\documentclass[11pt,letterpaper]{article}
\usepackage[T1]{fontenc}
\usepackage[utf8]{inputenc}
\usepackage{lmodern,amsmath,amsfonts,amssymb,amsthm,mathtools,booktabs,array,tabularx}
\usepackage[letterpaper,top=0.97in,bottom=.98in,left=.96in,right=.96in,headheight=14pt,footskip=31pt]{geometry}
\usepackage{microtype,xcolor,graphicx,fancyhdr,needspace,titlesec,adjustbox}
\colorlet{ink}{black}
\colorlet{accent}{black}
\colorlet{quiet}{black}
\colorlet{rulecolor}{black}
\usepackage[unicode,colorlinks=true,linkcolor=blue!64!black,urlcolor=blue!64!black,citecolor=blue!64!black,bookmarksnumbered=true,bookmarksdepth=1]{hyperref}
\hypersetup{pdftitle={Cubic Thue equations F(x,y)=1. At most six solutions with one exception},pdfauthor={David V. Chudnovsky, Gregory V. Chudnovsky},pdfsubject={Cubic Thue equations and integral points}}
\allowdisplaybreaks[1]
\newcommand{\running}{Overview}
\newcommand{\edition}{Six}
\titleformat{\section}{\centering\large\scshape}{\thesection.}{.5em}{}
\titleformat{\subsection}{\large\bfseries}{}{0pt}{}
\titlespacing*{\section}{0pt}{0pt}{9pt}
\titlespacing*{\subsection}{0pt}{9pt}{2pt}
\newcommand{\startchapter}[3]{\clearpage\renewcommand{\running}{#2}\section{#3}\label{ch:#1}}
\newcommand{\head}[1]{\par\Needspace{4\baselineskip}\subsection*{#1}}
\newcommand{\smhead}[1]{\par\Needspace{3\baselineskip}\smallskip{\bfseries\color{ink}#1}\enspace}
\newcommand{\page}[1]{\head{#1}}
\newcommand{\casehead}[1]{\par\Needspace{5\baselineskip}\medskip\noindent{\sffamily\small\bfseries\color{accent}#1}\par\nobreak}
\DisableLigatures{encoding=T1,family=lmtt}
\newcommand{\file}[1]{\texttt{\detokenize{#1}}}
\newcommand{\e}{\mathrm e}
\newcommand{\Z}{\mathbb Z}
\newcommand{\Q}{\mathbb Q}

\newcommand{\C}{\mathbb C}
\newcommand{\vol}{\operatorname{vol}}

\newcommand{\sP}{\mathcal P}

\newcommand{\LL}{\Lambda}
\newcommand{\eps}{\varepsilon}
\newcommand{\spr}{\operatorname{spr}}
\newcommand{\ord}{\operatorname{ord}}
\newcommand{\Nm}{\operatorname{N}}

\newtheorem*{thm}{Theorem}
\newtheorem{lem}{Lemma}
\newtheorem*{prop}{Proposition}
\newcommand{\xref}[1]{\S\ref{ch:#1}}

\begin{document}
\thispagestyle{plain}
\begin{center}
{\large\bfseries CUBIC THUE EQUATIONS \(F(x,y)=1\)\\[4pt]
AT MOST SIX SOLUTIONS WITH ONE EXCEPTION\par}
\vspace{1.35em}
{\small DAVID V. CHUDNOVSKY,\quad GREGORY V. CHUDNOVSKY\par}
\end{center}
\smallskip
\begin{quotation}\small\noindent
\textsc{Abstract.} Let \(F\) be an irreducible integral binary cubic form of discriminant \(D\). We prove that, if \(D\ne49\), the equation \(F(x,y)=1\) has at most six integral solutions. The bound is sharp.

For large positive \(D\), seven solutions would have to fall into three types, with three solutions of one type and two of each of the others. An interpolation determinant bounds the first solution of the triple, and a pair of Pad\'e forms bounds the second. On removing the last solution of each type we are left with four points. The three units obtained by taking their ratios to the first point satisfy one of five multiplicative relations.

We exclude these relations by determinant estimates and finite computations. In the one case in which the determinant can vanish, three lines in the logarithmic plane must be concurrent. This gives a further integral obstruction. Appendix~A gives a separate proof of the bound seven.
\end{quotation}
\medskip
\begin{thm}
Let \(F(X,Y)\in\Z[X,Y]\) be a homogeneous cubic irreducible over \(\Q\), and let \(D=\operatorname{disc} F\). If \(D\ne49\), then
\[
N_F=\#\{(x,y)\in\Z^2:F(x,y)=1\}\le6.
\]
\end{thm}
An irreducible cubic has nonzero discriminant. For \(D<0\), Delone and Nagell independently proved that \(N_F\le5\) (see \hyperlink{sourceB}{[B, p.~1509]}). We therefore assume \(D>0\) in what follows.

The bound is best possible. For \(X^3-3XY^2-Y^3\), of discriminant 81, these six points give \(1\).
\[
(-3,2),\ (-1,1),\ (0,-1),\ (1,-3),\ (1,0),\ (2,1).
\]
The exception is necessary. The form \(X^3+X^2Y-2XY^2-Y^3\) of discriminant 49 represents unity at
\[
(-9,5),\ (-1,-1),\ (-1,1),\ (-1,2),\ (0,-1),\ (1,0),\ (2,-1),\ (4,-9),\ (5,4).
\]
Both examples are irreducible by the rational root test. We count ordered pairs. As \(F\) has odd degree, exactly one of \((x,y)\) and \((-x,-y)\) represents \(1\) whenever \(|F(x,y)|=1\).

\vfill
\noindent\rule{.34\linewidth}{.35pt}\par
{\footnotesize\setlength{\parskip}{.15em}
\textit{Date.} 20 December 2026.\par
\textit{2020 Mathematics Subject Classification.} Primary 11D25. Secondary 11D59, 11J68, 11R16.\par
This work was developed with AI assistance from GPT (OpenAI) and Claude (Anthropic), including the derivation, verification and exposition of the mathematical arguments and the design, implementation and independent checking of the computations. Gemini (Google) also assisted with Appendix~A.\par}
\clearpage{\small\hypersetup{linkcolor=black}\setlength{\parskip}{.06em}\tableofcontents}
\startchapter{structure}{Introduction}{Introduction}
How often can an irreducible integral binary cubic form represent unity? The companion paper~\hyperlink{sourceC}{[C]} gives the bound eight with one exception. Here we reduce eight to six. For the history of the problem and references to earlier work we refer to the introduction of~\hyperlink{sourceC}{[C]}.

The conjecture of Nagell, Peth\H{o} and Lippok \hyperlink{sourceB}{[B, Conjecture~1.7]} predicts \(N_F\le5\) outside five equivalence classes. Besides the form of discriminant \(49\), these are the four forms of discriminants \(81,229,257\) and \(361\), each with six solutions.

For sufficiently large \(D\), \hyperlink{sourceC}{[C, Theorem~1]} gives the bound five. The explicit threshold in \hyperlink{sourceC}{[C, Remark~4.2]} leaves a range far beyond direct enumeration. The proofs of the bounds six and seven given here are independent of \(abc\).

Normalize the three real linear factors to have sum zero and product \(F\). At a solution the factor of least absolute value determines its \emph{type}. We order the solutions of each type by increasing \(s\), where \(\exp(-2s)\) is this least absolute value.

Why is the next step to \(N_F\le5\) difficult? Seven solutions force three of the same type. Six can occur in three pairs. Indeed, for the form of discriminant \(81\) on the first page, \((x,y)\mapsto(y,-x-y)\) preserves the form and cycles its three real linear factors, hence the three types. The six displayed solutions form two orbits of length three. If we remove the last solution of each type, only three points remain. Our argument for large discriminants needs four. We do not yet know how to close this gap.

A possible approach to this remaining problem is suggested by the recent work of OpenAI on absolute spectral height inequalities~\hyperlink{sourceO}{[O]}. It would be interesting to adapt these methods to the cubic Thue equation, in order to obtain explicit bounds for the Hessian.

\head{The three ranges}
A solution is primitive. Taking it as the first column of a unimodular substitution makes the form monic. Section~\ref{ch:height} shows that \(D\ge49\), so it suffices to treat \(D>49\).

Suppose there are at least seven solutions. We use two estimates.
\begin{enumerate}
\item For a single solution of parameter \(T\), an upper bound proportional to the area of a suitable unit lattice, subject to an absolute floor, controls the integer coefficients that may occur in a search. See \xref{height}.
\item In a pair \(s<T\) of one type, \(s<3\rho+1.736\), with \(\rho=(\log D)/6\). For a triple \(a<b<T\), also \(a<2\) if \(\rho\ge3.5\). The pair estimate in \xref{pair} applies to \(b,T\) as well. Sections~\ref{ch:method}--\ref{ch:first} prove the triple estimate.
\end{enumerate}
The finite searches start with a pair from a triple. The endpoints in the table are inclusive.
\begin{center}
\begin{tabular}{@{}llr@{}}\toprule
Original discriminant & Argument & Section\\\midrule
\(50\) to \(1\,318\,815\,734\) & One Hessian cutoff, all three types &\ref{ch:base}\\
\(1\,318\,815\,735\) to \(2^{54}\)& Marked-pair census &\ref{ch:census}\\
\(17\,136\,721\,293\,134\,891\) and above& Four marks &\ref{ch:weights}--\ref{ch:high}\\\bottomrule
\end{tabular}
\end{center}
The first boundary is \(\lfloor\e^{21}\rfloor\). The last range starts at \(\lceil\e^{37.38}\rceil\), corresponding to \(\rho\ge6.23\). Its overlap with the census contains \(877\,677\,216\,347\,094\) integers. The base calculation requires the pair bound and the uniform height theorem. It precedes any use of a numerical hypothesis on the first point of a triple.

\head{Four marks and the five placements}
In the last range two different triples would force two small nonproportional integral columns with determinant of absolute value less than one. A fourth point on the same type is ruled out by the gap. The only distribution is therefore \(3,2,2\). Write
\[
 (A,B,B'),\qquad(C,C'),\qquad(E,E')
\]
in increasing parameter order on the three types, with \(A\) the identity of the order and \(C\) no later than \(E\). We also write \(D_0\) for \(E\) when \(E\) denotes an error bound. Call \(A,B,C,E\) the marks and the primed points the mates. The ratios \(X=B/A,\ Y=C/A,\ Z=E/A\) are units of norm one. The same letters in additive formulas denote their absolute logarithm vectors. Section~\ref{ch:weights} gives a positive primitive relation
\[
 X^lY^mZ^n=1.
\]
We call the ordered triple \((l,m,n)\) the \emph{placement}. When the three coefficients are single digits we write \(lmn\) for it. After \xref{distinct} only five possibilities remain.
\begin{center}
\begin{tabular}{@{}llp{.47\linewidth}@{}}\toprule
Placement & Relation & Method\\\midrule
121, 211 & \(XY^2Z=1,\ X^2YZ=1\) & A unit basis and a homogeneous approximation on one chord.\\
131, 311 & \(XY^3Z=1,\ X^3YZ=1\) & A trace sieve, then an isolated term in a cyclic determinant.\\
111 & \(XYZ=1\) & A split cubic, followed by signed cancellation and concurrence.\\\bottomrule
\end{tabular}
\end{center}
The important distinction is whether the leading term in the cyclic integer is isolated. In 111 cancellation leaves the possibility that the integer vanishes. This describes a common point of three lines. The final argument constructs a different integer which is provably nonzero.

\head{Conventions for reading the proof}
The marked generator is an integral translate of \(q\) times the original generator, up to sign. Its order has discriminant \(\Delta=q^6D\) and scale \(r=\rho+\log|q|\). We prove that all partners are represented in the new order before applying theorems there. In particular the inequality \(r\ge8.08\) can hold even when \(\rho<8.08\). A marking determinant, a lattice index and a common denominator refer to different integers throughout.

Brackets are determinants in the first two log coordinates. Logs are natural unless marked with a base. We use \(H_F\) for the Hessian when a distinction is necessary. In a height estimate \(H\) is an area times a scale, possibly enlarged by a floor. Locally a root is denoted by \(\beta\) in norm coordinates \(x+y\beta\) and by \(\alpha=-\beta\) for \(x-y\alpha\). Relabeling the embeddings reverses transverse signs if the orientation changes.

Equation numbers are local to the argument in which they occur. A reference to a part identifies a heading within a section. For a summary of the ranges, see page~\pageref{ch:finish}. The appendix beginning on page~\pageref{appseven} has its own numbering and notation. The references are collected at the end of the paper. Its proof is independent of the six-solution argument.
\startchapter{height}{Uniform height}{Normalized factors and a uniform height bound}
\head{Uniform height theorem}
Let \(F\) be an irreducible integral binary cubic of positive discriminant \(D\), and put \(\rho=(\log D)/6\). Fix any solution \(A\) of \(F=1\). Work in monic coordinates at \(A\), with order \(\mathcal O=\Z[\beta]\). For any solution \(S\) of \(F=1\), let \(T(S)\) be minus half the logarithm of the least absolute value of its three normalized factors, as in Part 1.

Let \(\Lambda_*\) be any full-rank sublattice of the log lattice of norm-one units of \(\mathcal O\). Its area \(V_*\) is measured in the first two log coordinates. Assume its minimum nonzero spread exceeds \(23.54\), where spread is the largest coordinate minus the smallest. Then every solution satisfies
\[
   \boxed{\quad T(S)<25000\,\max\big\{3700,\ V_*\max(8,\rho)\big\}.\quad}
\]
The lattice may be chosen before the solution. No restriction is imposed on its coset in the full lattice of unit logs.

\head{Direct use in the original order}
If \(\rho\ge8.08\), the full log lattice itself suffices. Writing \(V\) for its area gives
\[
                        T(S)<25000\max(3700,\rho V).
\]
For arbitrary \(\rho\), multiplying every vector by the positive integer \(\nu=1+\lfloor23.54/(3\rho-\log 2)\rfloor\) suffices, with \(V_*=\nu^2 V\). A smaller lattice index may suffice if a sharper lower bound on spread is available.

\head{Proof outline}
Part 1 gives the normalization. Part 2 gives the lattice bounds. Part A proves the two-logarithm estimate. Part B handles a ratio of opposite gaps which is a unit in the splitting field. In the complementary case Part C constructs an interpolation determinant and proves its rank. Part D estimates that determinant by the product formula and a disk argument.

The two cases use the same final constant. The argument requires no triple of solutions and no special relation among marked solutions. The threshold \(3700\) permits the same estimate in the split census at \(12<r\le15\) and in the ordered \(311\) argument.
\head{1. Monic coordinates and the type of a solution}
A solution \(A\) is primitive, so extend \(A\) to an integral basis of determinant one. With respect to that basis the form has leading coefficient one. Thus it is \(\operatorname{Nm}(x+y\beta)\) for an integral generator \(\beta\) of a totally real cubic field. Here the monic coordinates identify \(A\) with \(1\), and a solution is a norm-one unit of \(\mathcal O=\Z[\beta]\) in the linear span of \(1,\beta\) over \(\Z\). The discriminant of this order is \(D\).

\smhead{A lower bound on the discriminant.}
In fact \(D\ge49\). Project the real embedding lattice of \(\mathcal O\) orthogonally off \((1,1,1)\). The area is \(\sqrt{D/3}\), since \(1\) extends to an integral basis. A shortest nonzero projected vector has squared length at most \(2\sqrt D/3\) by planar Gauss reduction. Choose its lift up to sign and integral translation with trace \(t=0\) or \(1\). If its polynomial is \(x^3-tx^2+qx-n\), this squared length is \(2(t^2-3q)/3\). So \(D<49\) forces
\[
      (t,q)=(0,-1),(0,-2),(1,0),(1,-1).
\]
For integral \(n\ne0\), the polynomial discriminant
\(t^2q^2-4q^3-4t^3n+18tqn-27n^2\)
can be positive here only at \((0,-2),\ n=\pm1\), when \(-n\) is a root. This contradicts degree three.

\smhead{The normalized factors.}
Put \(\rho=\frac16\log D>.64\), with natural logarithms throughout. Write \(\beta_i\) for the roots, \(\delta_i=\beta_j-\beta_k\) in cyclic order, and \(w\) for the real cube root of \(\prod\delta_i\). Then \(|w|=\e^\rho\). For a solution \(S=(x,y)\) use
\[
     \lambda_i(S)=\delta_i(x+y\beta_i)/w,\qquad
     U_i(S)=\log|\lambda_i(S)|.
\]
The \(\lambda_i\) add to zero and have product one. This normalization is intrinsic up to permutation. Indeed the three distinct linear factors have a unique relation up to scale. Sum zero fixes their relative scaling and their product \(F\) fixes the remaining real cube root.

The type is the index of smallest magnitude. Two equal least magnitudes would be equal negative factors, and cycling the equality of their numerators by a Galois three-cycle would give three equal factors. Hence the type is unique.

In cyclic positions starting at the type, the log vector has the form
\[
 U(S)=(-2t,t+p_t,t-p_t),\qquad
 t=T(S)>\tfrac16\log 2>.115,\qquad
 |p_t|=\theta(t)=\operatorname{arsinh}(\e^{-3t}/2)<.347.
\]
Indeed the largest factor is positive and the other two are negative. The formulas follow by sum and product. Equality of the two least magnitudes would occur at \(t=\log(2)/6\). We order the points on each type by increasing \(t\). Equal parameters on one type would give equal least factors and hence the same solution.

\smhead{Gap.}
For distinct solutions \(S,R\), direct expansion at two different embeddings gives
\[
 |\lambda_i(S)\lambda_j(R)-\lambda_j(S)\lambda_i(R)|
        =\e^\rho|\det(S,R)|\ge\e^\rho.                         \tag{1}
\]
Proportional solutions would coincide. On one type with parameters \(t<T\), use the least position and one other. The upper bound is
\[
 \e^{T-2t}\left(\e^{\theta(T)}+\e^{-3(T-t)+\theta(t)}\right).
\]
It follows that \(T\ge 2t+\rho-1.041>2t-.402\). If \(\rho\ge8.08\), this first gives \(T-t>7\), and substitution gives \(T\ge2t+\rho-.000085\).

\head{2. Minimum spread and area}
By the unit theorem the norm-one units of the order have log vectors forming a lattice of rank two in the sum-zero plane. Indeed the order has finite index in the maximal order, and a power of every unit of the latter is one modulo the conductor. The norm condition has index at most two. Write \(V\) for the area of this lattice in the first two coordinates.

The spread of a log vector is its largest coordinate minus its smallest. For a nonidentity norm-one unit the Vandermonde on its three conjugates is a nonzero integral multiple of \(\sqrt D\) in modulus. Indeed the unit has degree three and its powers \(1,\epsilon,\epsilon^2\) form an integral sublattice in \(\mathcal O\). If the magnitudes of the conjugates are \(h_1\ge h_2\ge h_3\), the Vandermonde is at most \(2h_1^2 h_2=2h_1/h_3\). Put \(x=h_2/h_1,\ y=h_3/h_2\). For the middle sign different, use
\[
 (1+x)(1+y)(1-xy)\le 2(1+xy)(1-xy)\le2.
\]
The first inequality is \((1-x)(1-y)\ge0\). For a different extreme sign use \((1+x)(1+xy)(1-y)\le2\) or interchange \(x,y\). The common sign is immediate.

Thus the minimum nonzero spread is at least \(3\rho-\log2\). The log map is injective on the norm-one units. In the sum-zero plane the hexagon of spread at most one has area one in our coordinates. Indeed successive differences map it to the region \(|x|,|y|,|x+y|\le1\) with Jacobian three. Packing open hexagons of half the minimum spread gives
\[
                  V\ge (3\rho-\log2)^2/4>.375.
\]

\head{Choosing the lattice and the scale}
If \(\rho\ge8.08\) then \(3\rho-\log 2>23.54\). The multiple stated at the beginning of this section works in the remaining cases as well. For any chosen sublattice with minimum spread exceeding \(23.54\) we have \(V_*>23.54^2/4>138\). Set
\[
               R=\max(8,\rho,3700/V_*),\qquad H=RV_*.
\]
It is enough to prove \(T<25000H\), which is the assertion in Part B. The notation \(R\) in Part A is local to the rectangle of interpolation points.

\smhead{Numerical checks.}
The script \file{height3700.py} with option \file{--height} checks the scalar comparisons by rational enclosures. It checks both the unit case and the nonunit determinant inequalities. This part of the proof has no enumeration of forms or solutions.

\head{A. Two logarithms and a direct rank test}
Parts A to D give a direct interpolation argument following the method of Laurent~\hyperlink{sourceL}{[L]}. We include the rank argument for the rectangles needed here.

Put \(\eta=54,\ d=(\eta+\eta^{-1})/2\). Use positive arguments \(\alpha,\beta>1\) in a real cubic splitting field of degree \(f=3\) or 6. In degree six assume that one transposition simultaneously inverts both. This holds for absolute off-type ratios, since the absolute value just selects a sign and a common permutation sign on the gaps cancels. It persists for products and inverses. Write \(\mathrm h\) for absolute logarithmic height.

\smhead{Estimate.}
For positive integers \(b_1,b_2\) put \(\Lambda=b_2\log\beta-b_1\log\alpha\). Take integers \(M\ge2,\ K\ge501,\ R_2,S_2\ge1\), set \(R=M+R_2-1,\ S=S_2,\ n=KM\), and suppose \(RS\ge n\),
\[
 R_2S_2>(K-1)M,\qquad
 (u,v)\mapsto b_2u+b_1v\ \text{injective for }(u,v)\in([0,R_2)\times[0,S_2))\cap\Z^2 .
\]
Write
\[
 \begin{aligned}
 A_1&\ge 6\mathrm h(\alpha)+(d-1)\log\alpha,\quad
 A_2\ge 6\mathrm h(\beta)+(d-1)\log\beta,\\
 B_0&\ge\max\{1,1.125((R-1)b_2+(S-1)b_1)/K\},\qquad
 \gamma=1/4-n/(12RS).
 \end{aligned}
\]
If
\[
 K(.92M-1)\log\eta>
 6\log n+11+3(K-1)\log B_0+\gamma M(RA_1+SA_2),                    \tag{5}
\]
then \(MS|\Lambda|/(4b_2)>\eta^{-.6n}\).

\smhead{Rank.}
On the full rectangle of integer points \(0\le u<R,\ 0\le v<S\) use the rows
\(\binom{b_2u+b_1v}{i}(\alpha^u\beta^v)^\ell\) with \(0\le i<K,\ 0\le\ell<M\).
A dependence gives an equation \(\sum_\ell P_\ell(x)y^\ell=0\) at \(x=b_2u+b_1v,\ y=\alpha^u\beta^v\), with \(J>0\) nonzero polynomials of degrees \(<K\). At any point of the smaller rectangle translate \(u\) by \(s=0,\ldots,J-1\). The matrix
\[
                  \big(\alpha^{s\ell}P_\ell(x+b_2s)\big)_{s,\ell}
\]
on these \(J\) indices kills \((y^\ell)_\ell\). Its determinant has degree at most \(J(K-1)\) and leading coefficient a nonzero Vandermonde times the leading coefficients. The distinct \(x\)'s outnumber this degree, a contradiction. Choose a nonzero square minor.

\clearpage
\head{Centering and the product formula}
Center \(\ell\) by subtracting \((M-1)/2\), denoting the result by \(\lambda\). Divide the determinant by the corresponding column factors. For half-integral powers apply the product formula to the square and divide the logarithms by two. The centered determinant \(C\) has the same absolute value at the \(f/3\) chosen embeddings, by reversal of the exponential blocks under inversion. This works throughout these parts. Integer binomial entries are retained at all finite places.

In any permutation term \(|\sum\lambda u|,|\sum\lambda v|\) are bounded by \(G_1=\gamma nMR/2,\ G_2=\gamma nMS/2\), respectively. For the first, rearrange both lists increasingly. View them as quantiles on \([0,1]\), centering \(u\) by \((R-1)/2\). Replace the first by \(M(t-1/2)\), which can only increase the integral since the previous quantile is its blockwise mean. Spread each \(u\)-atom uniformly over the interval of width one about it, for the same reason. The resulting density is bounded by \(S/n\), so for \(t\ge1/2\) its quantile is at most \(R/2-(1-t)n/S\). Use the reflected bound on the other half. Thus the first bound is
\[
  2nM\int_{1/2}^1(t-1/2)(R/2-(1-t)n/S)\,dt=G_1.
\]
Reflect \(u\) for the opposite inequality, and interchange \(u,v\) for the second sum.

Center \(u,v\) to \(u',v'\) also in the exponent. The row factors multiply to one. Put \(X=b_2u'+b_1v'\). Within each exponential block replace the binomials by \(X^i/i!\) and then use the monic Chebyshev polynomials of the same degrees divided by \(i!\). Both operations are triangular with unit diagonal. With \(D=(R-1)b_2+(S-1)b_1\), the monic norms are at most \(2(D/4)^i\). The polynomial and permutation cost at any real place is at most
\[
                       B=n!\,2^n B_0^{n(K-1)/2}.
\]
Indeed \(\sum_{i<K}\log i!\ge\sum_{i<K}(i\log i-i)\) and convexity gives
\(\sum_{i<K}i\log i\ge K(K-1)\log K/2-K^2/4\)
by the trapezoidal rule, with the convention \(0\log0=0\) given by continuity. Use \(\exp(1+K/(2K-2))/4<1.125\).

The absolute local logs of an argument \(\xi\) sum, with local degrees, to \(2f\mathrm h(\xi)\). Thus bounding the two other groups of real embeddings by \(B\) times their exponential cost and using the ultrametric inequality at finite places gives
\[
 \log|C|\ge-2\log B
   -G_1(6\mathrm h(\alpha)-\log\alpha)-G_2(6\mathrm h(\beta)-\log\beta).   \tag{6}
\]

\clearpage
\head{A disk estimate and the analytic upper bound}
For an entire function \(f_0\) of order of vanishing at least \(a\) at zero with \(|f_0(z)|\le C_0\exp(M_0|\Re z|)\), one has
\[
               |f_0(1)|\le C_0\,\eta^{-a}\exp(dM_0).             \tag{7}
\]
Indeed put \(R_0=(\eta-\eta^{-1})/2,\ z=2R_0w/(1-w^2),\ H_0=R_0(1+w^2)/(1-w^2)\). Both \(H_0\pm z\) have positive real parts on the disk. Apply Schwarz's lemma to \(f_0(z)\exp(-M_0H_0)\) at \(w=1/\eta\). Real lower bounds \(a\) are allowed by rounding up, and negative ones give a weaker estimate.

For the chosen embedding introduce two analytic variables and take the determinant with entries
\[
       \frac{X^i}{i!}\exp\{\lambda z X(\log\alpha)/b_2\}
                         \exp\{\lambda w v'\Lambda/b_2\}.
\]
At \(z=w=1\) this is \(C\). The coefficient of \(w^h\) vanishes to order at least
\[
               n K(.92M-1)/2-.6nh
\]
in \(z\). In fact expand the second exponential separately in each row. If \(n_j\) rows use degree \(j\), their final powers of \(X\) in a nonzero term must be distinct, since the extra column factor is \((v')^j\). The sum of final powers plus \(.6nh\) is therefore at least
\[
   \min_{\sum n_j=n}\sum_j\left(\tfrac12 n_j(n_j-1)+.6nj n_j\right)
                =.92n^2/2-n/2
\]
for real nonnegative \(n_j\), by the minimizing values \(.8n,.2n,0,\ldots\). Subtract the original powers, of sum \(n(K-1)/2\).

For the coefficient bound make the Chebyshev replacement before extracting coefficients. It preserves the full analytic determinant. The first exponential contributes at most
\[
          M_0=G_1\log\alpha+G_2\log\beta+G_2|\Lambda|/b_2
\]
as multiplier of \(|\Re z|\) in a permutation term. Under the negation of the conclusion of (5) each second exponential contributes at most \(\eta^{-.6nj}/j!\) in degree \(j\). Also \(dG_2|\Lambda|/b_2<1\). Apply (7) coefficientwise. The perturbation cost cancels the loss in order, and the remaining factorial weights sum to \(\e^n\). Thus
\[
           \log|C|\le\log B+n+dM_0-\tfrac12 nK(.92M-1)\log\eta .
\]
Combine with (6) and divide by \(n/2\). The resulting inequality contradicts (5).

\head{B. Applications of the two-logarithm estimate}
\smhead{A useful rectangle.}
Let \(x_0=.23\), \(A_1,A_2\ge80\), and suppose the coefficients \(b_1,b_2\) are coprime. For \(J\ge5\) put
\[
 \begin{aligned}
  M&=\left\lceil\frac{3J+\log54+.05}{.92\log54-.36/x_0}\right\rceil,\qquad
  K=\lceil x_0^2 M A_1A_2\rceil,\\
  R_2&=\lceil x_0 M A_2\rceil,\qquad S_2=\lceil x_0 M A_1\rceil .
 \end{aligned}
\]
Then \(M\ge10,\ K>2360,\ R_2S_2>(K-1)M\), and adding \(M-1\) to the first side gives \(RS\ge KM\). We have
\[
 R\le.2425M A_2,\quad S\le.2318M A_1,\qquad
 \gamma<.172.
\]
Here \(R\le x_0MA_2+M\) and \(S\le x_0MA_1+1\). Consequently the last cost in (5) divided by \(K\) is \(<.36M/x_0\) and the term \((6\log n+11)/K\) is \(<.05\). Whenever \(\log B_0\le J\) for the least permissible \(B_0\), (5) holds. If \(R_2\le b_1\) or \(S_2\le b_2\), injectivity follows from coprimality.

For the other case use the elementary bound
\[
   -\log|\log\xi|\le6\mathrm h(\xi)+6\log2+1\qquad(\xi>0,\ \xi\ne1)
\]
in a field of degree at most six. It follows by the product formula on \(\xi-1\), using \(|\xi-1|\le\e|\log\xi|\) when \(|\log\xi|\le1\). Taking \(\xi=\beta^{b_2}\alpha^{-b_1}\), the right side is then at most \(2x_0M A_1A_2+6\log2+1\). If the injectivity test holds, (5) applies directly. Since \(.6(\log54)7x_0^2>2x_0+.01\), both cases give, when \(\Lambda\ne0\),
\[
 -\log|\Lambda|\le .6(\log54)(x_0^2+.0001) M^2 A_1A_2
                      +\log(MS)+6.                                     \tag{8}
\]

\smhead{The uniform assertion.}
Let \(\Lambda_*\) be any rank-two sublattice of norm-one unit logs of the monic order, of minimum nonzero spread greater than \(23.54\). Its area in the first two coordinates is \(V_*>138\) by the hexagon estimate. Take
\[
     R\ge\max(8,\rho),\qquad H=RV_*\ge3700 .
\]
We prove for \emph{every} solution \(S'\) that \(T=T(S')<25000H\). There is no assumption on other solutions or on a multiplicative relation. Fix the two positions other than its type. The absolute ratio of a unit at these positions is \(1\) only for a rational unit. Indeed equal absolute values at two embeddings force its square to be rational, hence the unit itself is rational. Thus ratios of independent norm-one units are multiplicatively independent.

\clearpage
\head{When a ratio of gaps is a unit}
Suppose the ratio of the two opposite gaps is a unit in the maximal order of the splitting field. By transitivity and inversion, all gap ratios are units. Then \(\delta_i^3/\prod_j\delta_j\) are conjugate units of the cubic field, since the stabilizer of \(i\) fixes this expression, and their product is one. Multiplying by the cube of \(S'\) shows that \(3U(S')\) belongs to the norm-one log lattice of the maximal cubic order.

Use a Gauss-reduced basis \(v_1,v_2\) of this lattice, of Euclidean lengths \(l_1\le l_2\) in the sum-zero plane. Write \(V_0\) for its area in the first two coordinates. Each nonidentity norm-one unit generates an order of discriminant at least 49 by Part 1. Its spread is at least \(\log(7/2)>1.25\) by the Vandermonde bound. Thus
\[
      V_*\ge V_0> .39,\qquad l_1>1.25/\sqrt2,\qquad l_1l_2\le2 V_0 .
\]
Here we used the Euclidean area \(\sqrt3 V_0\) and the reduced angle. Put \(V_1=\max(1,V_0)\). If \(T\ge25000H\), then \(x=T/V_1\ge200000\). Write \(3U(S')=p v_1+q v_2\). Its length is below \(7.35T\). Taking areas gives
\[
                |p|<4.25 T l_2/V_0,\qquad |q|<4.25 T l_1/V_0 .
\]
The two ratios of the basis units give a log combination of magnitude \(6\theta(T)<3\e^{-3T}\). For each ratio \(\xi_i\), inverted if needed, take \(A_i=\max(80,40l_i)\) in Part A. Indeed \(6\mathrm h(\xi_i)\le2\spr(v_i)\) by summing conjugate differences, and \((d+1)\sqrt2<40\). Also \(A_i\le91l_i\), hence
\[
                     A_1A_2\le7280 V_1 .
\]
Use \(A_2=40l_2\) or \(A_1=A_2=80\). If a coefficient vanishes or the terms have like signs, the elementary estimate preceding (8) gives \(3T-\log3\le A_2+6\log2+1\). This is impossible since \(A_2<207 V_1\).

Otherwise divide out the gcd. With \(b_1\le |p|,\ b_2\le |q|\), use \(J=\log(3x)\) in (8). The minimal \(B_0\) is at most \(3x\), since
\[
    \frac{1.125(.2425+.2318)4.25}{40x_0^2(.39)}<3,\qquad V_1/V_0\le1/.39 .
\]
Write \(M^+=(3\log(3x)+\log54+.05)/(.92\log54-.36/x_0)+1\). Then \(S<48MV_1\), \(M\le M^+\), and \((M^+)^2/x\) decreases for \(x\ge200000\). At that endpoint \(M^+<21.89\). Thus \(M^2<x\), and (8) gives
\[
  3T\le .6(\log54)(.053)(7280)V_1(M^+)^2+\log(48T)+8<2.23T .
\]
This contradiction completes the unit case.

\head{C. Lattice geometry and rank for three logarithms}
\smhead{The choice of a representative.}
We now treat a nonunit gap ratio. Use the scale \(R=H/V_*\) and lattice \(\Lambda_*\) of Part B. Choose a Gauss-reduced basis \(L_1,L_2\) in the Euclidean metric of the sum-zero plane. Its area in this metric is \(\sqrt3 V_*\). The first length is at least \(23.54/\sqrt2\), and the angle has sine at least \(\sqrt3/2\), so each spread is at most \(4V_*/23.54<.171V_*\).

Fix any solution \(S'\) with parameter \(T\), type \(i\) and other positions \(j,k'\). Choose integers \(b_1,b_2\) by rounding so
\[
       L_3=U(S')-b_1L_1-b_2L_2
\]
lies in the centered fundamental parallelogram. Its spread is at most \(.171V_*\) as well. The first two columns come from units, the third from the gaps times a unit of the original order. At the two off-type positions let \(\alpha_1,\alpha_2,\alpha_3\) be the absolute ratios of the corresponding entries. They are independent by Part B. Indeed a relation would either contradict independence of the two basis units or make some power of the gap ratio a unit. For \(q\in\Z^3\) set
\[
 u=\sum q_a L_a,\quad x=u_j-u_{k'},\quad y=3u_i,\quad z=6R q_3,\qquad P_t q=(tx,y,z).
\]
Thus \(x=\log(\boldsymbol\alpha^q)\). Since \(x=u_i+2u_j\), the determinant has modulus \(36tRV_*=36tH\). The vector \(\mathbf b=(b_1,b_2,1)\) is primitive and
\[
     P_t\mathbf b=(t\Lambda,-6T,6R),\qquad
       0<|\Lambda|=2\theta(T)\le\e^{-3T}.
\]

\smhead{Heights.}
The three real log magnitudes, one per inverse pair in degree six, are \(|x|,|(y+x)/2|,|(y-x)/2|\). The finite local logs come solely from the gap ratio. Bound each absolute log difference by the sum of its two absolute terms. The gaps are integral, their product has modulus \(\e^{3\rho}\), and every gap occurs twice in the three undirected pairs. The product formula gives total finite cost at most \(6\rho\) for the third argument after dividing by \(f/3\). Since \(R\ge\rho\),
\[
        6\mathrm h(\boldsymbol\alpha^q)\le |x|+\max(|x|,|y|)+|z|.   \tag{9}
\]

\clearpage
\head{The metrics and the plane alternative}
For \(t=27.03\) or \(d=(54+1/54)/2\), the shortest lattice length exceeds \(m_*=46.5\). Indeed \(|z|\ge6R\) if \(q_3\ne0\). Otherwise
\(\max(|x|,(|x|+|y|)/2)=\spr(u)>23.54\), so apply Cauchy--Schwarz. The covering radius is at most \(W=H\) by rounding all three coefficients. The cost is at most
\[
     \tfrac32(.171)V_*\sqrt{t^2+4}+3R<H
\]
using \(R\ge8,\ V_*>138\). Here we use the bound \(|3u_i|\le2\spr(u)\).

We prove in this remaining case that
\[
                      T<B_*H,\qquad B_*=25000.                  \tag{10}
\]
Assume \(T=B_*H\e^\tau,\ \tau\ge0\). Then \(T\ge92\,500\,000\,\e^\tau\). In what follows \(t=27.03\) and \(d=(54+1/54)/2\).

\smhead{No small plane through the solution.}
In the metric \(P_d\) let a rational plane through \(\mathbf b\) have full lattice area \(Q_0\le1040H\). Gauss reduce its lattice, taking vectors \(v_1,v_2\) in coefficient coordinates with lengths \(a_1,a_2\) in this metric. Then \(A_1=\sqrt3 a_1,\ A_2=\sqrt3 a_2\) both exceed 80 and are at most \(2Q_0/m_*<46H\) since the sine of the angle is at least \(\sqrt3/2\). Moreover \(A_1A_2\le 2\sqrt3 Q_0\). The product arguments \(\boldsymbol\alpha^{v_i}\), inverted as necessary, satisfy Part A with these height costs. By (9)
\[
 d|x|+\max(|x|,|y|)+|z|\le\sqrt3\,\|P_d v_i\|
\]
by Cauchy--Schwarz, using \(1+1/d<\sqrt2\) if the maximum is \(|x|\).

Write \(\mathbf b=pv_1+qv_2\). The coefficients are coprime and by taking areas,
\[
              |p|\le6.001T a_2/Q_0,\qquad |q|\le6.001T a_1/Q_0 .
\]
If one coefficient vanishes or both terms have the same sign, the individual estimate in Part B on a single argument contradicts \(|\Lambda|\le\e^{-3T}\). Otherwise apply (8) with
\[
       b_1=|p|,\quad b_2=|q|,\qquad
       J=\max(5,\log(1.36\cdot6.001 T/(Q_0x_0))).
\]
Indeed \(1.125(.2425+.2318)/(x_0\sqrt3)<1.36\), giving \(\log B_0\le J\) for the minimal choice. With \(N_0=H\e^\tau\), the bound \(Q_0>1\) gives \(M<100+3\log N_0\), \(S<46MN_0\), hence \(\log(MS)+6<3N_0\).

Replace \(M\) by \(M^+=(3J+\log54+.05)/(.92\log54-.36/x_0)+1\). We obtain
\[
 B_*\le 1+\frac{.6\log54}{3}(x_0^2+.0001)\, 3.465
                  \frac{Q_0}{H\e^\tau}(M^+)^2 .
\]
The right side is increasing in \(Q_0/(H\e^\tau)\), since \(J\ge5\) on the logarithmic branch. At 1040 it is below 23960, a contradiction. Lattice areas cannot decrease on passing to \(P_t\) since \(t>d\). Thus all such areas in \(P_t\) also exceed \(1040H\).

\clearpage
\head{Rank from projected curves}
Let \(\mathcal G=\mathbb C^2\times\mathbb C^\times\) have addition in the first factor and multiplication in the second, and let \(p\) project to the first factor. Work in a subgroup whose nonidentity elements all have multiplicative component of infinite order. For integers \(J,L'\ge2\) set \(M=3L'-2\). Suppose three finite sets \(E_1,E_2,E_3\) in this subgroup contain the identity and have sizes strictly greater than \(L'-1,16JL',MJ^2\), respectively. Suppose \(p\) is injective on \(E_3\) and every irreducible plane curve of degree \(s\) contains at most \(.45sMJ\) points of \(p(E_3)\).

Then the polynomials of total additive degree \(<J\) and multiplicative degree \(<L'\) have full evaluation rank on \(E_1+E_2+E_3\). We give the translation argument used in the earlier project rank lemma.

Suppose a nonzero polynomial \(P\) in this space vanishes on the sum. Remove all powers of the multiplicative variable. Set \(k_0=J-1,\ l=L'-1\), and write \(P_e(g)=P(g+e)\). The gcd \(R\) of \(P_e\), \(e\in E_1\), is purely additive. Indeed an irreducible factor involving the multiplicative variable, with at least two powers present, cannot be preserved up to scalar by a nonidentity translation. Compare the leading additive homogeneous terms at two different powers. The multiplier would have a nonzero power equal to one. A common factor would therefore give \(|E_1|>l\) distinct factors of \(P\) of positive multiplicative degree.

Put \(r_0=\deg R,\ m=k_0-r_0\). The family \(F_e=P_e/R\) has gcd one and bidegrees at most \((m,l)\). Take \(F_0\) and a generic linear combination of the family coprime to \(F_0\), possible by avoiding finitely many linear subspaces. Their common zero locus \(Z\) in the group is empty or a union of curves. All points of \(E_2+E_3\) outside \(R=0\) lie on \(Z\).

For a component \(C\), let \(d_C,e_C\) count intersections of its closure with a generic additive line cylinder and a generic fixed multiplicative coordinate. In \(\mathbb P^2\times\mathbb P^1\), with the two hyperplane classes \(h,h'\), the intersection product is bounded coefficientwise by
\[
                      m^2h^2+2mlhh'.
\]
Indeed use actual bidegrees for the closures. They have no common component of codimension one, including on the boundary. Discarding boundary curves and excess multiplicities only decreases the two bounds. Hence \(\sum d_C\le2ml,\ \sum e_C\le m^2\). Vertical lines contribute one to the second count and contain at most one point of \(E_3\).

\clearpage
\head{Completion of the rank argument}
A generic linear combination of \(P_e(\,\cdot+\sigma)\), for \(e\in E_1,\ \sigma\in E_2\), vanishes on \(E_3\) and cuts every nonvertical component on which some member is nonzero. By restriction to the curves this accounts for at most \(\sum(k_0 d_C+l e_C)\) points on the cut components. Including vertical lines we have at most \(2k_0ml+(l+1)m^2\).

For a remaining nonvertical component \(C\), every translate \(C+\sigma\) lies in \(R=0\) or is a component of \(Z\), by the common vanishing of the shifted family there. The translates are distinct. Invariance by a translation \((v,\lambda)\) with \(v\ne0\) and \(\lambda\) of infinite order would give a two-dimensional subset in the closure, since \((nv,\lambda^n)\) is Zariski dense in \(\mathbb C v\times\mathbb C^\times\). Indeed distinct exponential sequences multiplied by polynomials in \(n\) are linearly independent, by applying powers of shift minus each base to isolate one term. When \(v=0\) one obtains a vertical line instead, also impossible.

At most \(2ml\) of the translates are nonvertical components of \(Z\). Hence at least \(7/8\) of the shifts put a point on a remaining curve into the cylinder \(R=0\). For each fixed shift the plane curve test bounds the number of such points by \(.45r_0 MJ\). Averaging and including the original cylinder accounts for at most \((1+8/7).45r_0 MJ\le r_0 MJ\). Finally
\[
 M k_0^2-2k_0ml-(l+1)m^2
   =r_0((4l+2)k_0-(l+1)r_0)\ge r_0 M k_0 .
\]
Thus the total is strictly below \(MJ^2\), a contradiction.

\head{Use in the lattice}
Choose integral quotient coordinates for \(\Z^3/\Z\mathbf b\) and use them together with \(\boldsymbol\alpha^q\) as the image of \(q\). Independence gives the required subgroup property. Put
\[
 \begin{gathered}
 L=18,\quad L'=\lfloor L\e^{\tau/2}\rfloor,\quad u=L'/L,\quad
 \sigma=\tau-2\log u,\quad 0\le\sigma<2/(Lu),\\
 k_*=13.2,\qquad K=\lceil k_*^3 H u\e^\sigma\rceil,\quad M=3L'-2,\quad
 n=K(K+1)L'/2 .
 \end{gathered}
\]
Then \(8.5\cdot10^6<K<1.13 k_*^3Hu\) and \(KL'\le(k_*^3+1/3700)H L\e^\tau\).

\clearpage
\head{Checking the projected curve bounds}
Write \(\mathcal B(R)\) for the integer points with \(\|P_t q\|\le R\). For \(.031K\le J\le K\) use the images of the three balls
\[
 \begin{aligned}
 E_1&=\mathcal B(c g(HL')^{1/3}+W),\\
 E_2&=\mathcal B(c g(16HKL')^{1/3}+W),\\
 E_3&=\mathcal B(R_J),\qquad R_J=r_J+W,\quad r_J=c g(HMJ^2)^{1/3},
 \end{aligned}
\]
where \(c=.621,\ g=9.91\). The three cardinalities suffice by the covering radius and \((4\pi/3)c^3>1,\ g^3>36t\), using Voronoi cells. Also \(r_J>100W\) and
\[
 \frac{r_K}{K}\le\frac{cg}{k_*}(3L-2/u)^{1/3}\e^{-\sigma/3}
       \le D(u)\e^{-\sigma/3},\qquad D(u)=1.741+.023(1-1/u)
\]
by the tangent bound. Thus \(2R_J<4K<6T\), proving injectivity on \(E_3\) since any collision gives a nonzero multiple of \(\mathbf b\). The sum of the first two radii plus \(W\), divided by \(K\), is at most
\[
  cg\left(\left(\frac{L}{k_*^9H^2}\right)^{1/3}
     +\left(\frac{16L}{k_*^6H}\right)^{1/3}\right)
       +\frac{3W}{k_*^3 H}<.019.
\]
Volume comparison at \(2R_J+W\le2.03 r_J\) gives \(|E_3-E_3|<8.5MJ^2\). If \(s\ge2\) and \(a\) projected points lie on an irreducible degree \(s\) curve, then \(a(a-1)\le s^2|E_3-E_3|\) by intersecting with each nontrivial projected translate. No nonlinear irreducible plane curve is invariant by such a translation, since iteration would force a line. Thus \(a<.45sMJ\).

For a line, the preimages are collinear in the lattice, giving at most \(1+2R_J/m_*\) points, or their differences span a rational plane containing \(\mathbf b\). Indeed the lifted linear functional annihilates \(\mathbf b\) and all differences. In that plane take the shorter Gauss length \(a_0\) and area \(Q_0>1040H\). With row spacing \(Q_0/a_0\), the sum of section lengths in a disk is at most \(\pi R_J^2a_0/Q_0+2R_J\) by unimodality. The number of rows is at most \(1+2R_Ja_0/Q_0\). Using \(Q_0\ge\sqrt3 a_0^2/2\) gives the bound
\[
            \pi R_J^2/(1040H)+4.32 R_J/m_*+1<.441 MJ.
\]
Indeed \(R_J<1.01r_J\) and \(J/(HM)\le1.13k_*^3/(3L-2)\), so
\[
 \frac{\pi R_J^2}{1040HMJ}
 <\frac{\pi(1.01cg)^2}{1040}\left(\frac{J}{HM}\right)^{1/3}<.4301.
\]
For the other terms use \(R_J/J<6,\ M\ge52,\ J\ge.031K\). All rank hypotheses hold.

\head{D. Estimating the three-logarithm determinant}
In the full sum at \(J=K\) consider the columns in order of increasing norm \(\|P_t q\|\), keeping each column that increases rank. Use the rows
\[
     \binom{U}{i}\binom{V'}j(\boldsymbol\alpha^q)^\ell,\qquad
       i+j<K,\quad 0\le\ell<L',
\]
where \(U,V'\) are the two integral quotient coordinates. The \(n\) selected columns give a nonzero determinant. For \(.1\le v\le1\) take \(J=\lfloor v^{3/2}K\rfloor\ge.031K\). The smaller sum has rank at least \(J(J+1)L'/2\) by restricting rows. It lies inside radius \(K(.019+vD(u)\e^{-\sigma/3})\). Thus at least the fraction \(v^3-4/K\) of the selected columns lies within this radius. For a uniform selected column put
\[
 Y=\frac{(\|P_t q\|/K-.019)_+}{D(u)\e^{-\sigma/3}} .
\]
Then \(Y\le1\) and integration gives
\(\mathbb E Y^2\le3/5+(2/5)(.1)^5+4/K<.775^2\).
In particular
\[
 \frac1K\left(\mathbb E\|P_t q\|^2\right)^{1/2}
           \le .019+.775D(u)\e^{-\sigma/3}.                        \tag{11}
\]

\smhead{Arithmetic and directional bounds.}
Center the exponents \(\ell\) by subtracting \((L'-1)/2\), writing \(\lambda\) for the centered value. The same product formula argument as in Part A applies. For a linear coordinate \(l\), write \(\|l\|_2\) for the root mean square on the selected columns. By Cauchy--Schwarz,
\[
            \left|\sum\lambda l(q)\right|\le
                  \frac{nL'}{2\sqrt3}\|l\|_2
\]
in any permutation term, since the centered powers have mean square \((L'^2-1)/12\). Thus after division by \(nKL'/2\), the sum of the exponential costs at the other real and all finite places, together with the selected direction at multiplier \(d\) as in (7), is bounded by
\[
 \frac{d\|x\|_2+\|(y+x)/2\|_2+\|(y-x)/2\|_2+\|z\|_2}{\sqrt3 K}.
\]
Here the finite bound follows as in (9) with all column exponents multiples of \(q_3\). The two middle terms sum to at most \((\|x\|_2^2+\|y\|_2^2)^{1/2}\). Since \(t^2\ge1+d^2\), Cauchy--Schwarz bounds the display by the right side of (11).

\clearpage
\head{Polynomial cost on a disk}
Put \(X'=x+\Lambda y/(6T),\ Z'=z+ R y/T\). They vanish on \(\mathbf b\) and have absolute determinant \(6H/T\) in integral quotient coordinates, since two lifts together with \(\mathbf b\) have determinant one in modulus and \(y(\mathbf b)=-6T\). In degree \(a\) a linear change of two variables has determinant the \(a(a+1)/2\)-th power of its determinant, by triangularization. Thus changing the polynomial rows to \((X')^i(Z')^j\) contributes the factor \((T/(6H))^{S_0'}\) to the original determinant, where \(S_0'=n(K-1)/3=\sum i=\sum j\), besides the factorials \(1/(i!j!)\).

In coordinates \(tX',Z'\) the projection from \(tx,y,z\) has norm at most \(1+2R/T\le1+2/(B_*V_*)\). The largest selected radius gives \( (tX')^2+(Z')^2\le (K\Gamma_z/2)^2\), with \(\Gamma_z=3.572,\ \Gamma_z/t<\Gamma_x=.133\). Scale to the unit disk. For its coordinates \(\xi,\upsilon\) put \(z_0=\xi+\mathrm i\upsilon,\ h_0=\sqrt{1-|z_0|^2}\). In total degree \(a\) take the change to \(z_0^b\bar z_0^{a-b}\), whose determinant has modulus \(2^{a(a+1)/2}\). For \(c=a-b\), the coefficient of \(U^b V^c\) in
\[
         (z_0U+h_0 V)^b(-h_0 U+\bar z_0 V)^c
\]
is bounded by one, being a diagonal coefficient of a unitary symmetric power in an orthogonal basis. Indeed normalized sums of the tensor words for each monomial form an orthonormal basis. The coefficient is a polynomial with leading term \(\binom ab z_0^b\bar z_0^c\) by expansion and Vandermonde's identity. The lower terms are available in the same exponential block. All changes here are used only at real places.

The binomial leading factors save at least \(S_0'(1-6\log(K+1)/(K-1))\) in logarithms. In fact \(\log\binom ab\ge a\mathcal H(b/a)-\log(a+1)\) by the mode of the binomial distribution, with binary entropy in natural logarithms. Its integral is \(1/2\), and its grid sum is at least \(a/2-\log2\) by the positive variation bound. Hence each degree saves at least \(a(a+1)/2-2(a+1)\log(K+1)\). Summing proves the claim.

For the factorials,
\[
 \sum_{i=1}^{K-1}(K-i)i\log i
       \ge\int_0^{K-1}(K-1-x)x\log x\,dx
       =\frac{(K-1)^3}{6}(\log(K-1)-5/6).
\]
Compare on unit intervals ending at \(i\). Using \(\log i!\ge i\log i-i\), each factorial family saves per \(S_0'\) at least \(\log K-1-5/6-(3\log K+2)/K\).

\clearpage
\head{Order of vanishing and the final inequality}
Including the two disk scalings, the quotient factor and the two changes of basis, the polynomial cost at each real place apart from \(n!\) is at most \(S_0'(C+\tau)\) in logarithms, with
\[
 C=1.98+\log(B_*\Gamma_x\Gamma_z/24),\qquad 8<C<8.1843 .
\]
Indeed the constant before the logarithm need only exceed \(2(1+5/6+(3\log K+2)/K)-1-\log2+6\log(K+1)/(K-1)\). We may further allow \(4^n\) per real place.

At the chosen embedding use the polynomial rows in \(X',Z'\), times
\[
     \exp(\lambda\zeta X')\exp(-\lambda w y\Lambda/(6T)).
\]
With \(\zeta=w=1\) this is the centered determinant in the new coordinates. At fixed polynomial power \(j\) of \(Z'\) there are \(n_j=L'(K-j)\) rows. If \(a_h\) use perturbation degree \(h\) in \(w\), they must have distinct final powers of \(X'\) in any nonzero Taylor determinant, since the common column factor is \((Z')^j y^h\). Give \(w\) weight \(D_*=.45KL'\). The sum of final \(X'\) powers and the perturbation weight in this group is at least
\[
 \sum_h\big(a_h(a_h-1)/2+D_*h a_h\big)
     \ge -n_j/2+n_j^2/2-(n_j-D_*)_+^2/4.
\]
Minimize over real nonnegative \(a_h\) of sum \(n_j\). Only \(h=0,1\) are needed since \(n_j\le3D_*\). Summing, subtracting the original degree sum \(S_0'\) and dividing by \(nKL'/2\) gives at least \(.6111-.67/L'\). Indeed the increasing-function lower sum by integration contributes \((2/3-.55^3/3)K/(K+1)>.6111\) and the subtraction costs at most \(.67/L'\).

Now \(KL'<2T\) and \(n<4T^2\), since \(K L'\le(k_*^3+1/3700)H L\e^\tau\). Also
\[
          .45(k_*^3+1/3700)L\log54/3+1<24773<B_* .
\]
Hence \(L'K\Gamma_z|\Lambda|/(24T)\le54^{-D_*}\), since \(L'K\Gamma_z/(24T)<1\) and \(3T>D_*\log54\). The replacement of \(x\) by \(X'\) costs below one in logs even after multiplying by \(d\), as \(1000T^5\e^{-3T}<1\). As in Part A the disk changes preserve the entire determinant up to the computed constant before extraction of perturbation coefficients. Apply (7) to each coefficient in \(w\) with its order reduced by \(D_*\) times the coefficient index. This loss is canceled by the small perturbation. The remaining factorial weights sum to \(\e^n\).

\clearpage
\head{Completion of (10)}
Use the product formula as in (6). The three real copies of the polynomial cost, divided by \(nKL'/2\), contribute at most \(2(C+\tau)/L'\). The three permutation factors and allowances \(4^n\), together with the preceding \(\e^n\) and log error, cost at most
\[
              \frac{6\log n+11}{KL'}<.0001 .
\]
Here \(n\le(KL')^2\) and \(K>8.5\cdot10^6\). Use the preceding order estimate, (11) and \(\tau=2\log u+\sigma\). A nonzero minor therefore requires
\[
 (.6111-.67/L)\log54\ \le\
 .0001+.019+.775D(u)\e^{-\sigma/3}
              +\frac{2(C+2\log u+\sigma)}{Lu}.                      \tag{12}
\]
The right side is largest at \(\sigma=0,\ u=1\). Indeed \(\e^{-\sigma/3}\le1-.3\sigma\) for \(0\le\sigma\le2/L\), and \(.775(1.741)(.3)>2/L\). Also \(\log u\le u-1\) and \(.775(.023)<2(C-2)/L\). At that endpoint the left side exceeds 2.28914 and the right side is below 2.27775. This contradiction proves (10).
\startchapter{pair}{Paired solutions}{Two solutions on one type}
\head{1. Statement}

Let \(F\) be an irreducible integral binary cubic with discriminant \(D>0\). Consider integer solutions of \(F=1\). Put \(\rho=(\log D)/6\) and let \(s\le T\) be the two parameters of distinct solutions of a single type, defined below. Then
\[
\boxed{\ s<3\rho+1.736\ }.                 \tag{1}
\]

There is no upper bound on \(D\) or on \(T\). Only the two explicit forms constructed below are required.

The proof uses symmetric interpolation at three points. The balanced form can in principle vanish. A neighboring form with a monomial determinant gives an arithmetic contradiction in that case. The nonvanishing argument is essential.

\head{2. Normalized factors and the first gap}

Use a primitive solution as a first basis vector to make \(F(X,Y)=\prod_i(X-\alpha_iY)\) monic, and set
\[
\delta_i=\alpha_{i+1}-\alpha_{i+2},\qquad
 W=\delta_1\delta_2\delta_3,\quad w=\sqrt[3]{W}\ \text{real},
 \quad \ell_i(S)=X_S-\alpha_iY_S,\quad \lambda_i(S)=\delta_i\ell_i(S)/w .
\]

Indices are cyclic. Then \(W^2=D,\ |w|=e^\rho\). The normalized factors have sum zero and product one. Their absolute values are distinct. Opposite values would give a zero, while equality of signed values propagates to all three by the transitive 3-cycle after canceling \(w\), impossible. Two factors are negative, one positive. The factor of smallest magnitude is negative and determines the type. Label it 1. The log magnitudes are
\[
(-2s,s+p_s,s-p_s),\qquad
     2|\sinh p_s|=e^{-3s},\qquad s>(\log2)/6.
\]

The last bound follows from \(|p_s|<3s\). Use \(S,S'\) for the solutions at \(s,T\). We have the Hessian and determinant identities
\[
H_F(S)=-\det F''(S)/4=e^{2(\rho+s)}(1+e^{-6s}),\qquad
 |\det(\lambda_i,\lambda_j)(S,S')|=e^\rho|\det(S,S')|
\]
for distinct coordinates \(i,j\). Indeed \(H_F=w^2\sum\lambda_i^2/2\) by expansion, and the coefficient determinant of the two forms has modulus \(|W|/|w|^2\). The column determinant \(\delta=\det(S,S')\) is a nonzero integer. All numerical inequalities below can be checked by bounds.py.

First, \(\rho>1/2\). In the three real embeddings of \(\mathbb Z[\alpha_1]\) the lattice has covolume \(\sqrt D\). Nonzero elements have absolute norm at least one and hence sum of absolute embedding values at least 3. The open octahedron of radius \(3/2\) in the sum norm injects modulo this lattice. Its volume \(9/2\) gives \(\sqrt D\ge9/2>e^{3/2}\).

Suppose for contradiction \(s\ge3\rho+1.736\). Then \(s>3.236\), \(|p_s|,|p_T|<p=.000032\). The determinant in the least coordinate and one other gives
\[
1\le|\delta|\le e^{T-2s-\rho+p}+e^{s-2T-\rho+p}.
\]

In particular \(T>2s+\rho-.1\). We claim
\[
T>2s+\rho+.4.                             \tag{2}
\]

Otherwise the same bound gives \(|\delta|=1\). The cubic \(F(XS+YS')\) then has coefficients \(1,a,b,1\), with \(a,b\) the first two elementary symmetric functions of the conjugate ratios \(\ell_i(S')/\ell_i(S)\). Write \(R=e^{T-s}\). The ratios are \(R^{-2},\sigma R e^{\pm\eta}\) with \(\sigma=\pm1,\ |\eta|\le e^{-3s}\), by norm one and the offsets. Thus
\[
a^2-4b=4R^2\sinh^2\eta-4\sigma R^{-1}\cosh\eta+R^{-4}.
\]

Using \(e^{s+\rho-.1}<R\le e^{s+\rho+.4}\), the absolute value is at most
\[
16e^{-4s+2\rho+.8}+8e^{-s-\rho+.1}+e^{-4(s+\rho-.1)}<1 .
\]

Consequently \(a=2h,b=h^2\) for an integer \(h\). The discriminant and the Hessian at \((1,0)\) in the unimodular basis give \(D=4h^3-27,\ H_F(S)=h^2\). As \(D\ge21\), \(h\ge3\) and \(h^2<D\). This contradicts \(H_F(S)>D\) when \(s>2\rho\), proving (2).

\head{\protect\hypertarget{part.forms}{}3. The two forms}

Fix any integer \(t\ge1\) and put \(m=2t+1,\ n=3t+1\). Use variables \((U,V)\), \((R,S_0)\) for two binary arguments. For \(\epsilon=0,1\), put \(d=t+\epsilon,\ N=n+\epsilon=m+d\), and take
\[
c_i=(-1)^{N-i}\binom{N}{i}\binom{i-t-1}{d},\quad
 H_\epsilon=\sum_{i=m+\epsilon}^N c_i U^iV^{N-i},\quad
 L_\epsilon=\sum_{i=0}^t c_i U^iV^{N-i},\quad
 P_\epsilon=H_\epsilon S_0+L_\epsilon R .
\]

The upper entry of the second binomial is interpreted by the falling product. All coefficients are integers. The support \(I\) is exactly \(0,\ldots,t\) and \(m+\epsilon,\ldots,N\). There are \(m+1\) exponents. At each one
\[
c_i=\frac{N!}{d!\prod_{j\in I,\ j\ne i}(i-j)} .
\]

Therefore \(\sum_i c_i\binom ij=0\) for \(0\le j<m\), by the leading coefficient in the Lagrange formula for interpolation at the nodes \(I\). This proves that \((U-V)^m\) divides \(H_\epsilon+L_\epsilon\). Moreover \(U^{m+\epsilon}\mid H_\epsilon,\ V^{m+\epsilon}\mid L_\epsilon\).

Define
\[
A_t=\binom{2t}t,\qquad B_t=\binom{3t+1}t,\qquad C_t=\binom{2t+1}{t+1}.
\]

The absolute coefficients of \(U^0\) and \(U^m\) in the first form are \(A_t,B_t\). The second has absolute constant coefficient \(C_t\) in the chart \(V=1\). Two facts follow.

\textbf{Symmetry.} Simultaneously exchanging \(U,V\) and \(R,S_0\), or transforming both pairs by \((U,V)\mapsto(U-V,-V)\), multiplies \(P_0\) by a sign. In fact these transformations permute the three points \(0,1,\infty\). The form has order at least \(m\) in the first argument at each when the second is fixed at the same point. These conditions characterize the form up to a scalar. The first and last give the indicated two supports, and the \(m\) remaining linear constraints on \(m+1\) coefficients have rank \(m\) by polynomial interpolation. Both transformations are involutions, so their scalars are signs. This argument is not needed for \(P_1\).

\textbf{Determinant.} There is the identity
\[
H_0L_1-H_1L_0=\pm B_t C_t\{UV(U-V)\}^m.                         \tag{3}
\]

Indeed the three coprime linear factors divide on the left to order at least \(m\), using \(H_\epsilon+L_\epsilon\) at \(U=V\). The total degree is \(2n+1=3m\). The coefficient of \(U^m\) determines the constant, since the high block in the second form begins at \(m+1\).

\head{\protect\hypertarget{part.gaps}{}4. Dividing by the product of all three gaps}

For a solution \(S\) take
\[
U=\delta_1\ell_1(S),\quad V=-\delta_3\ell_3(S),\qquad V-U=\delta_2\ell_2(S).
\]

In this section use \(\ell_i(S)\) for the original linear factors. Evaluate the second binary argument at \(R=U', S_0=V'\) from \(S'\). We have \(UV(U-V)=W\). Permutation of the three roots acts on both pairs by the two generating transformations in \hyperlink{part.forms}{part~3}. Thus the value of \(P_0\) has the same absolute value at every embedding.

We claim \(P_\epsilon/W\) is an algebraic integer for both forms, and remains so after dividing a form by any common integer divisor of its coefficients. Here is the point at primes dividing two or more gaps. After a content division, retain the same notation for the two blocks. First factor \(-\delta_1\delta_3\) algebraically, leaving
\[
\frac{H_\epsilon}{U}\ell_1(S)\ell_3(S')+
                   \frac{L_\epsilon}{V}\ell_3(S)\ell_1(S').
\]

The displayed quotients are polynomials. Modulo the principal ideal \((\delta_2)\) the first and third roots agree, their corresponding linear factors agree, and \(U\equiv V\). The sum of the two polynomial quotients is identically zero at \(U=V\), by the polynomial identity for \(H_\epsilon+L_\epsilon\). The displayed expression is therefore divisible by \(\delta_2\) \textbf{after} removal of the first two factors. No coprimality of gaps is assumed.

Let \(g_t=2,3,20\) at \(t=1,2,3\) respectively and \(g_t=1\) thereafter. These divide the first coefficient list by direct substitution. When \(P_0\ne0\) this gives
\[
|P_0|\ge g_t e^{3\rho}.                  \tag{4}
\]

Indeed the quotient \(P_0/(g_t W)\) is a nonzero algebraic integer with all conjugates of equal modulus.

\head{5. Why the balanced form cannot vanish}

We may interchange the two off-type coordinates so that \(U/V<0\), by taking the other negative normalized factor at index 3. This does not change whether \(P_0\) vanishes. Put \(H=H_0(U,V),\ L=L_0(U,V)\). If \(P_0=0\), then
\[
(H,-L)=c(U',V')
\]
with a nonzero scalar \(c\), since (3) precludes \(H=L=0\). This scalar has conjugates of equal modulus. Indeed \(P_0\) is the determinant of \((H,-L)\) and the second vector. For either generating matrix \(M\) of \hyperlink{part.forms}{part~3}, the first vector transforms by \(M\) times the corresponding symmetry sign divided by \(\det M=\pm1\). The second vector transforms by \(M\). Thus \(c\) transforms by at most a sign.

Equation (3) now gives \(|P_1|= B_t C_t|W|^m/|c|\), again with all conjugates of equal modulus. By \hyperlink{part.gaps}{part~4}, \(P_1/W\) is integral and nonzero. Hence
\[
|c|\le B_t C_t e^{6t\rho}.                  \tag{5}
\]

Within each block of \(P_0\) the coefficients alternate. As \(U/V<0\), terms in either block have one sign after evaluation. Thus
\[
|H|\ge B_t|U|^m |V|^t,\qquad |L|\ge A_t |V|^n .
\]

Use \(|U|=e^{\rho-2s},\ |V|\ge e^{\rho+s-p}\) and the corresponding bounds at \(S'\). From \(|c|^3=|H|\,|L|^2/(|U'||V'|^2)\) one obtains
\[
|c|\ge(B_t A_t^2)^{1/3}
             \exp\left(3t\rho+ts-\frac{(7t+4)p}{3}\right).
\]

Write \(\varepsilon=.0004\). The last loss is below \(\varepsilon t\). Combining with (5) gives
\[
e^{3t(s-3\rho-\varepsilon)}
                      \le B_t^2 C_t^3/A_t^2\le (729/4)^t .         \tag{6}
\]

The second inequality is proved in \hyperlink{part.coeff}{part~7}. Since \(e^{3(1.736-\varepsilon)}>729/4\), this contradicts the supposition on \(s\). This resolves nonvanishing for \textbf{every} integer order, independent of how large the second solution is.

\head{6. Covering all later parameters}

Let \(a_t=A_t/g_t,\ b_t=B_t/g_t,\ r=|U/V|\le e^{-3s+p}<.000064\). For \(0\le j\le t\) the coefficient in the low block satisfies \(|c_j|\le A_t\binom nj\), and the coefficient in the high block satisfies
\[
|c_{m+j}|/B_t
        =\binom tj\binom{t+j}j\big/\binom{m+j}j\le\binom tj .
\]

Use the binomial bounds \((1+r)^n,(1+r)^t\) for these two sums. Since \(n\le4t,\ 4(r+p)<\varepsilon\), (4) gives
\[
1\le e^{(3t-1)\rho+\varepsilon t}
       \left(a_t e^{(3t+1)s-2T}+b_t e^{T-(3t+2)s}\right).         \tag{7}
\]

In particular \(T\) cannot belong to the open interval \((l_t,u_t)\), where
\[
\begin{aligned}
 l_t&=\tfrac12\{(3t+1)s+(3t-1)\rho+\varepsilon t+\log(2a_t)\},\\
 u_t&=(3t+2)s-(3t-1)\rho-\varepsilon t-\log(2b_t).
 \end{aligned}
\]

The left endpoints increase strictly to infinity, by inspection for the first four orders and monotonicity of \(A_t\) thereafter. Also \(l_1<2s+\rho+.4<T\). Finally
\[
2(u_t-l_{t+1})
   =3t(s-3\rho)-(3t+1)\varepsilon-\log(8b_t^2 a_{t+1})>0
\]
by \hyperlink{part.coeff}{part~7} and \(e^{3(1.736)-4\varepsilon}>729/4\). The open intervals therefore cover every \(T>l_1\), a contradiction.

\head{\protect\hypertarget{part.coeff}{}7. Two coefficient bounds with the same constant}

Put \(M=729/4=4(27/4)^2\). We used
\[
B_t^2C_t^3/A_t^2\le M^t,\qquad 8b_t^2 a_{t+1}\le M^t .
\]

At \(t=1,2,3\) check by substitution. At \(t=4\) already \(8B_4^2 A_5=8(715)^2(252)<M^4\). The sequence \(A_{t+1}/4^t\) decreases. Also \(B_t/(27/4)^t\) decreases since
\[
27(2t+2)(2t+3)(t+1)-4(3t+2)(3t+3)(3t+4)
                           =(t+1)(54t+66)>0 .
\]

Thus \(8B_t^2 A_{t+1}<M^t\) for \(t\ge4\). As \(C_t/A_t=(2t+1)/(t+1)<2\), this also proves the first bound. This finishes (1).
\startchapter{method}{Arithmetic determinants}{Arithmetic normalization and the analytic disk}
Two constructions below use real changes of polynomial basis in an arithmetic determinant. We state the common conventions here. The two-variable argument in \xref{first} needs only the character and disk estimates. The full three-variable construction in \xref{sharp} will be used in a marked order, with its scale \(r\) in place of the local \(\rho\) below. All statements involving independent arguments are conditional here. The dependence alternative is dealt with in \xref{plane} before applying them.

\casehead{A \quad / \quad Coordinates, arithmetic and order}
The first two positive arguments are the absolute ratios of the conjugates at \(j,k\) of a norm-one basis. The last is the absolute ratio of the two opposite gaps. Thus the logarithm of their product with exponents \(q_1,q_2,q_3\) is precisely the transverse coordinate below. The bound 16 on the sum of spreads, in units of the scale, will be verified for every application.

\head{\protect\hypertarget{part.4A1}{}A.1. Geometry of the three arguments}

Fix \(i\) and its cyclic successors \(j,k\). Assume for the three-variable argument that the three positive arguments just defined are multiplicatively independent.

Let \(L_1,L_2\) be the two log-unit basis vectors \(X,Y\), and \(L_3=U(A)\) the normalized vector of the initial root gaps. For \(q\in\mathbb Z^3\) use
\[
u(q)=\sum q_a L_a,\qquad x=u_j-u_k=\log(\alpha^q),\qquad y=3u_i,\qquad z=6\rho q_3 .
\]

Here \(q\) is a vector and is distinct from the scalar coefficient used in the arithmetic sieve. Set \(H=\rho V\). The determinant of \((x,y,z)\) as a map of \(q\) has modulus \(36H\), since \(x=u_i+2u_j\). At a later solution of parameter \(T\), the coefficient vector \(b\) has last entry one, so is primitive, and
\[
(x,y,z)(b)=(\Lambda,-6T,6\rho),\qquad 0<|\Lambda|\le e^{-3T}.
\]

Use the Euclidean metric from \(P_{t,\zeta}q=(t x,y,\zeta z)\) with \(t\ge12,\ \zeta\ge1\). Its covolume is \(36t\zeta H\). For \(\rho\ge8.08\) its shortest nonzero length is at least \(5.8\rho\). Indeed \(q_3\ne0\) gives \(|z|\ge6\rho\). For \(q_3=0\) and \(q\ne0\), the spread is \(\max(|x|,(|y|+|x|)/2)\ge m=3\rho-.6933\). If \(|x|\ge m\) the length is at least \(12m\). Otherwise \(|x|+|y|\ge2m\), giving length at least \(2m/\sqrt{1+1/144}>5.8\rho\) by Cauchy--Schwarz. Rounding the original three coordinates gives covering radius at most
\[
\frac{\rho}{2}\left(16\sqrt{t^2+4}+6\zeta\right).
\]

Here \(|y|\le 2\,\operatorname{spr}(u)\) by the zero-sum condition. A lattice with covering radius \(W\) has between the volumes of the balls of radii \(R-W\) and \(R+W\), divided by covolume, many points in a ball of radius \(R\ge W\). This follows by using the Voronoi cells.

\head{\protect\hypertarget{part.4A2}{}A.2. An arithmetic minor}

Choose a nonzero square minor with \(N\) columns indexed by lattice points. The rows in the three-dimensional case are
\[
\binom{U(q)}i\binom{V'(q)}j(\alpha^q)^\ell ,
\]
where \(U,V'\) are integral coordinates of the quotient by \(\mathbb Z b\). On a plane there is one quotient coordinate and one binomial. For each frequency \(\ell\), the polynomial rows are closed under lowering indices and the block for \(-\ell\) has the same indices. Write \(L\) for the total number of consecutive frequencies, centered on zero, \(K\) for the polynomial scale. Use the normalization
\[
\mathcal N=NKL/2,\qquad
          \left(\frac1N\sum_{\rm rows}\ell^2\right)^{1/2}
                    \le \nu L/(2\sqrt3).
\]

Denote by \(\|w\|\) the RMS of a real coordinate \(w\) over the selected columns. For every permutation in the determinant, Cauchy--Schwarz bounds the absolute exponential log contribution in direction \(w\) by \(N\nu L\|w\|/(2\sqrt3)\).

Divide the product formula in the totally real splitting field of degree \(d=3\) or 6 by \(d/3\). When \(d=6\) the transposition of the two off-type embeddings inverts all three positive arguments, as algebraic numbers. The sign used to make each positive occurs also in its inverse. The two chosen determinants then have equal absolute value, by sending \(\ell\) to \(-\ell\). For \(d=3\) the selected factor occurs once. The remaining real directions in the normalized sum are \((y+x)/2\) and \((y-x)/2\) up to signs. This follows by permuting the three zero-sum coordinates. At a finite place, binomial values on integers have norm at most one, and only the third algebraic argument can have nonunit norm. The sum of the finite absolute log differences for the ratio of two root gaps is bounded by the sum for the two integral gaps separately. For one gap the negative finite log sum equals its real log sum, equal to \((d/3)3\rho\) by conjugacy and the discriminant. Thus the normalized finite contribution is bounded by the term for \(z\), with the same RMS factor. Local degrees are included in the product formula. Different places need not have a common maximizing permutation.

At the selected place write \(x=x'+\sum_j e_j\), for the tiny perturbations specified in the applications. Replace the exponential by
\[
\exp(\ell \xi x')\prod_j\exp(\ell v_j e_j)
\]
and evaluate eventually at \(\xi=v_j=1\). The absolute sum of log costs in the exponential directions divided by \(\mathcal N\) is bounded by
\[
\frac{\nu}{\sqrt3 K}\left[
       h(\eta)\|x\|+\|(y+x)/2\|+\|(y-x)/2\|+\|z\|\right],
      \qquad h(\eta)=(\eta+\eta^{-1})/2,                          \tag{1}
\]
plus the replacement error for \(x'\) and the perturbation series cost below. This formula uses the disk bound at the selected place only.

\head{\protect\hypertarget{part.4A3}{}A.3. The disk and weighted order}

Suppose the deformed determinant has weighted order at least \(D_*\) with weight 1 on \(\xi\) and weights \(w_j\) on \(v_j\). The coefficient of the multi-index \(a\) in the \(v_j\) has ordinary order at least \(D_*-\sum a_jw_j\) in \(\xi\). For an entire coefficient \(f\) with \(|f(\xi)|\le C e^{M|\Re\xi|}\) and order at least \(d_0\), one has
\[
|f(1)|\le C\eta^{-d_0}\exp(M h(\eta)).
\]

Indeed take \(R=(\eta-\eta^{-1})/2\), \(\xi=2R w/(1-w^2)\), \(B=R(1+w^2)/(1-w^2)\). Since \(B\pm\xi=R(1\pm w)/(1\mp w)\) have positive real parts, \(f(\xi)e^{-MB}\) is bounded by \(C\) in the open disk. Apply Schwarz's lemma with multiplicity at \(w=1/\eta\). A negative lower bound for the order is harmless.

Expansion by permutations gives such an estimate with \(M\le N\nu L\|x'\|/(2\sqrt3)\). Summing the absolute Taylor bounds for the other exponentials after this disk estimate costs in logs at most
\[
N\sum_j\max_{\ell,q}|\ell e_j(q)|\,\eta^{w_j}.
\]

The saving is \(D_*\log\eta\). The substitution \(x'\mapsto x\) in (1) costs at most \(\nu h(\eta)\|x'-x\|/(\sqrt3 K)\) after normalization. Weighted order is computed in monomials. Subsequent constant triangular row operations within each exponential block do not change it.

\head{\protect\hypertarget{part.4A4}{}A.4. Polynomial sizes}

A real linear transformation of the additive coordinates can be applied to the integer binomial rows for estimates at each real place, paying the determinant of the transformation on the permitted polynomial space. Lower monomials in the binomial expansion do not change this determinant. The factors \(1/(i!j!)\) are retained. Only total-degree blocks and one-coordinate blocks are needed here. On a block of all monomials of total degree \(<k\), an invertible linear substitution with matrix \(C\) acts on homogeneous degree \(j\) with determinant \((\det C)^{j(j+1)/2}\). For diagonal matrices this follows by multiplying the \(j+1\) diagonal entries. Elementary shears give triangular matrices of determinant one, and interchanging coordinates reverses the \(j+1\) monomials. These operations generate all invertible changes. Multiplying over \(0\le j<k\) gives exponent \((k-1)k(k+1)/6\), the sum of the degrees in either coordinate. For one coordinate use the sum \(k(k-1)/2\). Translations have determinant one. Thus when estimating the original determinant in the new coordinates we pay the inverse absolute determinant of the change, separately at each real place.

For a coordinate \(W\) and total index sum \(S_W\) over the rows, replace \(W^i\) by \(a^i H_i(W/a)\), where \(H_i\) is the probabilists' monic Hermite polynomial and
\[
a^2=\frac{N\|W\|^2}{2S_W}.
\]

The required bound \(|H_i(t)|\le4(i+1)\sqrt{i!}\,e^{t^2/4}\) follows, for instance, from the generating function \(\exp(st-s^2/2)\) by integrating two copies against the standard normal measure. This gives orthogonality and squared norms \(i!\). If \(g_i=H_i e^{-t^2/4}/\sqrt{i!}\), then \(g_i'=(\sqrt{i}\,g_{i-1}-\sqrt{i+1}\,g_{i+1})/2\) and \(|g_i(t)|^2\le2\|g_i\|_{L^2}\|g_i'\|_{L^2}\). These estimates imply the stated bound including \(i=0\).

All rows of lower degrees needed for this change are available. The norm of each coordinate used is positive by the full rank of the minor. With \(4(K+1)\) per row and coordinate and \(N!\) per real place kept apart, the log cost for \(W\) is at most
\[
S_W(\log a+1/2)-\tfrac12\sum_{\rm rows}\log(i!).
\]

Indeed the Gaussian exponent in each permutation is exactly \(S_W/2\). The original integer binomials at finite places have not been changed. These operations are made only in the real estimates.

\casehead{B \quad / \quad Shifted Hermite bounds}\head{\protect\hypertarget{part.4B1}{}B.1. Exact statement}

Use the arithmetic determinant and the polynomial changes just described. Write \(n\) for the number of rows, \(d_i\) for the sum of the degrees in the main polynomial coordinate \(X'\), \(L\) for the centered frequency length and \(K\) for the degree scale. Assume \(d_i>0\). The row at frequency \(\ell\) has at the chosen place a polynomial factor in \(X',Z\), and its exponential at column \(q\) is
\[
e^{\ell\,\xi X'(q)}
                       \prod_b e^{\ell v_b e_b(q)}.
\]

At each frequency the polynomial space is closed under lowering either degree. The determinant of the preceding change to these polynomial coordinates is charged as above. The determinant still used for arithmetic is the one with integer binomial rows. The deformations are used only for an absolute bound at this place.

Let \(f(\xi)\) be any fixed joint coefficient of the variables \(v_b\) in this determinant. Let \(d\) be a lower bound on the order at zero of \(f\), possibly negative. Put
\[
X=\|X'\|_{\rm RMS}/K>0,\quad
 B=\frac{nK\nu L}{2\sqrt3},\qquad
        \frac1n\sum_{\rm rows}\ell^2\le\frac{\nu^2L^2}{12}.
\]

The positivity of the norm follows from full rank, since the rows include a nonconstant power in this coordinate at some frequency and all lower powers. Let \(C\) collect all costs in logarithms for this coefficient except the \(d_i\log X\) from the \(X'\) Hermite scale, the main exponential and the order gain. Thus
\[
\log|f(\xi)|\le C+d_i\log X+BX|\Re\xi|
                                                                  \tag{1}
\]
by the usual separate estimates. In particular \(C\) includes the full permutation and Hermite prefactors, the Gaussian cost \(d_i/2\), and the coefficient bound from the other exponentials. This last bound can be taken by expanding each of them in each permutation, exactly as in \hyperlink{part.4A3}{part~A.3}.

Fix \(\eta>1,\ a=1/\eta,\ h=(\eta+1/\eta)/2\), a tangent point \(X_0>0\), and \(0<b<1\). Write
\[
c=BX_0/d_i,\qquad
       \lambda=\frac{2b(1+b^2)}{(1-b^2)c\,\eta(1-b^2/\eta^2)}.
\]

Suppose \(\lambda\le1\). Then with \(Y=X/X_0\),
\[
\boxed{\begin{aligned}
   \log|f(1)|\le{}& C-d\log\eta+BXh\\
    &+d_i\!\left(\log X_0+Y-1
           -\log(1+b^2)-\frac{b(1-b)}{1+b}Y\right).
 \end{aligned}}                                                   \tag{2}
\]

The usual tangent bound on \(\log X\) in the disk estimate would give the same first line and just \(\log X_0+Y-1\) on the second. In \xref{sharp} we use \(b=\beta=.89\) and \(\eta=88\). The two additional subtractions are both positive.

\head{\protect\hypertarget{part.4B2}{}B.2. A pointwise bound by shifting the polynomials}

Fix \(\xi\), write \(t=\Re\xi\) and take a positive scale \(s\). At each frequency \(\ell\) replace the monic degree-\(j\) power of \(X'\) by
\[
s^j H_j((X'-2s^2t\ell)/s),
\]
where \(H_j\) is the probabilists' monic Hermite polynomial. This is a triangular transformation of determinant one, including in the weighted spaces. It acts on all rows at a frequency before the joint coefficient is taken. Although the shift depends on \(t\), the function \(f\) has not changed at any \(\xi\), and so remains entire. The transformation in \(Z\) is unchanged.

By the Hermite bound in \hyperlink{part.4A4}{part~A.4} the new Gaussian exponent in a permutation, including the real main exponential, is a sum of terms
\[
\frac{(X'-2s^2t\ell)^2}{4s^2}+t\ell X'
                    =\frac{(X')^2}{4s^2}+s^2t^2\ell^2 .
\]

Every column and every row occurs once. The sum is at most \(nK^2 X^2/(4s^2)+s^2t^2 n\nu^2 L^2/12\). The bounds for the remaining coefficient terms are unaffected, since they use row and column maxima and the same number of permutations.

Write \(s^2=q nK^2 X^2/(2d_i)\). Relative to \(C+d_i\log X\) the cost per main degree is at most
\[
\tfrac12(\log q+1/q-1+q z^2),
                  \qquad z=BX|t|/d_i .
\]

The minimum is attained at \(q(z)=2/(1+\sqrt{1+4z^2})\). Denote its value by \(\Phi(z)\). Thus \(q+q^2z^2=1\) and
\[
\Phi(z)=qz^2+\tfrac12\log q,\quad
        \Phi'(z)=qz,\quad
        z^2\Phi''(z)=\tfrac12(1-1/\sqrt{1+4z^2}).
\]

In particular \(Y\mapsto\log Y+\Phi(vY)\) is concave for every \(v\ge0\) and \(Y>0\). Its tangent at 1 gives
\[
\log Y+\Phi(vY)
        \le Y-1+v\Phi'(v)Y+\tfrac12\log q(v).                     \tag{3}
\]

No estimate of the size of \(X\) relative to \(X_0\) is needed here.

\head{\protect\hypertarget{part.4B3}{}B.3. The corrected disk}

Use \(w\) in the unit disk and the rational functions
\[
A=\frac{2b(1+b^2)}{(1-b^2)c},\qquad
     R(w)=\frac{A w}{1-b^2w^2},\qquad
     U(w)=\frac{(\eta-\eta^{-1})w}{1-w^2},\qquad
     V(w)=\frac{\eta-\eta^{-1}}2\,\frac{1+w^2}{1-w^2}.
\]

Here \(R(a)=\lambda,\ U(a)=1,\ V(a)=h\). Consequently
\(\xi(w)=(1-\lambda)U(w)+R(w)\) satisfies \(\xi(0)=0,\ \xi(a)=1\).
Since \(\Re V\ge|\Re U|\) and \(R\) is bounded, (1) shows that
\[
f(\xi(w))\exp(-BX(1-\lambda)V(w))
\]
is bounded and analytic. Divide by \(w^{d_+}\), with \(d_+=\max(0,\lceil d\rceil)\). This quotient remains bounded. Apply the Poisson upper bound for its logarithmic modulus at \(a\). One may first use radii tending to 1, with the uniform upper bound and reverse Fatou. Equivalently truncate the subharmonic logarithm from below and pass to the limit. The two poles at \(w=\pm1\) have measure zero. The identically zero case is immediate.

On \(w=e^{i\theta}\ne\pm1\), the real parts of \(U,V\) vanish, and with \(\sigma=2b/(1+b^2)\),
\[
T(\theta)=\Re R(e^{i\theta})
            =\frac{\sigma\cos\theta}{c(1-\sigma^2\cos^2\theta)} .
\]

For \(v=c|T(\theta)|\), one has \(q(v)=1-\sigma^2\cos^2\theta\), and \(\Phi'(v)=\sigma|\cos\theta|\). Apply (3) to the boundary estimate in \hyperlink{part.4B2}{part~B.2}. Write \(\langle\,\cdot\,\rangle\) for integration against the Poisson probability measure centered at \(a\). We obtain
\[
\begin{split}
 \log|f(1)|\le{}& C-d\log\eta+BX(1-\lambda)h\\
 &+d_i\{\log X_0+Y-1+
      Y\langle 1/q-1\rangle+\tfrac12\langle\log q\rangle\}.
\end{split}                                                        \tag{4}
\]

\head{\protect\hypertarget{part.4B4}{}B.4. Three exact averages}

The following calculations retain the signs of the changes in (4).

\par\noindent\hangindent=1.45em\hangafter=1\makebox[1.45em][l]{\color{accent}\textbullet}Since \(q=|1-b^2w^2|^2/(1+b^2)^2\) on the circle, the mean of the harmonic logarithm gives
\[
\tfrac12\langle\log q\rangle
                 =\log(1-b^2a^2)-\log(1+b^2)\le-\log(1+b^2).
\]

\par\noindent\hangindent=1.45em\hangafter=1\makebox[1.45em][l]{\color{accent}\textbullet}Since \(\sigma\cos\theta \cdot c T=1/q-1\) and the real part of \((w+w^{-1})R(w)/2\) on the circle equals \(\cos\theta\,T\), we have
\[
\langle1/q-1\rangle
                       =\sigma c h\lambda .
\]

The product is analytic at zero because \(R(0)=0\).
\par\noindent\hangindent=1.45em\hangafter=1\makebox[1.45em][l]{\color{accent}\textbullet}Hence the net linear term beyond \(BXh\) is
\[
-d_i Y (1-\sigma)c h\lambda
             \le -d_i Y\,\frac{b(1-b)}{1+b}.
\]

Indeed substituting \(c,\lambda,h,\sigma\) gives that last coefficient multiplied by \((1+a^2)/(1-b^2a^2)>1\).

This proves (2) for every \(Y>0\) with \(\lambda\le1\). Sum the weighted coefficients as in \hyperlink{part.4A3}{part~A.3}. The other places, the perturbation weights and the weighted order are unchanged.

\head{\protect\hypertarget{part.4B5}{}B.5. Conversion to the normalized cost}

Let \(\mathcal N=nKL/2,\ u=3d_i/(nK)\). The gain in (2) divided by \(\mathcal N\) is at least
\[
\frac{2u}{3L}\left(\log(1+b^2)
                     +\frac{b(1-b)}{1+b}\frac{X}{X_0}\right).
\]

Only the distinguished real place is changed. The other two real places retain the ordinary logarithmic tangent. Indeed put \(Y=X/X_0\). The part of the three polynomial estimates that varies with \(X\) is \(3d_i\log X\) before the disk improvement. The tangent \(\log X\le\log X_0+Y-1\) and (2) give, after division by \(3d_i\), the upper bound
\[
 \log X_0-1-\tfrac13\log(1+b^2)
     +\left(1-\frac{b(1-b)}{3(1+b)}\right)Y.
\]
The transverse coordinate keeps its ordinary tangent. Thus the constant subtraction for the main coordinate gains \(\log(1+b^2)/3\), and its linear coefficient contributed by the polynomials is multiplied by \(1-b(1-b)/(3(1+b))\). The exponential coefficient still uses \(h(\eta)\). The net linear coefficient is positive, so the same upper estimate for \(X\) can be substituted, including its small projection error. The exact scalar check verifies the budget \(\lambda<1\) with an upper bound on \(u\) and a lower bound on the actual tangent point. The frequency multiplier \(\nu\) is the chosen upper bound throughout, including the construction of the disk.

\casehead{C \quad / \quad A second proof of (2) for \(0<Y\le2\) by an analytic multiplier}\head{\protect\hypertarget{part.4C1}{}C.1. An elementary tangent}

For the Hermite shift take the scale in \hyperlink{part.4B2}{part~B.2} with \(q=1-s^2\), where \(s\in[0,1)\) is chosen so that \(s/(1-s^2)=cY|\Re\xi|\). By the square completion the selected real bound after subtracting \(C+d_i\log X_0\) and dividing by \(d_i\) is
\[
\log Y+\tfrac12\log(1-s^2)+s cY|\Re\xi| .
\]

For \(v\in[0,1)\) satisfying \(v/(1-v^2)=c|\Re\xi|\), this is at most
\[
\frac{Y}{1-v^2}-1+\tfrac12\log(1-v^2).
                                                                    \tag{1}
\]

Indeed, apply \(\log u\le u-1\) at \(u=Y\sqrt{(1-s^2)/(1-v^2)}\), and use
\((1-sv)^2-(1-s^2)(1-v^2)=(s-v)^2\).
The resulting linear numerator \(Y(1-sv)\) acquires the missing \(Ysv\) from the last term. This is a purely algebraic proof of the tangent following the Gaussian identity.

\head{\protect\hypertarget{part.4C2}{}C.2. One rational disk and one analytic multiplier}

Fix \(0<b_0<1\) with \(\lambda(b_0)\le1\), where \(\lambda(b)\) is defined in \hyperlink{part.4B1}{part~B.1}. There is a unique \(b\in[b_0,1)\) with
\[
c\eta=\frac{2b(1+b^2)}
                      {(1-b^2)(1-b^2/\eta^2)}
\]
by strict monotonicity and the endpoint limits. Define
\[
\xi(w)=\frac{(\eta-b^2/\eta)w}{1-b^2w^2},\qquad
 D_b(w)=\frac{1+b^2}{1-b^2}\frac{1+b^2 w^2}{1-b^2w^2}.
\]

These are analytic on the closed unit disk, and \(\xi(0)=0,\xi(a)=1\). At \(w=e^{i\theta}\) let \(v=2b|\cos\theta|/(1+b^2)\). Direct multiplication by the conjugate denominator gives
\[
1-v^2=\frac{|1-b^2w^2|^2}{(1+b^2)^2},\quad
   c|\Re\xi|=\frac{v}{1-v^2},\quad
   \Re D_b=\frac1{1-v^2} .
\]

Consequently (1) is exactly canceled except for its constant \(-1\) by applying the maximum modulus principle to
\[
\frac{f(\xi(w))}{w^{d_+}}
     \left(\frac{1+b^2}{1-b^2w^2}\right)^{d_i}
                   \exp(-d_iY D_b(w)),\qquad
                  d_+=\max(0,\lceil d\rceil).
\]

The singularity at zero is removable by the order bound, and the modulus on the circle is at most \(\exp(C+d_i\log X_0-d_i)\).

Evaluate at \(w=a\). The elementary identity
\[
1+ch-D_b(a)=
       \frac{b(1-b)}{1+b}\frac{1+a^2}{1-b^2a^2}
\]
and \(\log(1-b^2a^2)<0\) give \hyperlink{part.4B1}{(2) of part~B.1} at this \(b\).

\head{\protect\hypertarget{part.4C3}{}C.3. Uniform gain at \(b_0\)}

It suffices to lower bound
\(G(b,Y)=\log(1+b^2)+Y b(1-b)/(1+b)\).
For \(0\le Y\le2\) its derivative in \(b\) is affine in \(Y\). At 0 it is positive. At 2 multiply it by \((1+b^2)(1+b)^2/2\) to obtain
\[
(1-b)(1+2b^2+b^3)>0 .
\]

Thus \(G(b,Y)\ge G(b_0,Y)\) for \(0\le Y\le2\). Only the combined gain is being compared.

The restriction \(Y\le2\) enters only this comparison. In \xref{first} we use \(Y=1\) and \(b_0=.78\). The thirteen-frequency determinant in \xref{sharp} uses (2) with \(b=.89\), proved directly in \hyperlink{part.4B4}{part~B.4} without comparing two values of \(b\).
\startchapter{first}{First point of a triple}{The first parameter of a triple is below two}
The first point bound will be used before we know which multiplicative relation holds. In particular it cannot depend on any of the individual exclusions of the five placements. Our only estimate on an earlier member of a pair is the one proved in \xref{pair}. For the elementary gap, if \(s<T\) are of the same type, the determinant identity first gives
\(T\ge2s+\rho-\log2-.347\).
Using the two individual terms next gives
\[
 \e^\rho\le\e^{T-2s+|p_T|}\big(1+\e^{-3(T-s)+|p_s|}\big).
\]
For \(\rho\ge3.5\), the first bound gives \(T-s>2.574\). Inserting it once gives \(T>2s+\rho-.001\), and once more gives \(T>2s+\rho-.000085\). These inequalities are valid after a change of order whenever the two points have transferred.

\head{1. Two statements}

Let \(F\) be an irreducible integral binary cubic of discriminant \(D\) with \(\rho=\log D/6\ge3.5\), based at a solution \(A\) of \(F=1\). Use the normalized factors of \xref{height} and their parameters. Then

\par\noindent\hangindent=1.45em\hangafter=1\makebox[1.45em][l]{\color{accent}\textbullet}The covolume \(V\) of the norm-one unit log lattice in its \textbf{first two} coordinates exceeds \(2.24\rho^2\).
\par\noindent\hangindent=1.45em\hangafter=1\makebox[1.45em][l]{\color{accent}\textbullet}If \(A,B,P\) have one type and parameters \(a<b<T\), then \(a<2\).

In particular the second statement holds at the lower endpoint of the census in \xref{census}. All numerical inequalities are rationally checked in \file{two.py} with transcript. There are 28 small intervals for a single rounding variable. No subdivision of the input forms is involved.

\head{2. The covolume}

Let the successive differences of the ordered log magnitudes of a nontrivial unit be \(x\ge y\ge0\), writing the larger difference first, and \(u=x+y\). By the discriminant in the monic order and norm one,
\[
e^{3\rho}\le e^u(1+e^{-x})(1+e^{-y})(1+e^{-u})
                          \le 2 e^u(1+e^{-u})^2 .
\]

The last inequality uses \((1-e^{-x})(1-e^{-y})\ge0\). Start with \(u\ge3\rho-\log8\); substitution gives \(u>3\rho-.694\). In particular \(u>9.8,\ x>4.9\). On each successive interval for \(y\) below, \(u>3\rho-c\). The bound uses \(c>\log(1+e^{-y_{\min}})+.0076\).

\begin{center}\small\setlength{\tabcolsep}{4pt}\renewcommand{\arraystretch}{1.15}\begin{adjustbox}{max width=\linewidth}\begin{tabular}{@{}lrr@{}}\toprule
Interval for \(y\) & \(c\) & Lower bound on half the squared Euclidean length divided by \(\rho^2\)\\\midrule
0 to 1 & .701 & 2.3733\\
1 to 2 & .321 & 2.3742\\
2 to 3 & .135 & 2.3221\\
3 to 4 & .057 & 2.2662\\
4 to 4.3 & .026 & 2.2627\\
4.3 and up & .022 & 2.2405\\
\bottomrule\end{tabular}\end{adjustbox}\end{center}

Indeed the squared length in the usual sum-zero plane in three real coordinates is \(u^2/2+(u-2y)^2/6\). Use \(u/\rho>3-c/3.5\) and \((u-2y)/\rho\ge\max(0,3-(c+2y_{\max})/3.5)\), taking zero on the last interval. If the shortest Euclidean length is \(\lambda\), the Euclidean covolume is at least \(\sqrt3\,\lambda^2/2\) by reducing a second basis vector against a shortest vector. The same area equals \(\sqrt3 V\) by the coordinate change. This proves the first assertion.

\head{3. The contradiction parameters}

Assume \(a\ge2\). Use the log vectors \(s r_1+p_s\omega_1\) of type 1, \(r_1=(-2,1,1),\ \omega_1=(0,1,-1)\). Set
\[
E=e^{3a}>403,\quad L=b-a,\quad H=T/L,\quad
                d=2(p_b-p_a),\quad \epsilon=2p_T.
\]

The elementary gap above and the pair bound of \xref{pair} give
\[
L>5.49,\quad L<3.30\rho,\qquad
  .99999/E<|d|<1.00001/E,\quad 0<|\epsilon|\le e^{-3T}.
\]

For the upper bound on \(L\), \(b<3\rho+1.736\) and \(3\rho+1.736-2<3.30\rho\) on this range. The bounds on \(d\) use \(e^{-3L}<8\cdot10^{-8}\) and the elementary cubic bound for the inverse hyperbolic sine. The two log differences at \(A\) are independent. In the determinant the main term has magnitude \(2|p_a|(T-b)\), while the other two together have modulus at most \(2e^{-3L}T/E\). Also \(T>2b\). Thus
\[
T>2.238\rho^2 E>11000,\qquad H>955,\qquad
        \frac{6\rho}{H}<Z_*=\frac{6(3.30)}{2.238(403)}.             \tag{1}
\]

Use the covolume just proved and \(T(1+2\cdot10^{-7})/E\) as an upper bound on the determinant.

Use the monic coordinates based at \(A\). Denote the norm-one units for \(B,P\) by \(\mathfrak b,\mathfrak p\), their conjugates by subscripts, and the opposite root gaps by \(\delta_i\). Choose the signs of
\[
 \alpha=\pm\frac{\mathfrak b_2}{\mathfrak b_3},\qquad
 \gamma=\pm\frac{\delta_2\mathfrak p_2}{\delta_3\mathfrak p_3}
\]
to give positive values in the distinguished embedding. The two logs are \(d,\epsilon\). Indeed the log triple for the column \((u,s)\) before taking the difference is \(u(U(B)-U(A))+sU(P)\). It has sum zero, its difference of entries 2 and 3 is \(x=du+\epsilon s\), and three times its first entry is \(y=-6L(u+Hs)\). The two remaining differences are therefore \((y\pm x)/2\) up to sign.

Apply the product formula in the splitting field with its local degrees, dividing by the field degree divided by three. In degree six, the transposition of 2 and 3 inverts both signed ratios. Reversing the centered frequencies leaves the determinant's absolute value unchanged. In degree three each of the three directions occurs once. At finite places the integer binomials have absolute value at most one. The units contribute nothing, and each integral gap has total negative finite log equal to its real log sum, namely \(3\rho\) after normalization, by the discriminant. Taking the two gaps separately gives the bound from \(z=6\rho s\). At each place the permutation sum is unchanged by subtracting a constant from the corresponding coordinate, because the frequencies sum to zero. This justifies the centering below even when the maximizing permutations depend on the place.

\head{4. Quadratic block lengths and rank}

Use
\[
m=7,\quad D_*=.03,\quad K=\lceil mD_* T\rceil,\quad N=mK,\quad
       S=\operatorname{nearest}(1.03mL),\quad f=S/(mL).
\]

Allow either tie choice. Then \(S\ge40,\ 1.016\le f\le1.044,\ K>K_0=2310\). Set \(C=mD_*H/f,\ c=m/C,\ w=.24\). For each \(s=0,\ldots,S-1\), put
\[
v=s-(S-1)/2,\quad t_s=2v/S,\quad
 A_s=1+w-3w t_s^2,\quad R_s^0=\lceil C A_s\rceil,\quad R_s=R_s^0+m-1.
\]

Take \(R_s\) consecutive integers \(u\) with their center within \(1/2\) of \(-Hv\). This gives \(R_s\le C(A_s+c)<H\). Here \(C>190\) and \(c<.037\). Use the \(N\) rows
\[
\binom u k(\alpha^u\gamma^s)^\ell,
           \qquad 0\le k<K,\quad -3\le\ell\le3 .
\]

The first \(R_s^0\) positions in each block have all their next \(m-1\) shifts available. Their \(u\) are distinct across blocks, since every such integer differs from \(-Hv\) by at most \(R_s/2<H/2\). Also
\[
\sum_s R_s^0\ge CS(1+w/S^2)>m(K-1).
\]

The equality for the mean uses the midpoint second moment below. For a vanishing linear combination with \(j\) active frequencies, the \(j\)-shift determinant of the coefficient polynomials times \(\alpha^{i\ell}\) at shifts \(i=0,\ldots,j-1\) would vanish at all those positions. Its degree is at most \(j(K-1)\) and its leading coefficient contains the nonzero Vandermonde in \(\alpha^\ell\). Thus it cannot vanish there. Select any nonzero minor of size \(N\).

\head{5. Moment bounds with the rounding included}

Center the characters at \(s_*=(S-1)/2\), keeping \(u\) unchanged. Write \(\|\cdot\|\) for RMS on the selected columns. Every upper estimate for a sum of squares uses the \textbf{entire} grid, divided by \(N\). For consecutive centered positions of length \(R_s\), the mean of \(u+Hv\) has modulus at most \(1/2\) and its second moment is at most \((R_s^2+2)/12\).

The interval calculation in \file{two.py} divided \(1.016\le f\le1.044\) into 28 intervals \([f_-,f_+]\) of length .001. On each put
\[
\begin{split}
 c_+&=f_+/(955D_*),\\
 P_*&=1-.8w+c_++ .0005,\\
 Q_*&=(1+c_+)^3+2.4(1+c_+)w^2-16w^3/35+.0015,\\
 X^2&=\tfrac1{12}\left(f_+^2 P_*/D_*^2+Q_* /(f_-^2(5.49)^2)\right),\\
 Y^2&=3Q_*/f_-^2,\qquad Z=Z_* f_+\sqrt{P_*/12}/D_*.
 \end{split}
\]

The positive roots may be rounded up. Then
\[
\|u\|\le KX,\qquad 6L\|u+Hv\|\le KY,\qquad
                             6\rho\|v\|\le KZ.                   \tag{2}
\]

Here are details. Denote the uniform mean over the \(S\) blocks by brackets and set \(h=S^{-2}\). Direct summation gives
\[
\langle t^2\rangle=(1-h)/3,\quad
 \langle t^4\rangle=1/5-2h/3+7h^2/15,\quad
 \langle t^6\rangle=1/7-h+7h^2/3-31h^3/21 .
\]

The program \file{two.py} checked these three identities by exact summation for \(S=1,\ldots,9\). This suffices since the cleared identities are polynomials of degree at most seven. Then
\[
\begin{split}
 3\langle (A+c)t^2\rangle&\le1-.8w+c_++(5w-1)/S^2
                 \le1-.8w+c_++ .0002,\\
 \langle(A+c)^3+2(A+c)/C^2\rangle&\le Q_* .
 \end{split}
\]

For the second inequality substitute \(c_+\). Replacing the discrete moments by \(1/3,1/5,1/7\) costs at most \((3w(1+w+c_+)^2+27w^3)/S^2\) on the upper side, which together with the \(2/C^2\) term fits .0015. Use \(CS=m^2D_*T\le N\) to bound \(\|v\|^2\le S^2P_*/12\) and \(\|u+Hv\|^2\le C^2 Q_*/12\). In the \textbf{full-grid} sum for \(u^2\), the cross term divided by \(N\) costs at most \(HS(1+w+c_+)/2\), using the centering by \(1/2\) per block. In units of \(H^2S^2/12\) this is below .00021, absorbed in \(P_*\) after .0002. Finally \(HS/K\le f/D_*,\ LC/K\le1/f\). These give (2).

\head{6. Separate costs and one shifted disk}

Take \(\eta=75,\ \mu=.47,\ \sigma=(1+2\mu-\mu^2)/2,\ q=\lceil\mu N\rceil\). Replace the character part in the centered determinant at the chosen place by
\[
\exp\{\ell \xi(\zeta)d u+\ell\epsilon v(\eta\zeta)^q\}.
\]

Here \(\xi\) is the rational disk map below, with a simple zero at 0 and \(\xi(1/\eta)=1\). By (1), \(q\log\eta<2.985T,\ N<1.471T,\ S<T\), so \(NmS e^{-3T}\eta^q<1\). This bounds the log cost of the perturbation on the whole disk.

Change the binomial rows to monomials within each frequency, temporarily multiplying the row of degree \(k\) by \(\xi^k\). In the row expansion a term of main order \(i\) and perturbation order \(j\) is a scalar multiple of
\[
 \xi^{k+i}\zeta^{qj}\big(u^{k+i}v^j\big)_{\rm columns}.
\]
Two rows with the same \(j,k+i\) are proportional. Thus among the \(n_j\) rows with a given \(j\) the distinct nonnegative exponents of \(u\) sum to at least \(\binom{n_j}{2}\). Since \(\xi\) has a simple zero, removing the temporary factors leaves multiplicity at least
\[
\sum_j\binom{n_j}2+q\sum_j j n_j-N(K-1)/2
                              \ge(\sigma N^2-NK)/2.
\]

The minimizing real proportions for the quadratic lower bound are \((1+\mu)/2,(1-\mu)/2,0,\ldots\), since \(3\mu\ge1\).

Normalize the log estimates by \(NK/2\) and write \(\nu=\sqrt{1-m^{-2}}\), \(\delta=1.00001/403\), so \(|d|\le\delta\). Cauchy--Schwarz and (2) bound the \textbf{other} two real exponential costs and the finite contribution together by
\[
\frac{m\nu}{\sqrt3}\left(\sqrt{(\delta X)^2+Y^2}+Z\right)+.00001 .
\]

Indeed \(\|(y+x)/2\|+\|(y-x)/2\|\le\sqrt{\|y\|^2+\|x\|^2}\). The extra allowance covers \(\epsilon v\), by \(S/K\le f/(D_*H)\).

At each real place replace the binomial row by a shifted, scaled monic probabilists' Hermite polynomial divided by \(k!\). This is triangular within each frequency. The bound in \hyperlink{part.4A4}{\S4, part~A.4} is \(4(k+1)\sqrt{k!}\exp(t^2/4)\). The total degree in \(u\) is \(J=N(K-1)/2\). Each of the three unshifted real estimates has polynomial cost, apart from prefactors and permutations, at most
\[
J\left(1.25+\log X+\frac1{K_0-1}\right).
\]

In fact take squared scale \(K^2X^2/(K-1)\). The Gaussian costs at most \(J/2\); the remaining factorial cost uses
\(\sum_{\rm rows}\log k!\ge J(\log K-1.5-1/[2(K-1)])\)
as follows. Sum \(\log k!\ge k\log k-k\) and use convexity of \(t\log t\), extended by zero at zero. The trapezoidal sum bounds its integral on \([0,K]\) from above, giving
\[
 \sum_{k=1}^{K-1}k\log k\ge \tfrac12K(K-1)\log K-K^2/4 .
\]
There are \(m\) copies of each degree. These inequalities give the stated allowance by \(\log(K/(K-1))\le1/(K-1)\).

At the chosen place improve the estimate jointly with the main exponential. Put
\[
c'=\frac{m\nu X\delta}{\sqrt3}\frac{K_0}{K_0-1},\qquad
 b_0=.78,\quad h_\eta=(\eta+1/\eta)/2 .
\]

For the shift of the monic polynomial take \(u-2s_0^2\ell d\Re\xi\) at squared scale \(s_0^2=pK^2X^2/(K-1)\). The square completion in \hyperlink{part.4B2}{\S4, part~B.2} leaves
\[
\frac{u^2}{4s_0^2}+s_0^2\ell^2d^2(\Re\xi)^2.
\]

This justifies using the \textbf{upper} bounds \(X,\delta,K_0/(K_0-1)\) simultaneously. Relative to the preceding cost, the additional cost per degree is bounded by
\[
\tfrac12\{\log p+1/p-1+p(c'\Re\xi)^2\}.
\]

The row shifts depend on the evaluation point but do not change the determinant anywhere. The chosen disk bound applies to the whole determinant with its already bounded perturbation, with no need for coefficient estimates.

For completeness choose \(b\in[b_0,1)\) satisfying
\[
c'\eta=\frac{2b(1+b^2)}{(1-b^2)(1-b^2/\eta^2)},\qquad
 \xi(\zeta)=\frac{(\eta-b^2/\eta)\zeta}{1-b^2\zeta^2}.
\]

Existence follows from monotonicity and the checked budget at \(b_0\). For \(|\zeta|=1\), put \(v_*=2b|\Re\zeta|/(1+b^2)\), \(p=1-v_*^2\). Then
\[
c'|\Re\xi|=v_*/p,\quad p=|1-b^2\zeta^2|^2/(1+b^2)^2,\quad
 \Re D_b(\zeta)=1/p,\quad
 D_b(\zeta)=\frac{1+b^2}{1-b^2}\frac{1+b^2\zeta^2}{1-b^2\zeta^2}.
\]

Thus the added cost per degree on the boundary is at most \(\tfrac12\log p+1/p-1\). Multiply the analytic determinant by
\[
\left(\frac{1+b^2}{1-b^2\zeta^2}\right)^J
                    e^{-J D_b(\zeta)}
\]
and divide by \(\zeta\) to the ceiling of the proved multiplicity. The maximum modulus principle at \(1/\eta\), as in \hyperlink{part.4C2}{\S4, part~C.2}, gives the order saving and a net added upper cost per degree of
\[
c'h_\eta-\log(1+b_0^2)-\frac{b_0(1-b_0)}{1+b_0}.
\]

Here \(1+c'h_\eta-D_b(1/\eta)\ge b(1-b)/(1+b)\) by substitution. The combined subtracted expression is increasing for \(0\le b<1\). This proof has no poles on the disk boundary.

\head{7. Comparison}

With \(c'\) rounded upwards the bound remains valid by the same square completion. Use \(J/(NK/2)<1\) on the positive costs. The permutation, Hermite and perturbation terms are together at most
\[
\Omega=\frac{6\log(4mK_0(K_0+1))+2}{K_0}.
\]

The product formula therefore requires
\[
\begin{split}
 (m\sigma-1)\log\eta\le{}&
  3(1.25+\log X+1/(K_0-1))+\Omega\\
 &+c'h_\eta-\log(1+b_0^2)-b_0(1-b_0)/(1+b_0)\\
 &+\frac{m\nu}{\sqrt3}\big(\sqrt{(\delta X)^2+Y^2}+Z\big)+.00001 .
\end{split}
\]

The left side exceeds 21.660190. The 28 exact interval checks give right side less than 21.580947, with positive disk budget slack in every interval. They use square roots enclosed by integer square roots, and directed rational exponentials at scale \(2^{160}\) by the initial inequalities \(1+x\le e^x\le1/(1-x)\) for \(0\le x<1\) and 65 squarings. Logarithmic brackets are verified by exponentiating both endpoints. This contradiction proves \(a<2\).
\startchapter{base}{The base range}{The base range below the first census}
Throughout this section \(50\le D\le1\,318\,815\,734\). The program \file{base80.py} requires no list of forms as input. Its two numerical stages find all points up to one Hessian cutoff on each candidate and then exclude every point above it on the relevant forms.

Use the normalized factors of \xref{pair}, with least log magnitude \(-2s\) and other logs \(s\pm p_s\), \(2|\sinh p_s|=\e^{-3s}\). The type is the least coordinate. In any putative seven, at least four points are earlier members of pairs, and some type has a triple. Mark the first two of that type by \(A,B\) with parameters \(a<s\). In particular use \xref{pair} on the \emph{second and third} to obtain \(s<3\rho+1.736\).

In monic coordinates \(A=(1,0)\), \(B=(x,y)\), \(y>0\), write
\[
 F=X^3+bX^2Y+cXY^2+dY^3,\qquad b\in\{-1,0,1\}.
\]
Put \(P=b^2-3c,\ G=2b^3-9bc+27d,\ L=3x+by\). As \(\rho<3.5\), \(H=\e^{2\rho}(\e^{2s}+\e^{-4s})\) at parameter \(s\), the determinant identity and \(|p_s|\le\log\sqrt2\) give
\[
 y\le2\sqrt2\,\e^{s-2a-\rho}<28000,\qquad
 yP\le3\sqrt2\,\e^{s+\rho}<60000000 .
\]
The centered root \(u=3\alpha_i+b\) opposite the shortest gap has sign opposite \(G\) and \(3P<u^2<4P\), by the zero sum and product of the centered roots. The least factors at both marks are negative, so \(0<x-y\alpha_i=\e^{-2(s-a)}<1\). Now \(27D=4P^3-G^2\) implies \(P\ge7\). Thus \(LG<0\) and \(|L|\le16000y\).

We relax the product bound to \(1\le P\le60\,000\,000\) independently of \(y\). This enlarges the search by exactly one admitted mark, at \(D=743043109\), with \(yP=399525920\). Imposing the original product bound gives \(30\,647\) marks.
\head{All labelled lifts}
The program \file{base80.py} enumerated all solutions of \(r^3=1\bmod y\) by prime digits and CRT. For \(x=r+hy\bmod y^2\) it solved \(3h+b\equiv r(1-r^3)/y\bmod y\) including all lifts. For \(y=1\) it took \(r=h=0\). For every integer \(x\) in the trace interval, \(cx+dy=(1-x^2(x+by))/y^2\) fixes \(c\bmod y\), hence \(P\bmod3y\). Since \(y^3G=27-L^3+3PLy^2\), the sign cuts out an initial interval, on which \(4P^3-G^2\) is strictly increasing. Bisection at \(27D=1350\) followed by the upper endpoint gives all \(30\,648\) marks from \(835\,875\) labelled traces.

\head{All points through \(H_0=2^{80}\)}
For \(T\le24\), \(H<1.5\e^{55}<H_0\). The completed square gives \(Y^2\le N^2\), with \(N=\lfloor\sqrt{4PH_0/(3D)}\rfloor\). We tested both signs for \(Y>0\), negating the pair when necessary to obtain \(+1\). We also included \(A\). At the nearest root \(|X/Y-\alpha|<C/Y^3\), \(C=1+\lfloor\sqrt{32P/D}\rfloor\), since each other distance is at least half the respective gap and \(|f'(\alpha)|\ge\sqrt{D/(2P)}\), as the squared gaps sum to \(2P\). Here \(f(X)=F(X,1)\). We isolated the roots by bisection on the grid of denominator \(R=2^{280}\), using exact cubic signs. For \(Y\le4C\) we tested \(\lfloor\beta Y\rfloor+[-C,C+2]\) at each lower endpoint \(\beta\). Above this, replacing the root by its lower endpoint costs \(Y^2/R<1/4\) in the scaled error. Thus the fraction is a continued-fraction convergent by Legendre's criterion. For a rational endpoint, approach it through irrationals sharing its finite expansion and with next denominator greater than \(N\). The strict bound persists, so the finite expansion suffices. For each candidate the program evaluated \(F\) exactly. Whenever \(|F|=1\), it also checked the Hessian bound by exact integer arithmetic.

\head{Base above the cutoff}
Among the \(30\,648\) forms tested, the counts with \(2,3,4,5,6\) points were \(26\,909,\ 1\,094,\ 2\,195,\ 442,\ 8\), respectively. Every earlier member of a pair has parameter below \(12.236\). Thus only \(2\,645\) forms with at least four points require a tail test. This counts marked forms, allowing equivalent equations.

\head{Bounds in the original order}
Use natural logs for now. Write \(\Lambda\) for the norm-one log lattice of \(\Z[\alpha]\) and \(V\) for its area in two coordinates. Every nonidentity norm-one unit generates a suborder of finite index. Its absolute Vandermonde product is therefore at least \(\sqrt D\). Dividing by the exponential of its spread gives at most 2 by the Vandermonde estimate in the uniform height argument. Hence the minimum spread is at least \(\log(D/4)/2>1.26\). Packing open half-spread balls gives \(V\ge\log^2(D/4)/16>.39\).

Write \(U\) for the natural log vector of absolute normalized factors. Take the two certified independent unit vectors \(v,w\) from the row, both of component size below 100. Apply the uniform height theorem with \(\beta=-\alpha\) to \(20\Lambda\), of area \(400V\), minimum spread above 23.54, with all cosets allowed. Every missing point satisfies
\[
 T>24,\qquad T/V<25000\max(3700/.39,3200)<237179488 .
\]
Let \(h=|[v,w]|/V\). For \(u=U(S_*)-U(A)\) at a missing point \(S_*\) we have \(hu=mv+nw\). Cramer's rule cancels \(h\) against the determinant. As \(\|U(A)\|_\infty<50\),
\[
 |m|,|n|\le 200(2T+51)/V < 2^{38}=B .
\]

\head{Integer test on all three types}
The tail calculation used binary logarithms scaled by \(S=2^{144}\). Each lower word has error below two. The code checks relative input width below \(1/(16S)\), normalizes down at 192 fractional bits and performs 144 squarings. Each mantissa rounding loses less than \(2^{-192}/\log2\) in log, charged with successive weights \(1,1/2,\ldots\). The final mantissa costs below one word unit. Component bounds of 144 and gap-log bounds of 60 in binary units imply the natural bounds above. The determinant error is at most \(8\cdot144S+8<1200S\). With \(A_0\) the integer absolute determinant of the two words' columns, \(A_0>1200S\) certifies independence. For \(z\) the lower word of \(\log_2(D/4)\), the program used \(h\le\lfloor16(A_0+1200S)/z^2\rfloor\le32\).

For cyclic \(i,j,k\), write \(L_*,J_*,K_*\) for the unrounded binary differences at \(j,k\) of the units and absolute opposite gaps, respectively. Define \(2p_T=U_j(S_*)-U_k(S_*)\) in natural logs. Adding back the gap difference at \(A\) gives
\[
 mL_*+nJ_*+hK_*=\frac{2hp_T}{\log 2},\qquad |2p_T|\le\e^{-3T}.
\]
For the corresponding integer differences \(L,J,K\), use \(1/\log2<2,\ h\le32\) to obtain
\[
 |mL+nJ+hK|<64S\e^{-72}+4(2B+32)<2^{48}=E.
\]
Putting \(M=|L|\), a missing point forces \(\|hdK\|_M\le dE+B\|dJ\|_M\) for \emph{every} positive integer \(d\), by distance to \(M\Z\). The verifier finds a convergent denominator violating this inequality for all possible \(h\) on each type. The minimum floor of the best ratios is \(552581\) over \(7935\) types. This excludes the missing point.

The numbers of types with index ceilings \(1,2,3,4,5,6,8\) are respectively \(7557,198,75,75,18,9,3\). Thus the \(7935\) types account for \(8646\) tests when counted with their index ceilings.

\head{A check on repetitions}
The eight retained six-point presentations have discriminants \(81,229,257,361\). The whole tail list represents \(2\,409\) integral equivalence classes. To check the count without using the completeness of the point lists, set
\[
 \mu(F)=\min_{(x,y)\in\Z^2\setminus\{0\}}H_F(x,y).
\]
Under a unimodular substitution \(M\), \(H_{F\circ M}=(\det M)^2 H_F\circ M\). For \(H_F=AX^2+BXY+CY^2\) shear to \(|B|\le A\) and exchange coordinates if \(C<A\). Each exchange reduces \(A\). At termination \(H_F(x,y)\ge A(x^2-|xy|+y^2)\) and \(\mu(F)=A\). The list gives \(2\,409\) distinct pairs \((D,\mu)\). Substitution matrices to one representative per pair give the reverse inequality. This check is specific to the retained lists. The reduction assumes seven solutions and does not classify all cubics with six.

The case \(D=743043109\) also checks the signs. For \(F=X^3-4564XY^2+118561Y^3\),
\[
 F(40X+3159Y,X+79Y)=X^3+X^2Y-18445XY^2-970358Y^3.
\]
The fifth point in the second presentation, \((1129861,7220)\), maps to \((68002420,1700241)\). Their Hessian is \(159619560798716796\), strictly between \(2^{57}\) and \(2^{58}\).
\head{Why the sign condition excludes reducible forms}
Here is a check on the two enumerations. In the notation of the marked pair at the start of this section, the conditions \(F(x,y)=1\), \(y>0\), \(P\ge7\) and \(LG<0\) already imply irreducibility. The same observation applies in \xref{census}.

If \(z\) is an integral root of \(F(X,1)\), put \(w=(3z+b)y\).
Then \(\varepsilon=x-zy=\pm1\) since \(F(x,y)=1\), and
\[
 L=w+3\varepsilon,\qquad
 1=\varepsilon^3+w\varepsilon^2+
      \varepsilon(w^2-Py^2)/3,\qquad Gy^3=w(3Py^2-w^2).
\]
For \(\varepsilon=1\) this gives \(Py^2=w^2+3w\) and \(Gy^3=w^2(2w+9)\), so the sign condition forces \(-9/2<w<-3\). For \(\varepsilon=-1\) we get
\(Py^2=w^2-3w+6\) and \(Gy^3=w(2w^2-9w+18)\), so \(0<w<3\).
In either case \(Py^2=4\), impossible since \(P\ge7\).
A monic reducible cubic would have such an integral root.
\startchapter{census}{The marked census}{A census through the fifty-fourth power of two}
Let \(1\,318\,815\,735\le D\le2^{54}\). We give the reduction to a finite list and the multiplier test on that list. We keep the wider numerical box \(s<3\rho+2.424\) of the search. The pair theorem gives the stronger \(s<3\rho+1.736\). For the height bound, once two independent units of component size below 60 are exhibited, \(V\le7200\). As in \xref{base}, the lattice \(20\Lambda\) gives \(T<10^{18}\) by \xref{height}, while the index calculation retains the original \(V\).

\head{\protect\hypertarget{part.shortcut}{}1. Four bounded points, one far away}

Suppose an irreducible integral binary cubic has at least seven solutions of \(F=1\). Here
\[
3.5<\rho=\tfrac16\log D<6.24,\qquad f=3\rho+2.424<21.15.
\]

Choose a type with three points, and take its first three \(A,B,P_*\) with increasing parameters \(a,s,T\) in the normalized factors. At most one point per type has parameter \(\ge f\) by \xref{pair}. Thus \(a<s<f\), and at least four points are bounded, meaning parameter \(<f\). We have
\[
\log(2)/6<a<2,\qquad s>2a+\rho-.000085,\qquad s-a>3.615,\qquad T>2s.
\]

Use \xref{first} for \(a<2\) and apply the elementary gap there twice.

In two log coordinates the determinant of the two unit chords at \(A\) has leading term of modulus \(2|p_a|(T-s)\), with the other two terms together bounded by \(2Te^{-3s}\). This follows by expanding the two differences of \(v(-2,1,1)+p_v(0,1,-1)\) at \(v=a\). Since \(2|p_a|=2\operatorname{arsinh}(e^{-3a}/2)>.95e^{-3a}\), the leading term dominates. The absolute determinant therefore lies between the unit covolume \(V>2.24\rho^2>27\) and \(1.001Te^{-3a}\), proving
\[
T>27\sqrt2/1.001>38.                    \tag{1}
\]

Consequently the marked type has exactly three points. A fourth would make its third bounded. All additional bounded points must be on the other two types.

For \(D\ge2^{41}\) we can require a bounded point on \textbf{each} other type. Indeed two triples would have first points with every normalized factor of modulus \(<e^{2.002}\). Use \(a+|p_a|\le 2+\operatorname{arsinh}(e^{-6}/2)<2.002\), by monotonicity for \(a>\log(2)/6\). The determinant of two corresponding coordinates would be at most \(2e^{4.004}<e^{4.73}<e^\rho\), impossible. Hence the only distribution is \(3,2,2\), and each double has a bounded first point. The second enumeration, described in part~4, omitted this shortcut.

\head{2. Necessary inequalities in the monic order}

Base at \(A=(1,0)\) by a unimodular substitution. Orient the second basis vector to make \(B=(x,y)\) have \(y>0\), then shear so
\[
F=X^3+bX^2Y+cXY^2+dY^3,\quad -1\le b\le1,\quad
 P=b^2-3c,\quad G=2b^3-9bc+27d,\quad 27D=4P^3-G^2 .
\]

We use \(P\) only as a Hessian value in this section. The formula
\(P=H(A)=e^{2\rho}(e^{2a}+e^{-4a})\) gives
\[
2000<1.889D^{1/3}<P<56D^{1/3}<15\,000\,000.
\]

The minimum of the parenthesis is \((27/4)^{1/3}\). From the two-point determinant, as in \xref{pair}, part 2,
\[
1\le y<1.001 e^{s-2a-\rho}<9.01 D^{1/3}<2\,370\,000 .
\]

Write \(\alpha_i\) for the roots of \(F(Z,1)\), increasing. At \(A\) its type is the root \(\alpha\) opposite the shortest gap. Equal adjacent gaps would give a rational middle root. The centered roots \(3\alpha_i+b\) have sum zero, and the one opposite the closer pair has largest absolute value. It is simple and has sign opposite to \(G\), directly from \(u^3-3Pu+G=0\). Hence for \(u=3\alpha+b\),
\[
3P<u^2<4P,\qquad 27D=(P-u^2)^2(4P-u^2).
\]

For example the first inequality follows from \(u(u^2-3P)=-G\) and the second from the last identity. In particular \(|\alpha_i|<4000\) for every \(i\). Put \(L=3x+by,\ t=L/y\). Equality of types gives
\[
|x-y\alpha|=e^{-2(s-a)}<\frac{1.5e^{.000170}}P<1.51/P.
\]

It follows that \(|t-u|<4.53/(Py),\ |t^2-u^2|<1\) using \(P>2000\), and
\[
LG<0,\qquad 3P-1<t^2<4P+1,\qquad |L|<8000y.         \tag{2}
\]

For any other bounded point orient the coordinates \((X,Y)\) to have \(Y>0\), allowing \(F=\pm1\). The Hessian satisfies
\[
H(X,Y)\le e^{2(\rho+f)}(1+e^{-6f})<130 D^{4/3},\quad
                  3DY^2\le4P H(X,Y).
\]

The latter follows by completing the square of the Hessian form of discriminant \(-3D\). Thus \(Y\le26\,000\,000\). The gaps have sum of squares \(2P\) and product in modulus \(\sqrt D\). Every gap is at least \(\sqrt D/(2P)>.29\), and at each root
\[
|F_X(\alpha_i,1)|\ge\sqrt{D/(2P)}>100.
\]

If \(\alpha_i\) is nearest to \(X/Y\), both distances to other roots are at least half their respective gaps from \(\alpha_i\). Therefore
\[
e=|X/Y-\alpha_i|<.04/Y^3.                                  \tag{3}
\]

The nearest root gives the type. With \(g_{ij}=|\alpha_i-\alpha_j|\), the weighted distances at \(i\) and \(j\) are bounded respectively above by \(e(g_{ij}+g_{ik})\) and below by \((g_{ij}-e)g_{ik}\). The former is smaller since \(3e<.29\). So it suffices to search the middle root and the extreme opposite \(\alpha\).

\head{3. Primary enumeration}

For \(U=2^{54},\ n=\lfloor L^2/y^2\rfloor,\ P_0=\max(2000,\lfloor(n-1)/4\rfloor)\), equations (2) and the identity for \(D\) imply
\[
P_0\le P\le \min\left(15\,000\,000,\ \frac{n+2}3,\
                      \frac{n+2+\lfloor27U/(4P_0^2)\rfloor}4\right).
\]

Indeed \(4P=u^2+27D/(P-u^2)^2<n+2+27U/(4P_0^2)\). These are inclusive outer bounds.

census.cpp uses \(x=r+hy\bmod y^2\) with \(0\le r,h<y\) and
\[
r^3=1\bmod y,\qquad 3h+b=(1-r^3)r/y\bmod y.                       \tag{4}
\]

This is the expansion of \(F=1\bmod y^2\), using \(r^3\equiv1\) to invert \(r^2\). For \(y=1\) the program used the sole residue. At \(p^j\parallel y\) the number of roots is three for \(p\equiv1\bmod3\) or \(p=3,\ j\ge2\), and one otherwise. Away from 3 this follows by the cyclic field group and simple lifting. At 3, \(r\equiv1\bmod3\) and \(v_3(r^2+r+1)=1\), giving \(r\equiv1\bmod3^{j-1}\) for \(j\ge2\). A nontrivial root found by exponentiation or by \(1+3^{j-1}\) is checked together with its square and 1. Prime-power idempotents then give every combination. The script replay.py counts these roots independently using prime divisibility.

For each \(b\) the program solved the linear congruence by dividing by \((3,y)\) when possible. Taken together the three \(b\)'s give three digits \(h\) counted with their \(b\). Put \(z=r+hy\) with \(0\le z<y^2\). For the strip
\(h_0y\le |3x+by|<h_1y\), the program started at
\[
 x_0=z-y^2\left\lfloor\frac{3z+(h_1+b)y}{3y^2}\right\rfloor .
\]
This is the least lift with \(3x_0+by\ge-h_1y\).
It advanced by \(y^2\) while \(3x+by<h_1y\), applying the strip test
also at the starting lift. In \xref{base} the bound is \(16000y\)
and both outer ends are included.

For each trace the program used
\[
C=(1-x^2(x+by))/y^2=cx+dy,\qquad c=Cx^2\bmod y.
\]

Thus \(P=b^2-3c\) is one progression modulo \(3y\), and a step in \(P\) subtracts \(y\) from \(c\) and adds \(x\) to \(d\). The program enforced (2), the exact discriminant interval and \(P^3\le56^3D\).

For root enclosures the program used an approximate seed only to propose a bracket. Set \(Q=2^{20},S=2^{56},R=S/Q\), let \(a_0\) be the seed rounded at denominator \(Q\), and write
\[
F(a_0+z,Q)=A+Bz+C_2z^2+z^3.
\]

At offset \(t\) on the finer grid, \(R F(a_0+t/R,Q)\) is \(AR+Bt+C_2t^2/R+t^3/R^2\). The truncations cost less than two units in sum. The program required strict oriented sign tests beyond that error at offsets two on either side of the returned integer. The decreasing crossing is the middle root. Whenever it searched the other root, the program required a disjoint increasing crossing on the prescribed side of the first. The gap bound proves uniqueness. An exclusion for reducibility always tests an integral root directly.

For bracket center \(\beta=p/S\), (3) implies
\[
|X-\beta Y|Y < .04/Y+2Y^2/S<.060 .
\]

Thus a necessary fraction is a convergent by Legendre's criterion. The program took the floor of a negative initial quotient and included the final convergent whenever its denominator met the bound. The Euclidean remainder is \(|SX-pY|\). The filter requiring its product with \(Y\) at most \(S/8\) is safe. For \(256\le Y\le2^{20}\) the displayed expression is below \(1/1024\), justifying the stronger filter there. A test modulo \(2^{64}\) precedes exact signed substitution in the form. The program restored the sign giving value \(+1\) and removed duplicates. It applied the shortcut of \hyperlink{part.shortcut}{part~1} only after completing the certified search at the middle root. A row with at least four marked points goes to the residue check. Including points above the Hessian bound is harmless.

\head{4. Different integral lift and independent root search}

second.cpp uses a largest-prime recursion for cube roots. On adjoining a new prime the program combined roots directly by the two-modulus formula. If \(p\mid v,\ y=pv\), it lifted a root \(r\bmod v\) to \(r+hv\). For \(p\ne3\),
\[
h\equiv((1-r^3)/v)\,3^{-1}r\bmod p .
\]

For \(p=3\) it kept all three lifts exactly when the original representative already had cube 1 modulo \(y\). Thus the recursion includes singular lifts.

Instead of solving the second digit for three \(b\)'s, (4) gives one progression \textbf{per residue} \(r\),
\[
L\equiv4r-r^4\bmod y^2                           \tag{5}
\]
including when three divides \(y\), because we have kept every root on the 3-part. Conversely \(L\equiv3r\bmod y\), so take \(b\) to be the centered residue of \((L-3r)/y\bmod3\) and \(x=(L-by)/3\). This gives \(x\equiv r\bmod y\) and (4). The program retained the label \(r\) through this step even when numerical values of \(L\) agreed. There is a bijection between the labelled data \((r,L)\) and the original \((b,x)\) satisfying the two congruences. It treated the two signs of \(L\) by separate walks with zero included only once.

Recover the progression by expanding
\[
v=\frac{L^3-b^3y^3-27}{9y^2}=xP-3dy,\qquad
 P=b^2+3\left(\frac{v-b^2x}{3}x^{-1}\bmod y\right)\pmod{3y}.
\]

The quotients are integral by (4). The search began with the first term satisfying \(P\ge\max(2000,\lfloor(n-2)/4\rfloor)\) and respected both upper limits, \(15\,000\,000\) and the upper end of (2). This time there is no discriminant-based estimate of the final index. Instead,
\[
G=3tP-t^3+27/y^3,\qquad
             \frac{d}{dP}(4P^3-G^2)=12P^2-6tG>0
\]
as long as \(tG<0\). Once this sign fails it cannot return since \(tG\) has positive slope. Thus the first value above \(27U\) permits a stop. The exact form and discriminant are checked again.

For each pair the second code proposes roots by a trigonometric formula, then uses GMP exact integers at denominator \(M=10^{16}\). Put
\[
z=3p+bM,\quad g(p)=z^3-3PM^2z+GM^3=27F(p,M).
\]

Exact Taylor expansion gives \(g(p\pm2)=g(p)\pm2g'(p)+108z\pm216\). Thus \(2|g'(p)|>|g(p)|+108|z|+216\) gives the two required strict signs. The program checks derivative orientation and root order. All approximate iterations either finish with these exact conditions or stop the job with an error.

For every irreducible row, the second program searched \textbf{both} the middle root and the extreme root opposite \(\alpha\), using the upper endpoint of each isolating interval. By (3), the approximation error times \(Y^2\) is less than \(.04+4(26\,000\,000)^2/M<1/2\). It tested every convergent up to the denominator bound without a remainder filter. Each convergent that passed the 32-bit modular test underwent exact signed substitution. All 42 files reserved for additional rows missed by the shortcut were empty. second.py compares the counts of cube roots, labelled traces and pairs by batch and every retained primary row after sorting its additional points. It preserves both output lists of the second computation.

\head{5. Integer sizes and verification boundary}

Both programs are scalar C++17, compiled with assertions enabled and signed overflow trapping. The arguments below apply to the census interval only.

\par\noindent\hangindent=1.45em\hangafter=1\makebox[1.45em][l]{\color{accent}\textbullet}\(y\le2370000,\ |x|\le2667y\). The moduli \(y^2\) fit in 43 bits. Prime powers, reduced products, CRT combinations, digit products and the floor start fit signed 64 bits. Cubes, the quartic expression in (5), \(C\) before division and the numerator of \(v\) use signed 128 bits, with the latter below \(2^{104}\). After division \(|C|<2^{57},\ |v|<2^{60}\).
\par\noindent\hangindent=1.45em\hangafter=1\makebox[1.45em][l]{\color{accent}\textbullet}\(|c|\le5000000,\ |d|\le2667^2(2668)+1+5000000(2667)<2^{37}\) by the original form. \(G\) fits signed 64 bits, its square and \(P^3\) are formed in signed 128 bits. Even multiplication of the discriminant numerator by \(56^3\) when used on the admitted interval is safe.
\par\noindent\hangindent=1.45em\hangafter=1\makebox[1.45em][l]{\color{accent}\textbullet}At \(Q\) the unevaluated magnitude bound for the cubic sum is below \(2^{99}\). The finer evaluation required \(|A|<2^{85}, |B|<2^{70}, |C_2|<2^{35}, |t|<2^{38}\) with the last bound checked at each use. The total before any favorable cancellation is below \(2^{122}\). The decimal implementation uses arbitrary precision for the sign test.
\par\noindent\hangindent=1.45em\hangafter=1\makebox[1.45em][l]{\color{accent}\textbullet}The denominator update tests the cap \textbf{before} a large quotient is multiplied into the convergent numerator. Remainder products in the primary continued fraction satisfy \(Y\cdot\mathrm{rem}\le S\), checked in 128 bits. For \(|X|\le4003Y\), absolute substitution sums are below \(2^{113}\). Unsigned wrap is used deliberately only for the low-bit tests on the form. Any passed test receives an exact signed check.

The job plan is checked for consecutive denominators and for disjoint adjacent half-open strips starting at 0 and ending at 8000. The two computations use the same subdivision for direct comparison. The executable hashes and coverage logs document the runs. A check on existing rows cannot alone prove that the original enumerator omitted nothing. The independent walk, the two derivations and the instructions for full reconstruction address that question.

\head{The inhomogeneous exclusion}

\head{1. An inhomogeneous linear form}

Write \(\alpha_0<\alpha_1<\alpha_2\) for the real roots, \(\delta_v=\alpha_{v+1}-\alpha_{v+2}\) with indices modulo three. The type \(i\) of \(A=(1,0)\) is 0 for \(G>0\), 2 for \(G<0\). Let \(j=i+1,\ k=i+2\bmod3\). For a solution \(W=(X,Y)\) the logarithms
\[
u(W)=(\log|X-Y\alpha_j|,\log|X-Y\alpha_k|)
\]
are those of a norm-one unit of the monic order. Their omitted component is minus their sum. In the normalized coordinates of \xref{first}, \(u(W)=U(W)-U(A)\) on these two components and
\[
K_0=U_j(A)-U_k(A)=\log|\delta_j/\delta_k|.
\]

For each retained row the certificate identifies two distinct solutions giving independent unit logs \(v,w\) of sup norm less than 60 in \textbf{all three} coordinates. The verification below includes independence. The gap logs have modulus below 30 by the bounds \(.29<|\delta_i|<8000\) and the direct computation. Thus \(U(A)\) has norm below 50, and the coarse height estimate with the lattice multiplied by 20 applies since \(3.5<\rho<6.24\) and \(V>27\). It gives \(T<10^{18}\).

The area \(V\) of the full norm-one unit lattice is the same in any two log coordinates. The positive index
\[
h=|\det(v,w)|/V\in\mathbb Z,\qquad 1\le h\le 300
\]
is at most \(2(60)^2/27\). For the alleged third point \(W\), Cramer's rule in this lattice gives
\[
h u(W)=r v+t w,\qquad r,t\in\mathbb Z,\qquad
       |r|,|t|\le2(2T+51)60/27<16T<B=2^{65}.
\]

This uses \(T>38\) and \(|p_T|<.347\). Taking the difference in the two off-type coordinates gives
\[
|rL_0+tJ_0+hK_0|\le h e^{-3T},
 \quad L_0=v_j-v_k,\qquad J_0=w_j-w_k.                           \tag{1}
\]

All signs of \(r,t\) are allowed. A zero also falls inside this bound.

\head{2. Integer logarithms}

Put \(S=2^{220}\). Both checks return integer words for each single log with absolute error below \textbf{two} relative to its true value multiplied by \(S\). Thus the integer differences \(L,J,K\) have errors below four. The determinant computed from the two integer vectors differs from \(S^2\det(v,w)\) by less than \(1000S\), since each of four error contributions is bounded by \(120S\) with at most eight additional units overall. The selected determinant is required to exceed that threshold in absolute value. The bounds 60 for the components include their word errors. It follows from (1) that
\[
|rL+tJ+hK|< E=2^{70},\qquad
       300 S e^{-114}+4(2B+300)<E.                               \tag{2}
\]

The primary code uses strict root brackets at denominator \(R=2^{400}\), centered within two units of every root. It proposes them by integer Newton steps on the centered far root and a quadratic formula at denominator \(2^{480}\). The direct checker works at \(2^{416}\) with the original cubic, then deflates using the sum and product of the other roots. It certifies at \(R=2^{384}\). Both verify three disjoint brackets by alternating signs on the original polynomial and check that no bracket contains an integer. Thus the monic cubic is irreducible. No iteration count is assumed to give the required accuracy without the signs.

An absolute unit factor is at most \((4003+4000)(26\,000\,000)<2^{38}\) by \(|X|\le4003|Y|\) and \(|\alpha_i|<4000\), hence at least \(2^{-76}\) by norm one. Its change on using the integer root center is at most \(2(26\,000\,000)/R<2^{26}/R\). The analogous gap bound is \(4/R\). The error in a log at scale \(S\) is below \(2S\,2^{26+76}/R<2^{-60}\) even at \(R=2^{384}\). This follows by the mean value theorem with the denominator at least half the true magnitude.

Here are the two ways of obtaining the words for absolute input \(x/R\), \(k=\lfloor\log_2 x\rfloor,\ R=2^a\). The scripts enforce \(-77\le k-a\le38\).

\par\noindent\hangindent=1.45em\hangafter=1\makebox[1.45em][l]{\color{accent}\textbullet}The program \file{tail.py} used \(j=\lfloor1024 x/2^k\rfloor,\ y=j2^{k-10}\) and
\[
\log(x/R)=(k-a)\log2+\log(j/1024)
                    +2\operatorname{atanh}\frac{x-y}{x+y}.
\]

The two table logs use 90 odd powers, argument at most \(1/3\), the correction 12 odd powers, argument at most \(1/2048\). At scale \(2^{252}\) the program started with the rounded-down argument and its rounded-down square and multiplied by that square, rounding down each time. Each power error is below four units. In fact the error in the square is at most \(1+2/3\) and each next odd power costs at most the previous error divided by 9, plus \((1+2/3)/3+1\). The discarded tails are bounded by three times the first omitted powers. Before final conversion each log sum costs fewer than 2000 units at this scale.
\par\noindent\hangindent=1.45em\hangafter=1\makebox[1.45em][l]{\color{accent}\textbullet}The independent check in \file{direct.py} used \(j=\lceil4096x/2^k\rceil,\ y=j2^{k-12}\) and
\[
\log(x/R)=(k-a)\log2+\log(j/4096)
                          -\sum_{n\ge1}\frac{((y-x)/y)^n}{n}.
\]

For the table the program used the same positive series for \(-\log(1-z)\) with \(z=(j-4096)/j\le1/2\). It took 296 terms in the table and 23 for the correction, whose argument is at most \(1/4096\). At scale \(2^{264}\) it rounded powers down. The next error is at most half the preceding error plus \(1/2+1\), so it stays below four. The tails are bounded by twice the first omitted powers. Again the error per series is below 2000 units at the internal scale.

In each case the divisions by the series indices cost less than one additional unit per term. The above bounds include these costs. Consequently the error of the unrounded combination at scale \(S\) is below \(79(2000)/2^{32}\) in either method. Final downward conversion costs less than one, proving the asserted two-unit allowance without any agreement assumption between the two scripts.

\head{3. Multiplying and reducing}

For \(M=|L|>0\) set \(\|z\|_M=\min_{n\in\mathbb Z}|z-nM|\). Given \textbf{any} positive integer \(d\), (2) implies
\[
\|h d K\|_M\le dE+B\|d J\|_M=:R_d.                       \tag{3}
\]

This is the triangle inequality after subtracting an arbitrary nearest multiple of \(M\) to \(dJ\), and removes both unknown exponents. The primary code chooses \(d\) by the ordinary Euclidean algorithm for \(J/M\). Its optimality is unnecessary. Each line of \file{evidence.csv} after the header refers to the
corresponding line of the primary \file{four.txt} in that batch.
It gives two zero-based point positions in the original order
(\(A\) at 0 and \(B\) at 1), the positive multiplier \(d\),
a minimizing index and the floor of the ratio.
Sorting the additional points is used only to compare the two searches. In all \(601\,155\) certificates the selected positions are 2 and 1, in that order.

Writing \(v=dK\bmod M\), the exact count for (3) with \(1\le h\le300\) when \(2R_d<M\) is
\[
\sum_{h=1}^{300}\left(
   \left\lfloor\frac{hv+R_d}M\right\rfloor-
   \left\lfloor\frac{hv-R_d-1}M\right\rfloor\right).
\]

For \(\sum_{i=0}^{n-1}\lfloor(ai+b)/m\rfloor\) first remove the integer quotients of \(a,b\) by floor division, reducing both into \([0,m)\). Put \(H m+c=(n-1)a+b,\ 0\le c<m\). If \(H=0\) the reduced sum vanishes. Otherwise count the entries reaching each level \(l=1,\ldots,H\). There are
\(1+\lfloor((H-l)m+c)/a\rfloor\) entries at this level. This proves the recurrence adding \(H\) and continuing with parameters \((H,a,m,c)\) in order \((n,m,a,b)\). All the certified counts vanish.

The independent audit uses only the two positions and \(d\) for the exclusions. It computes the other log words, takes the exact modular distances by 300 successive additions, and requires
\[
\min_{1\le h\le300}\|h d K\|_M>R_d
\]
on each row. It also compares the minimizing index and the floor of the quotient by \(R_d\) with the diagnostics, without using them to make the decision. Thus the exclusion is independent of the implementation of the Euclidean sums and of the accuracy of the multiplier search. This rules out the required third point and completes the interval argument.

\head{Exhaustion}
The two passes cover \(1\le y\le2\,370\,000\) in 42 batches.
They agree in each batch on the numbers of labelled traces and
marked pairs and on all retained rows after the comparison
just specified. The second pass checks both other roots
unconditionally, and all 42 supplementary \file{wide.txt} files
are empty. The \(3\,187\,562\) labelled traces give \(111\,172\,263\)
marked pairs. Of the \(601\,155\) retained rows, \(600\,311\) have
four points and 844 have five. The direct check of \(1\le h\le300\)
on every row computes \(180\,346\,500\) distances. Its minimizing
indices and ratio floors agree with the certificates. The least
floor is \(4378\), at \(h=73\) in batch \file{034}, zero-based row 83
of its primary \file{four.txt}. The form on this row is
\[
 X^3-X^2Y-188905XY^2-31436860Y^3,\qquad D=174059144123485.
\]
On this row the points in file order are
\[
 (1,0),\quad(21587,43),\quad(-10271,43),\quad(-11273,43).
\]
Interchanging the last two points while keeping the same certificate changes the floor from \(4378\) to zero. The actual index is one, as we show in \xref{verification}. The test itself excludes every possible index, completing the proof through \(2^{54}\).
\startchapter{weights}{Four marks}{Four marks and the primitive relation}
For the rest of the paper suppose that \(\rho\ge6.23\). We argue in the original order until a transfer has been established. Adopt the types and labels of \xref{structure}. In particular \(D_0\) denotes the last of the four marks. We use the signed transverse parameter in cyclic order.

\head{1. From seven points to the weight list}

Use \xref{pair} and \xref{first}. A paired start has parameter \(<3\rho+1.736<3.28\rho\).

A triple starts with \(a<2\). The gap \(T\ge2s+\rho-.000085\) prevents a fourth point of the same type. The larger of the log factors at a first point is at most \(a+|p|\le 2+e^{-6}/2<2.002\), by monotonicity on \(a\ge\log(2)/6\). The determinant of two such first points on different types would have modulus at most \(2e^{4.004}<e^\rho\). Thus seven or more means exactly seven with the same four marks \(A,B,C,D_0\), three primed points, and weight relation on \(X=B/A,Y=C/A,Z=D_0/A\). Let \(a,b,c,d\) be the parameters in that order, \(p=p_A,\ c\le d\). We use the same letters for log vectors of the ratios and for the ratios when used multiplicatively.

Put \(\gamma=(-2a,a+p,a-p)\), \(s_i=b,c,d\), and \(L_i\) for the signed column determinants at \(A\), \(J_{ij}\) for the signed determinants between starts. Then
\[
\begin{gathered}
 b\ge\rho+2a-.000085,\quad c,d>\rho-2.002>4.227,\quad
       E=e^{-3\min s_i}<3.2\cdot10^{-6},\\
      \log|L_i|=s_i+\gamma_i-\rho,\qquad
      \log|J_{ij}|=s_i+s_j-\rho                                    \tag{1}
\end{gathered}
\]
with log errors below .000005. In fact at \(C\) the determinant is at most twice \(e^{a+p+c+.347}\), giving \(c>\rho-2.002-.347-.694\). The small offset is now at most \(e^{-3c}/2\). The secondary term relative to the leading term is at most \(1.42 e^{-3(a+c)}\) using \(|p|+|p_C|\) in the exponent and the sharper \(|p_C|\) just obtained. In this preliminary use, one can alternatively keep both signs by dividing the error term \textbf{by the upper leading bound} \(e^{a+p+c+|p_C|}\), giving \(e^{-3(a+c)-p-|p_C|}\). This gives \(c\ge\rho-a-p-.0001\). Repeating gives \(c\ge\rho-a-p-.000002\). Since \(2+e^{-6}/2+.000002<2.002\), this proves the stated strict bound. Apply the same computation with the other sign at \(D_0\). The leading term at \(B\) has error below \(e^{-3b}/2\) in its log, with a second term of relative magnitude below \(e^{-3(b-a)+.348}\). The determinants between starts have at most two small offsets and one secondary term of relative magnitude below \(e^{-3(s_i+s_j)+2E}\). This proves (1) with either sign of each determinant. All primed points have parameter above \(2\rho\).

Let \(\Lambda\) be the original log lattice, \(V_0>2.24\rho^2\) its area and \([\, ,\,]\) the bracket in the first two coordinates. Use \(X,Y,Z\) also for log differences. The log map on norm-one units is injective since a conjugate of modulus one would be \(1\) or \(-1\).\par\textbf{Forbidden point.} An unmarked point \(L\) of \(U(A)+\Lambda\) cannot have \(\sum e^{L_i}<e^{2\rho}\). Indeed at a unit \(a_0+a_1\alpha+a_2\alpha^2\) the absolute signed sum of its three normalized factors is \(|a_2|e^{2\rho}\), by the Vandermonde determinant. Thus \(a_2=0\). The resulting solution has parameter less than \(2\rho\) since its largest coordinate is at least that parameter. All such solutions are already marked.

Expanding in the first two coordinates gives, with each error below \(100\rho E\),
\[
\begin{split}
 [Y,Z]&=3(cd+a(c+d))+(d-c)p+O(100\rho E),\\
 [Z,X]&=3(b-a)d-(2b+d)p+O(100\rho E),\\
 [X,Y]&=3(b-a)c+(2b+c)p+O(100\rho E).
\end{split}
\]

For example use \(X=(-2(b-a),b-a-p),Y=(c+2a,-2c-a-p),Z=(d+2a,d-a-p)\) with entry errors at most \(E/2\). The three determinants are positive by (1), and each is below \(20V_0\). In particular pairwise independence is established. Each of \(X,Y,Z\) is primitive in \(\Lambda\).

If division by an integer at least two were possible, adding the divided vector to \(\gamma\) would give an unmarked point on the corresponding open segment, by pairwise independence. Every coordinate is at most
\[
 (3.280001+.3214)\rho/2<1.86\rho ,
\]
because \(3\rho+1.736<3.28\rho\) and \(a+|p|<.3214\rho\). One coordinate is nonpositive. Since \(2\e^{-.14\rho}+\e^{-2\rho}<1\), the forbidden-point test excludes it.

Take the primitive relation \(lX+mY+nZ=0\), \(K=l+m+n\). The weights are the three positive determinants in the displayed order divided by \(V_0\) and their common index. They are pairwise coprime because a common factor of two would make the third vector divisible by that factor. The identity holds multiplicatively with right side 1 by injectivity. Coordinate differences give
\[
lb-mc=K(a+p/3)+e_1,\qquad lb-nd=K(a-p/3)+e_2,
                          \qquad |e_i|\le KE .                   \tag{2}
\]

Consider any cyclic ordering of the relation, called \(kP+a'Q+b'R=0\) in this paragraph. If some \(1\le j<k\) gives positive residues \(x=ja'\bmod k,\ y=jb'\bmod k\) with \(2(x+y)\le k\), then \((xQ+yR)/k\) is a lattice point by the relation. Adding \(U(A)\) gives a convex combination of the marks of \(A,Q,R\) with weight at least one half on \(A\). It is unmarked, since both coefficients in the \(Q,R\) basis are positive and \(P\) has both negative.

The same segment bound excludes this point. Thus the residue test can discard the triple.

\head{A finite calculation with three coordinates}
Each bracket divided by \(V_0\) is a positive integer below 20. We tested all \(2\,323\) ordered pairwise coprime triples from \(1,\ldots,19\), with no order restriction on \(m,n\). Write
\[
 \begin{gathered}S=10^6,\quad A_0=Sa/\rho,\quad P_0=Sp/(3\rho),\quad B_0=Sb/\rho,\\ C_0=lB_0-K(A_0+P_0),\quad G_0=lB_0-K(A_0-P_0).\end{gathered}
\]
The errors in \(C_0,G_0\) as estimates of \(mSc/\rho,nSd/\rho\) are at most 40 since \(57ES/\rho<40\). Use the bounded polytope
\[
\begin{aligned}
 &0\le A_0\le321400,\quad |3P_0|\le56000,\quad |P_0|\le A_0,\quad A_0+|3P_0|\le321400,\\
 &S\le B_0\le3280000,\quad B_0\ge S+2A_0-15,\qquad nC_0-mG_0\le40(n+m),\\
 &678000m-40\le C_0\le3280000m+40,\quad C_0\ge m(999996-A_0-3P_0)-40 .
\end{aligned}
\]
We also used the last line with \(C_0,m,P_0\) replaced by \(G_0,n,-P_0\). The determinant bounds imply these constraints. Every nonempty bounded polytope has a vertex, even in lower dimension. We solved independent triples of active constraints by Cramer's rule and checked feasibility.

Put \(U=(-2A_0,A_0+3P_0,A_0-3P_0)\), \(W=(-2B_0,B_0,B_0)\), \(V'=(C_0,-2C_0,C_0)/m\).
For \(mx\equiv ly\bmod n\), the relation puts \((xX+yY)/n\) in the lattice. We omitted \((0,0),(n,0),(0,n),(-l,-m)\). Each scaled coordinate after translation is bounded above by the corresponding coordinate of
\[
 \frac{(n-x-y)U+xW+yV'}{n}+
 \frac{|x|+|y|+80|y|/m}{n}(1,1,1).
\]
The allowance covers the offsets and the error in \(C_0\). We accepted a witness only if all three bounds were at most \(1860000\) at every vertex. We restricted the test to \(-2\le x,y\le2\), retaining all triples without a witness. The residue, emptiness and translate tests removed \(2244,58,12\) triples respectively, leaving
\[
 111,\ 121,\ 131,\ 132,\ 211,\ 231,\ 311,\ 321,\ 453 .
\]
\startchapter{distinct}{Distinct weights}{Elimination of the distinct weights}
\head{1. The ordered triple 453}
Let \(V=XYZ,\ W=YV,\ U=W^{-1}\) here denote units. The relation gives \(V^4=Z/Y,\ W^3=Y/X\). From the two linear equations at the end of \xref{weights},
\[
 b=5c/4+3a+p,\qquad d=5c/3+8p/3
\]
with errors below .00003. The embedding logs, up to .00004, are
\[
\begin{array}{c|rr}
 i&\log|U_i|&\log|V_i|\\ \hline
 1&-7c/6-2a-2p/3&c/6+2p/3\\
 2&13c/12+a+p/3&11c/12+2p/3\\
 3&c/12+a+p/3&-13c/12-4p/3 .
\end{array}
\]
In the determinant of \(1,U,V\), the product \(U_2V_1\) has log magnitude \(5c/4+a+p=3d/4+a-p\) to .0002. The five losses in log magnitude relative to that term are, up to .0004,
\[
 c/4,\quad c,\quad 5c/4+2p,\quad 3c/2+3a+p,\quad 7c/2+3a+3p .
\]
As \(c>4.228,\ |p|<.347,\ a>.1155\), the relative sum of the other magnitudes is below .41. Thus this determinant is nonzero, yet smaller than \(1.41\exp(2.46\rho+2.003)<\sqrt D\). This contradicts integrality in the original order.

\head{2. Slope and intercept estimates}
Let \(M\) denote the unit of weight three and \(m_0=|L_M|\). The signed column determinants in \xref{weights} give
\[
 \log|L_i|=s_i+\gamma_i-\rho,\qquad\log|J_{ij}|=s_i+s_j-\rho \tag{2}
\]
to .000005. For the remaining triples the equations
\[
 lb-mc=K(a+p/3),\qquad lb-nd=K(a-p/3) \tag{3}
\]
hold to .000020, since \(K=6\). Only the four marks are needed for the arithmetic below.

\head{3. Three distinct weights}

Order the units \(M,N,O\) by weights \(3,2,1\). Write
\[
\begin{gathered} M^3N^2O=1,\quad M^3-PM^2+QM-1=0,\quad N=uM+v,\\
 u=h/k,\quad v=J/k,\quad k>0,\quad (h,k)=1 .\end{gathered}
\]

Here \(P,Q\) are integers and \(O\) is also affine in \(M\) over the rationals. The columns of \(N,M\) give \(u=L_N/L_M\), so \(k\mid m_0\), and \(kN-hM\) is a rational algebraic integer \(J\). The absolute intercept is \(|J_{MN}/L_M|\). Both \(u,v\) are nonzero since all columns are distinct norm-one columns.

Set \(t=(u^3-1)/v\). Substitution in (2)--(3) gives this table. The local parameter \(s\) is exact. Errors on the other starts are below .0001 and on \(\log|u|,\log|v|\) below .0003.

\begin{center}\small\setlength{\tabcolsep}{4pt}\renewcommand{\arraystretch}{1.15}\begin{adjustbox}{max width=\linewidth}\begin{tabular}{@{}lrrrrrr@{}}\toprule
Weights & \(M,N\) & \(s\) & Other starts & \(\log\lvert u\rvert\) & \(\log\lvert v\rvert\) & \(\log\lvert t\rvert\)\\\midrule
321 & \(X,Y\) & \(b-2a\) & \(c=1.5s-p,\ d=3s+2p\) & \(s/2+a\) & \(1.5s+2a-p\) & \(a+p\)\\
231 & \(Y,X\) & \(c\) & \(b=1.5s+3a+p,\ d=3s+4p\) & \(s/2\) & \(1.5s+2a\) & \(-2a\)\\
132 & \(Y,Z\) & \(c\) & \(b=3s+6a+2p,\ d=1.5s+2p\) & \(s/2\) & \(1.5s-a+p\) & \(a-p\)\\
\bottomrule\end{tabular}\end{adjustbox}\end{center}

For instance in 321 the log of the intercept is \(b+c-(b-2a)=c+2a\) within the errors of (2). In all rows \(|u|>8\) since \(s>\rho-2.002\). Thus \(\log\lvert t\rvert\) in the last column has error below .01 by adding \(4(.0003)+\log(512/511)\).

\smhead{The arithmetic test}

Define
\[
B_*=-u(v+Pu),\quad R=B_*-Qt,\quad K_*=(t^3+1)/u,\quad
 g=k^2t,\quad j=k^2 R,\quad f_0=k^5 K_* .
\]

The norm of \(N\) gives \(t=-v^2-Puv-Qu^2\), so \(g,j\) are integers. Substitution of \(tv=u^3-1\) gives
\[
vR=Q+tu,\quad P=(t^2-v)/u-Ru,\quad K_*=u^2+t(P+Ru).
\]

The last formula proves integrality of \(f_0\). Consequently
\[
gJ=h^3-k^3,\qquad hf_0=g^3+k^6,\qquad (g,hk)=1 .                  \tag{4}
\]

Also \(g\ne0\).

For clarity, put \(W=M^{-1}=M^2-PM+Q\). We have
\[
W^2=QW-P+M,\quad W^3=QW^2-PW+1,\quad
 N^{-1}=v^2+Puv-uvM+u^2 W .
\]

Then \(W^2N^{-1}=u^2+B_* W-t W^2\). In \(O=(W^2N^{-1})^2/W\) the coefficient of \(W\) in the basis \(1,M,W\) must vanish. Expanding it gives \(R^2-2u^2t-Pt^2=0\). Hence
\[
j^2=g(Pg+2h^2),\qquad k^3j^2+hg^2j-g(h^2 k^3+f_0)=0.        \tag{5}
\]

The second equation follows by substituting the formula for \(P\). For any odd prime dividing \(g\), the second factor in the first equation is a unit at that prime. Hence \(|g|\) is a square or twice a square. The case \(g=-k^2\) would give \(t=-1,\ K_*=0,\ R^2+uR+u^2=0\), impossible over the reals for \(u\ne0\).

\textbf{Additional norm congruence.} Taking norms of \(hM=kN-J\) gives \(h^3\equiv-J^3\bmod k\), since the other three terms involve \(k\) and the trace coefficients of \(N\) are integral. Multiply by \(g^3\) and use (4), then cancel \(h^3\) modulo \(k\). We obtain
\[
h^6+g^3\equiv0\pmod k .                    \tag{6}
\]

Finally (5) requires the integer
\[
S=h^2 g^4+4k^3 g(h^2 k^3+f_0)                          \tag{7}
\]
to be a square, since it equals \((2k^3j+hg^2)^2\). None of these tests presumes that \(k=m_0\).

\head{4. Reducing the denominators}

\textbf{321.} Here \(s=\rho+\log m_0\) to .000005. Equations (1)--(3) yield
\[
3\log m_0<1.737-2p\le1.737+2(.347)<3\log3 .
\]

If \(k=2\) we have \(m_0=2\) and \(p<-.171\), so \(a<.36\) by \(|p|\le e^{-3a}/2\). Then \(3<4e^{a+p\pm.01}<9\), meaning both endpoints lie between 3 and 9. This excludes \(|g|\), which would be an odd square since \(k=2\). Therefore \(k=1\).

\textbf{132.} Now \(s=\rho+\log m_0-a-p\) to .000005. By the formula for \(b\),
\[
3\log m_0<1.737-3a+p<3\log2 .
\]

Thus \(m_0=k=1\).

In both rows \(|g|<e^{2.002+.01}<8\) and \(|g|\in\{1,2,4\}\). In 321 we have \(s\ge\rho-.000005\) since \(m_0\ge1\). Thus \(\log|u|>(6.23-.000005)/2+.1155-.0003>3.23\), giving \(|h|>10\) since \(k=1\). In 132,
\[
a-p<\log4+.01<1.397 .
\]

If \(a\le1\) then \(a+p<1.347\) with the endpoint interpreted via \(|p|<.347\). If \(a>1\) then \(|p|<.025\), so \(a+p<1.447\). In either case
\[
\log|u|>(6.23-1.447-.001)/2-.0003>\log10 .
\]

This handles the possible \(8<|u|\le10\) band directly, including the previously troublesome square at \((k,g,h)=(1,2,-9)\).

\textbf{231.} Here \(\log|t|<-2(.1155)+.01<0\), so \(k\ge2\). By the formula for \(d\),
\[
3\log m_0<3a-p+1.737,\qquad
   \log|g|\le2\log m_0-2a+.01<2(1.737+.347)/3+.01<\log5 .
\]

If \(|g|=4\), then \(k\) is odd and at least 3. The relation \(|\log|g|-2\log k+2a|<.01\) gives \(a>\log(3/2)-.005>.40\). Hence \(|p|<.151\), giving \(\log|g|<2(1.737+.151)/3+.01<\log4\), a contradiction. We have \(|g|=1,2\). From \(a<2\) we get \(k\le7\) for \(|g|=1\) and \(k\le10\) for \(|g|=2\).

Since \(\log m_0\ge\log k>a-.005\), the formula for \(s\) gives \(|u|>18\), hence \(|h|>18k\). For negative \(g\), division of (7) by \(h^2\) gives
\[
g^4+4gk^6+4k^3g(g^3+k^6)/h^3<0 .
\]

Indeed after division by \(|g|\) the upper bound is \(8-4k^6+4(8+k^6)/18^3<0\) for \(k\ge2\). Thus \(g\) is positive. The program \file{placements.py} checked (6) on units modulo \(2\le k\le7\) for \(g=1\) and odd \(3\le k\le9\) for \(g=2\). This leaves just
\[
(k,g)=(2,1),(5,1),(3,2),(9,2).
\]

For \(g=1\), \(-1\) must be a square, excluding multiples of 3, 4 or 7. For \(g=2\) the right side \(-8\) is not a square modulo 5 or 7.

\clearpage\head{5. Completion by a square test}
For the rows 321 and 132 we have \(k=1,\ |h|>10\) and \(g\in\{-4,-2,1,2,4\}\) after excluding \(-k^2\). For \(g=-2,1,2\) the absolute values of \(g^3+1\) are \(7,2,9\), so (4) leaves no divisor. For 231 the calculation used the four pairs just obtained, with \(|h|>18k\).

In each remaining row the program computed the divisors of \(z_0=g^3+k^6\). It retained both signs of the divisors \(h\) satisfying the size condition, \((h,k)=1,\ g\mid h^3-k^3\) and (6). It evaluated (7) with the integer quotient \(f_0=z_0/h\) formed before reduction. The entries in each of the last two columns correspond in order.
\begin{center}\small
\begin{tabular}{@{}rrlll@{}}\toprule
 \(k\)&\(g\)&\(z_0\)&\(h\)&\(S\bmod315\)\\\midrule
 1&\(-4\)&\(-3^2\cdot7\)&\(21,-63\)&\(48,299\)\\
 1&4&\(5\cdot13\)&\(13,65\)&\(58,96\)\\
 2&1&\(5\cdot13\)&\(65,-65\)&\(52,303\)\\
 3&2&\(11\cdot67\)&\(67,-67,737,-737\)&\(58,31,88,286\)\\
 5&1&\(2\cdot13\cdot601\)&\(1202,-1202,7813,-7813\)&\(199,114,249,139\)\\
 9&2&\(19\cdot83\cdot337\)&\(337,-337,1577,-1577\)&\(40,22,55,172\)\\
 &&&\(6403,-6403,27971,-27971\)&\(67,265,232,61\)\\
 &&&\(531449,-531449\)&\(286,277\)\\\bottomrule
\end{tabular}
\end{center}
For example, at \(k=5,\ g=1\), (6) requires \(h\equiv\pm2\pmod5\). This removes both signs of \(601\) and \(15626\). The square residues modulo \(5,7,9\) are respectively \(\{0,1,4\},\{0,1,2,4\},\{0,1,4,7\}\). Every entry in the last column fails at least one of the three tests. This contradicts (7) in all 24 cases and finishes the exclusion of 321, 132 and 231.

\head{Independent check with wider bounds}
The program \file{Weights/wide_divisors.py} also uses the larger ranges
\[
 1\le k\le14,\qquad 1\le |g|\le31,\qquad |h|>8k.
\]
Indeed \(k\le m_0\), and in 231 the upper bound for \(\log m_0\) is \((6+.347+1.737)/3<\log15\). In 321 and 132 one has \(k\le2\), \(|g|<4\exp(2.012)<32\). For each \(k,g\) the independent calculation omitted \(g=-k^2\) as proved above. It enumerated both signs of every divisor \(h\) of \(g^3+k^6\), with \((h,k)=1,\ g\mid h^3-k^3\). For each row it computed \(f_0=(g^3+k^6)/h\). It discarded rows with \(S<0\) and tested \(S=\lfloor\sqrt S\rfloor^2\) in (7) by integer square root in the remaining rows. This calculation omits the sharper size restrictions and (6), so it includes every candidate in the preceding table. Of \(3\,577\) rows only \((k,g,h)=(1,2,-9)\) gives a square. It gives \(j=-4,40\), hence \((P,Q)=(-77,1478),(319,-14582)\) and discriminants \(36913825,\ 34040266753529\). Both are below \(\e^{37.38}\). The exceptional row in this wider calculation is absent from the small table because \(9\le10\) at \(k=1\). Since \(M\) generates a suborder, its discriminant is \(m_0^6D\ge D\), a contradiction.
\startchapter{rank}{Rank and intersection}{Algebraic lemmas for the interpolation matrix}
The three-variable interpolation argument needs a nonzero minor whose columns have small mean square radius. We prove the algebraic ingredients before choosing the numerical parameters. Here \(D\) denotes a matrix, independently of the discriminant. The point of the triangular number in (1) is that it controls a loss of rank even when a pencil has common factors. In the application we increase all the ordinary degree limits by one at a time on the same outer set.

\head{1. The bound for divided minors}
Let $D$ be a matrix of affine linear forms on $\C^2$, of generic rank
$s>0$. Homogenize the entries to degree one in $X,Y,Z$. Take the gcd $G$
of the nonzero $s$-minors and put $g=\deg G$, $d=s-g$. The common projective
zeros of the minors after division by $G$ number at most
\[
                             \binom{d+1}{2}.                    \tag{1}
\]
Here $s$ can be strictly smaller than both matrix dimensions.

\head{Binary forms}
First take a matrix of homogeneous linear forms in two variables. Its
maximal nonzero minors divided by their common gcd span all binary forms
of their resulting degree. To prove this, start with $r$ independent rows
over the rational function field. A common linear factor gives a point of
$\mathbb P^1$ where the rows are dependent. Make the vanishing constant
combination the first row. Divide that row by the factor, then use constant
column operations to make it a coordinate row. Delete its row and column.
The resulting maximal minors, together with zeros, give the previous
minors up to the removed common factor and invertible constant changes
of coordinates. Iterate, with the empty minor equal to 1.

We are left with $r$ rows of rank $r$ everywhere on $\mathbb P^1$.
For $r>0$ there must be at least $r+1$ columns. If there are more,
project the ambient vector space along a vector outside all these row
spaces. Such a vector exists because their union has closure of dimension
at most $r+1$, by the parameter and $r$ coefficients. Repeat to obtain
$r+1$ columns. The projected minors are linear combinations of the old ones.

A constant relation among the $r+1$ signed minors gives a constant nonzero
vector in the generic row space. Its unique coefficients in the rows have
denominators dividing every nonzero maximal minor by Cramer's rule. Their
gcd is one. Thus the coefficients are polynomials, impossible since each
nonzero one is homogeneous of degree $-1$. The minors span the binary
forms of degree $r$.

For general rank $s$, the array of $s$-minors indexed by row and column
subsets has rank one over the fraction field, by factoring through dimension
$s$. After gcd removal it is $ab^{\mathsf T}$ for primitive homogeneous
polynomial vectors. Indeed divide a nonzero column by its gcd. Every
other column is a polynomial multiple by unique factorization. Each
vector, up to a constant, is the primitive vector from a fixed independent
row or column set. The two full binary spaces multiply onto the full
space of their summed degree.

\head{Return to the plane}
The divided forms have no common curve. Choose a line missing their finite
base set and not contained in $G=0$. The gcd on the line is exactly the
restriction of $G$. Taking that line as infinity, the binary result spans
all leading forms of degree $d$. Modulo the divided forms every monomial
reduces to degrees $<d$. Interpolation on the distinct zeros now gives
(1). For $d=0$ a nonzero constant leaves no zeros.

\head{2. The pencil and its polynomial annihilators}
Let $\Gamma$ be abelian, $\pi=(x,y)$ additive into $\C^2$ and
$\chi:\Gamma\to\C^\times$ a character. On a finite set $E_0$ with
injective projection take the evaluation space
\[
 W=\sum_{j=1}^n\chi^{\ell_j}\C[x,y]_{<d_j},\qquad
 W^+=W+xW+yW,\quad R=\dim W,\quad h=\dim W^+-R ,
\]
where the frequencies are distinct integers and $d_j$ are positive integers.
Degrees are total degrees. Suppose every affine line contains at most $C$
projected points. Assume a nonzero formal relation
\[
 \sum_j\chi^{\ell_j}P_j(x,y)=0,\qquad \deg P_j\le d_j,\qquad
          \text{on } E_0+\Sigma+\mathcal J c ,
\]
where $\mathcal J$ consists of $n$ consecutive integers, $\chi(c)$ has
infinite order and $|\pi\Sigma|>\sum_j d_j$. We may take $\Sigma$ finite.

\head{Clearing the pivot denominators once}
Make a linear coordinate change so that $x$ separates all projected points
of $E_0$. Take $R$ independent pivot columns, with pivot basis $\phi_i$ of
$W$ evaluating to the identity there. Let $\psi$ be a column of $h$
functions spanning the kernel of restriction to the pivots in $W^+$ and
forming a basis of that kernel. With constant rows $A_i,B_i$ write
\[
 (x-x_i)\phi_i=A_i\psi,\quad (y-y_i)\phi_i=B_i\psi,\quad
 D_i=(Y-y_i)A_i-(X-x_i)B_i .
\]
For any nonpivot $p$, $D(\pi p)\psi(p)=0$. If $\psi(p)=0$, all $\phi_i(p)$
vanish, impossible since $W$ contains a character. Put $L=\prod_i(X-x_i)$.
In the polynomial row module modulo the rows of $D$, define a complex
linear map on the displayed basis of $W^+$ by
\[
      \lambda(\psi_j)=[L e_j],\qquad
      \lambda(\phi_i)=[(L/(X-x_i))A_i].
\]
Then $\lambda(xf)=X\lambda(f)$ and $\lambda(yf)=Y\lambda(f)$ for $f\in W$.
The second identity follows by multiplying $D_i$ by $L/(X-x_i)$.
Evaluation at $\pi p$ against $\psi(p)$ recovers $L(\pi p)f(p)$ for
$f\in W^+$. The factor $L(\pi p)$ is nonzero.

\head{Eliminate the characters}
For the $m$ active frequencies take $m$ consecutive $a\in\mathcal J$ and put
\[
 Q=\det\big(\chi(c)^{a\ell_j}P_j((X,Y)+a\pi c)\big)_{a,j}.
\]
Its leading part is a Vandermonde factor times the leading forms, so
$Q\ne0$ and $\deg Q\le\sum d_j$. Apply $\lambda$ to the translated
relations. The penultimate degree is $<d_j$, so each multiplication is
permitted. Removing the nonzero factors $\chi(\sigma)^{\ell_j}$ by the
adjugate gives $Q((X,Y)+\pi\sigma)\lambda(\chi^{\ell_j})=0$ for each
active $j$ and every $\sigma\in\Sigma$.

\head{3. Cancellation with multiplicity and restriction}
Write $Q_\sigma=Q((X,Y)+\pi\sigma)$. Their common irreducible factors
are lines. A common nonlinear factor would yield more than $\deg Q$
distinct factors of $Q$, unless its curve were invariant by a nonzero
translation. Iterating such a translation through one point would put an
entire line in the irreducible curve.

\head{A polynomial identity}
If there is a nonpivot, the generic rank $s$ of $D$ is positive. Otherwise
a nonzero polynomial would annihilate a nonzero element of a free module.
Write $G_0=G(X,Y,1)$ for the affine gcd from part 1 and set
$B=\gcd(G_0,\{Q_\sigma\}_\sigma)$. Represent $\lambda(\chi^{\ell_j})$
for an active frequency by a polynomial row $A$. For any nonzero $s$-minor
$M$ choose the corresponding $s$ rows $D_i$. Since $Q_\sigma A$ belongs
to the row module, $A$ is in the generic row space. Cramer's rule gives
\[
 M A=\sum_i M_iD_i,\qquad G_0\mid Q_\sigma M_i\quad\text{for every }\sigma .
\]
Here $M_i$ replaces the chosen row by $A$ on the selected columns.
The divisibility follows by determinant multilinearity. At each irreducible
factor, take the minimum order of the $Q_\sigma$. This gives
$G_0/B\mid M_i$ with all required multiplicities. Consequently
\[
          B(M/G_0) A=\sum_i (B M_i/G_0)D_i                         \tag{2}
\]
is a polynomial identity. This also covers factors at infinity, which
become units upon dehomogenization.

Evaluate (2) against $\psi(p)$ at a nonpivot. The resulting value of $A$
is nonzero by part 2. Thus either $B(\pi p)=0$ or all divided minors
vanish there. Since $\deg B\le g$ and $B$ has only line factors, (1) gives
\[
 |E_0|-R\le gC+\binom{s-g+1}{2}
 \le\max\{Cs,s(s+1)/2\}\le\max\{Ch,h(h+1)/2\}.                    \tag{3}
\]
The middle inequality is convexity in $g$. With no nonpivots it is immediate.

\head{The correct rank on the outer set}
For $E\supseteq E_0+\Sigma+\mathcal J c$ containing $E_0$, a deficient
enlarged space on $E$ supplies the relation. Restriction maps
$W^+(E)/W(E)$ onto $W^+(E_0)/W(E_0)$. Both $h$ and $R$ can only increase
on passing to $E$. Thus (3) holds with $R(E),h(E)$ and the same $|E_0|$.
If the enlarged space has full row rank on $E$, then the old space
does too and the increment is exactly $\sum_j(d_j+1)$. This dichotomy
applies anew at each step without accumulating shifts.

\head{4. An elementary bound for isolated intersections}
Use the ambient space $\C^{b-1}\times\C^\times$ with $b=2$ or 3, and
Laurent polynomials in the last coordinate $t$. Suppose $g_1,\ldots,g_b$
have exponent supports in $a_i B$ respectively, where $B\subset\mathbb R^b$
is compact convex, $0\in B$, and $a_i>0$. The number of distinct isolated
common zeros is at most
\[
                      b!\,\vol(B)\prod_i a_i .                     \tag{4}
\]
There may also be positive-dimensional components. Additive coordinates
may vanish. No smoothness of the intersection is needed.

\head{A local coefficient test}
At an isolated common zero $p$ use the ambient local ring $\mathcal O$,
its maximal ideal $\mathfrak m$, and $I=(g_1,\ldots,g_b)$. Isolation gives
$\sqrt I=\mathfrak m$, hence $\mathfrak m^c\subset I$ for some integer $c$.
For each $k$, the products $g^\alpha$ with $|\alpha|=k$ are independent
modulo $\mathfrak m I^k$ over $\C$.

Indeed, a homogeneous relation of degree $d$ in
$\bigoplus_{k\ge0} I^k/\mathfrak m I^k$ gives, by all its polynomial
multiples, a dimension bound
\[
 \binom{k+b-1}{b-1}-\binom{k-d+b-1}{b-1}=O(k^{b-2})
 \qquad(k\ge d).
\]
If $J_k$ is generated by lifts of a basis, iteration gives
$I^k=J_k+\mathfrak m^c I^k\subseteq J_k+I^{k+1}$.
Thus $I^k/I^{k+1}$ has this many generators over the finite dimensional
algebra $\mathcal O/I$. Summing yields $\dim_\C\mathcal O/I^N=O(N^{b-1})$.
But it surjects onto $\mathcal O/\mathfrak m^N$ of dimension
$\binom{N+b-1}{b}$ by Taylor expansion. This contradiction proves the test.
The same argument with fewer than $b$ generators rules out isolated
common zeros for such a system.

\head{Count supported products}
For $q$ isolated points choose polynomial separators $L_j$ taking values
$\delta_{ij}$ at the points, by interpolation in a separating coordinate.
All $L_jg^\alpha$ are linearly independent. In a relation take the least
total $|\alpha|=k$ occurring. At each point the local test kills every
coefficient with its own separator in total degree $k$. Higher powers
lie in $\mathfrak m I^k$.

Restrict to $\sum_i a_i\alpha_i\le N$. There are
$N^b/(b!\prod_i a_i)+o(N^b)$ such $\alpha$ by simplex volume, whereas
all products have support in $NB$ plus one fixed box. Unit cubes at the
lattice points there give at most $N^b(\vol(B)+o(1))$ monomials.
Comparison proves (4).

\head{5. Count vertical components in the same bound}
On $\C^2\times\C^\times$ let $F,F'$ be coprime Laurent polynomials.
Their common set $Z$ is empty or a finite union of irreducible curves.
Indeed coprimality rules out a surface and part 4 rules out isolated
points. Use reduced components. A vertical curve is an entire fiber over
a single additive point.

Let $P$ be a third polynomial. Mark every isolated zero of $P$ on $Z$
and one point on each vertical component contained in $P=0$. We claim
that (4) bounds the combined count if the third allowed support also
contains $1,t$ as monomials.

\head{A proof with an indeterminate}
Choose $c_0\ne0$ avoiding the $t$-values of the isolated zeros and of all
intersections between distinct components of $Z$. On each contained
vertical component mark the point $t=c_0$. Choose polynomial separators
$L_j$ for all marks together. Over $\C(s)$ consider
\[
          g_1=F,\qquad g_2=F',\qquad g_3=P+s(t-c_0).
\]
We prove independence of the products $L_jg^\alpha$ over this field.
In a relation clear denominators, take the least total degree $k$ in the
three $g_i$ and choose $|\alpha|=k$ with coefficient vector
$(a_j(s))_j\ne0$. For every specialization $s=\sigma$ and every isolated
zero $p$ of the specialized system, the local coefficient test of part 4 gives
\[
                         \sum_j a_j(\sigma)L_j(p)=0 .                \tag{5}
\]
This holds even if the degree-$k$ terms vanish at that specialization.
Divide the vector by its largest common power of $s$, obtaining $b_j(s)$
with some $b_j(0)\ne0$. For $\sigma\ne0$ equation (5) holds with $b_j$.
Only this coefficient identity has been divided.

Each marked vertical point is isolated for every $\sigma\ne0$, since it
is off the other components and the restriction there is $\sigma(t-c_0)$.
Thus its coefficient $b_j$ vanishes identically.

For an original isolated point $p_0$, choose a component $C$ of $Z$
through it. On $C$ the function $f=-P/(t-c_0)$ is regular at $p_0$,
zero there and nonconstant. Otherwise $P$ would vanish identically on $C$.
On a dense open set of $C$, a point $p$ is off the other components,
$t\ne c_0$ and $f(p)\ne0$. It is an isolated zero at $\sigma=f(p)$,
since this level cuts $C$ properly. Consequently
$\sum_j b_j(f)L_j=0$ on that open set. This rational identity is regular
at $p_0$, where it gives $b_{j(p_0)}(0)=0$.

All coefficients now vanish at zero, a contradiction. The same support
count over $\C(s)$ proves the claim. In particular a singular point on
several components needs only one of them for this argument.

\head{6. Full initial rank by translation}
In $\mathcal G=\C^2\times\C^\times$ write the group law additively, with
multiplication in the last coordinate. Let every nonidentity element
of the subgroup used have multiplicative coordinate of infinite order.
Use $n\ge2$ consecutive integer frequencies in an interval $I$ containing
0 and 1. Let $f$ be positive, concave, piecewise linear on that interval,
$f(0)=1=\max f$, and $J f_j$ positive integers. Use rows
\[
             u^i v^k t^j,\qquad i+k<J f_j,\quad j\in I\cap\Z.
\]
Let $M\ge3\int_I f^2$. Suppose $E_1,E_2,E_3$ contain the identity, with
$|E_1|>n-1$, $|E_3|>MJ^2$ and additive projection injective on $E_3$.
Suppose each irreducible additive plane curve of degree $a$ contains at
most $\beta a M J$ projected points of $E_3$. Assume
\[
        2J(n-1)/|E_2|\le\eta<1,\qquad
                    \beta(1+1/(1-\eta))\le1.                      \tag{6}
\]
Then the rows have full evaluation rank on $E_1+E_2+E_3$.

\head{Divide only the additive gcd}
Suppose a nonzero combination $P$ vanishes on this sum. The gcd $R$ of
$P_e=P(\cdot+e)$ for $e\in E_1$ is purely additive up to a Laurent unit.
Indeed a factor with two different powers of $t$ cannot be fixed up to
a unit by nonidentity translation. The exponent endpoints forbid a
nonzero shift in powers and the top additive homogeneous parts at two
powers would force a root of unity. Such a common factor would therefore
provide $|E_1|$ distinct factors of positive exponent width in $P$.
Widths add, and $P$ has width at most $n-1$.

Choose $R$ additive, $r=\deg R<J$. Keep the original frequency indices
in $P_e/R$. Take $F=P_0/R$ and a generic linear combination $F'$ of the
divided family. They are coprime by avoiding the finitely many proper
subspaces for the factors of $F$. A unit gives the empty common set.
Otherwise use the curves $Z$ of part 5.

\head{Number of nonvertical components}
A generic additive line meets each nonvertical component in a nonempty
finite set, missing pairwise intersections and vertical bases. To see this,
choose a linear functional nonconstant on every nonvertical component.
Its image there omits at most finitely many values. Indeed each coordinate
generator of the curve ring is algebraic over the rational function field
of the functional. Invert a single nonzero polynomial to make the generators
integral, then use lying over for this finite extension. A generic level
therefore suffices.

On the line use coordinates $(z,t)$, shifting each equation by a Laurent
unit so its powers of $t$ start at zero. Both supports lie in
$[0,J]\times[0,n-1]$. Formula (4) in dimension two gives at most
$2J(n-1)$ intersections and hence at most this many nonvertical components.

\head{7. Closing the initial rank proof}
Take a generic linear combination $P_*$ of all $P_e(\cdot+\sigma)$
for $e\in E_1,\ \sigma\in E_2$. It vanishes on $E_3$. Choose coefficients
so that it vanishes identically on a component of $Z$ only when all
these polynomials do so, by finite avoidance.

\head{The exceptional nonvertical components}
On any such uncut nonvertical component $C$, every $C+\sigma$ lies over
$R=0$ or is a component of $Z$. In the second case divide on the dense
open set where $R\ne0$ and use closedness. The translates are distinct.
Invariance by $(w,\xi)$ with $\xi$ of infinite order would give a vertical
fiber for $w=0$. For $w\ne0$ the sequence $(kw,\xi^k)$ is Zariski dense
in $\C w\times\C^\times$. Indeed in a vanishing sum of polynomials in $k$
times distinct exponentials, powers of shift minus each unwanted base
kill its term and preserve the leading degree of the chosen term. A curve
cannot contain a translate of this surface.

By (6) at least fraction $1-\eta$ of the shifts put any point on an
uncut nonvertical component over $R=0$. For each fixed shift the translated
curve bound costs at most $\beta r M J$ points of $E_3$. Averaging over
shifts counts the union of these exceptional contributions. Including
the original cylinder $R=0$ costs altogether at most
\[
               \beta r M J(1+1/(1-\eta))\le r M J .                \tag{7}
\]

\head{The rest, including vertical fibers}
Outside the original cylinder, every point of $E_3$ belongs to $Z$, using
$0\in E_2$. After (7), each remaining point is an isolated zero of $P_*$
on $Z$ or belongs to a contained vertical component. Each such component
accounts for at most one point by projection injectivity.

Set $\lambda=1-r/J>0$ and use the convex body
\[
 \sP_\lambda=\{(i,k,x): i,k\ge0,\ x\in I,\ i+k\le\lambda J f(x)\}.
\]
The pair $F,F'$ has support there since $Jf_j-r\le(J-r)f_j$.
The support of $P_*$ and the two added monomials $1,t$ lie in $\sP_1$.
Concavity and the maximum at zero give $f(\lambda x)\ge f(x)$, hence
$\lambda\sP_1\subseteq\sP_\lambda$. The combined count of part 5, using part 4 with scales $1,1,1/\lambda$
therefore bounds the remaining number by
\[
 \frac6\lambda\vol(\sP_\lambda)
       =3\lambda J^2\int_I f(x)^2\,dx\le\lambda M J^2.
\]
Adding (7) gives at most $MJ^2$, contradicting the strict size hypothesis.
This proves initial full rank. \hfill$\square$

\head{8. Applications of the rank lemmas}
Use the independent case already obtained under the large-$T$ contradiction
in \xref{plane}, part 2, under the hypotheses at the start of \xref{sharp}. In the rank-three lattice the two additive coordinates
are quotient coordinates by the primitive later vector $b$ and the character
is $\alpha^q$. Its three positive arguments are multiplicatively independent.
The diameter of the outer ball is less than $6T\le\|b\|$, ensuring
injective projection. A change from monomials to binomials preserves
rank by triangularity.

\head{Initial central block}
At radius $v=i/4000$, write $U=24.499v^3$. Let $a$ be the cut,
$H_c=1-a$, $J=K-\lceil aK\rceil$, $h_0=J/K\le H_c$ and $p_j$ the
uncut thirteen-frequency profile. In the chosen central interval take
\[
       f_j=(p_j-1+h_0)/h_0,\quad
       M=U/h_0^2,\quad \beta=C_*h_0/U,\quad
       \eta=2(n-1)H_c/35.1 .
\]
Here $C_*K$ is the bound per degree for projected curves. Indeed
$\beta M J=C_*K$. The choice of $M$ gives $MJ^2=UK^2$.
Heights $p_j-1+H_c$ exceed $1/K_l$, so all actual degree limits are
positive. Decreasing $H_c$ to $h_0$ decreases the unnormalized volume
and the incidence charge. The two tests are exactly
\[
  3\int_I(p-1+H_c)^2\le U,\qquad
  C_* H_c(2-\eta)< U(1-\eta).
\]
The first two translation balls contain more than 13 and $35.1K$ points.
The inner ball has more than $UK^2$ points. Thus (6) applies to the five widths
$n=5,7,9,11,13$ used in \xref{sharp}. At the final radius the volume test is an equality, which is allowed.

\head{Increments on the same outer ball}
The first ball contains the multiples $-6c,\ldots,6c$ of the preceding
start vector since $6\cdot324\lambda<W$ with the radii of \xref{sharp}.
The second ball supplies more than $35.1K$ distinct projections, exceeding
the sum of the degree limits, at most $10.154K$. Both translations plus
the inner ball fit in the same outer ball at that radius. This supplies
the hypotheses of part 3 above at every increase. The same proof applies to
any alternative cuts obeying the same hypotheses.

\head{A second application}
In \xref{height}, Part C, take $I=[0,L'-1]$, $f=1$,
$M=3L'-2>3(L'-1)$ and $|E_2|>16JL'$. Then $\eta=1/8$ suffices, and
$\beta=.45$ gives $(1+8/7)\beta=27/28$. The same initial lemma applies
with its own curve and character inputs. This application is independent of the sharper height bounds in \xref{sharp}.
\startchapter{plane}{Plane area}{Plane area and independence}
Only three uses of the refined height estimate will be needed. In this and the next section we work conditionally with a norm-one basis in the order of scale \(r\). Write \(V\) for its area, \(H=rV\), and let a later parameter \(T\) satisfy \(T\ge BH,\ T\ge60\,000\,000\). The ranges in \xref{sharp} have \(r\ge14.4,\ B\ge6810\). Use \(\rho=r\) in the local determinant formulas. For clarity, \(h(t)=(t+1/t)/2\).

\head{1. Plane lemma}

Fix a type \(i\) and the two off-type embeddings \(j,k\). Throughout this section \(d=h(72)=(72+1/72)/2\). On an abstract rank-two lattice use a linear map to Euclidean coordinates \((d x,y,z)\), injective on the real span. Allow also the case \(z=0\). Suppose the following hold.

\par\noindent\hangindent=1.45em\hangafter=1\makebox[1.45em][l]{\color{accent}\textbullet}The shortest length exceeds \(.99\). The area of the full lattice in its real plane is \(Q\).
\par\noindent\hangindent=1.45em\hangafter=1\makebox[1.45em][l]{\color{accent}\textbullet}The character \(e^x\) is injective on the lattice. Its values are positive algebraic numbers in the totally real cubic splitting field. We have the three normalized archimedean directions \(x,(y+x)/2,(y-x)/2\) up to signs and the finite-place bound by the direction \(z\) as in \hyperlink{part.4A1}{\S4, parts~A.1--A.2}. In the unit-only case the finite cost is zero.
\par\noindent\hangindent=1.45em\hangafter=1\makebox[1.45em][l]{\color{accent}\textbullet}There is a primitive vector \(b\) of length \(b_*\in[3T,18.001T]\) with \(T\ge6\cdot10^7\), \(0<|x(b)|\le3e^{-3T}\) and \(\sqrt{d^2x(b)^2+z(b)^2}/b_*<10^{-6}\).

Then
\[
Q>T/50 .                              \tag{P}
\]

\textbf{Proof.} Suppose \(q=Q/T\le1/50\). Gauss reduction gives \(Q>.8\) and a plane covering radius \(W<.78Q\). Indeed with shorter basis length \(a\), the perpendicular height \(Q/a\) is at least \(\sqrt3a/2\). Write the vectors in orthonormal coordinates as \((a,0),(c,Q/a)\), where \(|c|\le a/2\) by reduction and the second vector has length at least \(a\). This proves the height bound and \(Q\ge\sqrt3\,a^2/2>.8\). Rounding first along the perpendicular, then along the shorter vector, leaves errors at most \(Q/(2a),a/2\). Their Euclidean norm is at most \(\sqrt{7/3}\,Q/(2a)<.78Q\), since \(a>.99\). Take \(q_0=10^{-6}\) and
\[
L=\begin{cases}19&q\ge q_0,\\
 19+2\lceil \tfrac12\log(q_0/q)\rceil&q<q_0,\end{cases}
 \quad K=\lceil T/L\rceil,\quad N=KL .
\]

In the second case \(q_0e^{19-L}\le q<q_0e^{21-L}\). Hence \(L<8+\log T\), \(K>2\,300\,000\), \(K/T<.053\) and \(T\le N<1.000001T\). Let \(u,v\) be orthonormal coordinates perpendicular and parallel to \(b\) in the plane. Up to sign \(U=b_*u/Q\) is a primitive integral coordinate on the quotient by \(b\), and \(x=c u+x(b)v/b_*\).

Use the \(N\) rows \(\binom{U}{i}e^{\ell x}\) for \(0\le i<K\), \(|\ell|\le(L-1)/2\), evaluated at lattice points. For \(1\le J\le K\), take the sum of two plane disks of lattice points of radii \(.565\sqrt{LQ}+W\) and \(.565\sqrt{JLQ}+W\). Their cardinalities are greater than \(L,JL\). The sum of radii divided by \(K\) is at most
\[
L(.566\sqrt q+1.56q)<2.2 .
\]

Check the endpoint \(q=1/50\) for \(L=19\) and use \(q<q_0e^{21-L}\) otherwise, with \(Le^{-L/2}\) decreasing. The diameter of the second disk is thus below \(b_*\), so \(U\) separates it.

For clarity, full rank \(JL\) of the rows \(i<J\) on this sum follows by a Vandermonde argument. If \(\sum P_\ell(U)e^{\ell x}\) vanishes, select as many points in the first disk as there are active frequencies, with nonsingular evaluation matrix on those frequencies. This is possible by injectivity and the Vandermonde determinant on all \(L\) consecutive frequencies. Replacing the entries by \(e^{\ell x_s}P_\ell(X+U_s)\) gives a nonzero polynomial determinant by its leading term. At every value \(X=U\) from the second disk the columns have a linear dependence with coefficients \(e^{\ell x}\). Its degree is at most \(L(J-1)\), impossible. Greedy selection in order of radius therefore places the \(J\)th group of \(L\) columns within this sum of radii. The RMS radius divided by \(K\) is at most
\[
R=L(.402\sqrt q+1.56q),
\]
using \(\sqrt{(K+1)/(2K)}+1/\sqrt K<.709\). This gives a nonzero square minor.

We include the cost calculation to specify exactly how the lower bound on the shortest length is used. Put \(U_r=\|u\|/K,\ V_r=\|v\|/K\) for the RMS over selected columns. Then \(U_r^2+V_r^2\le R^2\). The first and third coordinates of the unit direction of \(b\) have combined norm below \(10^{-6}\) by hypothesis. Thus \(d\|x\|+\|z\|\le\sqrt2 K(U_r+10^{-6}V_r)\) and \(\|y\|\le K(V_r+10^{-6}U_r)\). The remaining directions sum to at most \(\|x\|+\|y\|\). With \(\nu\le1\), \hyperlink{part.4A2}{(1) of \S4, part~A.2} costs at most \(.834U_r+V_r/\sqrt3+.00001\) in units of \(N^2/2\).

At the selected place take main direction \(cu\) and perturbation \(x(b)v/b_*\) of weight \(N/2\). Use monomial rows and temporarily multiply each row of degree \(i\) by \(\xi^i\). A term of exponential order \(s\) and perturbation order \(j\) is a scalar multiple of the evaluation row \(u^{i+s}v^j\), with weight \(i+s+(N/2)j\). In a term of the determinant expansion let \(n_j\) count rows with perturbation power \(j\). Final powers of \(u\) in each class must be distinct. Otherwise two proportional monomial rows occur. The order before removing the initial powers of \(\xi\) is at least
\[
-N/2+\sum_{j\ge0}(n_j^2/2+Nj n_j/2)
          \ \ge\ -N/2+7N^2/16 .
\]

The minimum in real nonnegative counts with sum \(N\) is at \(3N/4,N/4,0,\ldots\) by convexity. Subtract \(N(K-1)/2\) to get normalized order \(7/8-1/L\). For the perturbation the largest entry argument is at most \(1.1N e^{-3T}/T\) and \((N/2)\log72<2.14T\). Its exponential series therefore costs less than \(N\) in logs. Replacing \(cu\) by \(x\) in the disk growth term costs less than \(.00001\) in normalized units. Permutations, Hermite prefactors and the \(N\) allowance cost at most \((12\log T+24)/T<.0001\). We allow \(.001\) in total.

For the binomials use \hyperlink{part.4A4}{\S4, part~A.4} with \(S=N(K-1)/2\) and scale \(b_* K U_r/(Q\sqrt{K-1})\). The weighted mean of \(\log(i!)/i\) is at least \(\log K-1.501\) by \(\log(i!)\ge i(\log i-1)\) and
\(\sum_{i=1}^{K-1}(i/K)\log(K/i)\le K/4+1\).
Indeed \(t\log(1/t)\), continued by zero at zero, has integral \(1/4\) and variation \(2/\e<1\) on the unit interval. On each of the \(K\) equal parts the error of the right-endpoint sum is at most the variation there times \(1/K\). After division by \(K(K-1)/2\), the resulting lower bound for the mean factorial log per degree is \(\log K-1-(K/2+2)/(K-1)>\log K-1.501\). The per-degree cost at each of the three real places after normalization of the product formula is at most
\[
1.252+\log(18.001\,U_r/q).
\]

Use the upper tangent at \(U_r=R/\sqrt2\). It is positive even at \(U_r=0\), so the resulting coefficient \(3(K-1)/N\) may be rounded up to \(3/L\). By Cauchy--Schwarz the product formula contradicts the nonzero minor if
\[
\left(\tfrac78-\tfrac1L\right)\log72>
 .001+\sqrt{(.834R+3\sqrt2/L)^2+R^2/3}
       +\frac3L\left(.252+\log\frac{18.001R}{\sqrt2 q}\right).
\]

For \(L=19\) the right side is convex in \(\log q\), by the increasing convex norm of the positive sum of exponentials \(R\) and convexity of \(\log R\). The slacks at \(10^{-6}\) and \(1/50\) exceed 1.432 and .490. For \(L\ge21\) we have \(R<.009\) and the logarithmic parenthesis is below \(L\) by \(q\ge q_0e^{19-L}\). The slack now exceeds .327. This proves (P).

\head{2. The dependence alternative}

Let \(\rho=r\ge14.4\). Write \(V\) for the covolume in the first two coordinates of the log lattice of norm-one units in the order based at \(A\). Write \(V_{\max}\) for that in the maximal order, so \(V_{\max}\le V\). The solution \(S\) has parameter \(T\) on type \(i\). At off-type indices \(j,k\) take ratios of the two basis units and of the two root gaps \(\delta_j,\delta_k\), in absolute value. The two unit arguments are independent, since equal moduli of two conjugates make the square of the cubic unit rational and hence equal to 1. Suppose the three arguments are dependent.

A nonzero power of \(\delta_j/\delta_k\) is then a unit in the splitting field. By valuations so is that ratio. The Galois group acts transitively on unordered pairs of the three roots, so all gap ratios are units. Thus
\[
\gamma_i=\frac{\delta_i^3}{\delta_1\delta_2\delta_3}
\]
are conjugates of a norm-one unit of the \textbf{maximal} cubic order. In fact each is a product of two ratios of integral gaps. A permutation changes the signs of the cyclic gaps simultaneously when it is odd, so the expression is invariant under the stabilizer of its index. Its logs are \(3U(A)\), using the presentation at \(A\). It follows that \(3U(S)\) is in the maximal-order log lattice. No index estimate for this lattice is needed.

Apply (P) in this rank-two unit lattice, in coordinates \((d x,y,0)\) with \(x=u_j-u_k,\ y=3u_i\). Its area is \(6dV_{\max}\). The finite-place costs are zero. The two other directions are \hyperlink{part.4A2}{as in \S4, part~A.2}. The shortest length exceeds \(.99\). Indeed a nontrivial unit of log spread at most \(1/2\) has all three log moduli in \([-1/3,1/3]\). The sum of the squares of its conjugates is then at most \(3\cosh(2/3)<4\) by the secant line for \(e^{2x}\) on this interval and zero log sum. But that sum is an integer strictly above 3 by AM--GM. The spread formula \hyperlink{part.4A1}{in \S4, part~A.1} and Cauchy--Schwarz now give the length bound.

One must check primitivity. Write \(3U(S)=n b\) with \(n>0\) integral and \(b\) primitive in this lattice. If \(n\ge7\), let \(\beta\) be the unit of log vector \(b\). Its square has degree three, so the product of the three absolute pairwise differences of the conjugates of \(\beta^2\) is at least 1. All their magnitudes are at most \(\exp(6(T+1)/n)\). The two off-type log magnitudes of \(\beta^2\) differ by at most \(6e^{-3T}/n\). By the mean value theorem the difference of these conjugates is at most that last number times the same exponential. Hence the product is at most
\[
(6/n)e^{-3T+18(T+1)/n}<1 ,
\]
impossible. Thus \(1\le n\le6\), \(0<|x(b)|\le3e^{-3T}\), and \(|y(b)|=18T/n\). The hypotheses on \(b\) in (P) follow. Dependence would imply
\[
6d V\ \ge 6d V_{\max}>T/50 .
\]

Dependence would imply \(Br<300d=129625/12\), contrary to \(B\ge6810,\ r\ge14.4\). This proves independence under the contradiction hypothesis. The character is therefore injective on each rational plane through the later vector. The shortest length in the metric \((dx,y,z)\) exceeds
\[
 \min\{6r,2(3r-.6933)/\sqrt{1+1/36^2}\}>83
\]
by the two cases of \hyperlink{part.4A1}{\S4, part~A.1}, with \(d\ge36\). The last integral coordinate of the later vector is one, so the vector is primitive on the plane. Its tilt in either metric is at most
\[
 (54\e^{-3T}+1.305\cdot6r)/(6T)<10^{-6}.
\]
Indeed \(r/T\le r_0/(BH_0)\) by the data in the next section. Its length is between \(6T\) and \(6.001T\). The first lemma gives area \(>T/50\), and we next improve this lower bound.

\head{3. The ellipse and full rank}

By the formula for area in the three coordinate projections, increasing either metric factor cannot reduce the area. Thus in the second metric it remains to contradict
\[
1/50\le q=Q/T\le .755 ,
\]
where \(Q\) is the full plane area. Use orthonormal coordinates \(u,v\) in the second metric, respectively perpendicular and parallel to \(b\), and \(b_*=\|b\|\in[6T,6.001T]\). Then \(U=b_*u/Q\) is a primitive integral coordinate on the plane modulo \(b\), up to sign. The off-axis length of the parallel unit vector is below \((54+1.305(6r))/(6T)<10^{-6}\). In particular \(x=c u+x(b)v/b_*\).

Select points by their norm in coordinates \((a u,v/a)\), \(a=1.5\). The plane area is still \(Q\), and the shortest length now exceeds \(83/a\). A Gauss-reduced basis therefore gives covering radius
\(\le \sqrt{7/3}\,aQ/(2\cdot83)<.015 Q\). Its shortest vector \(c_1\) has length \(\le\sqrt{2Q/\sqrt3}<1.075\sqrt Q\).

Take
\[
\begin{gathered}L=7,\quad w_\ell=(9,21,28,30,28,21,9),\quad -3\le\ell\le3,\\
 W=\sum w_\ell=146,\quad N=W\lceil1.197T/W\rceil,\quad K=N/L.\end{gathered}
\]

The number \(K\) is a real scale. The integers \(n_\ell=Nw_\ell/W>4000000\) are the degree limits for the rows
\(\binom U i\exp(\ell x)\), \(0\le i<n_\ell\). For each \(j=1,\ldots,N\) choose any smaller block sizes with sum \(j\), allowing zero. Take the lattice points of norm at most \(\sqrt{jQ/\pi}+.015Q\) and their translates by \(-3c_1,\ldots,3c_1\). The first set has at least \(j\) points by covering. Their \(U\)'s are distinct since even the enlarged set has radius below \(.549T\) and hence parallel diameter below \(2a(.549)T<6T\).

The \(j\) rows are independent on the translated set. For a nontrivial relation with \(m\) active frequencies use \(m\) consecutive translates. Let \(t_0,\ldots,t_0+m-1\) be the translation indices and write \(P_\ell\) for the nonzero coefficient polynomials. The matrix
\[
 \left(\exp(t\ell x(c_1))P_\ell(\xi+tU(c_1))\right)_{t,\ell}
\]
has determinant with leading coefficient equal to the product of the leading coefficients, the nonzero factors \(\exp(t_0\ell x(c_1))\), and a Vandermonde determinant in the distinct \(\exp(\ell x(c_1))\). The latter are distinct by injectivity. At the quotient coordinate \(\xi=U(q)\) of a point of the first disk, the relation supplies the kernel vector \((\exp(\ell x(q)))_\ell\). The determinant has degree at most \(j-m\) and vanishes at \(j\) distinct values, a contradiction. Thus greedily selecting independent columns in order of the new norm places the \(j\)-th column inside the displayed radius plus \(3.225\sqrt Q\).

Write \(U_r=\|u\|_{\rm RMS}/K,\ V_r=\|v\|_{\rm RMS}/K\) on the \(N\) chosen columns. Taking the RMS of these radius bounds gives
\[
a^2 U_r^2+V_r^2/a^2\le R^2,\qquad
 R=7\left(.400\sqrt{q/1.197}+.015q/1.197+.0005\right)<2.30 .
\]

For the square-root term use \(\sum_{j=1}^N j=N(N+1)/2\), so \(\sqrt{(N+1)/(2\pi N)}<.400\). The last constant covers the short translations.

\head{4. Unequal blocks and the product formula}

Set
\[
F= L\sum w_\ell^2/W^2,\quad
 \nu^2=12\sum\ell^2 w_\ell/(L^2W),\quad
 d_f=\frac{\sum w_\ell^2\log(Lw_\ell/W)}{\sum w_\ell^2}>.1875 .
\]

The polynomial degree sum is \(S=N(FK-1)/2\). At any of the three real directions apply the monic Hermite bound at scale \(b_* K U_r/(Q\sqrt{FK-1})\) in \(U\). For a degree block of size \(n\), the sum of \(\log(i!)\) divided by \(n(n-1)/2\) is at least \(\log n-1.501\), by the variation estimate in part 1 with \(K=n\). Averaging across blocks gives at least \(\log K+d_f-1.501-.00001\). The adjustment from weights \(n_\ell^2\) to \(n_\ell(n_\ell-1)\) is bounded by \(2/(FK-1)\) since \(|\log(Lw_\ell/W)|<1\). Thus the cost per degree and real direction after the factorials is at most
\[
1.252+\log(6.001 U_r/q)-\tfrac12(\log F+.1875).
\]

This includes the Gaussian term and the correction \(-\frac12\log(1-1/(FK))\). The bound is evaluated by a tangent at \(U_r=.70R/a\). Its constant term is positive even at \(U_r=0\), since \(R/q\) decreases and the endpoint test is positive. So \(2S/N^2\le F/L\) can be used with this upper tangent.

Use \(\eta=120,\ \omega=.52\) in the deformation of \hyperlink{part.4A2}{\S4, part~A.2} with main direction \(cu\) and perturbation \(x(b)v/b_*\) of weight \(\omega N\). For counts \(m_j\) of the perturbation orders, the nonzero terms require distinct final powers of \(u\) at each order. The minimum of \(\sum m_j^2/2+\omega N\sum j m_j\) with \(\sum m_j=N\) occurs at proportions \((1+\omega)/2,(1-\omega)/2,0,\ldots\) since \(3\omega\ge1\). Deducting \(N/2+S\) gives normalized saving
\[
\left((1+2\omega-\omega^2)/2-F/L\right)\log\eta
\]
in units \(N^2/2\). The series costs at most \(N\) in logs since \(\omega N\log\eta<2.982T\), \(|v|<T,\ b_*\ge6T\). The overhead with permutations and prefactors fits \((24\log T+80)/T\).

With
\[
B=\nu/\sqrt3,\qquad
 C=B\left(\sqrt{(h(\eta)/54)^2+1/1.305^2}+1/54\right)
\]
the exponential cost is at most \(CU_r+BV_r+.00001\). This uses Cauchy--Schwarz for the first and third components of the perpendicular unit vector and \(\|x\|+\|y\|\) for the sum of the two other real directions. The tilt and replacement errors fit the stated allowance by \(R<2.30,\ a=1.5\) and the tilt above. More explicitly the tilt contributes at most
\(10^{-6}B[(\sqrt{(h(\eta)/54)^2+1/1.305^2}+1/54)V_r+U_r]\), with the exponentially small deformation error in addition.

Consequently the right side of the product formula after taking the tangent is at most
\[
.001+\sqrt{(CR/a+3F/(.70L))^2+(BaR)^2}
 +\frac{3F}L\left(.252+\log\frac{6.001(.70)R}{a q}
                            -\frac{\log F+.1875}2\right).
\]

The positive part of the norm is an increasing convex function of \(R\). Both \(R\) and \(\log R\) are convex in \(\log q\) by their explicit forms. The upper bound is therefore convex in \(\log q\). 

For precision, with the present lower endpoint \(1/50\) the two endpoint evaluations of the final surplus have minimum greater than .02768. In both radius formulas we use the allowance .015, valid since \(\sqrt{7/3}(1.5)/(2\cdot83)<.015\). The norm term is increasing and convex in \(R\), and \(\log R\) is convex in \(\log q\) by the weighted variance formula for a sum of exponentials. Thus the comparison covers the full interval. We conclude \(Q>.755T\) in the metric \((54x,y,1.305z)\).
\startchapter{sharp}{Thirteen frequencies}{The ordinary thirteen-frequency determinant}
\begin{prop}
Work in the marked monic order of discriminant \(\Delta\), with \(r=(\log\Delta)/6\). The two units are assumed to be a basis of its full norm-one group, with log covolume \(V\) in the first two coordinates. The starts and all their mates are solutions of the marked equation. For a start \(s_i\) its later mate has parameter \(T_i\) of the same type, so the gap used here is \(T_i>2s_i+r-.000085\) by \xref{first} in that order. Suppose the log vectors of the two basis units and the initial normalized gaps have total spread less than \(s_0 r\). Suppose the three starts lie strictly between \(r-2.102\) and \(3.30r\), \(V>v_0r^2\), \(H=rV>H_0(r/r_0)^3\), and \(r\ge r_0\). Under the data below, every mate satisfies \(T_i<BH\).
\end{prop}
\begin{center}
\begin{tabular}{@{}lrrrrrr@{}}\toprule
Case&\(r_0\)&\(v_0\)&\(H_0\)&\(s_0\)&\(B\)&\(W_0\)\\\midrule
131&15.1&8&27500&16&6810&6610\\
121 or 211&\(221/15\)&5&15900&16&6950&6450\\
111 high&14.4&2.90&8650&10&6950&4000\\\bottomrule
\end{tabular}
\end{center}
The proof is conditional on these geometric inputs. We check them separately in each application. In particular, we use no sharpened estimate to establish the basis. Suppose \(T=T_i\ge BH\). By \xref{height}, since \(r\ge14.4\), \(H>3700\), and the full lattice qualifies,
\[
 T=BH\e^\tau,\qquad 0\le\tau<\log(25000/B)<1.31<5,\qquad T>60\,000\,000. \tag{1}
\]
This is the only preliminary height bound needed. Section~\ref{ch:plane} now gives independence and a plane bound. We give the parameters and the test of the resulting determinant. All lower bounds for rank will be applied before estimating its absolute value.

\head{Profile and radii}
Let \(\lambda=r/r_0,\ \eta=88,\ \omega=.404,\ \beta=.89\), with metric parameters \(t=54,\ \zeta=1.305\). Write \(k_*=9.541\) in 131 and \(9.605\) otherwise. Set \(W=W_0\lambda\) and
\[
 K=1000\lceil k_*^3H\e^{\tau/2}/1000\rceil,\quad L=13,\quad
 1000 f_\ell=1000,985,936,853,744,601,458\quad (|\ell|=0,\ldots,6).
\]
Interpolate \(f\) linearly. The sums of \(f_\ell,f_\ell^2,f_\ell^3\) are \(A=10.154,\ S=8.396862,\ D_f=7.24266491\), respectively, and \(M=3\int_{-6}^{6} f^2=24.499\). At frequency \(\ell\) use the binomials of total degree less than \(Kf_\ell\) in two primitive integral coordinates on the quotient by the later vector. Use the notation of \hyperlink{part.4A1}{\S4, part~A.1}. Write \(a_*=.62036,\ g_*=13.6386\). The three radii are
\[
 R_1=a_*g_*(HL)^{1/3}+W,\quad R_2=a_*g_*(35.1HK)^{1/3}+2W,\quad
 R_3=a_*g_*(HMK^2)^{1/3}.
\]
The inner and outer radii are \(vR_3+W\) and \(vR_3+W+R_1+R_2\). Here \(W\) bounds the covering radius by rounding the coefficients of the given basis and the gap vector. Indeed the estimate in \hyperlink{part.4A1}{\S4, part~A.1} uses \(s_0\) in place of 16. As \(g_*^3>36t\zeta\) and \(4\pi a_*^3/3>1\), the translation balls have more than \(13,35.1K\) points, respectively. In the first ball use the multiples \(-6,\ldots,6\) of a preceding start vector in the translated lattice. Its norm is at most \(324\lambda\), using \(x=2p_s,\ y=-6s,\ z=6r\). Its character has infinite order.

Put \(D_3=a_*g_*M^{1/3}/k_*\) and
\[
 D_c=a_*g_*\left[(L/(k_*^9 H_0^2))^{1/3}
            +(35.1/(k_*^6 H_0))^{1/3}\right]+4W_0/(k_*^3H_0).
\]
Then \((W+R_1+R_2)/K\le D_c\) and \(R_3/K\le D_3\e^{-\tau/6}\). The numerical inequalities below show that the outer diameter is smaller than \(6T\). Thus projection along the primitive later vector is injective on the outer ball.

\head{Points on curves}
For a line the lifted differences span a line or lie in a rational plane through the later vector. For inner radius \(R\), the collinear count is at most \(1+2R/83\). On a plane of area \(Q\), with shortest Gauss length \(a_0\), sum chord lengths at spacing \(Q/a_0\). Unimodality gives the integral divided by the spacing plus at most one maximum. Including the endpoints yields
\[
 \pi R^2/Q+2R(1/a_0+a_0/Q)+1\le\pi R^2/Q+4.32R/83+1 .
\]
For an irreducible nonlinear curve of degree \(s'\), any nonzero translate meets it in at most \(s'^2\) points by B\'ezout. Translation invariance would force a line. Let \(h_0\) projected inner points lie on the curve. Add to their lifts the lattice ball \(C_0\) of radius \(.03vR_3\). By counting equal sums and using Cauchy--Schwarz,
\[
 \frac{h_0^2|C_0|^2}{1.12 UK^2}\le h_0|C_0|+s'^2|C_0|^2,\qquad U=Mv^3 .
\]
Indeed the sumset has at most \(1.12UK^2\) points and \(|C_0|\ge.027^3 UK^2\) by the volume bounds, since \(W/(vR_3)<.003\). This gives the curve constant below.

\head{The rank certificate}
Take \(K_l=7500000\), \(v=i/4000,\ 640\le i\le4000\), and set \(s=2.576v+.00055\). The line and curve bounds, after division by \(K\) and by degree in the curve bound, are
\[
 c_0=\frac{3.141593(.1276)}{.755}s^2+\frac{4.32s}{83}+\frac1{K_l},\qquad
 C_*=\max\{c_0,\sqrt{1.12U}+1.12/(.027^3K_l)\}.
\]
Indeed \(K>K_l,\ K/T<.1276,\ W/K<.00055,\ W/(.16 R_3)<.003,\ D_c+D_3<2.59,\ D_3<2.576\) in all three rows. These follow on substitution at the lower endpoints since \(H\ge H_0\lambda^3,\ \lambda\ge1,\ \tau\ge0\). Use \(Q>.755T\) on every plane. 

\smhead{Initial rank}
Use the frequencies \(-m,\ldots,m\), where \(m\) starts at 2 and
increases by one at each of \(v=.21,.36,.54,.69\). Put
\[
 V_m(t)=3\int_{-m}^m(f-t)^2,\quad
 \mu_m=\frac1{2m}\int_{-m}^m f,\quad G=10^{10}.
\]
Write \([x]_-=\lfloor Gx\rfloor/G,\ [x]_+^*=[x]_-+1/G\), reserving
\(x_+=\max(x,0)\) for the positive part. Choose
\[
 a'=\mu_m-\left[\sqrt{\mu_m^2+(U-V_m(0))/(6m)}\right]_-,
 \qquad \delta=4m(1-a')/35.1 .
\]
Since \(V_m(t)=V_m(0)+6m(t^2-2\mu_m t)\), this rounds the smaller root of \(V_m(t)=U\) upwards. At \(v=1\)
take \(a'=0\). At every grid point the rational calculation verified
\[
 0\le a'<f_m-1/K_l,\quad V_m(a')\le U,\quad
 \delta<1,\quad C_*(1-a')(2-\delta)<U(1-\delta).
\]
With \(b_*=\lceil Ka'\rceil,\ J=K-b_*\), the translation lemma of
\xref{rank} applies to \((Kf_\ell-b_*)/J\) with volume parameter
\(UK^2/J^2\). Rounding \(b_*\) upwards decreases or preserves the
unnormalized volume and incidence charge. Thus the central rows of
degree limits \(Kf_\ell-b_*\) have full rank on the outer ball.
This proves full rank for the entire profile at \(v=1\).

\smhead{A direct bound for the rank increase}
Write \(c=c_0\) and, summing over the central frequencies, put
\[
 \theta_\ell=f_\ell-a'-1/K_l,\qquad
 d=U-\tfrac12\sum\theta_\ell^2,\qquad \xi=\sqrt{2d}.
\]
The same calculation verified \(d>0\) and \(\sum\theta_\ell\ge\xi\). Since \(K>K_l\),
\(b_*<Ka'+1<Ka'+K/K_l\), so \(Kf_\ell-b_*>K\theta_\ell>0\).
Increase all the central degree limits by one at each of \(b_*\) steps,
ending at \(Kf_\ell\). Let \(\mathcal R_j\) be the rank after \(j\)
steps on the same outer ball and put
\(\xi_j=\sqrt{2(U-\mathcal R_j/K^2)_+}\).
The initial row count gives \(\xi_0\le\xi\).

If \(\xi_{b_*}=0\), the rank is already at least \(UK^2\).
Otherwise all \(\xi_j\) are positive, and at each step
\[
 \xi_{j+1}\le \xi_j-1/K
 \qquad\text{or}\qquad
 \xi_{j+1}\le \xi_j\exp(-1/(2cK)).                                   \tag{5}
\]
Indeed, write \(h=\mathcal R_{j+1}-\mathcal R_j\).
If the enlarged rows have full rank, \(h\ge K\sum\theta_\ell\ge K\xi_j\).
Otherwise (3) of \xref{rank}, in the form at the end of part 3,
uses both ranks on the outer ball and the point count on the inner ball.
Since the latter exceeds \(UK^2\), we have
\[
 K^2\xi_j^2/2\le\max\{cKh,h(h+1)/2\}.
\]
The same translations suffice throughout since the degree limits sum to
at most \(10.154K<35.1K\).
The linear term gives \(\xi_{j+1}^2\le(1-1/(cK))\xi_j^2
\le\exp(-1/(cK))\xi_j^2\).
The triangular term gives \(h\ge K\xi_j-1/2\), as does the full case.
Then \(\xi_{j+1}^2=\xi_j^2-2h/K^2\le(\xi_j-1/K)^2\).
Here \(h\) is a positive integer, so
\(K^2\xi_j^2=K^2\xi_{j+1}^2+2h>2\), justifying the square root.

For \(u>0\) define
\[
 \Phi_c(u)=(u-2c)_++2c\log\frac{\min(u,2c)}{2c},
 \qquad \Phi_c'(u)=\max\{1,2c/u\}.
\]
In either case of (5), \(\Phi_c(\xi_j)-\Phi_c(\xi_{j+1})\ge1/K\).
Indeed, integrate the lower bound \(1\) for the derivative in the first
case and \(2c/u\) in the second. Since \(\log y\le y-1\) and
\(b_*/K\ge a'\), summation gives
\[
 2c\log\frac{\xi_{b_*}}{2c}\le\Phi_c(\xi_{b_*})
 \le\Phi_c(\xi)-a'.
\]
Consequently, including the case \(\xi_{b_*}=0\),
\[
 \xi_{b_*}\le\min(\xi,2c)\exp\bigl(((\xi-2c)_+-a')/(2c)\bigr).
\]
Set \(X_i=(a'-([\xi]_+^*-2c)_+)/c\), which the calculation found to be nonnegative throughout the grid.
Using the cubic Taylor lower bound for \(\exp X_i\), the full profile
has rank at least \(K^2 Z_i\), where
\[
 Z_i=U-\frac{\min(d,2c^2)}{1+X_i+X_i^2/2+X_i^3/6}.
\]
Only the exponent uses the rounded value of \(\xi\).
Adding the other frequencies cannot lower the rank.

\smhead{Selection of columns}
Put \(p_i=[2Z_i/(S+13/K_l)]_-\). This is a lower bound for the fraction
of the required rank since \(N=(SK^2+AK)/2\) and \(A<13\).
Use the full matrix throughout, selecting independent columns in order
of increasing norm. At every radius the selected columns inside the ball form a basis
for all columns there. Their number equals the rank of the full matrix
on that ball, which each chosen width bounds from below. Subtract \(W+R_1+R_2\) from each selected norm, take the
positive part and divide by \(R_3\). The resulting \(Y\)'s lie in
\([0,1]\), with at least fraction \(p_i\) at most \(i/4000\). Thus
\[
 \operatorname{mean}(Y^2)
 \le 1-\sum_{i=640}^{3999}\frac{(2i+1)p_i}{4000^2}
 =\frac{32750787366722611}{80000000000000000}<.63984^2 .
\]
The rational calculation in \file{rank_closed.py} checks the stated
inequalities and this sum, rounding the radical in \(C_*\) upwards
by the same convention. Retain \(\gamma=.63991\).
By the triangle inequality in quadratic mean the RMS radius in units
of \(K\) is at most \(D_c+\gamma D_3\exp(-\tau/6)\).
Put \(R_*=D_c+\gamma D_3\) rounded upwards to \(10^{-7}\).

\head{Cost of a block}
We give details of the normalization used in the final comparison. Put
\(F=D_f/S,\ F_\pm=F\pm10^{-6}\). In the block of degree limit \(k=Kf_\ell\), the row count is \(k(k+1)/2\) and each coordinate degree sum is \((k-1)k(k+1)/6\). Let \(N\) be the total count and \(S_x\) either total degree sum. Thus \(u=3S_x/(NK)=(F-A/(K^2 S))/(1+A/(KS))\) lies between \(F_-\) and \(F_+\).

Put \(X'=x+x(b)y/(6T),\ Z'=z+ry/T\). The determinant of this pair on an integral basis modulo \(b\) has magnitude \(6H/T\) by expansion along \(b\). On homogeneous degree \(j\) the Jacobian is raised to \(j(j+1)/2\). Passing back to the binomial basis therefore costs \((T/(6H))^{S_x}\) at each real place. All finite-place estimates use integral binomials.

For either coordinate \(W'\), take Hermite scale \(a^2=N\|W'\|^2/(2S_x)\) with RMS norm. The Gaussian exponent is \(S_x/2\). The remaining cost apart from the polynomial prefactor is \(S_x\log a-\tfrac12\sum\log i!\), summing over the coordinate degrees of the rows. The inequality \(\log i!\ge i\log i-i\) and
\[
 \sum_{i<k}(k-i)i\log(k/i)\le\frac{k^3-k}6(5/6+100/k)
\]
give an upper cost per degree \(\log(\|W'\|/K)+C_b\). The sum follows by comparing the unimodal function \(t(1-t)\log(1/t)\) to its integral \(5/36\), with error at most twice its maximum divided by \(k\) in the normalized sum. With \(d_f=\sum f_\ell^3\log(1/f_\ell)/D_f\), the change in this mean from weighting by \(k^3-k\) is below .00002. The bound used is
\[
 C_b=\tfrac12+.91672+\tfrac12(d_f+.00002)+\tfrac12\log(1.5/F_-) < 1.7589392 .
\]
The inequality is to be read with the rounding convention in the numerical computation below. The exponents contribute their frequency RMS, with
\(\nu^2\le12\sum\ell^2 f_\ell^2/(13^2 S)+3A/(KS)\).
By the parallelogram identity the two conjugate directions contribute at most \((\|x\|^2+\|y\|^2)^{1/2}\). Only the distinguished direction receives the disk saving, hence the factor \(1/3\). The RMS bound gives \(X\le R_*(1/54+|x(b)|/(6T))<2X_0\) for \(X_0\) below. Take upper tangents at \(X_0,Z_0\) and combine the three linear terms by Cauchy--Schwarz.

\head{The order saving}
At fixed final degree in the second additive coordinate the available number of rows is the sum of the positive remaining block lengths. For \(x\) equal to that degree divided by \(K\), put \(P(x)=\sum_\ell(f_\ell-x)_+/13\). In each perturbation class the final powers in the first coordinate must be distinct. If the class sizes in units of \(13K\) are \(t_j\), minimize \(\sum_{j\ge0}(t_j^2/2+j\omega t_j)\) subject to \(\sum t_j=P(x)\). Since \(P(0)<3\omega\), at most two classes are active. The minimum is \(P(x)^2/2-(P(x)-\omega)_+^2/4\). Sum over the second coordinate and subtract the initial degree in the first. The left Riemann sum majorizes the integral. The linear rounding loss from \(\binom n2\) is at most \(N/2\). With the conservative allowance \(10/K_0\), the lower saving is
\[
 E=\frac{52}S\int_0^1\left(\tfrac12P^2-\tfrac14(P-.404)_+^2\right)dx,\qquad
 \left[\frac{E-10/K_0}{1+A/(K_0 S)}-\frac{2F_+/3+1/K_0}{13}\right]\log88 .
\]
Here \(K_0=k_*^3H_0\). The integrand is piecewise quadratic. Write \(\alpha=\sqrt{54^2-1}\), \(X_0=R_*/(\sqrt3\alpha)\), \(Z_0=R_*/(\sqrt3\zeta)\), and \(C_*=F(2C_b+\log(BX_0 Z_0/6))+.0001\) for this cost calculation. With \(h(\eta)=(\eta+\eta^{-1})/2\),
\[
 \mathcal A^2=\frac13\left[
 \left(\frac{\nu h(\eta)}\alpha+\frac{6F_+}{13R_*}
 \left(1-\frac{\beta(1-\beta)}{3(1+\beta)}\right)\right)^2
 +\nu^2+\left(\frac\nu\zeta+\frac{6F_+}{13R_*}\right)^2\right].
\]
The cost at zero is bounded above by
\[
 C(0)=\mathcal A R_*+\frac2{13}
 \left(C_*-F_-\left(2+\frac{\log(1+\beta^2)}3\right)\right)+.0002 .
\]

\begin{center}\small
\begin{tabular}{@{}lrrr@{}}\toprule Case& Lower bound for \(K\)& \(R_*\)& \(\beta\)\\\midrule
131&23884400&1.6593313&.89\\
121 or 211&14089290&1.6509434&.89\\
111 high&7664930&1.6539039&.89\\\bottomrule
\end{tabular}\end{center}

\head{Uniformity of the cost}

Use the preceding cost calculation with the parameters in the table. There is still just one perturbation, \(-x(b)y/(6T)\) in the notation of \hyperlink{part.4A2}{\S4, part~A.2}, of weight \(.404\,KL\). In particular
\[
.404(k_*^3+1000/H_0)13\log(88)/3+1<B
\]
in every row. The maximum reference norm of a column is below \(2.59K\). The perturbation in the principal direction contains the exponentially small \(x(b)\). In the transverse direction \(2.59r/T<10^{-6}\), by the same endpoint argument as for the tilt. The two factorial estimates, frequency factor \(\nu\) and degree errors are all recalculated with the actual lower \(K_0\). Use \(C_b=1.7589392\). Rounding the square root of the bound for \(\nu^2\) upwards to seven decimal places at the respective \(K_0\), we use \(.7852705,.7852706,.7852707\) in table order, both in the disk budget and in the amplitude. For the shifted disk, the derivative argument there is valid throughout \(0<\beta<1\). The largest checked budget ratio is below .964. Both Hermite factors, permutations and tangent errors are included in the displayed allowances.

The reason no preliminary refined row is needed is the following convexity check. Let \(C(0)\) be the upper cost above with the new bounds and \(\mathcal A\) its fixed positive amplitude \(A_*\). On \(0\le\tau\le5\) our envelope is
\[
C(0)+\frac{2F_+}{13}\tau-
       \mathcal A\,\gamma D_3(1-\exp(-\tau/6)) .
\]

This follows by subtracting from \(R_*\) the actual decrease in the radius bound, with the amplitude and all tangents fixed. Use its smaller directed bound for the decrease. This envelope is convex. Thus add to \(C(0)\) the positive part of \(10F_+/13-\mathcal A\,\gamma D_3(1-e^{-5/6})\). For each row this increment is zero. The bounds, rounded outwards by \file{uniform_cost_fixed.py}, are
\begin{center}
\begin{tabular}{@{}lrrr@{}}\toprule Case&Saving above&Cost below&Surplus above\\\midrule
131&1.9209171&1.9189456&.001971\\
121 or 211&1.9209157&1.9146643&.006251\\
111 high&1.9209129&1.9171293&.003783\\\bottomrule
\end{tabular}\end{center}

In each required row the normalized saving exceeds the normalized cost. Since the selected minor is nonzero, this contradicts the product formula. The proposition follows. The rounded radius coefficient is .63991 throughout. In particular, no improvement of the line coefficient or assumption of a larger minimum plane area is used.
\startchapter{two}{Weight two}{The placements 121 and 211}
We treat the two possible positions of the coefficient 2 simultaneously. Throughout this section the middle range means \(6.23\le\rho\le8.08\) and the upper range means \(\rho\ge8.08\). We prove the transfer in both ranges. In the middle range the enlarged numerical tolerance also permits checking the exclusion in the original order. Parts 1--5 establish the basis and transfer. Parts 6--12 give the bounds and finite tests.

\head{\protect\hypertarget{part.slope1}{}1. The four marks and their determinants}

For distinct solutions, any two normalized rows have determinant of modulus \(e^\rho\) times a positive integer. Indeed the original integer columns are independent by homogeneity, and the row change has determinant of modulus \(e^\rho\). At two solutions of the same type with \(s\le T\), use the least row and one other. This gives
\[
1\le e^{T-2s-\rho+|p_T|}+e^{s-2T-\rho+|p_s|}.
\]

First \(T\ge2s+\rho-1.041\), since \(T\ge s\) and \(\log2+.347<1.041\). Factoring the leading term and bounding the other by the ratio \(e^{-3(T-s)+.347}\), then inserting \(|p_T|\le e^{-3T}/2\), gives \(T>2s+\rho-.000085\). The same inequality holds in any marked form of scale \(r\ge6.23\) for points represented there.

A fourth solution of a type would start a triple at its second member, contradicting \(a<2\). Two distinct types with triples would have first-point determinant at most \(2e^{4.004}<e^\rho\). A putative seven therefore consists of \(A,B,B'\) on type one, \(C,C'\) on type two, and \(E,E'\) on type three. Take \(c\le d\) for the last two starts. Write \(s_i=b,c,d\) for \(B,C,E\), and \(T_i\) for their mates.

\smhead{Errors in the two scales}

One has \(b\ge\rho+2a-.000085\). At \(C\) first use \(e^\rho\le e^{a+c+.694}+e^{-2(a+c)}\) to get \(a+c>\rho-.70\). This implies \(|p_c|<.000013\). The discarded term divided by \(e^\rho\) is below \(e^{1.4-3\rho}\). The leading term now gives \(c>\rho-a-p-.000014>\rho-2.002\). Similarly \(d>\rho-2.002\). The gap then puts all primed points above \(2\rho\).

Write \(E_0=e^{-3\min s_i}\) and \(L_i=\det(A,S_i)\), with \(S_i=B,C,E\). Then
\[
\log|L_i|=s_i+\gamma_i-\rho+\eta_i .
\]

\begin{center}\small\setlength{\tabcolsep}{4pt}\renewcommand{\arraystretch}{1.15}\begin{adjustbox}{max width=\linewidth}\begin{tabular}{@{}lrr@{}}\toprule
Range & Bound on \(E_0\) & Bound on \(\lvert\eta_i\rvert\)\\\midrule
\(6.23\le\rho\le8.08\) & \(3.2\cdot10^{-6}\) & \(5\cdot10^{-6}\)\\
\(\rho\ge8.08\) & \(1.7\cdot10^{-8}\) & \(10^{-6}\)\\
\bottomrule\end{tabular}\end{adjustbox}\end{center}

The discarded ratio is bounded by \(e^{-3(b-a)+.347+E_0}\) at \(B\) and by \(e^{-3(a+s_i)+.347+E_0}\) at \(C,E\). Charge at most \(z/(1-z)\) for a ratio \(z\), and \(E_0/2\) for the leading offset. Between different starts the leading log is \(s_i+s_j-\rho\), with two offsets and ratio at most \(e^{-3(s_i+s_j)+2E_0}\). These bounds handle either determinant sign.

\head{\protect\hypertarget{part.slope2}{}2. The two integral slopes}

Let \(X=B/A,\ Y=C/A,\ Z=E/A\) denote the affine norm-one units, with the same letters for their log differences. In placement 121 take \(M=Y\). In 211 take \(M=X\). Call the other two \(N,O\) in either order. The primitive relation is
\[
M^2NO=1 .
\]

The absolute log map on the norm-one units is injective. Its kernel is contained in \(\{1,-1\}\), and \(-1\) has norm \(-1\) in degree three. Thus the multiplicative identity follows even if one starts with the additive relation.

\smhead{Polynomial comparison}

Write \(M=x_0+k\theta\) in the original monic basis, orienting \(\theta\) so that \(k>0\). This \(k\) is the absolute column determinant at \(A\). Since \(M\) is nonrational, it has a cubic polynomial
\[
f(t)=t^3-Pt^2+Qt-1 .
\]

Write \(N=u(M-v),\ O=w(M-z)\) with rational coefficients. Both slopes are nonzero, since a rational norm-one solution ratio would be one. Now \(f(t)\) divides \(t^2uw(t-v)(t-z)-1\). The constant and linear terms of the product force the quotient \(1+Qt\). The leading and cubic terms give \(uw=Q\ne0\) and \(Q(v+z)=PQ-1\). In particular division by \(Q\) is safe.

Norm one gives \(f(v)=-1/u^3,\ f(z)=-1/w^3\). Evaluation of the quotient identity at those points gives \(u^3=1+Qv,\ w^3=1+Qz\). Thus \(u^3,w^3\) have integral sum \(1+PQ\) and product \(Q^3\). Rational algebraic integers are integers, so \(u,w\) are integers. The affine constants are also rational algebraic integers. Consequently
\[
P=(u^3+w^3-1)/(uw),\quad N=uM+(1-u^3)/w,\quad O=wM+(1-w^3)/u .
\]

In particular \(u\mid w^3-1,\ w\mid u^3-1,\ \gcd(u,w)=1\). The inverses of these units lie in \(\mathbb Z[M]\) by their monic polynomials.

\smhead{Which discriminant is being used}

The marked form is \(x^3+Px^2y+Qxy^2+y^3\). The change from \(1,\theta,\theta^2\) to \(1,M,M^2\) has determinant \(k^3\). Therefore
\[
\Delta=(PQ)^2-4(P^3+Q^3)+18PQ-27=k^6D,\quad r=\rho+\log k .
\]

Each new root difference and the common real cube root scale by the same signed factor of magnitude \(k\). Thus the normalized factors agree up to relabeling. At this stage the four marks are represented. Representation of later partners still requires an argument.

\head{\protect\hypertarget{part.slope3}{}3. Starts, areas and the original index}

Take \(l,j,n\) to be the three digits of the placement in this section. Use log vectors \(U(B)=(-2b,b+p_b,b-p_b)\), \(U(C)=(c-p_c,-2c,c+p_c)\), \(U(E)=(d+p_d,d-p_d,-2d)\). Subtract coordinate one from coordinates two and three in their weighted sum. This gives
\[
lb-jc=4(a+p/3)+e_1,\qquad lb-nd=4(a-p/3)+e_2 ,
\]
\[
3e_1=-lp_b-jp_c+2np_d,\qquad 3e_2=lp_b-2jp_c+np_d .
\]

Each error is at most \(4E_0/3\). In 121 substitute \(r=c+a+p+\eta_2\). In 211 use \(r=b-2a+\eta_1\). The resulting errors in each start are at most \(2\max|\eta_i|+8E_0/3\), less than \(.001\) in the middle and \(.00001\) above.

\begin{center}\small\setlength{\tabcolsep}{4pt}\renewcommand{\arraystretch}{1.15}\begin{adjustbox}{max width=\linewidth}\begin{tabular}{@{}lrrr@{}}\toprule
Type & \(b\) & \(c\) & \(d\)\\\midrule
121 & \(2r+2a-2p/3\) & \(r-a-p\) & \(2r-2a+2p/3\)\\
211 & \(r+2a\) & \(2r-4p/3\) & \(2r+4p/3\)\\
\bottomrule\end{tabular}\end{adjustbox}\end{center}

Write \([\, ,\,]\) for the determinant of the first two log coordinates. Direct expansion gives
\[
[X,Y]=3(b-a)c+(2b+c)p+(b-a-p)p_c-(c+2a)p_b+p_bp_c .
\]

The leading terms of \([Z,X]\) and \([Y,Z]\) are respectively \(3(b-a)d-(2b+d)p\) and \(3(cd+a(c+d))+(d-c)p\). In each expansion the omitted terms cost less than \(100\rho E_0\), since each affected entry changes by at most \(E_0/2\) and every coordinate is bounded by \(8\rho\).

\smhead{A preliminary bound on the original index}
Here \(V_0\) denotes the covolume of the original monic order as in \xref{weights}. It need not be the maximal-order covolume used in \xref{height}, part~B.

With \(C_0=3.39\), \(c,d>.678\rho\), \(b-a>\rho\), the three brackets are positive. For the first two, divide by \(\rho^2\) and use \(3(.678)-3C_0(.347)/\rho-100E_0/\rho>1\). For the last use \(3(.678)^2-C_0(.347)/\rho-100E_0/\rho>1\). Upper bounds are
\[
3C_0^2+3C_0(.347)/\rho+100E_0/\rho,\quad 3(C_0^2+4C_0/\rho)+C_0(.347)/\rho+100E_0/\rho .
\]

Both are below \(20(2.24)\). In fact \(|[M,N]|=|[M,O]|=[X,Y]\) since \(O=-2M-N\) in logs. Thus \(h=[\Lambda:\mathbb Z M+\mathbb Z N]=[X,Y]/V_0<15.645<20\). This is an index in the original unit lattice \(\Lambda\), with no assumption about which long point is selected.

\head{\protect\hypertarget{part.slope4}{}4. An original-order basis theorem}

\textbf{Lemma.} Assume the seven-point configuration of \hyperlink{part.slope1}{part~1}, \(a<2\), \(s_i<3\rho+1.736\) and \(\rho\ge6.23\). Then \(M,N\) generate the original norm-one unit group, in either placement.

\smhead{The forbidden-point test}

Write \(\theta=\pm\alpha_1\). For a unit written as \(v_0+v_1\theta+v_2\theta^2\), the signed sum of its three normalized factors has modulus \(|v_2|e^{2\rho}\) by the Vandermonde determinant. Indeed the constant and linear terms cancel in the weighted sum, and the quadratic term contributes \(\pm v_2\sqrt D/w_0\). Thus if \(L\in U(A)+\Lambda\) satisfies \(\sum e^{L_i}<e^{2\rho}\), it represents an affine integral unit. It is a solution of parameter below \(2\rho\), since the largest coordinate is at least the parameter. By \hyperlink{part.slope1}{part~1} it must be one of the four marks.

Put \(K=3\rho+1.736,\ q=a+|p|<2.002\). Each of \(M,N,O\) is primitive. Otherwise adding a division by an integer at least two to \(U(A)\) gives an interior point of the segment to that mark. Pairwise independence makes it unmarked. Its largest coordinate is at most \((K+q+E_0)/2\), and three times its exponential is below \(e^{2\rho}\), even at \(\rho=6.23\).

\smhead{Parity excludes every even index}

Extend \(M\) to a basis \(M,L\) of \(\Lambda\), choosing the sign so \(N=-jM+hL\). Primitivity gives \(\gcd(j,h)=\gcd(2-j,h)=1\). For even \(h\), \(j\) is odd and \((M+N)/2\in\Lambda\). Injectivity on norm-one units makes \(MN\) a square of a unit. Hence \(M,N\) have equal signs at each embedding. Since \(M^2NO=1\), the same holds for \(O\).

Multiplication by the common signed factors at \(A\) now gives identical sign patterns at \(B,C,E\). Every coordinate is the least one at some mark, and is negative there. All three coordinates would be negative at every mark. This contradicts product one.

\smhead{The possible odd index}

For \(h\ge3\), interchange \(N,O\) if necessary. This sends \(j\) to \(2-j\) modulo \(h\). Choose \(1-\lfloor h/2\rfloor\le j\le1\) by taking the shorter signed displacement from 1. Zero is excluded by primitivity. Consider the point
\[
L_*=\gamma+(N+jM)/h .
\]

Its coefficient on \(N\), relative to \(U(A)\), is \(1/h\). The corresponding coefficients of the marks are \(0,0,1,-1\). Thus \(L_*\) is unmarked. The bounds below exclude both possible signs of \(j\).

\head{\protect\hypertarget{part.slope5}{}5. Completing the lemma and transferring partners}

It suffices to bound one coordinate of \(L_*\) by \(2\rho-.24\) and each of the other two by \(1.45\rho\). The normalized exponential sum is then at most
\[
e^{-.24}+2e^{-.55\rho}<.852<1 .
\]

Let \(U_M,U_N\) denote the logs of the marks themselves. The short parameter is at most \(K/2+2a+.0001\). Indeed in 121 use \(2c=b-4(a+p/3)-e_1\). In 211 use \((c+d)/2=2b-4a-(e_1+e_2)/2\).

For \(j=1\), the point is a convex combination of \(\gamma,U_M,U_N\), with equal weights \(1/h\) at the last two. Its maximum is at most \(K/2+(2a+q)/3+.001<2\rho-.24\), using \(h=3\) for the upper envelope. At either coordinate where one start is small the bound improves to \(q+K/3+.001<1.45\rho\).

For \(j=-v<0\), then \(h\ge4\), \(1\le v\le h/2-1\). The point is \((1+(v-1)/h)\gamma+U_N/h-vU_M/h\). Away from the small coordinate of \(M\) each entry is at most \(1.5q+K/4+.001<1.45\rho\). At that coordinate the following upper bounds use the short-parameter formulas just proved.
\[
121:\quad K(1+v)/h+(1-1/h)(a+p)+(v/h)(-3a-p/3)+.001 ,
\]
\[
211:\quad K(1+v)/h+a(-2+(2v+2)/h)+.001 .
\]

Both are at most \(K/2+q+.001<2\rho-.24\). In 121 the actual coordinate \(a+p\) is useful, since \(3a>|p|\). This contradicts the forbidden-point test and proves \(h=1\). The numerical comparisons above are weakest at \(\rho=6.23\). For the last coefficient in 121 use \((1-1/h)(a+p)\le q\), which remains valid for negative \(a+p\).

\smhead{Transfer to the marked order}

The lemma puts every original unit of norm one in \(\mathbb Z[M]\), including every partner. For an affine solution ratio, the coefficient on \(M^2\) must vanish because its contribution on \(\theta^2\) is a multiple of \(k^2\) with no other contribution. Hence the partner is integral on \(1,M\). The marked norm-one group is the same group, with the same basis. Conversely every marked solution is an original solution by the integral substitution. This conclusion concerns units. It does not force equality of the orders or \(k=1\).

\head{\protect\hypertarget{part.slope6}{}6. Applying the height theorems}
Write \(V\) for the marked area. The basis just established gives \(V_0=V\). To see the weaker preliminary estimates directly, for \(6.23\le\rho\le8.08\) apply \xref{height} to \(2\Lambda\) of area \(4V_0\). Its spread is at least \(2(3\rho-.694)>23.54\). As \(V_0>2.24\rho^2\),
\[
 T/V_0<25000\max(3700/(2.24\rho^2),4\max(8,\rho))<10^6\rho .
\]
For \(r\ge8.08\) in the marked equation, the full lattice gives \(T/V<10^6r\) by \(V>(3r-.694)^2/4\). In the sharp range below, the proposition of \xref{sharp} gives the stronger estimate.

For the ordinary row let \(r_0=221/15\). Substitution in \([X,Y]\) gives, to absolute error below \(.001r\), respectively
\[
6r^2-3(a+p)r-3(a-p/3)^2,\qquad 6r^2+6ar-4p^2/3 .
\]

For \(r\ge r_0\), \(5.511r^2<V<6.856r^2\). The spread sum is below \(3(b+c+a)+4|p|+.001<16r\). The shortest length exceeds 83 by the same test with \(d=36\). The table in \hyperlink{part.slope3}{part~3} gives \(s_i>r-2.003>r-2.102\) since \(a+|p|<2.002\) and the errors are below \(.001\). The pair bound gives \(s_i<3.30r\) as \(r\ge\rho\). Thus \(H=rV>15900(r/r_0)^3\). Since \(6950(15900)>60000000\), the absolute option drops out. Thus \xref{sharp} gives \(T_i<6950rV<9360rV\) for each partner.

\head{\protect\hypertarget{part.slope7}{}7. The signed comparison and finite cutoffs}

Let \(v_i=U(S_i')-U(S_i)\), \(\ell_i=T_i-s_i\) and \(q_i=p_{T_i}\). In the marked order put
\[
I=V^{-2}\sum_{\rm cyc}[v_j,v_k][v_i,U(S_i)] .
\]

Subtracting \(\gamma\) from each second argument changes nothing, by \(\sum_{\rm cyc}[v_j,v_k]v_i=0\). The two brackets then involve only lattice vectors, so \(I\) is an integer. In the upper range \(T_i>2s_i\). Cyclic expansion gives
\[
|[v_j,v_k]/(\ell_j\ell_k)-3|<.001,\qquad [v_i,U(S_i)]=-2(T_i p_{s_i}-s_i q_i).
\]

Indeed \(v_i\) is the cyclic permutation of \((-2\ell_i,\ell_i+q_i-p_{s_i},\ell_i-q_i+p_{s_i})\). Each normalized perturbation is below \(E_0\). In modulus the second bracket differs from \(T_i e^{-3s_i}\) by relative error below \(10^{-6}\), using \(0<x-{\rm arsinh}(x)<x^3/6\) and the gap. In 121 the minimum is \(c\), since \(b\ge2c-.00001,\ d\ge2c-8(.347)/3-.00001\). In 211 it is \(b\), since \(c,d\ge2r-4(.347)/3-.00001\) and \(b\le r+4.20+.00001\). The separation exceeds 3 in both cases.

Divide by \(\ell_1\ell_2\ell_3\). The two possible competing terms lose a factor \(e^{-9}\) each and \(1<T_i/\ell_i<2\). In fact \(2.999(1-10^{-6})>4(3.001)(1+10^{-6})e^{-9}\), so the leading term cannot cancel. For the upper bound \(3.001(1+10^{-6})(1+2e^{-9})<3.01\). With \(T_i<CrV\) and \(V<7r^2\),
\[
1\le|I|<3.01\,T_1T_2T_3 e^{-3\min s_i}/V^2<3.01(7)C^3r^5 e^{-3\min s_i}.
\]

If \(c\ge15\) in 121 then \(r>r_0,\ r<c+2.10101\). If \(r\ge r_0\) in 211 then \(b>r+.23\). The logarithmic derivatives of the resulting bounds are \(5/(c+2.10101)-3\) and \(5/r-3\), both negative.

\begin{center}\small\setlength{\tabcolsep}{4pt}\renewcommand{\arraystretch}{1.15}\begin{adjustbox}{max width=\linewidth}\begin{tabular}{@{}lrr@{}}\toprule
Cap \(C\) & 121 at \(c=15\) & 211 at \(r=221/15\)\\\midrule
9360 & < 0.723352 & < 0.383282\\
6950 & < 0.296126 & < 0.156908\\
\bottomrule\end{tabular}\end{adjustbox}\end{center}

Consequently \(c<15\) in 121 and \(r<221/15\) in 211. Both imply \(r<17.102\). The ordinary row is invoked only on the proposed excluded side. In the middle the average of the two long starts is \(2r\) within .001. Since each is below 26.664, \(r<13.34\).

\head{\protect\hypertarget{part.slope8}{}8. Slope ranges, Hessian and chord}

The slopes satisfy \(|u|=|\det(A,S_N)|/k,\ |w|=|\det(A,S_O)|/k\), with \(S_N,S_O\) the two long marks. Subtract \(\log k\) from the corresponding determinant logs of \hyperlink{part.slope1}{part~1}. The leading terms for the two logarithms are as follows. Each error is below .00002 in the upper range and .001 in the middle range.
\[
121:\quad r-2p/3,\qquad r-a-p/3 .
\]
\[
211:\quad r+a-p/3,\qquad r+a+p/3 .
\]

In 121, substituting \(r=c+a+p+\eta_2\) gives \(c+a+p/3+\eta_2\) and \(c+2p/3+\eta_2\), respectively. Thus \(m=\min(|u|,|w|)>1\). Coprimality prevents equal magnitudes. The log ratio is bounded by \(a+|p|+2(.001)<\log10\). In the upper range use \(m\le e^{15+2(.347)/3+.00002}<4200000\) in 121 and \(m\le e^{221/15+2.10+.00002}<21000000\) in 211. The middle bounds follow from \(r<13.34\), with \(r+.347/3+.001\) sufficient for the smaller slope in 121.

\smhead{Selection and the actual lattice}

For the marked form the Hessian is
\[
H(x,y)=(Px+Qy)^2-(3x+Py)(Qx+3y)=e^{2r}(e^{2s}+e^{-4s})
\]
at a solution of parameter \(s\). Its derivative in \(s\) is positive for \(s>(\log2)/6\). An arbitrary tie can be resolved either way. Choose the larger Hessian of \(N,O\), writing this unit as \(W_*\). Its parameter \(s\) is at least \(2r-.001\), or \(2r-.00001\) above. Only its small embedding has modulus below one, since the coordinates of the ratio are obtained by subtracting \(\gamma\) and \(s\) exceeds the largest coordinate of \(\gamma\) by more than one.

Take the other two embeddings \(i,j\). Write \(A_1=|\log|M_i/M_j||,\ G=|\log|(W_*)_i/(W_*)_j||\). Multiplication by \(h\) puts the chord to the later mate in the original sublattice generated by \(M,W_*\). Its coefficients are integers. By Cramer each equals, up to sign, a bracket of the \textbf{unmultiplied} chord with a sublattice generator divided by \(V_0\), since \(|[M,W_*]|=hV_0\). Any two coordinates give the same absolute area because their sum with the third is zero.

In these coordinates the chord entries are \(T-s\) plus or minus an offset difference, hence have modulus below \(T\). Each generator entry is below \(7.2r\) in modulus. Above use \(6.60r+4.20\). In the middle the long starts are below \(2r+4.01\) by \hyperlink{part.slope3}{part~3} and \(a+|p|<2.002\), so \(4r+12.02\) suffices. The bounds on the two coefficients and the resulting tolerance follow in \hyperlink{part.slope9}{part~9}.

\head{\protect\hypertarget{part.slope9}{}9. A common test and the exceptional line}

Let \(B_*=2^{34}\). After absorbing signs, the necessary comparison is
\[
|vA_1-tG|<\varepsilon,\qquad |v|,|t|<B_*,\qquad (v,t)\ne(0,0).
\]

Above, the marked basis gives coefficient bound \(15rT/V<15\cdot10^6(17.102)^2=4387176060\). The off-type log difference is bounded by \(e^{-3s}+e^{-3T}<1.01/\Delta\). In the middle, even without transfer, the original cap gives
\[
15rT/V_0<15(13.34)10^6(8.08)=1616808000 .
\]

Only the tolerance pays the index. From \(h<20,\ T>2s\) and \(s\ge2r-.001\),
\[
h(e^{-3s}+e^{-3T})\le20 e^{.003}(1+e^{-3(2r-.001)})/\Delta<21/\Delta .
\]

Since the \hyperlink{part.slope4}{basis lemma} gives \(h=1\), the smaller tolerance \(1.01/\Delta\) works throughout. The computations retain the wider middle tolerance for the finite list. All bounds also fit \(2^{32}\) if one uses the factor \(14.4\) in place of 15. We use the bound \(2^{34}\) including the endpoint in the searches.

\smhead{The whole line in 211}

If \(u+w=1\), label the slopes \(m+1,-m\). With \(z=m(m+1)\),
\[
P=-3,\quad Q=-z,\quad \Delta=4z^3+9z^2+54z+81 .
\]

For \(m\le2000\) this is below \(10^{21}<e^{48.48}\). In the middle the direct list ends at 1999 and the long calculation starts at 2000, inclusive. In 211 subtraction gives log difference \(2|p|/3\) within .0001 in the middle. The common marking term cancels and the error is at most \(2\max|\eta_i|+8E_0/3\). Thus \(2(.00123)/3-.0001>1/2000\). Above use \(2(.00091)/3-.00004>1/2000\). Both contradict \(\log(1+1/m)\le1/m\) for \(m\ge2000\).

\textbf{A stronger sign exclusion.} In 211, \(M=B/A\) is positive at embedding one because both least factors there are negative. The two long units have identical signs at each embedding by \(M^2NO=1\). Their normalized factors are therefore both negative at coordinates two and three, since each is least at one of them. Both first factors must be positive. Dividing by the negative first factor of \(A\) gives \(N_1,O_1<0\). If the slopes have opposite signs, label them \(u>1,w<0\). Then
\[
N_1=uM_1+(1-u^3)/w>0 ,
\]
a contradiction. Thus \textbf{211 requires slopes of the same sign}. This removes the entire line and 988 of the 1,716 off-line pairs for 211. Both signs are included in the searches. In 121 the two long starts have types one and three, so this exclusion does not apply.

\head{\protect\hypertarget{part.slope10}{}10. The finite comparisons}
Write \(J=M\) and \(W,W'\) for \(N,O\). We use \(A,G\) below for the positive off-type log differences denoted by \(A_1,G\) above, and \(B=2^{34}\). The two tolerances are \(1.01/\Delta\) for the upper calculation and \(21/\Delta\) for the enlarged middle calculation. To choose the longer start, the program evaluated the Hessian
\[
 (P^2-3Q)x^2+(PQ-9)xy+(Q^2-3P)y^2
\]
at the coefficients \(x+yJ\) of both units. The larger value gives the larger parameter. The comparison uses \(W_*\), the selected unit. The following description uses the upper tolerance. The middle-range calculation used 21 in place of 1.01 in the radius.

At positive scale \(S\), suppose the true scaled logarithms differ from integers \(A_0,G_0\) by at most \(e_A,e_G\). Define
\[
L=\lceil 1.01 S/\Delta\rceil+B(e_A+e_G).
\]

It suffices to show \(A_0>L\) and
\[
m_0=\min_{1\le t\le B}{\rm dist}(tG_0,A_0\mathbb Z)>L .       \tag{3}
\]

The former covers \(t=0\). Allowing every integer as the multiplier of \(A_0\) in (3) only enlarges the test.

For clarity the positive-remainder algorithm starts at \(a=A_0,b=G_0\bmod A_0\) and denominator magnitudes \(v=0,w=1\). It advances by quotient \(q=\lfloor a/b\rfloor\) to \(b,a-qb\) and \(w,v+qw\) until \(b=0\) or the next denominator exceeds \(B\). The final \(b\) is \(m_0\). Indeed the two signed pairs \((a,v),(-b,w)\) form a basis of the residue and denominator lattice up to reversal of the first coordinate. To obtain modulus below \(b\) with a nonzero coefficient on the \(a\)-vector, the two coefficients must have like signs and the coefficient in magnitude on the \(b\)-vector must be at least \(q\). Thus the denominator has magnitude at least \(v+qw\). The case of coefficient zero on the first vector is immediate. This argument covers exact divisibility. On the small controls and the cases listed below, an independent floor sum checks the same minimum. The number of pairs at radius \(L\) is
\[
\sum_{t=1}^{B}\left(\left\lfloor\frac{tG_0+L}{A_0}\right\rfloor
               -\left\lfloor\frac{tG_0-L-1}{A_0}\right\rfloor\right).
\]

Evaluating at \(m_0-1,m_0\) gives zero and a positive integer respectively. For the reduction of \(\sum_{i=0}^{n-1}\lfloor(ai+b)/m\rfloor\) first remove integral quotients from \(a,b\). For \(0\le a,b<m,\ an+b=mq+c\), the remaining sum is zero if \(q=0\). Otherwise it equals \(\sum_{j=0}^{q-1}\lfloor(mj+c)/a\rfloor\) by counting thresholds from the top. This is the recurrence used in residual.py.

\head{\protect\hypertarget{part.slope11}{}11. Off the line}

For each \(2\le m\le21000000\), the signed larger variable \(y\) is a cube root of 1 modulo \(m\). For a residue \(a\) in \(1,\ldots,m-1\), the full list with \(m<|y|<10m\) is
\[
a+jm,\qquad a-(j+1)m,\qquad 1\le j\le9 .
\]

The smaller signed parameter is \(+m\) for \(m^3\equiv1\bmod |y|\) and \(-m\) for residue \(-1\). Both are tested. For \(a=1,\ m>5000\), write \(y=1+tm,\ |t|\le10\). Then \(t^3m^3\equiv-1\bmod|y|\), forcing \(t^3=\pm1\) since \(|y|>1001\). Only \(t=1\) has the required size. The smaller parameter is \(-m\), on the line.

The C++ enumeration factors by smallest prime factors. For odd primes other than 3, the roots are one alone if \(p\equiv2\bmod3\) and three if \(p\equiv1\bmod3\), by the cyclic group of the finite field and simple lifting. At 2 the unique root lifts. For \(3^a,\ a\ge2\), the three roots are \(1+j3^{a-1}\) modulo \(3^a\), since at \(x\equiv1\bmod3\) one has \(v_3(x^2+x+1)=1\). The code verifies a root of exact order 3 in each applicable component. Other components have only 1. The two additional choices on a component \(Q\) are introduced by adding the corresponding difference from 1 times the idempotent \((m/Q)((m/Q)^{-1}\bmod Q)\). Thus all tuples occur exactly once. The root multiplicities are also checked by a second sieve counting the distinct primes \(1\bmod3\) and one additional factor for \(9\mid m\). A direct loop exhausts both signed variables through smaller magnitude 500. Comparison with the earlier enumeration restricted to this domain agrees on every pair.

\begin{center}\small\setlength{\tabcolsep}{4pt}\renewcommand{\arraystretch}{1.15}\begin{adjustbox}{max width=\linewidth}\begin{tabular}{@{}lr@{}}\toprule
Stage & Count\\\midrule
Smaller magnitudes & 20,999,999\\
Complete cube-root list & 124,405,141\\
Signed larger values tested after the residue-one shortcut & 1,861,382,538\\
Off-line pairs & 1,716\\
Discriminant at most \(10^{21}\) & 210\\
Pairs tested by (3), all excluded & 1,506\\
\bottomrule\end{tabular}\end{adjustbox}\end{center}

For the last check, roots of \(f\) are bracketed on mesh \(2^{-256}\) by bisection on the three intervals separated by integer approximations to the critical points. The signs of \(f\) are tested on both ends of every bracket. All affine magnitudes have positive lower endpoints. The program records the three left numerators and the selected Hessian column. It computes both absolute-log intervals at \(S=2^{168}\). After removing powers of 2, the interval for \(\log(x/y)\), \(1\le x/y<2\), is from 64 odd powers of \((x-y)/(x+y)\), rounded down at every step. In mesh units the successive odd-power errors satisfy \(e'\le1+2/3+e/9\), thus are below 3. A total allowance of 500 covers 64 terms of at most 7 units and the tail \(3/3^{129}\). The constant \(\log 2\) uses \(\log(4/3)+\log(3/2)\). The lower endpoints are the comparison integers, with the widths as error bounds. The minimum integer part of \(m_0/L\) is \textbf{93,104,276,515}. Independent floor sums confirmed the computed minimum on each of the \(1\,506\) rows.

For widths, in the C++ search \(|y|<10m\); reducing \(m^2\) first makes the modular product less than \(10m^2\). The cube-root verification uses a reduction before the last product too. Each modulus is at most 21 million, the extended Euclidean coefficients have size bounded by that modulus, and the pre-subtraction products fit signed 64 bits. The direct unreduced cubes at a hit use signed 128 bits. Each count block has at most 50,000 moduli. Even using seven independent three-choice factors bounds the residue sum by \(50000\cdot3^7\cdot21000000<2^{63}\). Seven suffice by multiplying the smallest possible factors \(7,9,13,19,31,37,43,61\). The observed maximum root count is 729. C++ signed overflow traps were enabled.

\head{\protect\hypertarget{part.slope12}{}12. On the line}

For \(u=m+1,\ w=-m\), the two units are
\[
W=(m+1)J+m^2+3m+3,\qquad W'=-mJ+m^2-m+1 .
\]

The Hessian at \(W\) exceeds the other by \(54+168m+196m^2+184m^3+80m^4+32m^5\). Use \(z=1/m\). The scaled roots \(L(z),R(z),O(z)\) of
\[
x^3+3zx^2-(1+z)x-z^3=0
\]
are near \(-1,1,0\) respectively and give the three roots of \(f\) on multiplying by \(m\). They are analytic on \(|z|\le1/24\). On the circles of radius \(1/4\) at the two outer roots, \(x^3-x\) has modulus at least \((1/4)(3/4)(7/4)\), whereas the perturbation has modulus at most \((3(5/4)^2+5/4)/24+24^{-3}\). At zero the corresponding lower bound is \((1/4)(3/4)^2\) and the upper bound uses \(1/4\) in place of \(5/4\). Rouché proves the assertion.

Put \(V=1+3z+3z^2\). At the real input the two large embeddings of \(W\) are \(m^2(V+(1+z)R),m^2(V+(1+z)O)\), both greater than 1, the first larger. Their product determines the small one. Thus on the off-type pair, by \(LRO=z^3\),
\[
\begin{split}
 A&=3\log m+\log(-L)+2\log R,\\
 G&=\log2+\log((V+(1+z)R)/2)-\log(V+(1+z)O).
 \end{split}
\]

On the disk the arguments in the first correction differ from 1 by at most \(1/4\); those in the second differ by less than .22 and .40 respectively. Each correction is analytic of modulus below 2. The exact series generator solves the cubic recursively at all three simple roots and computes the log coefficients by differentiation through degree 16. The remainder after multiplication by \(S=2^{105}\) is at most
\[
2S(24/2000)^{17}/(1-24/2000)<1 .
\]

This uses the actual algebraic roots, with no shifted rational-root approximation. The coefficients and integer input permit direct inspection.

The program line.cpp uses the coefficient floors with Horner division by \(m\) toward zero. The evaluation error per correction before the analytic remainder is bounded by \((1+1/m)/(1-1/m)<2\) mesh units. To compute the log of \(m\), the program used \(h=\lfloor\log_2m\rfloor,\ j=\lfloor m/2^{h-10}\rfloor,\ q=j2^{h-10},\ r=m-q\). Then
\[
\log m=h\log2+\log(j/1024)+\log(1+r/q).
\]

For \(1024\le j\le2048\) the scaled log floors are certified by the odd series for twice the inverse hyperbolic tangent through degree 93 and upper tail \(3u^{95}\), with \(u=(j-1024)/(j+1024)\). The last log uses the alternating series through 11, with \(0\le r/q<1/1024\), scaled remainder below one, and Horner error below \(2/(1-1/1024)\). Thus the error in each of \(A,G\) is below 200 mesh units. The largest signed table magnitude has 119 bits. The largest log-step intermediate before division has magnitude at most \(2S\cdot4095\); the largest anchor multiplier is 22. All these fit signed 128 bits. The denominator update compares before multiplying, with both denominator magnitudes bounded by \(2^{34}\). In the exact Euclidean subtraction the product is at most the dividend. The program asserts all widths and inequalities needed for accepting a case.

Since \(\Delta>4m^6\), it suffices to use the uniform radius \(2^{44}\) in (3). The computed minimum over the 4,198,001 integers is
\[
45\,844\,537\,675\,282\,095
                    \quad\text{at }m=3\,282\,451,
\]
strictly above \(2^{44}=17\,592\,186\,044\,416\). Thus there is no exception.

The independent check uses integer floor sums on 1,863 points, including every block minimum, endpoints and interior samples. At the 1,862 of these above the discriminant threshold, it regenerates the real roots by bisection and independently verifies the log enclosures. The observed scaled error is below 64, compared with the proved allowance of 200. The control file records the root brackets. This sample supports the implementation. Completeness uses the full enumeration, the analytic bounds and the proof of (3).

\head{The lower end of the slope range}
The middle-range calculation added all \(1998\) line pairs \(2\le m<2000\) to the \(1716\) off-line pairs. Among these \(3714\) rows, 504 have \(\Delta<16\cdot10^{15}<\e^{37.38}\). On each of the remaining \(3\,210\) rows, \file{weight2.py} recomputed the root and log intervals and tested the enlarged radius with numerator 21. The smallest floor of the ratio to this radius is 776. For the long line \(\Delta>4m^6\) and the lemma \(h=1\) allows the original \(1.01/\Delta\) threshold on both ranges. This proves the exclusion of 121 and 211.
\startchapter{three}{Weight three}{The placements 131 and 311}
\head{The original order and the necessary equations}
Write \(U(S)\) for the logs of the three absolute normalized factors. Label the four marks \(A,B,C,E\), with mates \(B',C',E'\) at parameters \(T_1,T_2,T_3\). Thus
\[
\begin{aligned}
 \gamma=U(A)&=(-2a,a+p,a-p),& U(B)&=(-2b,b+p_b,b-p_b),\\
 U(C)&=(c-p_c,-2c,c+p_c),& U(E)&=(d+p_d,d-p_d,-2d).
\end{aligned}
\]
Here \(|p_t|=\operatorname{arsinh}(\e^{-3t}/2)\), \(a>(\log2)/6>.1155\), \(|p|<.347\). Use \(X=B/A,Y=C/A,Z=E/A\) for norm-one units or their log differences from \(\gamma\). In either case \(M^3NO=1\), where \(M=Y\) in 131 and \(M=X\) in 311. The other two units are \(N,O\). Let \(k_0\) be the absolute column determinant of the powered mark against \(A\), and \(r=\rho+\log k_0\).

\head{Marking before all height arguments}
The original determinant estimates have errors below \(5\cdot10^{-6}\) in the logarithms. In 131 use \(c=r-a-p\) to this error, and in 311 use \(b=r+2a\). The log relations give respectively
\[
 b=3r+2a-4p/3,\qquad (c+d)/2=3r+a
 \quad\text{to within } .001 .
\]
In the second case apply the pair bound to \emph{both} starts. Thus \(3\log k_0\) is below \(1.737-2(.1155)+4(.347)/3\) or \(1.737-.1155\), respectively. Both are below \(3\log2\), giving \(k_0=1\). The monic generator \(M\) is an integral translate of the original generator up to sign. All partners are preserved and \(r=\rho\).

\head{Trace identities, with no inversion modulo a prime}
Write \(f(t)=t^3-Pt^2+Qt-1\) for the polynomial of \(M\). Put \(N=uM+v,\ O=wM+z\), and \(G=Q^2-P\). The slopes are nonzero. Polynomial division gives
\[
 t^3(ut+v)(wt+z)-1=f(t)(1+Qt+Gt^2).
\]
In particular \(uw=G\), \(uz+wv=Q-PG\), \(vz=1-PQ+QG\). Evaluating at the two affine roots and using the norms gives
\[
 u^3+w^3=G(P^2-2Q)+PQ=J,\qquad
 (uz-wv)^2=G^2(P^2-4Q)+2PQG+Q^2-4G=\mathcal H .
\]
The rational cubes satisfy the monic quadratic with sum \(J\) and product \(G^3\), giving integral slopes. The rational intercepts are algebraic integers. Every modular projection must retain zero residues of the slopes. At \(P=0\) the intercepts must be restored separately.

\casehead{The signed region for 131}
\head{The middle box}
By the pair bound and \(b=3r+2a-4p/3\) within .001,
\(2a-4p/3<1.737\). Since \(2(.895)-2\e^{-3(.895)}/3>1.737\), we have \(a<.895\). Write \(y=a+p\). Monotonicity gives \(y<.930\). The middle term of \(\operatorname{Tr}(Y^{-1})\) has magnitude \(\e^{2c+y}\). Each other term relative to it is at most \(\e^{-3c+2}\), by the displayed coordinates above. As \(c>r-2.002\), this yields
\[
 |Q|>(1-.00005)\e^{2r-.930-.00001}>100000 .
\]
For \(r\le8.08\), \(0<P^2-3Q=H_F(A)<56\e^{2r}\). For a root \(x\) of modulus at most one and other roots \(v_1,v_2\),
\[
 4(P^2-3Q)=(P-3x)^2+3(v_1-v_2)^2 .
\]
Thus \(|P|\le50000,\ |Q|\le900000000\). Both signs and all nonzero \(P\) in this box were covered by two fresh runs.

\head{The R1 strip}
For \(8.08\le r\le15.1\) use \(\sigma=\operatorname{sign}p,\ q=|Q|,\ t=|P|\) and \(\epsilon=10^{-5}\). Since \(a+c>r-.695\), the secondary term of the mixed determinant relative to \(\e^r\) is below \(2\cdot10^{-10}\) and \(|p_c|<5\cdot10^{-8}\). Hence \(|c-r+y|<10^{-7}\). Exact elimination gives
\[
\begin{aligned}
 b&=5a+3c+5p/3-p_b/3-p_c+2p_d/3,\\
 d&=3c+10p/3-2p_b/3+p_c+p_d/3 .
\end{aligned}
\]
Since \(b>8,\ d>13\), both \(b=3r+2a-4p/3\) and \(d=3r-3a+p/3\) hold to \(\epsilon\). Put \(\theta(x)=\operatorname{arsinh}(\e^{-3x}/2)\). For \(x>(\log2)/6\) we have \(|\theta'(x)|=3\tanh\theta(x)<1\), so \(2x-4\sigma\theta(x)/3\) and \(x+\sigma\theta(x)\) increase. By \xref{pair}, \(2a-4p/3<1.73601\). Since \(\theta(.8911)<.03450520\) and \(\theta(.8414)>.04005048\), this gives
\[
\begin{array}{lll}
 \sigma=1 & a<.8911,& y<.92560520,\\
 \sigma=-1 & a<.8414,& y<.80134952.
\end{array}
\]
At \(x=(\log2)/6\) we have \(\theta(x)=(\log2)/2\), hence \(\e^{3y}\ge4\) or \(1/2\), respectively.

At \(A\) the sign of coordinate two is \(\sigma\), since the least factor is negative and the largest is positive. At \(C\) coordinate two is negative. Thus \(Q=-\sigma q\). The reciprocal estimate now gives \(|\log q-2r+y|<\epsilon,\ q>4000000\). Summing the absolute conjugates gives \(t<6\e^r<16\sqrt q\). This avoids subtracting two nearly equal large numbers in the trace.

\casehead{The R1 cover, trace zero and finite 311}
\head{A domain check independent of the staircase construction}
Unimodularity gives \(\e^{6r}=t^2q^2+4\sigma q^3-4P^3+18PQ-27\). The last three terms together divided by \(q^3\) have modulus below \(\epsilon\). Therefore
\[
 \e^{3y-3\epsilon}-4\sigma-\epsilon<t^2/q<\e^{3y+3\epsilon}-4\sigma+\epsilon,
 \qquad t^2\le g(q)=\e^{90.6}/q^2+(-4\sigma+\epsilon)q .
\]
For negative and positive \(Q\), respectively, the bounds on \(y\) give \(t^2/q<12.068266<12.068773\) and \(4.49<t^2/q<15.068237<15.069516\). Take \(R=12.068773,15.069516\) and \(H_1=4,1/2\) in that order. Since \(\e^{3y}\ge H_1\), we have \(q^3<\exp(90.6+3\epsilon)/H_1\), giving ceilings \(8222635381428,16445270762856\). The script \file{arithmetic/checks/Weight3/trace/trace_join.py} used the exponential series through degree 400 with tail bounded by twice the next term. After trace \(t_0\), for the next ceiling \(u\), it checked \(g<(t_0+1)^2\) at \(u+1\) and the global ceiling whenever this interval was nonempty. Convexity excludes the whole interval. For the first omitted trace \(t_*\) and all later ones the same test starts at \(\lceil t_*^2/R\rceil\). With slightly larger \(q\) ceilings, \file{inputs/Weight3/trace/check_R1.py} split at the first integer with \(Rq\ge g(q)\), using the ratio bound to the left and convexity to the right. It gave
\begin{center}\small
\begin{tabular}{@{}lrrr@{}}
\toprule
Sign of \(Q\)&Transitions&Trace ceiling&Table reaches\\\midrule
Negative&775&7,900,984&7,903,994\\
Positive&147&9,394,528&9,397,825\\\bottomrule
\end{tabular}
\end{center}

\head{The missing line if only nonzero traces are searched}
At \(P=0\), positivity gives \(q=-Q>0\) and the equal cubes force \(u=w=q\). Comparing coefficients restores \(v+z=-1,\ vz=1-q^3\), so \(t_0=-z\) satisfies \(t_0^2-t_0+1=q^3\). Here \(100000<q<2^{50}\). In the Eisenstein ring the conjugate factors are coprime, since the only possible common prime would give norm valuation one at 3. Units, interchange and sign reduce the problem to \(x^3-3xy^2+y^3=1\), \(x^2-xy+y^2=q\). The included 69 rational brackets cover \(|y|<2^{26}\), with the small denominators checked directly. Only norms 1 and 7 survive. The reduction is given in the next section.

\head{311 needs only the positive-\(Q\) search}
Let \(s=b-a>r+.1155-.000005>5/2\). With \(\eta=p_b-p\), \(|\eta|<.348\), and a common sign \(\xi=\pm1\) on the other two ratios,
\[
 P=\e^{-2s}+2\xi\e^s\cosh\eta,\qquad Q=\e^{2s}+2\xi\e^{-s}\cosh\eta .
\]
Thus \(1<|P|<2.125\e^s,\ Q>.22P^2\). Also \(P^2-4Q\ge-4\e^{-s}\cosh\eta>-1\), hence \(4Q\le P^2\) by integrality. For \(s<15.75\) the entire region is inside \(1\le |P|<15000000,\ \lceil11P^2/50\rceil\le Q\le\lfloor P^2/4\rfloor\). The sole retained pair \((2,1)\) has discriminant \(-23\).

\casehead{One integer and the upper 311 proof}
\head{Isolation in the actual unit lattice}
Put \(t_i=b,c,d\), let \(S_i\) be their marks and \(v_i=U(S'_i)-U(S_i)\). Write brackets for determinants in the first two log coordinates. Take \(V\) to be the full norm-one log lattice area of the original order. Then
\[
 I=V^{-2}\sum_{\rm cyc}[v_j,v_k][v_i,U(S_i)]\in\Z .
\]
Indeed \(\sum_{\rm cyc}[v_j,v_k]v_i=0\), so one may subtract \(\gamma\) from the second argument of the last bracket. Each bracket is now a multiple of \(V\).

Suppose each start exceeds 13, the least is separated by more than 20, and \(\ell_i=T_i-t_i>20,\ \ell_i>.48T_i\). The last two inequalities follow in both applications from the same-type gap \(T_i>2t_i+r-.000085\). For cyclic shifts of \(R=(-2,1,1)\), \(W=(0,1,-1)\), the exact formulas are
\[
 v_i=\ell_iR_i+(p_{T_i}-p_{t_i})W_i,\qquad
 [v_i,U(S_i)]=-2(T_i p_{t_i}-t_i p_{T_i}).
\]
The first bracket divided by \(\ell_j\ell_k\) differs from 3 by less than \(10^{-10}\), since the perturbation in each normalized chord is below \(\e^{-39}/20\). The modulus of the second bracket divided by \(T_i\e^{-3t_i}\) differs from one by less than \(10^{-10}\), using \(x-x^3/6\le\operatorname{arsinh}x\le x\) and the gap. The leading term dominates the others even after the factor \(.48^2\) is lost. Each competitor loses at least \(\e^{-60}\). Consequently
\[
       1\le |I|<3.001\, T_1T_2T_3\,\e^{-3\min t_i}/V^2 . \tag{1}
\]

\head{311 above the finite search}
Let \(s\ge15.75\). The log relation gives
\[
 c=3s-2a-5p/3+p_b+p_c/3-2p_d/3,\quad
 d=3s-2a+5p/3-p_b+2p_c/3-p_d/3 .
\]
The pair bound on the two long starts gives \(a<1.737\), whence \(14<r<s\) and \(c,d>b+23\). Expansion gives
\(
 [X,Y]=9s^2-6as-5p^2/3
\)
to within \(.001s\). Thus \(V\le[X,Y]<9s^2\). The spread-ball bound gives \(rV>r(3r-.694)^2/4>5000\). The uniform height theorem supplies \(T_i<25000rV\). By (1)
\[
 |I|<3.001(25000)^3\,9s^5\e^{-3(s+.1155)}<.873 .
\]
The bound decreases for \(s\ge15.75\). This contradiction requires no claim that \(X,Y\) generate the entire group in 311.

\casehead{131 needs an index argument}
Take \(r\ge15.1\). The geometric estimates of the signed region calculation apply on this half-line as well. In particular \(-.347<y<.926,\ c=r-y\) within \(10^{-5}\). Hence \(c>14\) and \(b,d>c+20\).

\head{The index of the two units}
Extend \(Y\) to a basis \(Y,L\) of the original lattice. If the index of \(Y,X\) is \(h>1\), choose the sign and translate of \(L\) so that \(X=-jY+hL,\ 0<j<h\). Primitivity of \(X,Z=-3Y-X\) implies
\(\gcd(j,h)=\gcd(3-j,h)=1\).
Thus \(h\) is odd and at least three. Consider
\[
 \gamma+(X+jY)/h=(1-(1+j)/h)\gamma+U(B)/h+jU(C)/h.
\]
It is unmarked since its \(X\)-coefficient is \(1/h\), whereas the marks have coefficients \(0,1,0,-1\). Its largest coordinate is below
\((3.30+2\cdot1.10)r/3+.00001<1.84r\), using \(c<1.10r\) and \(a+|p|<2.002\). One coordinate is nonpositive. Thus the normalized exponential sum is below \(2\e^{-.16r}+\e^{-2r}<1\), contradicting the original forbidden-point test. All partners have parameter above \(2r\) by the original gap. This proves \(V=[X,Y]\).

\head{Verification of the 131 row}
The exact bracket is
\[
 3(b-a)c+(2b+c)p+(b-a-p+p_b)p_c-(c+2a)p_b .
\]
Substitution gives \(9r^2-6ry-3a^2+4ap+p^2/3\) to within \(.001r\). The constant term is \(-3(a-2p/3)^2+5p^2/3\). Hence
\[
 8r^2<V<9r^2-6ry+.02r<10r^2 .
\]
This yields \(H=rV>27500(r/15.1)^3\). The spread sum is at most \(3(b+c+a)+4|p|+.001<16r\). Each start is between \(r-2.102\) and \(3.30r\). The preliminary length bound \(\min(6r,2(3r-.694)/\sqrt{1+1/36^2})\) exceeds 83.

Under a contradiction to \(T_i<6810H\), the uniform height theorem bounds \(\tau=\log(T_i/(6810H))\) by \(\log(25000/6810)<1.31\). Also \(6810H>60000000\). The ordinary 131 row therefore applies, giving \(T_i<6810H\) for every mate. The rational rank and cost replays used the original \(.63991\) bound with slack above .001971. 

\head{131 with one chosen Pad\'e order}
Put \(B=6810,\ \epsilon=10^{-5}\). In (1) insert the three upper bounds on the mates. The result is
\[
 |I|<F(r,y)=3.001B^3r^4(9r-6y+.02)\e^{-3(r-y-\epsilon)} .
\]
This increases with \(y\) and decreases with \(r\) by logarithmic differentiation. Since \(F(15.4,.926)<.984\), only \(15.1\le r<15.4\) remains. Applying (1) with only \(T_2,T_3\) bounded gives
\[
 92000000<\frac{\e^{3(r-.926-\epsilon)}}{3.001(Br)^2}
       < T_1 < 10Br^3 <249000000 .
\]
Suppose \(s=b\ge3r+1\). Use \xref{pair}, (5)--(7) and its integrality argument, with \(\rho=r,\ s=b,\ T=T_1\). Only one order will be used. In particular, the neighbor has content at least \(D_i/(i+1)\). Write \(\eta=.0004,\ g=.738,\ M_0=729/4\). For each integer \(900000\le i\le2800000\), both forms in \xref{pair} have contents exceeding \(\e^{gi}\), as shown below. If the balanced form vanishes, divide its neighbor by the neighbor's content. The upper bound for the proportionality constant in (5) of \xref{pair} is divided by that content, while the lower bound uses the original balanced form. Thus (6) gives
\[
  \e^{3i(s-3r-\eta)}\le M_0^i\e^{-3gi},
\]
impossible because \(3-3\eta+3g-\log M_0>.0074\).

For the nonzero balanced form divide by its own content. Using \(A_i\le4^i,\ B_i\le(27/4)^i\), inequality (7) of \xref{pair} excludes the open interval
\[
 \left(Li+(s-r+\log2)/2,\quad Ui+2s+r-\log2\right),
\]
where
\[
 L=(3s+3r+\eta+\log4-g)/2,\quad
 U=3s-3r-\eta-\log(27/4)+g .
\]
Here \(92<L<96\) and \(U-L\ge(3-3\eta-\log M_0+3g)/2>.003\). Choose
\[
 \boxed{\quad i=\lfloor T_1/L\rfloor-1.\quad}
\]
The stated bounds give \(900000\le i\le2800000\). Since \((s-r+\log2)/2<L\), the left endpoint is strictly below \(T_1\). Also \((U-L)i>2L\), so \(Ui>(i+2)L>T_1\). The excluded interval contains \(T_1\), a contradiction.

Thus \(b<3r+1\). If \(a\ge.562\), then \(b-3r\ge 2a-2\e^{-3a}/3-\epsilon>1\), impossible. Hence \(y<.562+\e^{-3(.562)}/2<.655\) by monotonicity of \(a+\operatorname{arsinh}(\e^{-3a}/2)\). Finally \(F(15.1,.655)<.985\), contradicting (1).

\casehead{Content certificate and computational audit}
\head{Why both contents are large}
Let \(D_i\) be the product of primes \(\ell\ge5\) with \(3(i\bmod\ell)\ge2\ell\). In the low block of form \(e=0,1\) the absolute coefficients are
\[
 \binom{3i+1+e}{j}\binom{2i+e-j}{i+e},\qquad 0\le j\le i .
\]
Reversal gives the high block. Put \(v=i\bmod\ell\). In the case \(e=1,\ v=\ell-1\) charge \(\ell\) to \(i+1\). Otherwise absence of a carry in the first binomial implies
\(j\bmod\ell\le3v+1+e-2\ell\le2v+e-\ell\).
The second top residue is then \(2v+e-\ell-(j\bmod\ell)<v+e<\ell\), forcing a carry. Thus \(D_i\mid G_i\) and \(D_i\mid(i+1)H_i\) for the balanced and neighboring contents.

The program \file{prime_window.py} gives each prime the weight \(\lfloor\log_2(\ell^{128})\rfloor\) by integer bit length. It adds these weights on the exact allowed residue intervals and takes the minimum ratio by cross multiplication. With \(\log 2>.693147180559\) from the positive atanh series,
\[
 \frac{\log D_i}{i}\ge
 \frac{151471262(.693147180559)}{128\cdot1109987}>.73897 .
\]
The possible loss \(\log(i+1)/i<.00002\) is harmless. This proves the bound in the preceding argument. 

The proofs of the upper inequalities are independent of the trace computations. We now supply the missing zero-trace argument and the details of what the finite congruence tests certify.
\startchapter{trace}{Trace computations}{The zero trace and modular exclusions}
\head{Proposition}

Suppose a marked relation \(M^3NO=1\) as in the preceding section gives the two positive integral slopes \(u,w\) and signed coefficient \(q=-Q\), with \(P=0\), \(u>7\) and \(|q|\le 2^{50}\). Then the reconstruction identities are impossible. This includes the 131 range in this calculation.

\textbf{Proof.} The two symmetric identities give \(uw=q^2\), \(u^3+w^3=2q^3\). Positivity gives \(q>0\), and \((u^3-w^3)^2=0\). Hence \(u=w=q\). Set \(N=uM+v\) and \(t=(u^3-1)/v\). The constant term \(v\) is nonzero, since \(N=uM\) of norm one would give \(u=1\). The identities \(tv=u^3-1\) and \(wv=ut+Q\) give
\[
v=t-1,\qquad t^2-t+1=u^3.                              \tag{1}
\]

Alternatively, substitute \(P=0\), \(u=w=q\) in the polynomial identity for \(M\) and compare the coefficients of degree four and degree three to get \(v+s=-1\) and \(vs=1-q^3\). These give (1) with \(t=-s\) directly.

Write \(\omega^2+\omega+1=0\). The norm on \(\mathbb Z[\omega]\) is \(x^2-xy+y^2\). The ring is Euclidean, since rounding both coefficients of a quotient leaves a norm at most \(3/4\). A common prime divisor of \(t+\omega\) and \(t+\omega^2\) divides their difference of norm 3. This would require \(t=-1\bmod3\), for which the norm \(t^2-t+1\) has 3-adic valuation exactly one. That contradicts (1). Unique factorization therefore gives
\[
t+\omega=\epsilon(x+y\omega)^3,\qquad x^2-xy+y^2=u
\]
for a unit \(\epsilon\in\{\pm1,\pm\omega,\pm\omega^2\}\). Put
\[
A=x^3-3xy^2+y^3,\qquad B=3xy(x-y).
\]

Then \((x+y\omega)^3=A+B\omega\). The second coefficient after multiplication by the unit is \(\pm B,\pm(A-B)\) or \(\pm A\). The first is a multiple of 3 and cannot be 1. Since \(A-B=A(y,x)\), swapping \(x,y\) and negating both if necessary reduces the remaining cases to
\[
x^3-3xy^2+y^3=1,\qquad x^2-xy+y^2=u.                      \tag{2}
\]

Both transformations preserve the norm. As \(3y^2/4\le u\le2^{50}\), one has \(|y|<2^{26}\).

\head{A finite certificate with 69 rows}

Use \(f(z)=z^3-3z+1\). For \(|y|\ge2\), \(f(x/y)=1/y^3\) belongs to \([-1/8,1/8]\). The three disjoint intervals
\[
[-2,-7/4],\qquad[1/4,1/2],\qquad[7/5,8/5]
\]
each contain a root of \(f(z)=c\) for every such \(c\), by opposite endpoint signs with margins greater than \(1/8\). This gives all possible roots, and \(|f'|\ge9/4\) throughout the intervals. With \(\alpha\) the root of \(f=0\) in the same interval, the mean value theorem gives
\[
|x-y\alpha|\le\frac{4}{9|y|^2}.             \tag{3}
\]

For \(N=2^j\), \(3\le j\le25\), and each of the three roots, zero\_trace.csv gives relatively prime integers \(a,b\) with \(1\le b\le4N\) and \(|b\alpha-a|<1/(4N)\). The verification substitutes \((4Na-1)/(4Nb)\) and \((4Na+1)/(4Nb)\) in \(f\), checks they lie in the indicated interval, and verifies opposite signs. Thus there is no reliance on the method used to find \(a,b\).

For \(N\le |y|<2N\), (3) implies
\[
|bx-ay| < \frac{4b}{9N^2}+\frac{2N}{4N}
                    \le\frac{16}{9N}+\frac12 <1 .
\]

This integer is zero. Since (2) forces \(\gcd(x,y)=1\), the verifier tested only \(\pm(a,b)\) in the indicated denominator range. For \(|y|\le7\) it tested all integers \(x\) with \(|x|\le15\). This bound follows from the three intervals when \(|y|\ge2\) and directly by (2) for \(0,\pm1\). The complete list obtained is
\[
(-3,-2),\ (-1,-1),\ (0,1),\ (1,0),\ (1,3),\ (2,-1).
\]

Their norms are 1 and 7. This contradicts \(u>7\) and proves the proposition.

\head{Necessary local conditions}
At each modulus \(d\) the sieve used the complete image of the two residues \(u,w\) under
\((u,w)\mapsto(uw,u^3+w^3)\). It retained a pair \(P,Q\) only if \((G,J)\) lay in this image and \(\mathcal H\) was a square modulo \(d\), including zero. No slope need be invertible. For a fixed trace the list modulo a divisor \(m\mid d\) consists of all residues with at least one lift. This projection can enlarge the search. It cannot lose a global integral solution.

\head{Traversal of an interval}
With pairwise coprime moduli \(m_i\), write \(L\le q\le U\) for an inclusive interval, \(W=U-L+1\). The middle search used signed \(Q\) directly. At a partial product \(M\) a possible offset \(x\) with \(0\le x<M\) has one lift for each residue \(s\) at the next modulus:
\[
 x+Mt,\qquad 0\le t<m,\qquad t\equiv(s-L-x)M^{-1}\pmod m .
\]
A lifted offset at least \(W\) can never reenter the interval. At any stage one may traverse the remaining progressions and test all unused conditions.

The larger searches used factors with product at least \(W\). One implementation writes residues as sums of CRT idempotents. Fixing a partial sum \(x\) leaves a circular interval of exactly \(W\) positions starting at \(L-x\) modulo the product. This implementation split the interval at the period when necessary and included both endpoints in the bucket test. The other implementation partitions the product as \(A B\). For \(x=(q-L)\bmod A<W\) this second implementation tested \(q=L+x+Aj\) with \(0\le j<\lceil(W-x)/A\rceil\le B\). The second list, in residues of \((q-L)A^{-1}\bmod B\), is searched from \(xA^{-1}\), wrapping if necessary. The code uses the common length \(\lceil W/A\rceil\le B\). As \(0\le x<A\), this adds at most one offset, removed by the final test \(q\le U\). Only the choice and ordering of the factors are heuristic.

The fast bucket test for \(q<2^{48}\), \(m\le241\) replaces \(2^{64}/m\) by its ceiling. In units of a top-byte bucket the error is below \(256q/2^{64}<1/m\), less than the smallest nonzero distance below the next bucket boundary. An exact boundary stays in its bucket. For the second traversal \(AB<2^{62}\) bounds the product with the inverse. The reciprocal rounded down for an odd residual modulus gives a quotient short by at most one. The independent table check compares the image with the identity \(u^3+w^3=(u+w)^3-3uw(u+w)\). It covers \(11\,218\,005\) entries across the six large-search tables and \(3\,259\,475\) more in the signed middle table.

\begin{center}\small
\begin{tabular}{@{}lrr@{}}\toprule
Region & Signed coefficient pairs per search & Admissible rows\\\midrule
Middle, \(P\ne0\) & \(179\,980\,000\,200\,000\) & 0\\
131, signed strip & \(151\,041\,422\,483\,981\,488\,882\) & 0\\
311, main blocks & \(67\,499\,993\,245\,693\,974\,840\) & 0\\
311, small block & \(4\,318\,925\,158\) & 0\\\bottomrule
\end{tabular}
\end{center}
The middle count is \(100000\cdot2(900000000-100000+1)\). For 131 the two signs of \(Q\) contribute 483 and 574 blocks per traversal. The two partitions for 311 use 750 and 1200 main blocks, respectively, and a small block each. Together these cover \(67\,499\,993\,250\,012\,899\,998\) pairs per traversal. The row \((2,1)\) in the small block fails positive discriminant. Counts are per domain and are never added across traversals. The block checks use exact integer counters, accumulated across blocks with arbitrary precision. These results and the preceding proposition complete both weight-three exclusions.
\startchapter{transfer}{The split order}{Placement 111 and integral transfer}
Assume \(XYZ=1\) and \(\rho\ge6.23\). We first locate the three integer positions in the marked polynomial. The formulas for the four original marks use only the original determinant identities. After proving transfer we shall reapply the gap, first-point and height estimates to the marked equation itself. We need no induction on the discriminant.

\head{1. The common coefficient and the right type}

With the monic generator \(\beta\) based at \(A\), write
\[
X=B/A,\quad Y=C/A,\quad Z=D_0/A,\qquad XYZ=1 .
\]

These are ratios of norm-one elements. Call the three affine polynomials \(x_i+y_i t\). No \(y_i\) is zero by distinctness. Their product minus one is \(\prod_i y_i\) times the monic polynomial of \(\beta\). Evaluation at \(-x_i/y_i\), using the norm of the corresponding element, gives \(y_i^3=\prod_j y_j\). Thus every \(y_i\) is the same integer \(q\). The other coefficients are distinct. Translating and possibly reflecting gives
\[
z(z-k)(z-N)=e,\quad e=\pm1,\quad N\ge 2k\ge2,\quad
 \{X,Y,Z\}=\{e(z-N),e(z-k),ez\}.
\]

Put \(M=N-k,\ P=kNM,\ m=k^2M\). The order generated by \(z\) has discriminant
\[
\Delta=q^6D=P^2-2e(N+k)(2N-k)(N-2k)-27,\qquad
                r=\tfrac16\log\Delta=\rho+\log|q|.
\]

Normalizing the opposite differences divides out the same \(|q|\) as the discriminant factor. In particular \(U(A)\) and the other log vectors are unchanged in the two orders.

For the parameters \(b,c,d\) of \(B,C,D_0\) and \(a\) of \(A\), (1) of the four-mark calculation at these equal absolute determinants gives
\[
b=r+2a,\quad c=r-a-p,\quad d=r-a+p
                    \qquad\text{to within }5\cdot10^{-6}.                 \tag{1}
\]

The calculation uses the bounds on \(b,c,d\) and applies unchanged to 111. Apply \xref{first} to the original triple \(A,B,B'\) before invoking any transfer. It gives \(.1155<a<2\), and the normalization just proved preserves \(a\). In particular \(|p|=\operatorname{arsinh}(\exp(-3a)/2)>.0012\). As \(c\le d\), one has \(p>0\). Consequently \(a+p<2.002,\ 3a+p<6.002\) by monotonicity and \(\e^{-6}/2<.002\). The original gap bound in \xref{first} shows that all three primed points are later than \(B\). Indeed for the other types \(2c+\rho-.000085>r+2a+.000005\), since \(2\rho-2(2.002)-.00010>4+.00001\). Thus every point earlier than \(B\) is among the four marks.

The three roots of the equation in \(z\) lie within .023 of \(0,k,N\) by the following estimate. For clarity it suffices here to note that \(N\ge48\) by the discriminant, that \(|\Delta-P^2|\le 4N^3+27<.09P^2\) from \(P\ge N(N-1)\), and hence that \(|\log P-3r|<.05\). In particular \(P>1.2\cdot10^{8}\), so \(N>750\) by \(P\le N^3/4\). At each integer parameter the sign of the cubic changes within .023, since at both endpoints the product of the other two distances exceeds \((1-.023)(N/2-.023)\). These intervals are disjoint.

At \(A\), the opposite gaps in increasing order are
\[
\exp(r-2a),\qquad \exp(r+a-p),\qquad \exp(r+a+p).
\]

For the strict first inequality use \(3a>p\), with equality possible only at the symmetric endpoint. Equal successive real gaps would put the middle conjugate at a rational mean, impossible by irreducibility. The largest gap is opposite the middle root, hence the second type is at \(k\). The shortest actual gap is at \(0,k\) if \(N>2k\) by the integral difference. At \(N=2k\) reflect if necessary to make that true, changing \(e\) if required. Thus the three types in order correspond to \(N,k,0\). Each ratio has its small conjugate at its own integer parameter. More explicitly, the corresponding coordinate at the start of type \(i\) has changed by \(-2s_i-U_i(A)\), with \(s_i=b,c,d\), so its exponential is below .1. At another integer the ratio has absolute value at least \(1-.023\). This identifies
\[
X=e(z-N),\qquad Y=e(z-k),\qquad Z=ez .        \tag{2}
\]

For \(N=2k\) put \(t=z-k\). The middle root of \(t^3-k^2t=e\) has sign opposite to \(e\), and the left gap minus the right gap equals three times this root. This fixes the reflection exactly.

\head{2. Simultaneous reduction of the units}
Let \(L\) have columns \(\log|X|,\log|Y|,\log|Z|\), where the absolute values are componentwise. The row and column sums vanish. Write \(\epsilon=.000007\). The corresponding pairs of off-diagonal entries lie within \(\epsilon\) of
\[
 L_{12},L_{21}\colon r+a-p,\qquad L_{13},L_{31}\colon r+a+p,\qquad
 L_{23},L_{32}\colon r-2a.
\]
For example \(L_{21}=b+p_b-a-p\). These estimates follow from (1) and the bound \(1.6\cdot10^{-6}\) on each offset. The entries in these pairs are positive.

For every sum-zero vector \(x\) there are integers \(t_1,t_2\) for which \(x-L(t_1,t_2,0)^t\) has largest coordinate at most \(R=r+\epsilon\). Indeed let \(y=R\mathbf1-x\) and maximize \(t_1+t_2\) subject to the first two entries of \(y'=y+L(t_1,t_2,0)^t\) being nonnegative. The leading block of \(L\) has negative diagonal, positive off-diagonal and positive determinant by strict row dominance. Its inverse is entrywise negative, giving upper bounds on both variables. Taking both variables sufficiently negative gives feasibility. At a maximum, increasing one coordinate at a time shows \(y'_j<-L_{jj}\) for \(j=1,2\). Increasing both gives \(y'_i<L_{i3}\) for at least one \(i\in\{1,2\}\). For the other index \(j\),
\[
 y'_1+y'_2<L_{i3}-L_{jj}=L_{i3}+L_{ji}+L_{j3}<3r+3\epsilon .
\]
Thus \(y'_3>0\), as claimed.

\head{3. Transfer and the basis}
Take a norm-one unit \(U\) in the original order with quadratic coefficient divisible by \(q\) in the basis \(1,\beta,\beta^2\). This includes every ratio \(S/A\) with \(S\) a solution, and all norm-one units of \(\Z[q\beta]\). Apply the preceding argument to \(x=\gamma+\log|U|\). Both \(X,Y\) and their inverses belong to the marked order, so their powers are scalar modulo \(q\Z[\beta]\). The reduced unit \(W=UX^{-t_1}Y^{-t_2}\) still has quadratic coefficient \(a_2\) divisible by \(q\). By the Vandermonde identity,
\[
 |a_2|\e^{2\rho}\le3\e^{r+\epsilon}<|q|\e^{2\rho}.
\]
Hence \(a_2=0\). The resulting solution has parameter at most \(R<b\). It must be a mark. Therefore \(U\in\langle X,Y\rangle\), since \(Z=(XY)^{-1}\).

All seven ratios are consequently integral in the new order. An element affine in \(\beta\) has zero quadratic coefficient also in \(z\), so all seven are represented in its integral plane. Conversely each marked solution is an original one by substitution. Moreover \(X,Y\) generate the whole marked norm-one group and are independent by positivity of the leading determinant.

Write \(V=[X,Y]\). The off-diagonal estimates give
\[
 |V-3(r^2-a^2)+p^2|<.0002r .
\]
Indeed diagonal errors are at most \(2\epsilon\), and the nominal entries are bounded by \(3r\). Using \(a<2\) and \(|p|<.347\), we have
\[
 3-\frac{12+.347^2}{r^2}-\frac{.0002}r < \frac{V}{r^2}<3.01.
\]
The left side increases with \(r\). At \(6.23\) it exceeds \(2.6876\) and at \(8.08\) it exceeds \(2.8143\). Thus \(V>2.68r^2\) throughout, and \(V>2.81r^2\) for \(r\ge8.08\).

\head{4. Integer distances}
The distances \(k,M=N-k,N\) differ by less than .046 from \(\e^{r-2a},\e^{r+a-p},\e^{r+a+p}\), respectively. Again using \(a<2\), for \(r\ge8.08\) we obtain \(k>\e^{8.08-4}-.046>59\) and \(P>\e^{24.24-.05}\). Then \(m^2=k^3PM/N\) gives \(m>4\cdot10^7\). Writing \(z_i=i+\delta_i\) at each integer position, the root equation and the .023 brackets give
\[
 |\delta_0|<1.01/(kN),\quad |\delta_k|<1.01/(kM),\quad
 |\delta_N|<1.01/(NM).
\]
It follows that each off-type log differs from its integer-distance log by at most \(1.02/m\), and each gap log by less than \(3/m\). In particular \(|\log P-3r|<9/m\). This holds for all \(r\ge8.08\).\par
\startchapter{below}{Small split parameters}{The split equation up to marked scale twelve}
\casehead{The first interval \(\boldsymbol{6.23\le r\le8.08}\)}
\head{1. Height in the marked equation}
In this section \(T\) is the parameter of the third point of the first type. All gaps are now taken in the marked equation of \xref{transfer}. For \(6.23\le r\le8.08\) use \(2\Lambda\) in that order. Its minimum spread exceeds \(2(3r-.694)>23.54\) and its area is \(4V\). Thus
\[
 T/V<25000\max(3700/V,4\max(8,r))<900000.
\]
We can retain the larger coefficient box originally used for the first interval. In this interval \(k>\e^{6.23-4}-.046>9\) and \(P>\e^{18.69-.05}>120000000\).

\head{2. Domain and small form}

Assume \(r\le8.08\). Because \(m^2=k^3PM/N\), \(m>200000\). Each root \(z_i=i+\delta_i\) at \(i=0,k,N\) has
\[
|\delta_i|\le 1.01/|ab|,\qquad a=i-i',\quad b=i-i'',
\]
where \(i',i''\) are the two other integer parameters. Indeed \((1-.023/9)^{-2}<1.01\). Hence the errors in off-diagonal logs and in gap logs are bounded by \(1.02/m,3/m\). This gives \(|\log P-3r|<9/m\) and \(\log(N/k)<6.002+6/m\) by comparing the largest and smallest opposite gaps in \xref{transfer} and using \(3a+p<6.002\). Using \(2k^3\le P\), the domain to be checked is
\[
\begin{split}
  &9\le k\le2600,\qquad 2k\le N\le\min(406k,25000),\\
  &120000000<P\le34000000000 .
 \end{split}                                                       \tag{1}
\]

All of these ranges are enlarged. The quantity \(kM>3400\) follows from \(m>200000\) and \(kM\ge m^{2/3}\).

The later solution has parameter \(T>2b+\rho-.000085>19\). We retain \(T/V\le8080000\), a weakening of the marked height estimate above.

Write the later solution as \(X^h Y^j\) relative to \(A\). Use the two exact differences
\[
A_0=\log[(k-\delta_0)(k+\delta_k)(M-\delta_k)],\qquad
 B_0=\log[(N-\delta_0)/(M-\delta_k)].
\]

These are the log differences of \(Y,X\) in coordinates 0 minus \(k\). We have
\[
|A_0-\log m|<3.1/m,\quad |B_0-\log(N/M)|<3.1/P,\quad
 12<A_0<3r+.01,\quad 1/407<B_0<.695 .
\]

The transverse difference at \(B\) has size below \(e^{-3b}<.501/P\) and that at the later point is below \(e^{-3T}<.001/P\). Thus \(|j A_0+(h-1)B_0|<1/P\). Neither integer is zero by distinctness and the lower bounds, and the signs are opposite. As in the common reduction, taking determinants of the chord from \(B\) to the later point with \(X,Y\) gives
\[
\begin{split}
  J=|j|&\le(T B_0+100/P)/V\le6000000,\qquad JN\le17000000k,\\
  H'=|h-1|&\le(T A_0+100/P)/V\le200000000,\qquad
                   |J A_0-H'B_0|<1/P.                             \end{split}\tag{2}
\]

Here \(V\ge V_0>2.24\rho^2\). For the first extra bound use \(B_0\le 2k/N+3.1/P\). The determinant errors are covered by the fact that the chord differs from \((T-b)(-2,1,1)\) by at most \(1/P\) in each coordinate and the log coordinates of the two units are below 30 in modulus. This step uses no numerical log lower bound.

\head{3. A single grid with root corrections}

\file{split.cpp} uses signed integer truncation toward zero and scale \(S=2^{76}\). It first built the table of natural logarithms of integers from 9 through 25000 by flooring terms at \(W=2^{115}\). It used \(\log9=4\operatorname{atanh}(1/2)\) through power 121 and increments \(2\operatorname{atanh}(1/(2n+1))\) through power 31. The tails are below one unit per series before the factor four at the seed. Nested integer divisions give the intended floors. The total working-grid error is below \(4\cdot62+25000\cdot17<2^{19}\); shifting by 39 therefore gives errors below 1.01 units of \(S\).

For \(i=0,k\) the program used the signed differences \(a,b\) above. It set \(c=\operatorname{trunc}(eS/(ab))\) and initialized \(x=0\). It performed five updates
\[
v=\operatorname{trunc}(x/a),\quad w=\operatorname{trunc}(x/b),\quad
 t=v+w+\operatorname{trunc}(vw/S),\qquad
            x\leftarrow c-\operatorname{trunc}\frac{ct}{S+t}.
\]

The exact map \(F(x)=eS/((a+x/S)(b+x/S))\) has \(S\delta_i\) as fixed point. On \(|x|\le2S/|ab|\) both relative changes are at most \(2/m\), and the derivative has modulus at most \(2/(m(1-2/m)^3)<3/200000\). The exact \(t\) before truncations would be \(x/a+x/b+x^2/(abS)\). The computed \(t\) differs by less than 4. The error in the update is less than 3 including truncation of \(c\) and the final division, since \(|c|<S/3400\) and \(|t|<S/60000\). These last bounds follow also by induction, as each update has modulus below \(1.01S/|ab|\) from the map bound and 3 units of error. Thus the position error after five updates is below
\[
(S/3400)(3/200000)^5+3/(1-3/200000)<4 .
\]

Each log correction is computed by truncating \(x\) divided by a signed distance. The input \(v\) to the log series consequently has error below 1.5 and \(|v|<S/180000\). The program summed the first five terms of \(\log(1+v/S)\) times \(S\) with the power recursion \(y\leftarrow-\operatorname{trunc}(yv/S)\), starting at \(y=v\). Relative to the exact series for this grid input, each power has absolute error less than two grid units and each division costs less than one. The tail costs less than one, and the input error costs less than two in the log. Thus 20 units cover each correction. It added the three corrections for \(A_0\) to \(2\log k+\log M\), and the two for \(B_0\) to \(\log N-\log M\). The resulting integers \(\widehat A,\widehat B\) have errors below 100 each.

The largest signed working products of grid quantities are bounded by \(S^2/(3400\cdot60000)\) for \(ct\) and \(S^2/180000^2\) for the powers. These bounds and \(11W\) fit signed 128 bits. The final product bound \(25S(200000000+6000000)\) fits as well. Pair counts and sums in the searched box fit signed 64 bits. The scalar checks are in \file{arithmetic/checks/Middle/split_bounds.py}.

\head{4. One direction and every signed multiple}

The program computed exact Euclidean remainders starting at \(\widehat A,\widehat B\) with stopping threshold
\[
E=\lfloor S/P\rfloor+100(200000000+6000000).
\]

Every putative exponent pair in (2) gives a residual at most \(E\). At each step the adjacent vectors form a unimodular pair with alternating signed residuals and increasing nonnegative second coordinates. If the next denominator exceeds the bound before this cut is attained, taking nonnegative multiples cannot use it, and opposite signs add the residual magnitudes, including a copy of the larger one. This rules out every admissible pair. The quotient is compared before updating the coefficient vector. For a first passing vector \((j,h)\), the determinant against any admissible pair has modulus at most \(2(200000000)E/\widehat A<1\), hence is zero. The vector is primitive. To make the early exit explicit, let adjacent absolute remainders be \(U>V>E\). A candidate cannot be a multiple of either column. Opposite signs in the combination add residuals, while two negative coefficients give a negative denominator. For positive coefficients \(d,f\), \(|dU-fV|\le E<V\) implies \(f\ge d\lfloor U/V\rfloor\). Hence the candidate denominator is at least that of the next column.

For each retained primitive vector the program tested both signs for every
\[
1\le d\le\min(\lfloor6000000/j\rfloor,\lfloor200000000/h\rfloor,
                                     \lfloor17000000k/(jN)\rfloor).
\]

Here \(j,h\) denote the positive entries of the primitive direction. Since the original exponent of \(X\) was shifted by one in (2), restoring it gives exactly \(X(Y^jX^{-h})^{\pm d}\). Every marked solution is affine in \(z\), so its coefficient of \(z^2\) in the integral basis \(1,z,z^2\) must vanish. Here we reduce modulo \(2^{64}\). Only the cubic-ring operations and the checksum in that block use unsigned wraparound. The rest of the program has no modular overflow assumption. The criterion requires only that the cubic is monic. Every coefficient is tested individually. The running checksum starts at zero and adds each quadratic residue after multiplying the preceding checksum by 1000003, in order \(1,\ldots,d_*,-1,\ldots,-d_*\). It is additional replay data. No zero test is inferred from a hash.

\file{split_check.py} uses exact square roots for the two row boundaries, and its \file{--full} mode replays every direction and every signed exponent over Python integers. It uses descending polynomial division for the residue and reads powers in the reverse binary order from the C++ test. The full log gives 104,531 directions and 2,682,112 signed exponents, all rejected. The source files are \file{inputs/Middle/split.cpp} and \file{inputs/Middle/split_check.py}.

Across the \(2592\) rows in the first interval there are \(2562\) nonempty rows and \(11\,506\,877\) unsigned pairs. At the two signs the numbers of primitive directions are \(51\,970\) and \(52\,561\), giving \(2\,682\,112\) tests of signed multiples. Every quadratic coefficient tested is nonzero modulo \(2^{64}\).

\casehead{The second interval \(\boldsymbol{8.08\le r\le12}\)}

\head{1. Domain and cap}

Continue the notation there. The integral pair for any putative example satisfies
\[
\begin{split}
 &48\le k\le130000,\quad 2k\le N\le\min(550k,1350000),\\
 &33\,000\,000\,000<P=kN(N-k)\le4\,312\,000\,000\,000\,000,\qquad
                  m=k^2(N-k)>42\,000\,000 .
\end{split}\tag{1}
\]

Indeed \(|\log P-3r|<9/m\) first gives \(P>33\,000\,000\,000\), and \(m^2=k^3PM/N\) with \(k\ge60\) improves the lower bound on \(m\). The remaining inequalities follow from \(2k^3\le P,\ N<\e^{r+2.002}+.046\) and \(N/k<550\). Use the full lattice in \xref{height}. The gap \(T>2b+r-.000085\) here is in the marked equation. It and the height bound give
\[
 \begin{gathered}T>2b+r-.000085>3r+4(.1155)-.000095>24.70,\\
 T<25000\max(3700,3.01\cdot12^3)<131000000 .\end{gathered}\tag{2}
\]
In particular \(T/V<25000\max(3700/(2.81r^2),r)<504212\).

\head{2. Reduction to two integers}

Use \(M=N-k\) for the integer gap and \(z_i=i+\delta_i\) for the three real roots. Write the later solution relative to \(A\) as \(X^hY^j\). Set \(H_1=h-1\) and put
\[
\begin{gathered}A_0=\log[(k-\delta_0)(k+\delta_k)(M-\delta_k)],\quad
 B_0=\log[(N-\delta_0)/(M-\delta_k)],\\
 D_0=B_0+\log[(M+\delta_N-\delta_k)/(N+\delta_N-\delta_0)].\end{gathered}
\]

In the two coordinates at \(0,k\) these are the differences of the logs of \(Y,X\), and of the normalized factors of \(B\), respectively. The signs are those of \(0\) minus \(k\), so
\[
|j A_0+H_1 B_0+D_0|\le \exp(-3T),\qquad
         |D_0|\le \exp(-3b)<.501/P .                                \tag{3}
\]

Indeed \(\log P-3b<-6a+.00004\). For \(A_0\) the three logarithmic corrections are each bounded by \(1.02/m\) by \xref{transfer}. For \(B_0\), the relative displacements in the two factors cost in total at most \(1.02(M/N+N/M)/P\le2.55/P\) in logarithms. Indeed \(N\ge2k\) gives \(1\le N/M\le2\), so \(M/N+N/M\le5/2\). Thus
\[
|A_0-\log m|<3.1/m,\quad |B_0-\log(N/M)|<3.1/P,\quad
 17<A_0<3r,\quad 1/551<B_0<.694.
\]

For the last lower bound use \(\log(N/M)\ge k/N\ge1/550\). For the upper bound on \(A_0\) use \(\log m=3r-3a-p\) to within \(9/m\).

The chord from \(B\) to the later point differs componentwise from \((T-b)(-2,1,1)\) by less than \(1/P\). Taking determinants with the basis elements gives
\[
|j|\le(T B_0+100/P)/V,\qquad |H_1|\le(T A_0+100/P)/V.
\]

The error allowance follows since the two coordinates of each vector have modulus below 30. Neither exponent can vanish by (3) and distinctness, and the signs must be opposite. With \(J=|j|,\ H'=|H_1|\) the necessary bounds are
\[
\boxed{1\le J\le530000,\quad 1\le H'\le18000000,\quad
        JN\le1500000k,\quad |JA_0-H'B_0|<1/P.}                     \tag{4}
\]

For the first and third bounds use \(T/V<730000\), \(B_0<.694\) and \(B_0\le2k/N+3.1/P\). For the second keep the dependence on \(r\), using \(3(131000000)/(2.75r)+1<18000000\). Finally \(P\exp(-3T)<.001\).

\head{3. Direct fixed-point calculation}
For reproducibility we describe the version that uses the roots directly. Put \(x=\delta_0/k,\ y=-\delta_k/k,\ l=k/N,\ u=k/M\). Then
\[
\begin{aligned}
 x(1-x)(1-lx)&=e/(k^2N),& y(1-y)(1+uy)&=e/m,\\
 A_0&=\log m+\log(1-x)+\log(1-y)+\log(1+uy),\\
 B_0&=\log(N/M)+\log(1-lx)-\log(1+uy).
\end{aligned}
\]
The program \file{scan.cpp} used scale \(2^{120}\) for the ordinary logarithms. At composite indices it added the entries of two factors. For primes it added \(2\operatorname{atanh}(1/(2n-1))\) to the preceding entry, using downward odd powers and downward division. The tail after the last nonzero scaled power costs less than two units. Accumulating two units per summand and two for the tail gives less than 4096 by the sieve check. After shifting by 36 the two combinations have errors below two units at \(S=2^{84}\).

For each small root the program computed an approximation to the solution of \(q(1-q)(1-cq)=t\) with \(|c|\le1,\ |t|\le1/m\). It started at the truncation of \(t\) and iterated twice
\[
 q\longleftarrow t+q(q+cq-q(cq)).
\]
The program truncated fixed-point products toward zero. On \(|q|\le1.01/m\) the derivative is bounded by \(5/m\). The initial error in grid units is at most \(1+3S/m^2\) by substitution. Each iterate adds less than three units beyond the propagated error. Both stay in the indicated interval, and after two steps the error is below four units, below five for \(cq\). It approximated \(\log(1-v)\) by \(-v-v^2/2-v^3/3\). The tail costs less than one unit, the input below six and truncation below four. Thus 64 units per combined word suffice. A shift to 58 fractional bits gives error below two units. The scaled root corrections are smaller than \(2^{59}\), the other factor in each update below \(2^{61}\), and the products fit signed 128 bits.

\head{4. Two Euclidean tests}
Set \(J_*=530000,\ H_*=18000000\). At scale \(D_*=2^{58}\) or \(2^{84}\), let \(a_*,b_*\) be the two integer logs, and use
\[
 E=\lfloor23D_*/P\rfloor+\epsilon(J_*+H_*)+1,\quad\epsilon=2,\ 64
\]
respectively. The enlarged radius \(23/P\) covers (4). The 58-bit test used the first Euclidean remainder at most \(c=2^{36}\). Its primitive column has second coefficient at most \(a_*/c\) by the determinant with the preceding column. Its determinant with any admissible pair is bounded by \(E/c+H_*c/a_*<.26\). Thus it is parallel to that pair and its own remainder must be at most \(E\). This includes a zero remainder.

At 84 bits the program sought the first remainder at most \(E\). The condition \(2H_*E<a_*\) is checked. Two admissible columns are therefore parallel. If the next denominator would exceed \(H_*\) before the cut, express a possible column as a combination of the adjacent columns whose remainders are \(U>V>E\) with opposite signs. Opposite nonzero coefficient signs would add residuals, and no single column can work. Both coefficients must be positive. But \(|dU-fV|\le E\) implies \(f\ge d\lfloor U/V\rfloor\), which already crosses the denominator cap. Hence the early exit is valid. The primitive column must satisfy all three integer restrictions itself.

\head{5. Return to the integral ring}
In \((\Z/(10^{18}+3)\Z)[z]/(z(z-k)(z-N)-e)\), the inverses of \(X,Y\) are \(z(z-k),z(z-N)\). For each retained primitive pair \(j,h>0\), the ring test examined
\[
 X(Y^j X^{-h})^{\pm d},\quad
 1\le d\le\min(J_*/j,H_*/h,1500000 k/(jN)).
\]
An affine element must have zero quadratic coefficient. The full search covered \(30\,238\,387\,070\) pairs at both signs and retained \(28\,912\) directions. Of these, \(1281\) had the direct scaled residual strictly below one. Every direction entered the ring test regardless of this diagnostic. All \(603\,860\) quadratic residues were nonzero. Thus the entire second interval is excluded. See \xref{verification} for the distinction between the original checker and the replay version.
\startchapter{main}{The split census}{The central split census}
We need \(12<r\le14.4\). In the estimates below we sometimes use the larger upper endpoint \(15\) for an exponent bound. The product interval itself stops at \(14.4\). For this section only, write \(m=N-k\) for the integer distance denoted by \(M\) in \xref{transfer}, and \(\Delta_i=z_i-i\) for a displacement. Let \(S\) be the third point on the type of \(A,B\). Its parameter \(T\) is \(>2b+r-.000085\). Since \(V>2.81r^2\), \(rV>3700\) and \xref{height} gives \(T<25000rV\). The first two points and the full unit basis have already been identified. We use the following section of the split census only on these transferred inputs.

\head{The product interval}
The inequalities for the root positions show
\[
 2981\le k\le1500000,\quad 2k\le N\le\min(405k,13400000),\quad
 4310\cdot10^{12}<P\le5774596166691580490 .
\]
Indeed \(k>\e^8-.046\), \(N<\e^{16.402}+.046\), \(2k^3\le P\), and
\(\log(N/k)\le3a+p+6/(k^2m)<6.002\). Here \(3a+p\) is increasing in \(a\). For the product first use \(P>\e^{36-.05}\) and \(k^2m\ge\sqrt{k^3P/2}\), so \(|\log P-3r|<10^{-11}\). Exponentiating at 36 and 43.2 proves the stated bounds. They overlap the preceding calculation at 12.

\smhead{The exponent window.}
Write \(S=X^hY^j\), \(g=h-1\). Then \((j,g)\ne(0,0)\). By Cramer's rule on \(U(S)-U(B)\),
\[
 |g|\le ((T-b)A_0+10000)/V,\qquad A_0=\log|Y_0/Y_k|<3r+.001 .
\]
Indeed \(A_0\) is the coefficient of the longitudinal parameter, and the transverse error is below \(2\cdot.347\cdot50\). The bound uses \(k^2m\le P\) and the root estimates. Thus \(T<25000rV\) gives \(|g|\le12\,800\,000\) for \(r\le13.01\) and \(|g|\le17\,000\,000\) through 15.
\head{A common approximation for both signs}
Set \(\alpha=2\log k+\log m,\ \beta=\log(N/m)\). The off-type logarithms for \(S\) give
\[
 \begin{aligned}
 A_0&=\log\big((k-\Delta_0)(k+\Delta_k)(m-\Delta_k)\big),\\
 B_0&=\log\big((N-\Delta_0)/(m-\Delta_k)\big),\\
 D_0&=B_0+\log\big((m+\Delta_N-\Delta_k)/(N+\Delta_N-\Delta_0)\big),\\
 0&<|j A_0+g B_0+D_0|\le\e^{-3T}.                              
 \end{aligned}\tag{2}
\]
Indeed the two unit ratios have logs \(A_0,B_0\) by the root equation at \(k\). The gap ratio contributes \(D_0-B_0\). Subtracting the mark changes \(h\) to \(g=h-1\). In particular \((j,g)\) is nonzero. We make no primitivity assumption on this pair.

\smhead{Bounds uniform in the sign.}
Use the product boxes at the end of this section. In both programs \(u=1/(k^2m)<2^{-40}\) since \((k^2m)^2=k^3Pm/N\ge k^3P/2\). For a root at \(i\) let \(a',b'\) be its signed integer distances to the other parameters, and put \(f=1/(a'^2b')\), \(f'=1/(a'b'^2)\). The two relative displacements \(x=\Delta_i/a',y=\Delta_i/b'\) satisfy
\[
 x(1+x)(1+y)=ef,\quad y(1+x)(1+y)=ef',\qquad |f|,|f'|\le u.
\]
Thus \(|x|,|y|\le1.03u\), and \(|\log(1+x)|\le1.01|f|\) by resubstitution. Consequently
\[
 |A_0-\alpha|\le\frac{1.01}{P}\left(\frac m k+\frac N k+\frac N m\right),\qquad
 |B_0-\beta|\le\frac{1.01}{P}\left(\frac mN+\frac Nm\right).
\]
The last parenthesis is at most 2.5. The expression for \(D_0\) is the difference of two logs of \(1+\Delta_N/(m-\Delta_k)\) and \(1+\Delta_N/(N-\Delta_0)\). Replacing the two fractions by \(e/(Nm^2)\) and \(e/(N^2m)\) and linearizing costs at most \(12u^2\) in total. Thus \(|D_0|<1/P\) since \(k^2/(Nm)\le1/2\) and \(Pu^2\le2/k^3\).

With \(Q\) the appropriate bound on \(|g|\), equation (2) gives
\[
 |j|\le \frac{1.01 Q k}{27m},\qquad |j|<.026Q .
\]
Use \(\alpha>27.01,\ \beta\le\min(\log 2,k/m)\), and \(P k/m=k^2N\). Multiplying the parenthesis for \(A_0\) by \(k/m\) gives at most 5. Therefore
\[
              \boxed{|j\alpha+g\beta|<3Q/P .}                     \tag{3}
\]
This uses \(1.01(2.5+1.01\cdot5/27)<3\), leaving room for \(D_0\) and the residual in (2).

\head{A certificate from approximate Euclidean steps}
Let \(S_0=2^{54}\) and let \(L(n)\) be an integer within .500001 of \(S_0\log n\). The first filter rounded \(2L(k)+L(m)\) and \(L(N)-L(m)\) separately to nearest binary64 integers \(A,B\). Their conversion errors are at most \(64,1\) respectively, using \(\alpha<46\) and \(\beta<.694\). Thus (3) gives
\[
    |jA+gB|\le E,\qquad
    E> (4+3S_0/P)Q .
\]
The additive coefficient 4 covers \((1+2\cdot.500001)+.026(64+3\cdot.500001)\). Write \(H_c\) for the stopping threshold.
\begin{center}
\begin{tabular}{@{}lrrrrr@{}}\toprule
Program&\(Q\)&\(H_c\)&\(E\)&\(A/S_0>\)&Ratio below\\\midrule
13&12,800,000&27,000,000,000&\(17Q\)&27&.832\\
15&17,000,000&28,000,000,000&\(5Q\)&30&.927\\\bottomrule
\end{tabular}
\end{center}
The last column bounds \(QH_c/A+15E/H_c\). Both values are strictly less than one.

\smhead{The first small remainder.}
The filter started with \(r_0=A,r_1=B\) and took fourteen steps \(r_{i+1}=|r_{i-1}-w_i r_i|\) with integral \(w_i\). Each adjacent pair is given by a unimodular transformation of \((A,B)\). Suppose the first entry \(c\le H_c\) is \(r_s\), with \(s\le15\). For \(c>0\) write \(r_i=p_iA+q_iB\) with signs incorporated into the row. Then
\[
 \left|\frac{q_i}{r_i}-\frac{q_{i-1}}{r_{i-1}}\right|
      =\frac A{r_i r_{i-1}},\qquad |q_s|\le 15 A/H_c .
\]
Indeed \(q_0=0\). There are at most fifteen terms, and each term after multiplication by \(c\) is at most \(A/H_c\), since all earlier entries exceed \(H_c\). Consequently
\[
 |g p_s-jq_s|A\le Qc+E|q_s|<A .
\]
The determinant vanishes. Since \((p_s,q_s)\) is primitive, every nonzero possible \((j,g)\) is an integer multiple of it, forcing \(c\le E\).

\smhead{Acceptance rule.}
If the divisor is at most \(H_c\) we put \(w_i=0\). A remainder at most \(E\) therefore remains present in the pair, since division of that small entry by the other, larger than \(H_c\), also gives rounded quotient zero. Zero itself is included. The code tests the final minimum. If it is at most \(H_c\), a first small entry occurred. Thus a final minimum in \((E,H_c]\) rigorously excludes both signs. All other outcomes go to the next test.

\clearpage
\head{Why the accelerated calculation is an integer recurrence}
The following argument assumes binary64 conversion and arithmetic with rounding to nearest on each active SIMD lane, correct masks and comparisons, and a single rounding for each fused multiply-add or multiply-subtract. The reciprocal instruction \file{VRCP14PD} is used only through its error bound. For positive normal input \(b\) the reciprocal estimate is \((1+\epsilon)/b\) with \(|\epsilon|<2^{-14}\).\footnote{Intel, \emph{Architecture Instruction Set Extensions Programming Reference}, 319433-024, entry \href{https://www.intel.com/content/dam/develop/external/us/en/documents/319433-024-697869.pdf\#page=1016}{VRCP14PD}. The proof uses only the error limit.} A masked reciprocal is zero on the inactive lanes. With \(a\) the current dividend, the program evaluates the nearest binary64 value of \(2^{52}+a(1+\epsilon)/b\) by a fused operation, then subtracts \(2^{52}\). Since the ratio is nonnegative and below \(2^{27}\), the resulting \(w\) is an integer. Thus
\[
       |a-wb|\le b/2+2^{-14}a .
\]
For the first active step this is at most \((.695/2+47\cdot2^{-14})S_0<2^{53}\). For all subsequent active steps the dividend is at most \(47S_0\) and the divisor at most \(.695S_0\), so the same conclusion holds. The initial \(B\) is above \(H_c\), since \(k\ge890,\ N<50\,000\,000\). All active remainder operations are fused and their exact results are representable integers. Inactive steps copy the dividend unchanged. The first-remainder proof thus applies even if the quotient differs from the nearest integer to \(a/b\). The archived build disabled fast math and implicit contraction. The code checks \file{fegetround()} on each worker. The return does not record the SIMD rounding bits separately.

\head{The two logarithm tables}
For each integer needed the program stored a higher-precision integer \(L_*(n)\) at scale \(F_*=2^{118}\). At the start of each block of 8192 entries, it used \(\log n=l\log2+2\operatorname{arctanh}((n-2^l)/(n+2^l))\) with \(l=\lfloor\log_2 n\rfloor\). Both series use arguments at most \(1/3\) and odd powers through 101, rounding every scaled term down. For the step to \(n+1\) it used \(2\operatorname{arctanh}(1/(2n+1))\) through power 11. Only zero integer terms may be skipped in that finite sum. The residual tails cost less than one per series, by
\[
             3F_*<3^{103},\qquad 3F_*<1781^{13}.
\]
The cumulative error is below \(32\cdot52+8192\cdot8<100000\) units. The initial sums use exact integer arithmetic. The archived run generated the anchors with Python integers and loaded each sum as two 64-bit words. The alternative build uses GMP. In the update the denominator power is multiplied by \((2n+1)^2\) only when the product is at most \(2F_*\). The low table \(L(n)\) is \(L_*(n)\) rounded after dropping 64 bits. Its error is therefore below \(.500001\) at scale \(S_0\).

\head{The two signed integer tests}
Use the same \(F_*\) and the variables \(x,y,f,f',u\) from the approximation above. The equations for the displacements give \(|x-ef|,|y-ef'|<3u^2\). Inserting these estimates into \(x=ef-x(x+y+xy)\) and expanding the logarithm gives
\[
 \left|\log(1+x)-ef+\tfrac32 f^2+ff'\right|<30u^3.
\]
Indeed replacing \(x(x+y)\) by \(f(f+f')\) costs at most \((3\cdot2.06+6)u^3\), the term \(x^2y\) costs at most \(1.03^3u^3\), and the remaining square and logarithm-tail errors cost less than \(5u^3\).

The four \(f\)'s for the two roots \(0,k\), paired by root, are
\[
   a=-1/(k^2N),\quad b=-1/(kN^2),\qquad c=-1/(k^2m),\quad d=1/(km^2).
\]
In \(A_0\) the corrections are those for \(a,c,d\). In \(B_0\) they are those for \(b\) minus those for \(d\). The program truncated the scaled fractions toward zero. Before multiplying in the quadratic term, it dropped 18 further low bits toward zero. This costs less than one scaled unit since \(6(2^{18}+1)u<1\). The quadratic numerator is bounded by \(5(2^{118-40-18})^2<2^{127}\), and the divisor is \(2^{83}\). Since \(30F_*u^3\le7.5\), each log correction has error below 12 scaled units including truncations.

Let \(A',B'\) denote the resulting integers for a chosen sign. Set
\[
 D_*=\left\lfloor\frac{F_*}{Nm^2}\right\rfloor-
       \left\lfloor\frac{F_*}{N^2m}\right\rfloor.
\]
The errors for \(A',B'\) are below 300036 each. That for \(eD_*\) as an approximation to \(F_*D_0\) is below \(12F_*u^2+2<2^{42}\). Equation (2), with an overall sign change of the integer pair when necessary, now gives
\[
       |jA'+gB'-D_*|\le E_*=2^{44},\qquad |g|,|j|\le Q .           \tag{4}
\]
Indeed \(2(300036)Q+2^{42}+F_*\e^{-99}<2^{44}\).

\smhead{A final single progression.}
The signed test used exact positive Euclidean remainders from \(A',B'\), stopping at the first \(b=|qB'-pA'|<\lfloor A'/(4Q)\rfloor\). Consecutive denominators start at \(0,1\). The usual determinant identity gives \(q\le4Q+2\), and \(\gcd(p,q)=1\). Since \(D_*<2^{68}\) and \(A'>27F_*\),
\[
 |jq+gp|A'\le Qb+q(D_*+E_*)<A'.
\]
The row is a nonzero integer multiple of \((-p,q)\). Since \(D_*\ge0\), replacing a negative signed multiplier by its magnitude in the residual \(|vb-D_*|\) can only decrease that residual. Hence (4) requires \(v\ge1,\ vq\le Q,\ |vb-D_*|\le E_*\) for an integer \(v\). For \(b=0\) the program tested \(D_*\le E_*\). Otherwise it sufficed to test the least possible \(v=\max(1,\lceil(D_*-E_*)/b\rceil)\). Failure excludes the sign.

\head{Product boxes and the count}
Use the following ranges for \(P/10^{12}\), open on the left and closed on the right. The right column gives the coefficient cap \(Q\) on \(|g|\).
\begin{center}
\begin{tabular}{@{}rrrrr@{}}\toprule
Left&Right&First \(k\)&Last \(k\)&\(Q\)\\\midrule
4300&86700&890&352000&12800000\\
86700&389000&2400&580000&17000000\\
389000&1740000&4000&955000&17000000\\
1740000&3683000&6600&1226000&17000000\\
3683000&7795000&8500&1574000&17000000\\\bottomrule
\end{tabular}
\end{center}
For the first row the upper endpoint implies \(r<13.01\). For a product bound \(W\), the final possible \(N\) at \(k\) is
\[
 n(k,W)=\left\lfloor\frac{k+\lfloor\sqrt{k^2+4\lfloor W/k\rfloor}\rfloor}{2}\right\rfloor .
\]
The coverage check intersected each row with the necessary product interval. For the resulting endpoints \(L,U\), the listed \(k_0,k_1\) satisfy \(405\cdot404(k_0-1)^3\le L,\ 2(k_1+1)^3>U\). For every allowed \(k\), it compared \(\max(2k,n(k,L)+1)\) through \(\min(405k,13400000,n(k,U))\) to the corresponding search interval without those extra restrictions. The search included every consecutive block of 4000 values of \(k\), clipped at its end, meeting this intersection. The \(1120\) blocks contain \(4\,495\,606\,965\,093\) pairs, including all \(3\,582\,168\,014\,147\) required pairs. The first test referred \(17\,877\,740\,858\) pairs to the signed tests. None remained unresolved.
\startchapter{signed}{Signed cancellation}{The signed determinant and concurrence}
It remains to treat \(r\ge14.4\) in the split placement. Return to \(M=N-k,\ m=k^2M\), with the order of conjugates \(N,k,0\). Let \(v_i\) be the chords to the mates, \(s_i=b,c,d\), and \(U_i=U(S_i)\) the vectors at the three starts. By the same cancellation of the common translation as in \xref{three},
\[
 I=V^{-2}\sum_{\rm cyc}[v_j,v_k][v_i,U_i]\in\Z.
\]
Here none of the individual leading terms is required to dominate. We prove instead that this integer vanishes, and then show that the resulting incidence is impossible.

The signs of the normalized factors at the identity are \((-,+,-)\). At \(e(z-N),e(z-k),ez\) their off-type signs in cyclic order are respectively \((-e,e),(e,-e),(-e,e)\). In each case the positive factor has the larger magnitude. Thus the signs of the offsets \(p_i\) are \((-e,e,-e)\). Write \(q_i\) for the offsets at the mates. Keep \(p>0\) for the offset at \(A\).

\begin{prop}
For placement 111 in the marked order, \(r\ge14.4\) implies \(I=0\). Equivalently, the three lines through the starts in the directions of the chords to their mates are concurrent.
\end{prop}

\smhead{The height input for \(\log\Delta\ge86.4\)}

Let \(r\ge14.4\). With \(M_0=N-k,\ m=k^2M_0,\ P=kNM_0\), the formula \(m^2=k^3P M_0/N\), \(k>\exp(r-4)-.046\) and \(\log P>3r-.05\) give \(m>10^{15}\). By \xref{transfer}, \(a<2\) and \(p>0\). Then the errors in \(r+2a,r-a-p,r-a+p\) are below \(10^{-9}\). The error in \(3(r^2-a^2)-p^2\) for \(V\) is below \(1000r/m\). The preceding lower bound for \(m\) makes this error less than \(10^{-9}\) and decreasing in its majorant. Hence \(2.90r^2<V<3r^2,\  \max s_i<1.36r,\ \exp(-3\min s_i)<10^{-15}\). This proves the inputs to the high split row without assuming it.

For the spread sum use \(\operatorname{spr}U(S)\le3s+|p_s|\) at each start and the triangle inequality on the two basis differences. A sharper estimate follows from their entries. At the nominal values the spreads of \(X,Y,\gamma\) are bounded by \(3r+3a+p,\ 3r-2p,\ 3a+p\), respectively, since \(3a>p>0\). The total is \(<10r\) with the stated errors. The shortest length exceeds 83 by \xref{plane}, and \(H=rV>8650(r/14.4)^3\). All three starts lie between \(r-2.102\) and \(3.30r\). Thus the last row of \xref{sharp} applies to every mate and gives \(T_i<6950rV\).\head{The signed determinant}

Put \(x=e^{-2p},\ y=e^{-3a-p}\), with exponentials interpreted in the usual way. We have \(x+y=1\) from the definition of \(p\). Up to the displayed errors in the initial parameters, the signed sum \(2\sum_i p_i\) equals
\[
e\exp(-3(r-a-p))(1-y^3-x^3)
       =3e\exp(-3r)
\]
since \(xy=\exp(-3(a+p))\). Here \(e=\pm1\) in front is the equation sign. In detail \(e^{-3s_i}<10^{-15}\), and \(0<e^{-3s_i}-2\theta(s_i)<e^{-9s_i}\) by integrating the derivative of the inverse hyperbolic sine. Each replacement of \(s_i\) by its main value costs at most \((\exp(3\cdot10^{-9})-1)\exp(-3r+7.803)\).

Write \(\ell_i=T_i-s_i>s_i\) and \(M_*=6950rV\). Direct expansion gives
\[
[v_j,v_k]=3\ell_j\ell_k(1+\gamma_i),\quad
 [v_i,U(S_i)]=-2\ell_i p_i-2s_i(p_i-q_i),\qquad
 |\gamma_i|<10^{-14}.
\]

For the last bound each transverse difference has modulus below \(10^{-15}\), all \(\ell_i>12\), and the cyclic direction determinants have modulus at most 3. The leading signed sum shares the same factor \(\prod_i\ell_i\le M_*^3\). Each correction costs at most \(s_i M_*^2(1+10^{-14})\,2\exp(-3r+7.803)\) inside the factor \(3/V^2\). With \(s_i<1.36r\), this proves
\[
\begin{aligned}
 \frac{|I|V^2}{3M_*^3}
 &\le e^{-3r}\left[3+2450\left(4\cdot10^{-8}
                          +\frac{8.3}{6950(2.90)r^2}\right)\right]\\
 &<3.01e^{-3r},\\
 |I|&< 3.01^2\cdot3\cdot6950^3 r^5 e^{-3r}
       < .978362 .
 \end{aligned}
\]

The last expression decreases on this range. Since \(I\in\Z\), we conclude \(I=0\).

In fact \(I=0\) is exactly the consistency condition for the three affine equations \([v_i,L]=[v_i,U_i]\). The first two have independent normals since \([v_1,v_2]\ne0\). Substituting their solution in the third gives \(V^2 I=0\) up to sign. The remaining task is to exclude this common point \(L\).

\casehead{Geometric consequences of concurrence}
In what follows all gaps are in the marked equation. In particular \(T_i>2s_i+r-.000085\). The geometric estimates in the next two local subsections use only lower bounds on \(r\). The finite interval \(14.4\le r\le70/3\) is used for the subsequent enumeration. Section~\ref{ch:high} treats the complementary half-line afresh.

\head{\protect\hypertarget{part.conc1}{}1. Statement and notation}

Take \(r\ge14.4\), with \(r\le70/3\) only for the finite list. In the gap inequality use \(\rho=r\) for the transferred equation.

The signed integer gaps are represented by
\[
z(z-k)(z-N)=e,\quad M=N-k,\quad N\ge2k,\quad
 X=e(z-N),\ Y=e(z-k),\ Z=ez,\qquad e=\pm1.
\]

As in \xref{transfer}, use logarithms at the embeddings associated to \(N,k,0\) in this order. Let \(r_i,\omega_i\) be cyclic shifts of \((-2,1,1),(0,1,-1)\). Write
\[
U_i=s_i r_i+p_i\omega_i,\qquad
 v_i=\ell_i r_i+(q_i-p_i)\omega_i,\qquad
 \ell_i=T_i-s_i,\qquad (s_1,s_2,s_3)=(b,c,d).
\]

Here \(q_i\) refers to a signed offset, not an integer gap. Use additive notation \(X,Y,Z\) for the logarithms only when operating on the log lattice. Its oriented area is \(V=[X,Y]>0\).

\head{\protect\hypertarget{part.conc2}{}2. From \(I=0\) to a short third chord}

The proof uses no interpolation determinant. The bounds on the unit logarithms in part 4 of \xref{transfer} persist on this interval, with \(k>895,\ m=k^2M>10^{12}\). Indeed \(k>\exp(r-4)-.046\) and \(m^2=k^3(kNM)M/N\) give the lower bounds at 12. The upper bounds on \(N,P\) for \(r\le15\) are not used. An off-type log differs from its integer-distance log by \(1.02/m\) at most, and a gap log by \(3/m\). Thus
\[
b=r+2a,\quad c=r-a-p,\quad d=r-a+p
       \quad\text{to error }5/m,\qquad
 |V-3(r^2-a^2)+p^2|<10^{-8}.
\]

For the determinant use the two-by-two expansion in part 3 of \xref{transfer} with entry magnitudes below 60 on the finite range. To see the first three estimates, average the two off-type logs at each marked solution. Replacing each off-type factor of its unit by the corresponding root gap costs below \(5/m\) in logs. The two opposite-gap logarithms at the identity have sum equal to minus the remaining one. In particular \(V>2.85r^2\), \(s_i>9.39\) and \(E=\exp(-3\min s_i)<6\cdot10^{-13}\).

Suppose \(I=0\). The three lines \(U_i+\mathbb R v_i\) concur since \([v_1,v_2]\ne0\), by expansion using \(\ell_i>9\) and the small transverse offsets. Their common point has the expressions
\[
L=U_i-w_i v_i=t_i r_i+h_i\omega_i,\quad
 t_i=s_i-w_i\ell_i,\qquad h_i=(1+w_i)p_i-w_iq_i.
\]

The zero coordinate sum gives \(\sum t_i=\sum h_i=0\), since \(L_i=-2t_i\) and \(h_i=t_{i+2}-t_{i+1}\). Thus \(\max |t_i|\le(2/3)\max |h_i|\). With \(t_*=\max|t_i|\) we have \(|w_i|\le1+t_*/9\), \(|p_i|,|q_i|\le E/2\), hence \(t_*<2E\). The ordinary gap now gives \(0<w_i<1\).

Set \(x=\exp(-2p),\ y=\exp(-3a-p)=1-x,\ \delta=-\log y\). Here \(p>0\), \(1/2<x<1\), \(.0004<y<1/2\) and \(\delta<7.801\). The sign triple of \(p_i\) is \((-e,e,-e)\) by the sign computation at the start of this section. With \(A_i=1+w_i\), divide \(\sum h_i=0\) by the middle leading offset. This gives
\[
|A_1 y^3-A_2+A_3 x^3|<10^{-9}.
\]

Indeed \(|b-c-\delta|,|d-c-2p|\le10/m\), each \(2|p_i|\) differs from \(\exp(-3s_i)\) by a relative error at most \(E^2\), and the later-to-initial ratio is at most \(2\exp(-3\ell_i)\). If \(x\le.75\), then \(2(x^3+y^3)\le7/8\), impossible. Now
\[
w_3 x^3\ge3xy-y^3-10^{-9},\qquad w_3>3y,
\]
because \(3xy-3x^3y-y^3=(3x^2+4x-1)y^2>2y^2\). In particular \(p<.144,\ a>.40,\ d<r\).

The integers \(P=[v_3,X-Z]/V,\ Q=-[v_3,Y-Z]/V\) are positive, since
\[
P V/\ell_3=3b+O(40E),\qquad QV/\ell_3=3c+O(40E)
\]
where the indicated quantities bound the absolute errors. For example subtract \(L\) from \(U_1\) in the first determinant. The error from \(L\) has size at most \(8E\) after division by \(\ell_3\), apart from a product of two transverse errors. The contribution of the transverse part of \(v_3\) is bounded by \(3b E/\ell_3<10E\), and the remaining one by \(3E\). The second computation uses \(c\) in place of \(b\).

In the basis \(X,Y\) with \(Z=-X-Y\) it follows directly that
\[
j=(P-Q)/3\in\mathbb Z_{>0},\qquad
              v_3=jX+(Q+2j)Z.                                    \tag{1}
\]

Indeed, writing \(v_3=A X+B Y\) in additive coordinates, the two raw brackets divided by \(V\) are \(A-2B\) and \(2A-B\). The minus sign in the definition of \(Q\) gives \(P=A-2B,\ Q=B-2A\). Thus \(j=A-B\) and \(Q+2j=-B\), as required. Since \(jV/\ell_3\) differs from \(\delta\) by less than \(10^{-9}\), one has
\[
3y<w_3<1.004\delta/(2.85r),\qquad y<.04,\quad p<.021 .
\]

Check the second inequality at \(y=.04,\ r=12\), noting that \(-\log y\) decreases. Also \((Q+2j)V/\ell_3\) differs from \(2b+c\) by less than \(10^{-9}\). Using \((2b+c)d=V+(2r+4a)p\) to error \(10^{-7}\) gives
\[
(Q+2j)y<.336,\qquad Q+2j\le840.
\]

Indeed use \(\ell_3=(d-t_3)/w_3\), \(V>2.85r^2\), and \((2r+10.4).021+10^{-6}<.008\cdot2.85r^2\) for \(r\ge12\).

\head{\protect\hypertarget{part.conc3}{}3. Covering every exponent ratio}

Put \(G=Q/j\). The estimates just proved give \(|G\delta-3c|<.00001\), since \(G\le840\). Thus the errors are below .00002 in both formulas
\[
3r=(G+1)\delta+2p,\qquad 3\log k=(G-1)\delta+4p .
\]

With \(3.2<\delta<7.801\) this implies \(3.60\le G\le22,\ j\le210\). Divide \(Q,j\) by their gcd, \textbf{retaining the possibility of every multiplier later}. Then
\[
\begin{split}
 L&=\max\left(3.2,\frac{35.95}{G+1},\log\frac{Q+2j}{.336}\right),\\
 H_0&=\min(7.802,70.001/(G+1)),\qquad L\le\delta\le H_0,\\
 (G-1)L-.001&\le3\log k\le(G-1)H_0+.09 .
 \end{split}
\]

\head{\protect\hypertarget{part.conc4}{}4. A purely integral necessary test}

Write \(H=Q-j,\ g=Q+j,\ a_*=Q+2j,\ b_*=Q+4j,\ t=3j/H,\ w=2j/H\). Thus \(t\le15/13,\ w\le10/13\). A real solution as above has \(N>24k\), since \(\log(k/N)\) differs from \(\log y\) by at most \(6/m\). On the third chord use the log difference at \(N\) minus \(k\). In (1) the two terms for \(X,Z\) are \(-\log N-2\log M,\log(N/k)\), with errors at most \(10/m,4/m\), respectively, by the off-type bounds and norm one. The whole difference is at most \(2e^{-3d}\le2.2/m\). For the last assertion use \(e^{-3d}\) approximated by \(M/(k^2N^2)\) with relative error less than .01 from the gap logarithms. Division by the gcd only decreases the bound. As \(a_*/H\le28/13,\ j/H\le5/13\), this proves
\[
|F(N,k)|<\frac{40}{k^2M},\qquad
  F(s,k)=\log(s/k)-t\log k-w\log(1-k/s).                       \tag{2}
\]

In particular with \(A=N^g,\ B=k^{a_*}M^{2j}\),
\[
|A-B| k^2M \le 80 H\min(A,B).                 \tag{3}
\]

Indeed \(HF(N,k)=\log(A/B)\), its modulus is below \(10^{-5}\) and \(\exp x-1\le2x\) there for \(x\ge0\).
\startchapter{curves}{Finite concurrence}{The finite curves up to log discriminant 140}
We use a real root to select a narrow interval of integers and a final power inequality to discard the remaining candidates. The first calculation below takes \(87\le\log\Delta\le140\). The interval \(86.4\le\log\Delta\le87\) uses the same reduction with changed endpoints and direct bisection.

\head{1. The reduced list}

Suppose the three later chords concur. Take \(14.5\le r=\log\Delta/6\le70/3\), \(a<2\) by \xref{first} in the original order. The normalization of \(a\) is unchanged by the transfer. With \(p>0,\ \delta=3a+p=-\log y\) use \hyperlink{part.conc1}{\S19, parts~1--3}. We obtain integers \(Q,j>0\) from the third direction. Divide by their gcd for the following estimates, writing the new integers with the same letters. Put \(G=Q/j\). In particular
\[
\begin{split}
  &3.2<\delta<6.002,\quad p<.021,\quad
                 (Q+2j)e^{-\delta}<.336,\\
  &|3r-(G+1)\delta-2p|<.00002,\qquad
  |3\log k-(G-1)\delta-4p|<.00002 .
 \end{split}                                                     \tag{1}
\]

The stronger upper limit follows from monotonicity of \(3a+\operatorname{arsinh}(e^{-3a}/2)\) and \(e^{-6}/2<.002\). It implies \(e^\delta<405\) and \(Q+2j\le136\). Also \((G+1)\delta>43.45\), \((G+1)\delta<70.001\), giving
\[
6.22\le G\le22,\quad 1\le j\le16,\quad k>35000.
\]

For the last inequality use \(k>e^{14.5-4}-.046\). The simultaneous necessary bounds are
\[
\begin{split}
 L&=\max(3.2,43.45/(G+1),\log((Q+2j)/.336)),\\
 U&=\min(6.002,70.001/(G+1)),\\
 L&\le\delta\le U,\qquad
    (G-1)L-.001<3\log k<(G-1)U+.09.
 \end{split}
\]

The program \file{plan.py} used a lower bound for the logarithm at \(L\). It enumerated every coprime pair in these ranges and checked both endpoints in \file{intervals.txt}. For the log series it removed powers of two and took the odd series for twice the inverse hyperbolic tangent through power 101, rounding both ways at \(2^{148}\), with tail at most three times the next power as the argument is at most \(1/3\). For \(w>0\) at the exponential limits it applied \(1+w/2^{64}\le e^{w/2^{64}}\le(1-w/2^{64})^{-1}\) and squared the bounds 64 times on that same outward grid. All final inequalities for the endpoints were also checked on the log side. Of 452 primitive pairs, 182 have disjoint bounds. The resulting 270 intervals have 11,865,431,517 integer positions with curve labels, including both endpoints.

\head{\protect\hypertarget{part.deriv}{}2. The fourth derivative}

Use \(m=Q-j,\ g=Q+j,\ A=Q+2j,\ t=3j/m,\ w=2j/m\). The geometric argument \hyperlink{part.conc4}{in \S19, part~4} gives \(N>24k\) and
\[
|F(N,k)|<40/(k^2(N-k)),\quad
 F(s,k)=\log(s/k)-t\log k-w\log(1-k/s).
\]

In particular the necessary integer test is
\[
\boxed{\quad |N^g-k^A(N-k)^{2j}|\,k^2(N-k)
         \le80m\min(N^g,k^A(N-k)^{2j}).\quad}                     \tag{2}
\]

This inequality must hold after dividing out the common multiplier since the logarithmic residual is divided by it. If no position meets it, no affine or multiplier restrictions are needed.

Let \(s(k)>20k\) solve \(F(s,k)=0\). For \(s>20k\), the derivative in \(\log s\) is \(1-wk/(s-k)>.95\) since \(w<.39\). For each interval \([a,b]\), the exact comparisons in \file{plan.py} have signs
\[
F(20a,a)<0,\qquad F(512(b+12288),b+12288)>0,\qquad
 F(2^{38},b+12288)>0 .
\]

The comparisons use the sign of \(s^g-k^A(s-k)^{2j}\). As a function of the ratio \(s/k\), the equation has an increasing left side and right side \(t\log k\), so the ratio increases with \(k\). Hence the unique smooth root on the enlarged interval satisfies \(20<s(k)/k<512,\ s(k)<2^{38}\). Applying the mean value theorem in \(\log s\) gives
\[
|N-s(k)|<64/k^2                                    \tag{3}
\]
using \(N/(N-k)<24/23\) and \(e^x-1<1.001x\) at the small positive bounds here.

Set \(D=k\,d/dk,\ q=k/s,\ c=1+w\). Log differentiation gives
\[
f=D\log s=1+\phi(q),\qquad
       \phi(q)=t(1-q)/(1-cq),\qquad Dq=-q\phi .
\]

Since \(0<q<1/20,\ 1-cq>.93,\ t<.58\), we have \(0<\phi<.625\), and the first three ordinary derivatives of \(\phi\) in \(q\) have absolute values less than \(.30,.80,4\) respectively, by differentiating the displayed rational function. Thus \(|Dq|<.032,\ |D^2q|<.021,\ |D^3q|<.015\) and each \(|D^i f|<.01,\ 1\le i\le3\). For example use the chain rule in the order \(Dq,Df,D^2q,D^2f,D^3q,D^3f\), differentiating \(Dq=-q\phi\) and using \(\phi'=tw/(1-cq)^2\). The exact margins are in plan.py.

Finally the identity \(k^4s^{(4)}=D(D-1)(D-2)(D-3)s\) gives
\[
\frac{k^4s^{(4)}}s=f(f-1)(f-2)(f-3)+(6f^2-18f+11)Df+
           (4f-6)D^2 f+3(Df)^2+D^3 f.
\]

Using \(1<f<1.625\), the absolute values of the two linear derivative coefficients are at most 2.5 and 2. With \(s/k<512\), even replacing .01 by 1 suffices for
\[
|s^{(4)}(k)|<10000/k^3.                  \tag{4}
\]

\head{3. Interpolating three equal steps}

For a block beginning at \(k_0\), the program chose the largest power of two \(h\le4096\) with \(2^{28}h^4\le k_0^3\). We have \(h\ge16\). It searched the integers \(k_0,\ldots,k_0+3h-1\), clipping to the upper endpoint \(b\). The next block began at \(k_0+3h\) if required. All four interpolation nodes \(k_i=k_0+i h,\ i=0,1,2,3\), are within the enlarged interval. Put \(S=2^{22}\). At each node the integer \(u_i=\lfloor S s(k_i)\rfloor\) is certified by two exact integer signs. At argument \(x\) the program compared
\[
x^g\quad\hbox{to}\quad
                    k_i^A S^{Q-j}(x-k_iS)^{2j}.
\]

The program verified that the left side was no larger at \(u_i\) and strictly larger at \(u_i+1\). The left endpoint \(20k_iS\) is below the root. A floating-point iteration proposed the integer. The fallback was bisection with the same integer tests.

Write \(P\) for the unique cubic interpolating \(u_i/S\). The maximum of \(|z(z-1)(z-2)(z-3)|\) on \(0\le z\le3\) is 1, by writing the product as \((z^2-3z+1)^2-1\). Hence (4) and the interpolation remainder bound the error from using exact nodes by \(10000/(24\cdot2^{28})\). The sum of the absolute Lagrange basis values on this interval is at most 2. Indeed on \([0,1]\) only the weight at 2 is negative in the interior and its modulus is \(z(1-z)(3-z)/2\le3/8\). On \([1,2]\) the two exterior weights have modulus at most \(1/12\) each, and the last interval follows by reflection. Since the weights sum to 1, the floor errors cost at most \(2/S\). With (3) any possible input therefore satisfies
\[
|N-P(k)|<\frac{64}{35000^2}+\frac{2}{S}
                  +\frac{10000}{24\cdot2^{28}}
            <2.082\cdot10^{-6}<2^{-18}.                         \tag{5}
\]

Consequently the only integer to test at a position is the nearest one and only if the last inequality is met.

\head{4. Integer loop and certificates}

At offset \(x=k-k_0\), the formula used for the integer cubic \(J(x)=6 h^3 S\,P(k_0+x)\) was
\[
\begin{split}
 J(x)={}&-u_0(x-h)(x-2h)(x-3h)+3u_1x(x-2h)(x-3h)\\
        &-3u_2x(x-h)(x-3h)+u_3x(x-h)(x-2h).
 \end{split}
\]

Let \(B=6h^3S\). Starting with \(J(0)\) and the first three forward differences at 0, the program reduced all four values modulo \(B\) to \([0,B)\). Replacing each of the first three entries by its sum with the following \textbf{old} entry, from left to right, advances exactly one integer by the difference identity. The last difference is constant. For each residue \(r\le B/2^{18}\) or \(r\ge B-B/2^{18}\), the program recomputed the full signed cubic, checked the residue and recovered the unique nearest integer. It then tested (2) by exact integer arithmetic and recorded each position and result in the \file{near} file.

The C++ program uses GMP for the powers. The largest \(k_i\) is below \(10^9+12288\), and \((2^{38})S=2^{60}\). Values above the width of an unsigned long are imported explicitly as 64-bit words. Only \(k_i\), the small exponents and \(80m\) use single words in the GMP interface. For the cubic, all three factors in each product have absolute value at most \(3h\). The sum of absolute multiplier coefficients is 8. Thus the full cubic is below \(216 h^3 2^{60}\) in modulus, and even eight times that value fits signed 128 bits. The modulus \(B\) is at most \(6\cdot2^{58}<2^{63}\), hence two reduced residues fit unsigned 64 bits without wraparound. No division by a signed cubic value is used.

The node file records all four \(u_i\) on the first block at each step size. For the following blocks of that size its first entry is zero, indicating reuse of the previous last node. Each further entry is the fourth forward difference of the floor sequence ending at the new node. These numbers have absolute value at most \(10000S/2^{28}+16<200\) by (4) and the sum of the absolute fourth-difference coefficients. The program checks this bound and forms the difference in signed 128 bits. Decoding uses
\[
u_{i+4}=4u_{i+3}-6u_{i+2}+4u_{i+1}-u_i+\Delta^4 u_i .
\]

The Python verifier used exact integer powers to check the brackets of all \(4\,273\,098\) distinct labelled nodes. At each step change it compared the repeated endpoint with the preceding one. It computed its block ranges from the cube thresholds for each possible step, and evaluated the cubic in Newton form on every close record. In seven test windows covering \(11\,898\,896\) positions, we also ran the program with the optional argument \file{control}. This compared the residue from the forward differences with that of the exact cubic at every position in those windows before filtering. The outputs agreed in all seven windows.

\smhead{The band from 86.4 to 87}

Use part 1 of this section, with \(a<2,\ p>0,\ 3.2<\delta<6.002,\ Q+2j\le136\) proved there without using the lower endpoint 87. For the ratio \(G=Q/j\), here \(43.15<(G+1)\delta<43.501\) by (1) above since \(43.2\le3r\le43.5,\ p<.021\). Thus \(6.18\le G\le22,\ 1\le j\le16,\ k>e^{10.4}-.046>32000\). The short-interval calculation replaced 43.45 by 43.15 and 70.001 by 43.501 in the bounds on \(L,U\), keeping the other bounds unchanged. The directed integer series give 55 intervals totaling 314,200 integer positions.

Here we used \textbf{no interpolation}. At each integer \(k\), set
\[
A(N)=N^{Q+j},\qquad C(N)=k^{Q+2j}(N-k)^{2j}.
\]

At the lower endpoint of each interval \(A(20k)<C(20k)\), at the upper \(A(512k)>C(512k)\). These bounds persist by monotonicity of the real root ratio. Here \(w=2/(G-1)\le2/5.18<.39\), so by \hyperlink{part.deriv}{part~2} the relevant real root is unique above \(20k\), and any solution lies within \(64/k^2<1/2\) of it. The program \file{band.py} found the last integer with \(A\le C\) by bisection. For this integer and its successor it verified exactly
\[
|A(N)-C(N)| k^2(N-k)>23\cdot80(Q-j)\min(A(N),C(N)).
\]

The necessary inequality had factor 1 in place of 23 and the opposite weak sign. Thus all 628,400 neighbors fail. This eliminates concurrence from 86.4 through 87 including equality.

For the longer interval, of 452 coprime pairs considered, 182 have disjoint bounds. The 270 remaining intervals contain \(11\,865\,431\,517\) integers counted with their labels. The interpolation test leaves \(90\,760\) positions and none passes the exact power inequality. This exhausts the finite part of the concurrence case. The common endpoints at 87 and 140 are included.
\startchapter{high}{The sextic}{An integral sextic for the unbounded range}
Now \(r\ge70/3\). We retain only the incidence \(I=0\), the marked basis and the estimates already established on this half-line. In particular \(T_i<6950rV<9360rV\). The finite interval restriction on the exponent ratios has been dropped. The letters \(q,z,t\) below are local real variables. In particular \(z\) here denotes a normalized gap and no longer the generator of the split cubic. The coefficient list in \file{sextic_a.json} is part of the polynomial certificate.

\head{1. Geometry and lengths}

Use the notation of \hyperlink{part.conc1}{\S19, parts~1--2}. In particular \(s_i=b,c,d\), the signed offsets are \(p_i\), the later offsets \(q_i\), \(v_i\) the chords and \(\ell_i=T_i-s_i\). Suppose \(I=0\). As there, the common point of the lines is
\[
L=U_i-w_iv_i=t_i r_i+h_i\omega_i,\quad |t_i|<2E,\quad
 0<w_i<1,\quad A_i=1+w_i,\quad E=e^{-3\min s_i}.
\]

The arguments here are in the actual split order with unit covolume \(V\). Set
\[
x=e^{-2p},\quad y=e^{-3a-p}=1-x,\quad
 \delta=-\log y,\quad q=k/N,\quad z=1-q,\quad t=e/N^3,\quad e=\pm1.
\]

Here \(p>0\) at \(A\), \(k\) is the short gap, and \(N>0\). The sign in \(t\) is essential.

We spell out the errors for this unbounded interval. By \xref{transfer}, \(a<2\), so \(a+p<2.002,\ \delta<6.002\) and \(y>1/550\). The integer distances differ by at most .046 from \(e^{r-2a},e^{r+a-p},e^{r+a+p}\), respectively for \(k,M=N-k,N\). Thus \(k^2M>e^{3r-8.9}>10^{26}\) by \(p<.347\). The root displacements and logarithmic comparisons in part 4 of \xref{transfer} apply with no upper bound on \(N\), since the estimates in terms of \(1/(k^2M)\) use only the lower gap bounds. In particular
\[
\begin{gathered}
 |b-r-2a|,\ |c-r+a+p|,\ |d-r+a-p|<10^{-24},\\
 |\log q+\delta|,\ |\log z-\log x|,\ |\log(kNM)-3r|<10^{-24},\\
 |V-3(r^2-a^2)+p^2|<10^{-20}r,\qquad V>2.96r^2.
 \end{gathered}
\]

For these estimates average the two off-type logs \hyperlink{part.conc2}{as in \S19, part~2}. For the determinant the entries are bounded by \(4r\) and the log errors by \(10^{-24}\). In particular \(E<3\cdot10^{-28}\). The common-point and sign computation \hyperlink{part.conc2}{in \S19, part~2} therefore gives
\[
|A_1y^3-A_2+A_3x^3|<10^{-18},\quad x>.75,\quad w_3>3y,\quad
 d<r,\quad b>d>c .                                             \tag{1}
\]

The previous proof of the offset equation uses only the two log differences, the relative errors in \(2\theta(s_i)\), and the relative later offsets. All are below \(10^{-22}\) here. The numerical upper bound on \(r\) from the finite curve argument plays no part.

For \(i\ne j\) put \(D_{ij}=|[v_i,U_j-U_i]|/V\), and let \(n_i\) be the content of \(v_i\) in the split lattice. Replacing \(U_i\) in the determinant by \(L\) does not change it. Expansion gives
\[
\left|D_{ij}V/\ell_i-3s_j\right|<70E.                  \tag{2}
\]

Indeed \(|h_i|\le 2E,\ \ell_i>s_i\), the ratios \(s_j/s_i\) are below 2, and each determinant of two of the vectors \(r_i,\omega_i\) has magnitude at most 3. The leading signed determinants for fixed \(i\) have opposite signs. The sum of their signed numerators is \([v_i,3(U(A)-U_i)]\) since \(XYZ=1\). Hence \(3n_i\mid D_{ij}-D_{ik}\) for distinct indices. The differences are nonzero since \(b-c=\delta\), \(d-c=-\log x\) and \(b-d=\log(x/y)\) up to \(10^{-22}\). In particular
\[
\ell_i/n_i>V/(1.004\delta),\qquad
          3y<w_3<1.004\delta/(2.96r).
\]

The last inequality uses \(w_3\ell_3=d-t_3<r\) with the margin in \(d<r\). Thus \(y<.021\), checking at .021 and using monotonicity. Now \(d-c<1.031y\), so the difference with \(i=1\) yields
\[
n_1<1.05\ell_1 y/V,\qquad w_1<.02y .
\]

By (1),
\[
2.8y<w_3-w_2<3(1+w_3)y+10^{-18},\qquad
        \ell_3<.334 r/y.
\]

For the first assertion substitute \(x=1-y\) in (1) and use \(w_3>w_1\).

The integer \(D_{31}D_{23}-D_{21}D_{32}\) is divisible by three by the same congruences. Its value by (2) is
\[
\frac{9\ell_2\ell_3}{V^2} b(d-c)(1+\epsilon),\qquad
                   |\epsilon|<10^{-18}.
\]

Indeed the absolute product error in the bracket after factoring out \(9\ell_2\ell_3/V^2\) is below \(200rE\), and \(d-c>y/2\). It is positive and thus at least three. Multiply by \(w_2w_3\) and use \(bcd\le(r+10^{-24})^3\). It follows that
\[
w_2w_3<3.2r^3 y/V^2<.016y.
\]

If \(\delta\le4.5\), the bound on \(\ell_i/n_i\) gives \(\ell_i>15.2r\). Otherwise \(w_3\ge.05\) would give \(w_2\ge.05-3.15e^{-4.5}-10^{-18}\) by the preceding upper difference bound, contradicting the product estimate. Then \(w_i<.05\) suffices. Thus
\[
\begin{gathered}\ell=\min_i\ell_i>15.2r,\qquad
      1\le u=A_3/A_1\le1.07,\quad A_1<1.003,\\
      1/600<q<1/40,\quad z>.97,\quad
      .8q e^{-3r}<|t|<1.01q e^{-3r}.\end{gathered}\tag{3}
\]

Use \(w_3<.07\) in the first alternative and \(N^3 zq=kNM\) for the last bound.

\head{2. A shorter denominator argument}

The intersection equations give rational \(w_i\) because any two directions are independent and the differences of the origins are lattice vectors. Let \(R\) be their common reduced denominator, meaning the least positive integer clearing all three. The last two intersection equations show that
\[
\Delta_{23}=|[v_2,v_3]|/V
\]
clears \(w_2,w_3\) by Cramer's rule. Then \(\Delta_{23}w_1v_1\) is integral by the first equation. Since \(v_1/n_1\) is primitive, \(R\) divides \(n_1\Delta_{23}\). This requires only the first content, which has already been estimated. In particular
\[
\begin{split}
 R&\le 3.001 n_1\ell_2\ell_3/V\\
  &<3.001(1.05)(.334)\ell_1\ell_2 r/V^2
        <1.06\,(9360)^2 r^3 .                                 \end{split}\tag{4}
\]

The last inequality uses the two later-parameter bounds from \xref{sharp}, weakened to \(9360rV\). There is no additional estimate on the primitive exponents of the first two chords.

\head{3. A direct analytic ratio}

Put \(P=-qz,\ h=t/P^2\). By (3), \(|h|<10^{-27}\). Use cyclic labels in order \(N,k,0\), so the integer positions divided by \(N\) are \(m_i=1,q,0\), and \(g_i=m_j-m_k\) make the triple \(q,-1,z\). Here \(k\) as a cyclic subscript is local. Set \(D_i(0)=1\) and solve
\[
D_i=1-h(g_k-g_j)g_i^2D_i^2+h^2P g_i^3D_i^3,
 \quad E_i=1+h g_jg_k(g_kD_k-g_jD_j).
\]

The displacement of the corresponding root divided by \(N\) is \(-Phg_iD_i\), by expanding the cubic at \(m_i\). The perturbed opposite gap is \(g_i E_i\). On \(|h|\le.001\), Rouché on \(|D_i-1|=.003\) isolates a unique simple analytic branch in that circle. The actual displacements give this branch. In fact their ratio to the first approximation is the product of two unperturbed distances divided by the corresponding perturbed distances to the two other integer positions. Each relative distance change is at most \(1.01/(k^2M)\).

Define the analytic functions
\[
C_i(h)=-\frac1h\left(\log E_j-\log E_k
 +\log(1+h g_i g_j^2D_j)-\log(1-hg_i g_k^2D_k)\right).
\]

All branches are at 1. The constant term is \(g_i^3\) since \(g_1+g_2+g_3=0\). At the actual point the expression inside parentheses equals \(2p_i\). Indeed the off-type ratio for the unit \(e(Z-M_i)\) is the ratio of two opposite gaps times the ratio of the corresponding root distances to \(M_i=Nm_i\). The constant absolute factors cancel, leaving exactly the four factors displayed. This proof handles both signs of the source \(e\).

On the disk \(|C_i-g_i^3|<.03\). In the first two log terms replacing \(D\) by 1 costs at most .006 each after division by \(h\), and in the last two it costs .003 each. Bound the remaining log error by \(|v|^2/(2(1-|v|))\) at \(1+v\), using \(|v/h|\le2.006\) or 1.003 respectively. In particular
\[
B(h)=-\frac{C_1(h)+u C_3(h)}{C_2(h)},\quad |B(h)|<3,\qquad
      |B(h)-A_2/A_1|<20e^{-3\ell}.                             \tag{5}
\]

The last inequality follows from \(\sum_i(A_i p_i-w_iq_i)=0\), with \(|q_i|\le e^{-3\ell_i-3s_i}/2\) and \(c=\min s_i\). Absolute values of \(h\) are used in estimates, while the identities retain its sign.

\head{4. One exact polynomial certificate}

Take the records \(j,a,b,c,p_{jabc}\) of sextic A, using local exponent letters. Their checks give \(a+b+c=6,\ 0\le j\le10,\ \deg p_{jabc}\le3j\), and total coefficient length below \(2^{104}\). There are 308 records and 3,844 nonzero coefficients. Put
\[
\mathcal U=\sum N^{3j}e^j A_1^a A_2^b A_3^c p_{jabc}(z),\quad
 W=\sum t^{10-j}B(h)^b u^c p_{jabc}(z)=\sum_{m\ge0} W_m(q,u) h^m .
\]

The sign \(e^j\) takes account of \(N>0\) in this convention. We have \(R^6\mathcal U\in\mathbb Z\) since \(Nz\) is integral. Replacing \(B(h)\) in \(W\) by \(A_2/A_1\) gives \(W_{\rm true}=t^{10}\mathcal U/A_1^6\).

The verifier established the identities \(W_0=\cdots=W_{13}=0\). It also verified the following bounds for \(1/600<q<1/40,\ 1\le u\le1.07\).
\[
\begin{gathered}
 Z_A=h^{14}q^{18}=t^{14}z^{-28}q^{-10},\\
 2^{79}< q^{-18}W_{14}<2^{88},\qquad
   \sum_{j=1}^5 |h|^j q^{-18}|W_{14+j}|<66251 .
 \end{gathered}
\]

For reproduction, every coefficient at order \(i\) in \(D_j\) has degree at most \(3i\) in \(q\) by induction. The same bounds hold for each factor inside a log and for the logs themselves. Thus the coefficients of \(C_j\) have degree at most \(3(i+1)\), and those of \(B\) have degree at most \(6i+3\) by formal division by a series with constant \(-1\). Consequently \(W_m\) has degree at most \(6m+48\) in \(q\) and at most 6 in \(u\). This follows by adding \(3j+4(10-j)+6(m-10+j)+3b\) for a record that contributes. Degree 162 suffices through \(m=19\).

The program specializes \(q=0,1,\ldots,162\) in the formal recurrences. There is no division by \(P\) at those specializations since \(t=P^2 h\) in the series. It computes logs by logarithmic differentiation, scaling \(h\) by the lcm of 1 through 20 to clear all the coefficient denominators. It recovers \(W_{14},\ldots,W_{19}\) by forward differences, undoing the scale exactly. After removing \(q^{18}\) the leading bidegree is \(54,6\). The convex hull property of the Bernstein basis on \([0,1/40]\times[1,1.07]\) gives the two strict bounds. To see the conversion, express the monomial \(x^j\) on the unit interval in degree \(d\) with coefficients \(\binom{k}j/\binom dj\) and apply the two affine substitutions. The other five jets use absolute values term by term. The full coefficient lists, in ascending order of \(h,u,q\), are recorded.

\head{5. Returning to the integer}

On \(|h|=.001\), \(|W|\le3^6 2^{104}\) by \(|t|=|P^2h|\le1\). The normalized tail starting at 20 is bounded by
\[
2\cdot3^6 2^{104}10^{60}|h|^6 q^{-18}<1.
\]

Returning to the true ratio costs at most
\[
|(W_{\rm true}-W)/Z_A|
       \le20\cdot6\cdot3^5 2^{104}(.8)^{-14}q^{-4}
                         e^{42r-3\ell}<2^{40}
\]
by (3) and (5). Thus \(0<|W_{\rm true}/Z_A|<2^{89}\). Undoing the normalization gives
\[
0<|R^6\mathcal U|
   <2^{92}\left(600\cdot1.06\cdot9360^2 r^3\right)^6 e^{-12r}
   <e^{-11}.
\]

Indeed \(1.003^6 1.01^4 .97^{-28}<8\), and the last majorant decreases from \(r=70/3\) by \(18/r-12<0\) for its log derivative. This contradicts integrality.
\startchapter{finish}{Conclusion}{Completion of the argument}
\begin{proof}[Proof of the theorem]
Suppose \(F\) is irreducible, \(D\ne49\) and \(N_F\ge7\). Irreducibility excludes \(D=0\), and the theorem of Delone and Nagell excludes \(D<0\) \hyperlink{sourceB}{[B, p.~1509]}. Normalize at any solution. By \xref{height}, \(D\ge49\), so \(D>49\). If \(D\le2^{54}\), either \xref{base} or \xref{census} applies. Both give contradictions. Otherwise \(\rho>6.23\).

The pair and first-parameter estimates in \xref{pair} and \xref{first} apply to the original equation. Sections~\ref{ch:weights}--\ref{ch:distinct} force the ordered distribution \(3,2,2\) and a primitive multiplicative relation of one of the five remaining forms. In \xref{two} the integral basis theorem and the two finite comparisons exclude 121 and 211. The determinant of the marked column has absolute value one for 131 and 311. For 131 the finite strip extends through \(r=15.1\), at which the upper argument begins. For 311 the two parts meet at \(s=b-a=15.75\). Thus \xref{three} and \xref{trace} exclude both placements, including zero trace.

For 111 use \xref{transfer} to represent all seven points in the integral plane of the marked equation, with \(r\ge\rho\). Sections~\ref{ch:below} and \ref{ch:main} exclude the required third point up to \(r=14.4\). For greater \(r\), \xref{signed} forces concurrence. Section~\ref{ch:curves} excludes it through \(6r=140\), and \xref{high} excludes it from \(6r=140\) onwards. No placement remains.
\end{proof}

\head{Dependence of the argument}
The universal height theorem uses no multiple-solution hypothesis. The bound for a pair is independent of that theorem. The first-point bound uses the pair and the area estimate in the original order. The ordinary three-start height comparison of \xref{sharp} requires the algebraic lemmas and plane estimate of \xref{rank} and \xref{plane}, and uses the universal theorem only to restrict \(\tau\). None of these comparisons assumes a finite exclusion of solutions in another discriminant range. In particular the transfer does not appeal to the desired theorem at a larger discriminant.

\head{Where the ranges meet}
We consider the five placements for \(\rho\ge6.23\). The variable \(c\) is the first parameter on the second type. In 131 and 311 we have \(r=\rho\). In 111 we use \(r\) after the transfer in \xref{transfer}.
\begin{center}\small
\renewcommand{\arraystretch}{1.17}
\begin{tabular}{@{}llll@{}}\toprule
Placement & Range searched & Remaining argument & Section\\\midrule
121 & \(c<15\) & \(c\ge15\) & \ref{ch:two}\\
211 & \(r<221/15\) & \(r\ge221/15\) & \ref{ch:two}\\
131 & \(r\le15.1\) & \(r\ge15.1\) & \ref{ch:three}--\ref{ch:trace}\\
311 & \(b-a<15.75\) & \(b-a\ge15.75\) & \ref{ch:three}--\ref{ch:trace}\\\midrule
111 & \(6.23\le r\le12\) & Two searches meet at \(r=8.08\) & \ref{ch:below}\\
111 & \(12<r\le14.4\) & Concurrence forced for \(r\ge14.4\) & \ref{ch:main}--\ref{ch:signed}\\
111, concurrent & \(86.4\le6r\le140\) & \(6r\ge140\) & \ref{ch:curves}--\ref{ch:high}\\\bottomrule
\end{tabular}
\end{center}
The two finite tests for concurrence in \xref{curves} meet at \(6r=87\). Both include the endpoint. The sextic argument applies at \(6r=140\) itself.

The small examples on the first page show the sharpness of the bound and the need for its exception. The separate argument in Appendix A addresses the weaker bound of seven without using the five-placement classification.
\startchapter{verification}{Reproducibility}{Computations and sources}
\head{Map of the finite tests}
The accompanying computational material is organized by mathematical role. The primary finite assertions are the coverage of the indicated domains, the validity of all rejections and the evaluation of the final integral tests. File digests identify the data being checked. Replaying a list of survivors alone would leave the coverage assertion to be justified separately.
\begin{center}\small
\renewcommand{\arraystretch}{1.17}
\begin{tabularx}{\linewidth}{@{}lXr@{}}\toprule
Argument & Finite assertion or check & Section\\\midrule
Height & Scalar inequalities at and above the minimum height & \ref{ch:height}\\
Pairs, first points & Pad\'e and moment bounds, including the rounding intervals & \ref{ch:pair}, \ref{ch:first}\\
Base & \(30\,648\) forms, \(8\,646\) type and index tests & \ref{ch:base}\\
Census & \(111\,172\,263\) pairs and \(601\,155\) rows & \ref{ch:census}\\
Weights & \(2323\) triples and the signed divisors & \ref{ch:weights}, \ref{ch:distinct}\\
Interpolation & \(3360\) direct rank bounds and the terminal full rank test & \ref{ch:sharp}\\
Weight two & \(1716\) off-line pairs and \(4\,198\,001\) long-line parameters & \ref{ch:two}\\
Weight three & Signed residue tables, trace intervals and Pad\'e contents & \ref{ch:three}, \ref{ch:trace}\\
Split & Middle, direct-root and central searches, each at both signs & \ref{ch:below}, \ref{ch:main}\\
Concurrence & 55 short intervals, 270 longer intervals, then a sextic & \ref{ch:curves}, \ref{ch:high}\\\bottomrule
\end{tabularx}
\end{center}
\head{How to read the computational evidence}
The numerical comparisons and the exhaustive searches play different roles. For example, the rank calculation in \xref{sharp} bounds the second moment of a set of columns. It is short enough to repeat directly. The central search in \xref{main} has to exclude every admissible pair. A check of its interval endpoints establishes coverage of the planned ranges. The conclusion also requires the recorded result of processing each range.

\smhead{Short calculations.}
In the computational supplement run \file{python3 -B review.py} with Python 3.11 or later and assertions enabled. This verifies the manifest and runs 30 short checks. The same checks can be run separately by entering \file{arithmetic/} and running \file{python3 -B check.py}. The option \file{--base} of the latter command adds the enumeration of \xref{base}.

\smhead{The direct rank calculation.}
In \file{arithmetic/checks/Thirteen/}, the two programs \file{rank_closed.py} and \file{crosscheck.py} evaluate the bound of \xref{sharp} independently. The program \file{cost_check.py} checks the three numerical comparisons. The driver compares all three outputs with the supplied transcripts.

\head{The separate argument for seven}
Appendix~A gives a proof of the bound seven independent of the proof above. Its external sources are listed in the paragraph on dependencies at the end of the appendix. Its computations can be repeated separately by running \file{python3 -B review.py --seven} from the root of the supplement. The compiler requirements are given at the end of Appendix~A.

\clearpage
\head{Reproduction and independent checks}
The files for the large searches are under \file{inputs/}. A new build may have a different executable digest. Record that digest separately and compare the mathematical outputs with the archived tables. The file \file{README.txt} gives the commands for each comparison.

For \xref{below} a separate implementation uses binary logarithms and multiplication matrices modulo \(2^{61}-1\). Its outer tests retain \(144\,989\) and \(6991\) primitive directions on the two intervals. Direct cubic brackets give the same respective sets of \(104\,453\) and \(1281\) directions strictly inside the necessary inequality as in the original lists. All \(8\,026\,626\) and \(191\,780\) signed powers in the new lists have nonzero quadratic coefficient modulo this modulus. These are independent checks of the two lower searches. For \xref{main} the additional calculation is a sample across all blocks. The full central exclusion and the large trace exclusions still use the original complete traversals.

\head{Which calculations a replay performs}
In the second interval of \xref{below}, the original checker in \file{inputs/split111/historical/} reads the row endpoints and verifies them. The later \file{inputs/split111/check.py} regenerates them. The two checkers agree on the bounds, logarithms, direct test and ring test. Both test every retained direction, including those outside the stricter diagnostic threshold.

The command \file{python3 -B review.py --records} requires SymPy. It repeats the base enumeration. In \xref{census} it checks the prescribed batch domains, the two saved lists and the structure of the multiplier certificates. To recompute the numerical exclusions on all saved rows run
\[
 \hbox{\file{python3 -B run.py multipliers}}
\]
from the root of the supplement. This invokes \file{tail.py --check --full} and \file{direct.py} in a temporary copy of \file{inputs/Census/}. To repeat the two census traversals themselves use \file{python3 -B run.py census}.

The option \file{--records} does not repeat the large modular or central split searches. The sources and return records for 131 and central 111 are in \file{Six_Server_A_02.zip} and \file{RETURN.zip} under \file{inputs/Weight3/}. The supplement explains how to match the records to the original input manifest.

For the separate source-only check of \xref{below}, enter \file{Section17/} and run \file{python3 -B run.py both} on a little-endian GNU/Linux machine with GNU C++17, OpenMP and the undefined behaviour sanitizer. The derivation is in \file{section17.tex}. The program generates its own logarithms and candidate lists. Adding \file{--lists ../records} skips generation and tests the retained lists.

\head{The actual index on the row of least margin}
In batch \file{034}, row 83 of \xref{census}, put \(\epsilon=-10271-43\alpha\), \(\eta=21587-43\alpha\). The three roots in increasing order lie in \((-525/2,-262),(-240,-238),(502,503)\) by substitution. Hence \(1<|\epsilon_0|<2^{10}\), \(1<|\epsilon_2|<2^{15}\), and \(1<\eta_0,\eta_1<2^{31/2}\). Norm one gives \(\bigl|\log|\epsilon_1|\bigr|<25\log2\). The determinant is therefore less in modulus than \(35(31/2)(\log2)^2\). Since \(D>2^{47}\), the bound \(V\ge(\log(D/4))^2/16\) of \xref{height} gives \(h<5\).

If \(\ell\mid h\) for a prime \(\ell\), the two unit vectors in a full lattice basis are dependent modulo \(\ell\). Thus \(\epsilon^u\eta^v\) is an \(\ell\)-th power of a unit for some \(u,v\) not both divisible by \(\ell\). Reduce at \(\alpha=0\bmod p\) and raise to \((p-1)/\ell\). For \(\ell=2\) the images of \((\epsilon,\eta)\) at \(p=5,7\) are \((1,4),(6,6)\). For \(\ell=3\) at \(p=7,13\) they are \((4,1),(1,9)\). Each reduction is defined since \(p\) divides the constant term. In each case the two tests force \(u\equiv v\equiv0\bmod\ell\). Thus \(h=1\), for which the ratio floor is \(144\,339\,890\,686\).

\clearpage
\renewcommand{\edition}{Seven}
\renewcommand{\running}{Appendix A}
\renewcommand{\ord}{\mathcal O}
\renewcommand{\page}[1]{\clearpage\section{#1}}
\setcounter{section}{0}
\renewcommand{\theHsection}{seven.n.\arabic{section}}
\phantomsection\label{appseven}
\addcontentsline{toc}{section}{Appendix A\quad An independent route to seven solutions}
\hypersetup{bookmarksdepth=2}
\makeatletter\def\toclevel@section{2}\makeatother
\setcounter{tocdepth}{0}
\addtocontents{toc}{\protect\setcounter{tocdepth}{0}}
\casehead{APPENDIX A\quad / \quad SEVEN}
{\LARGE\bfseries Excluding an eighth solution of a cubic Thue equation\par}
\medskip
{\large The fifth small point, the translated unit lattice and a collinear exception\par}
\medskip

\begin{thm}
Let $F\in\Z[X,Y]$ be a binary cubic, irreducible over $\Q$, with discriminant $D>0$, $D\ne49$. Then
\[
 N_F=\#\{(x,y)\in\Z^2:F(x,y)=1\}\le 7.
\]
\end{thm}

\textbf{Abstract.} The new range is $D\ge e^{21}$. We use the bounds of two small solutions and one large solution per type in the companion paper [C]. By allowing a possible sixth small point in the lattice argument, we avoid [C, Proposition 15.1] and its computation of 44 configurations. The proof uses neither $abc$ nor the asymptotic theorem of [C]. We count integral pairs. In odd degree exactly one of $P,-P$ represents $+1$ when $|F(P)|=1$.

\subsection*{Reduction and proof outline}
For $0<D\le10^6$, $D\ne49$, we use Bennett's table [B, Section 9]. For $10^6<D<e^{21}$, Appendix B uses a bounded search and explicit certificates. This middle-range calculation does not invoke the complete PARI/GP Thue solves of [C, Corollary 16.5].

Let $D\ge e^{21}$. At least eight solutions force two types each to have two small solutions and a large one. The two small pairs determine lines in the logarithmic plane. On the third type we select the earliest small point. Three steps give a contradiction.

\begin{enumerate}
\item A lattice point sufficiently close to the origin represents a small solution. We locate the region where a second small point of the third type could occur and omit it from the exclusion test. On each selected type, the large point bounds the second small point if the first is ordinary (Sections 1--5 and Appendix A).
\item If neither start is the intersection of the lines, its position and that of the fifth point leave only nineteen configurations, counted with the two choices of size regime. Rounding integral determinants and using unit identities excludes them all (Sections 3--8).
\item If a start is the intersection, a unimodular substitution gives $X^3-mXY^2+Y^3$ with $m\ge691$. A direct approximation at its middle root contradicts the required third point (Sections 9--12).
\end{enumerate}

\smallskip
\textbf{Guide to the proof.} The list of configurations is on page~\pageref{list7}. The signed determinant identity is on page~\pageref{signed7}, and the elimination table follows on page~\pageref{table7}. The middle-root estimate starts on page~\pageref{middle7}. Appendix B starts on page~\pageref{bridge7}. Appendix C, page~\pageref{family7}, checks the second parametric family directly.

\textit{Local numbering.} Within Seven, Appendices A, B and C are local to Seven. Its symbol \(\Delta\) denotes \(3D\). The numbering of the companion paper [C] refers to its submitted version.
\clearpage
\section{Selecting the five small points}
We recall the notation of [C, Sections 2, 3 and 9]. Put $\rho=\frac16\log D\ge3.5$, $\Delta=3D$. We may suppose there is a solution. It is primitive, so take it as first column of an integral unimodular substitution. Thus $F(X,Y)=\prod_l(X-\alpha_lY)$, $\ord=\Z[\alpha]$, $\eps(x,y)=x-\alpha y$. Set $\delta_l=\alpha_{l+1}-\alpha_{l+2}$ cyclically, $w=\sqrt[3]{\delta_1\delta_2\delta_3}\in\mathbb R$, $|w|=e^\rho$. For a unit of norm one define
\[
 \lambda_l(\eps)=\delta_l\eps_l/w,\qquad U(\eps)=(\log|\lambda_l(\eps)|)_{l=1}^3 .
\]
Write $F=X^3+BX^2Y+CXY^2+EY^3$ in these coordinates. Its Hessian in our normalization is
\[
 H=(B^2-3C)X^2+(BC-9E)XY+(C^2-3BE)Y^2.
\]
At a solution $\sum\lambda_l=0$, $\prod\lambda_l=1$. The index of the least absolute factor is its type. Put $T=-\tfrac12\log\min_l |\lambda_l|$. The other magnitudes are $e^{T\pm\theta(T)}$ with $\theta(T)=\operatorname{arsinh}(e^{-3T}/2)$. By [C, Section 2],
\[
 H=\tfrac12e^{2\rho}\sum_l\lambda_l^2=e^{2\rho}(e^{2T}+e^{-4T}),\qquad T>\tfrac16\log2.
\]
Thus $H$ increases with $T$. Call the solution \emph{small} if $H\le(.24\Delta)^2$, \emph{large} otherwise, and \emph{tiny} if $H<\sqrt\Delta/2$. We call a non-tiny point ordinary. For any two solutions $P,Q$ and distinct indices $i,j$, expansion gives
\[
 |\lambda_i(P)\lambda_j(Q)-\lambda_j(P)\lambda_i(Q)|=e^\rho|\det(P,Q)|.
\]

Here $\eps_l$ denotes the $l$-th conjugate. We also write $U(P)$ for a solution. The rank-two unit lattice $\LL$ consists of the absolute logarithm vectors $(\log|\nu_l|)_l$, $\nu\in\ord^\times$. We measure area in the first two coordinates of the plane $\sum z_l=0$. Every point of $U(P)+\LL$ corresponds to a unique unit of norm one. Choose the sign using the norm. Injectivity follows because a real conjugate of absolute value one is $1$ or $-1$.

\begin{lem}\label{free}
If $Z\in U(P)+\LL$ and $\sum_l e^{Z_l}< e^{2\rho}$, then $Z$ represents a small solution.
\end{lem}
\begin{proof}
Write $\eps=a+b\alpha+c\alpha^2$ with integer coefficients. The Vandermonde identity gives $|\sum_l\lambda_l(\eps)|=|c|\sqrt D/|w|=|c|e^{2\rho}$. Hence $c=0$, giving $F(a,-b)=1$. Also $H=\tfrac12e^{2\rho}\sum e^{2Z_l}<D/2<(0.72D)^2$.
\end{proof}

Assume at least eight solutions. By [C, Propositions 6.1(i) and 7.1(ii)] each type has at most two small solutions and one large solution. Thus five or six solutions are small. With five, the multiplicities are $2,2,1$ and each type has a large solution. With six, the multiplicities are $2,2,2$ and at least two types have a large solution.

Choose types 1 and 2 each with two small solutions and a large one. At most one solution is tiny, so take the first point of type 1 ordinary. On type 3 let $C$ be the small point of least $T$, and $C'$ the other small point if it exists. We require no large point on type 3.

\page{The two lines and the extra size estimate}
Write $A_1,B_1,A_2,B_2,C$ for the five selected small points, $a_l=T(A_l)<b_l=T(B_l)$, $t=T(C)$. Here the type is the index of the least absolute normalized factor and $T$ is minus half its logarithm. With cyclic indices put
\[
 r_1=(-2,1,1),\ r_2=(1,-2,1),\ r_3=-r_1-r_2,
 \qquad \omega_l=(r_{l+2}-r_{l+1})/3 .
\]
Then $U(A_l)=a_l r_l+p_l\omega_l$, $U(B_l)=b_l r_l+p'_l\omega_l$, $U(C)=t r_3+p_3\omega_3$, where $|p|=\theta(T)=\operatorname{arsinh}(e^{-3T}/2)$. For $l=1,2$ set
\[
 v_l=U(B_l)-U(A_l)=L_l r_l+\eta_l\omega_l,\quad L_l=b_l-a_l,\quad
 \eta_l=p'_l-p_l,\quad \kappa_l=\eta_l/L_l .
\]
Call the start ordinary if $H(A_l)\ge\sqrt\Delta/2$ and tiny otherwise. At least one start is ordinary. Use (F1)--(F6) of [C, Section 9], writing $\spr(z)=\max z_i-\min z_i$. In particular, with $V$ the covolume of $\LL$,
\begin{align*}
 &L_l\ge a_l+\rho-.000085,\quad b_l,t\le5\rho-.3285,\quad
 |\eta_l|\le1.001\theta(a_l),\\
 &\spr(\lambda)\ge3\rho-.6933\quad(0\ne\lambda\in\LL),\qquad
 V\ge(3\rho-.6933)^2/4 .
\end{align*}
For an ordinary start the separate Pad\'e argument gives
\[
 H(B_l)<16\Delta^{4/3},\qquad b_l<3\rho+2.119. \tag{1}
\]
To see this, let $c$ be the parameter of the large point on the chosen type $l\in\{1,2\}$. By (F4), $c-b_l\ge b_l+\rho-.000085>b_l-a_l$. The absolute transverse increments strictly decrease. Indeed $\theta(b_l)/\theta(a_l)\le2e^{-3L_l}<10^{-4}$, so the first transverse difference has magnitude at least $\theta(a_l)-\theta(b_l)$ and the next at most $2\theta(b_l)$. The slopes differ. Expanding the determinant with $|[r_l,\omega_l]|=2$, its absolute value lies between $V$ and
\[
 2\{(c-b_l)\theta(a_l)+(c-a_l)\theta(b_l)+(b_l-a_l)\theta(c)\}
 \le2c(\theta(a_l)+\theta(b_l)).
\] Thus, with $d=\log\Delta$,
\[
 c\ge (3\rho-.72)^2 e^{1.5\rho-.234}/4.004>7d^2
\]
by evaluation at $3.5$ since $(3\rho-.72)/d$ increases. Put $X=\sqrt{H(B_l)}$ and let $Y$ be the square root of the large Hessian. If $4\Delta^{2/3}\le X\le .24\Delta$, take $R=X^3/(2.3\Delta)$, $s=\lceil\log(Y/\Delta^{1/6})/\log R\rceil$. Since $\log Y\ge c+\rho$, $0<\log R<2d$, we have $s-1>(7d^2-\log(3)/6)/(2d)-1>3.4d$. In the off-diagonal inequality of Appendix A
\[
  1<\tfrac12 4^s\Delta^{1/3}X^{3s}Y^{-2}
       +\tfrac12 2.3^s\Delta^{s-1/6}YX^{-3s}
\]
the second term is at most $1/2$ and twice the first is below
$4X^3(4(2.3)^2\Delta^2/X^3)^{s-1}<\Delta^3\,3^{1-s}<1$.
Here $3\sqrt\Delta/X^3<10^{-9}$ and $s\ge9$, as required by that estimate. Indeed $4(2.3)^2/64<1/3$ and $4(.24)^3<1$. Thus $X<4\Delta^{2/3}$, since $B_l$ is small. This proves (1) by
\[
 b_l\le\log X-\rho<3\rho+\log4+\tfrac23\log3<3\rho+2.119 .
\]

\page{Integer coordinates at the intersection}
Take start 1 ordinary. For either ordinary start we have
\[
 a_l\ge\rho/2-.078,\quad L_l<2.5\rho+2.198,\quad
 |p_l|<.00332,\quad |\eta_l|<.00333,\quad |\kappa_l|<.00065 .
\]
Even if start 2 is tiny, $a_2>.1155$, $|\eta_2|<.347$ and $|\kappa_2|<.0961$. Write $[\ ,\ ]$ for the determinant in coordinates 1 and 2. Direct expansion gives
\[
 [v_1,v_2]=L_1L_2(3+\kappa_2-\kappa_1+\kappa_1\kappa_2)>0.
\]
Put $N=[v_1,v_2]/V$. It is a positive integer. It is at most 14 for ordinary starts and at most 24 in general. Indeed use $3.002(2.5\rho+2.198)^2/V$ in the first case and $3.1(2.5\rho+2.198)(5\rho-.444)/V$ in the second. With the lower bound on $V$ the maxima occur at $3.5$.

Define $X=U(A_1)-w_1v_1=U(A_2)-w_2v_2$. Then
\[
 m=Nw_1,\quad n=Nw_2\ \in\Z,\qquad u=L_1/N,\quad v=L_2/N .
\]
Indeed $U(A_1)-U(A_2)\in\LL$ and determinants with either $v_l$ belong to $V\Z$. Write $X=t_l r_l+h_l\omega_l$. Then
\begin{align*}
 &a_1=mu+t_1,\quad a_2=nv+t_2,\quad h_l=p_l-w_l\eta_l=p_l-a_l\kappa_l+t_l\kappa_l,\\
 &3t_1=h_1+2h_2,\qquad 3t_2=-2h_1-h_2,\qquad
 X=(2h_2r_1-2h_1r_2)/3 .
\end{align*}
For ordinary starts $|p_l-a_l\kappa_l|<.00665$ since $a_l<L_l$. For the tiny start the bound is $.365$ by $a e^{-3a}\le1/(3e)$. Substituting in the two linear equations gives $|h_1|<.007$, $|h_2|<.379$ (the indicated bounds map strictly inside themselves and the absolute row sums for the linear part are below $.097$). If both starts are ordinary both bounds are $.007$. In particular $|t_1|<.256$, so $0<a_1-t_1<L_1$ and $0<w_1<1$. If both starts are ordinary assume $m\le n$ by exchanging labels, so $0<m\le n<N$.

For the tiny start $|t_2|<.131$ and
\[
 v=\frac{V}{L_1(3+\kappa_2-\kappa_1+\kappa_1\kappa_2)}
 \ge\frac{(3\rho-.6933)^2}{12.4(2.5\rho+2.198)}>.20\rho .
\]
Thus $nv=a_2-t_2>-.016$ implies $n\ge0$. The case $n=0$ is treated in Sections 9--12.

\page{Bounding the position of the fifth point}
Suppose $n>0$. If start 2 is tiny, $a_2\ge.7-.131=.569$ and $w_2\le(a_2+.131)/(a_2+\rho-.000085)<.37$. Thus $|h_2|<.125$, whence $a_2>.7-(.014+.125)/3>.65$. Repeating gives $|\eta_2|<.075$, $|h_2|<.10$, $|t_2|<.040$. Since $a_2<\rho/2-.0719$, $3(a_2+.040)<a_2+\rho-.000085$. Thus $3n<N$ and $nv=a_2-t_2<\rho/2-.0319$ gives $n\le2$ since $v>.20\rho$. We allow $3n=N$ in the enumeration.

The following are upper bounds in the two cases. The bound $E=.00333$ for $|\eta_1|$ is common.
\begin{center}
\begin{tabular}{lrrrrrr}
\toprule
Starts & $|t_1|$ & $|t_2|$ & $|h_2|$ & $|\eta_2|$ & $\|X\|_\infty$ & $|p_3|$\\
&$T_*$&$S_*$&$H_*$&$J$&$Z_*$&$P_*$\\
\midrule
Both ordinary & .008&.008&.007&.00333&.023&.347\\
Second tiny & .070&.040&.10&.075&.147&.00333\\
\bottomrule
\end{tabular}
\end{center}
The last entry uses the uniqueness of a tiny point. Also $0<w_l<.59$ for ordinary starts by $2a_l\le2\rho+2.119+.000085$ and the bounds on $t_l,L_l$.

Put $U(C)=X-(i v_1+jv_2)/N$. The same determinant argument gives integers $i,j$. Comparing coefficients of $r_1,r_2$ yields
\begin{align*}
 3(iu-t)&=p_3+2h_2+(i\eta_1-2j\eta_2)/N,\\
 3(jv-t)&=-p_3-2h_1+(2i\eta_1-j\eta_2)/N. \tag{2}
\end{align*}
Here $\omega_1=(-r_1-2r_2)/3$, $\omega_2=(2r_1+r_2)/3$ and $\omega_3=(-r_1+r_2)/3$. With $M=\max(|iu|,|jv|)$, $|\kappa_2|<.021$ gives $M\le t+.183+.015M$. Indeed $|i\eta_1|/N\le M|\kappa_1|$ and $|j\eta_2|/N\le M|\kappa_2|$. Thus $M<5.08\rho$, $|i|\le4N$, $|j|\le6N$ by the lower bounds on $L_l$. Substitute these bounds on $|i|,|j|$ in (2). With the second start tiny this gives both errors below $.38$ and $t\ge1.672$. Otherwise both errors are below $.141$, while $u,v>.36$. Zero for one index then forces zero for both, impossible since $\|U(C)\|_\infty\ge2t>.23$. In either case $i,j\ge1$.

Write $\Gamma=\{(x,y)\in\Z^2:(xv_1+yv_2)/N\in\LL\}$. Its index is $N$, since $N\LL\subset\Z v_1+\Z v_2$ and the indicated map scales area by $V/N$. It contains $(m,-n)$ and $(i+m,j)$. The translate consists of the points
\[
 X+(xv_1+yv_2)/N,\qquad (x,y)\in(m,0)+\Gamma .
\]
The five selected pairs of coordinates are $(m,0),(N+m,0),(0,n),(0,N+n),(-i,-j)$.

\textbf{The possible sixth point.} If $C'$ exists, write $t'=T(C')$ and its coordinates as $(-i',-j')$. Since $t<t'$, we have $H(C)<H(C')$. If $C'$ were tiny, $C$ would be tiny too, contrary to (F2). Hence $C'$ is ordinary. If start 2 is tiny, $C$ is ordinary as well. The estimates from (2) therefore apply to both small points, giving
\[
 \max\{|iu-t|,|jv-t|,|i'u-t'|,|j'v-t'|\}<.38.
\]
By (F4), $t'-t\ge t+\rho-.000085>.76$. Subtraction gives $(i'-i)u>0$ and $(j'-j)v>0$, hence $i'>i$ and $j'>j$.

\page{The finite list when \texorpdfstring{$n>0$}{n is positive}}\label{list7}
The program \texttt{lattice.py} enumerated all index-$N$ lattices using generators $(a,0),(b,c)$ with $ac=N$, $0\le b<a$. It tested membership modulo $N$. When both starts are ordinary and $m=n$ one may take $i\le j$ by symmetry. For the first start it used the bounds just proved together with the following inequalities.
\[
 \max\left\{\frac{\rho-T_*-.000085}{N-m},\frac{\rho/2-.078-T_*}{m}\right\}
 \le u\le\frac{3\rho+2.119+T_*}{N+m}.
\]
The calculation used the same bounds with $n,S_*$ for $v$ if ordinary. Otherwise it used
$\max((\rho-.0401)/(N-n),.2\rho)\le v\le\min(\rho/(2n),5\rho/(N+n))$.
In (2) it used $|iu-t|\le e$, $|jv-t|\le f$, with
\[
 e=\frac{P_*+2H_*+(iE+2jJ)/N}{3},\qquad
 f=\frac{P_*+.014+(2iE+jJ)/N}{3}.
\] The calculation also used $t\le5\rho$, $a_1+a_2\ge\rho-.16$, $a_l+t\ge\rho-.35$ from (F3), since at least one member of each pair is ordinary and $a_2>.65$. The program divided by $\rho$ and enlarged each constant error by taking $1/\rho\le2/7$. It intersected the intervals seven times unless an interval became empty sooner. It lowered $P_*$ to $.025$ or $.0042$ when $t>1$ or $t>1.6$ respectively. It tightened $P_*$ only if the current lower bound for $t/\rho$ times $3.5$ exceeded the indicated threshold. Each pass preserves all possible solutions.

For $|x|,|y|\le N$ the test used the following necessary condition in $\Gamma\setminus\{0\}$
\[
 3\max(|xu|,|yv|,|xu-yv|)\ge 3\rho-.6933-2(|x|E+|y|J)/N.
\]
The maximum on the left is nondecreasing in each magnitude for fixed signs. The interval program uses a subset of the boundary representatives, which can only weaken this test.

In the coset the program skipped the five selected points and all positions satisfying \emph{both} $x<-i$ and $y<-j$. This prevents $C'$ from causing an exclusion. At each remaining position tested, it bounded from above each entry of
$(-2xu+yv,xu-2yv,xu+yv)$ by interval arithmetic, also writing $Au+Bv=(A/i+B/j)t+O(|A/i|e+|B/j|f)$ with constant one. It added $Z_*+(|x|E+|y|J)/N$. Writing the two largest upper bounds as $s_1\ge s_2$, the program discarded the configuration when $s_1<2\rho-1.099$, or when $s_1<2\rho-.054$ and $s_2<2\rho-3.75$. Indeed $3e^{-1.099}<1$ and $e^{-.054}+2e^{-3.75}<1$. This is Lemma~\ref{free}.

\begin{center}\small
\begin{tabular}{ll}
\toprule
Starts & Retained $(N,m,n,i,j)$\\
\midrule
Ordinary & $(3,1,1,1,1),(5,1,1,2,2),(5,1,2,1,1)$\\
& $(6,1,2,1,2),(8,2,2,1,1),(12,2,2,2,2)$\\[2pt]
Second tiny & $(3,1,1,1,1),(4,1,1,1,2),(5,1,1,2,2),(5,2,1,1,1)$\\
& $(6,1,2,1,2),(6,2,1,2,1),(8,2,1,2,2),(8,3,1,2,1)$\\
& $(9,2,1,3,2),(9,3,1,3,1),(12,2,2,2,2),(12,3,1,3,2)$\\
& $(18,3,2,3,2)$\\
\bottomrule
\end{tabular}
\end{center}
The window $|x|,|y|\le N$ only supplies exclusions. We do not assume that every extra point lies in the window. A second enumeration projects the rational inequalities to $(u/\rho,v/\rho)$ by eliminating $t/\rho$ and checks extrema at the vertices. It gives the same list.

In every row $mn+in+jm=N$. The two columns $(m+i,j),(i,n+j)$ therefore have determinant $N$. Since the area scale is $V/N$, the differences from $C$ to $A_1,A_2$ form a basis of the full lattice $\LL$. This conclusion uses only the selected points.

\page{Rounding the determinants}
Put $a_3=t$, $s=\min a_l$, $p=e^{-3s}/2$, $f=m/i$, $g=n/j$ (the error notation of Section 5 is no longer needed). The following triples are the floors of $1000$ times the lower bounds for $a_1/\rho,a_2/\rho,t/\rho$ in \texttt{lattice.log}. Each occupies the same position as its configuration in the table on page~\pageref{list7}.
\begin{center}\small
\setlength{\tabcolsep}{4pt}
\begin{tabular}{@{}lllll@{}}\toprule
Ordinary & $(496,496,496)$ & $(473,473,948)$ & $(473,940,473)$ &\\
 & $(492,496,496)$ & $(473,473,203)$ & $(473,473,473)$ &\\
Second tiny & $(469,482,490)$ & $(607,318,653)$ & $(437,431,890)$ & $(890,463,477)$\\
 & $(445,482,490)$ & $(469,463,477)$ & $(527,248,523)$ & $(664,463,477)$\\
 & $(437,318,663)$ & $(469,463,477)$ & $(437,463,477)$ & $(527,250,526)$\\
 & $(437,463,477)$ & & &\\
\bottomrule\end{tabular}
\end{center}
Multiplication by $.0035$ gives absolute lower bounds since $\rho\ge3.5$. We obtain $s>.71$, and $s>1.50$ except for the following:
\[
 (8,2,2,1,1),\ (4,1,1,1,2),\ (8,2,1,2,2),\ (12,3,1,3,2),\ (9,2,1,3,2).
\]
In the last case the integers are $437,318,663$, so $s>1.11$, $t>2.32$. Since $|h_l|,|t_l|\le1.6p$, (2) and $i,j\le N/2$ give
\[
 |a_1-ft|\le (1.6+1.92f)p,\qquad |a_2-gt|\le(1.6+1.92g)p.\tag{3}
\]
For $d_{kl}=|\det(A_k,A_l)|$ with $A_3=C$, the two-factor determinant in coordinates $k,l$ gives
\[
 |\log d_{kl}-(a_k+a_l-\rho)|\le2.1p.\tag{4}
\]
Indeed the smaller product divided by the larger is at most $e^{-3(a_k+a_l)+2p}$, with one parameter at least $1.672$ and both at least $s$. Its effect on the logarithm is less than $.1p$.

When the second start is tiny, (4) excludes every row with $g=1$ or $f=g=1/2$. In those rows $s>1.50$, and either $|t-a_2|\le3.52p$ or $|a_1-a_2|\le5.12p$. Since $2a_2<\rho-.1438$, (4) would make one determinant smaller than one.

For the remaining rows except $N=9$, the following rule suffices. Assign weights $(f,g,1)$ to the starts. Equal weights at $k,l$ force $d_{kr}=d_{lr}$ for the remaining index $r$. Here are the details. The weights up to permutation are
\[
 (1,1,1),\ (1,1,2),\ (1/2,1/2,1),\ (2,2,1),\ (1,1/2,1).
\]
In the last two patterns $s>1$: for $(2,2,1)$ we have $s=t$ and $3s\ge\rho-7.54p$ by (3),(4). For $(1,1/2,1)$ the second start is tiny, $s=a_2$ by (3) and $t\ge1.672$, and $3s\ge\rho-7.22p$. Use $p<.060$ initially. In every pattern $p<.025$. By (3) equal weights give $|a_k-a_l|\le10.88p$. The larger of $a_k+a_r,a_l+a_r$ is at most $3s+20p$: for $(1,1,2)$ use $t\le s+3.52p$ and the error $5.44p$ on $2t$, with one possible additional $3.52p$ on the other start. For $(1/2,1/2,1)$ use $t\le2s+5.12p$. In the pattern $(2,2,1)$ the common partner has parameter $s$ and the two other parameters are at most $2s+5.44p$. In $(1,1/2,1)$ it has parameter $s$ and the other two are at most $2s+8.64p$. When all weights agree, $t\le s+3.52p$. Thus by (4)
\[
 |d_{kr}-d_{lr}|\le 15.08p\, e^{3s-\rho+22.1p}<1.
\]

\page{The remaining determinant and the unit identities}\label{signed7}
\begingroup\small
For $(N,m,n,i,j)=(9,2,1,3,2)$ one has $(f,g)=(2/3,1/2)$.
By $t>2.32$, $s>1.11$ and (3), $s=a_2$ and $p<.018$.
Thus $|t-2s|\le5.12p$, $|a_1-4s/3|\le6.3p$ and
$|\log d_{12}-(7s/3-\rho)|\le8.4p$. Since $d_{12}\ge1$,
$s\ge3(3.5-8.4\cdot.018)/7>1.43$, so $p<.007$.

Keep the signs of the transverse coordinates in (4). The dominant products give
\[
\begin{aligned}
 \log d_{12}&=a_1+s-\rho+p_1-p_2+R_{12},\\
 \log d_{23}&=s+t-\rho+p_2-p_3+R_{23},\\
 \log d_{13}&=a_1+t-\rho-p_1+p_3+R_{13},
\end{aligned}
\qquad |R_{kl}|<.1p .
\]
Indeed the discarded-to-dominant ratio is at most
$e^{-3(a_k+a_l)+2p}$ as in (4). Subtracting twice the first
equation of (2) from the second and using
$2s+t-3a_1=(2v-t)-2(3u-t)+2t_2-3t_1$ gives
\[
 2s+t-3a_1=-p_3-3h_1-4h_2+2\eta_2/9
           =-p_3-3p_1-4p_2+2(\eta_1+\eta_2)/3 .
\]
Consequently, for $D_*=\log(d_{23}^3/(d_{12}d_{13}^2))$,
\[
 \left|D_*-\frac{-8p_1-2p_2-18p_3+2p'_1+2p'_2}{3}\right|<.6p .
\]
Here $|p_1|/p\le e^{-s+18.9p}<.28$,
$|p_3|/p\le e^{-3s+15.36p}<.016$, and
$|p'_l|/p\le e^{-3L_l}<.001$. Hence $|D_*|<2.2p$.
By (4), $3\log d_{23}\le9s-3\rho+21.66p$.
The mean value theorem and $\rho>2s+.1438$ now give
\[
 \big|d_{23}^3-d_{12}d_{13}^2\big|
 \le 2.2p\, e^{9s-3\rho+24p}
 <1.1e^{-.4314+24\cdot.007}<.846 .
\]
Thus $d_{23}^3=d_{12}d_{13}^2$.

\subsection*{Elimination}
Put $Z=\eps(A_1)/\eps(C)$ and $W=\eps(A_2)/\eps(C)$. By Section 5 every solution $S$, including $C'$ if present, satisfies $\eps(S)/\eps(C)=Z^rW^s$ for some $r,s\in\Z$. This follows from the full lattice basis and injectivity on norm-one units. The solution space before imposing the norm condition is the rational plane spanned by $1,Z$ after division by $\eps(C)$. In particular
\[
 W=uZ+v,\qquad |u|=d_{23}/d_{13},\quad |v|=d_{12}/d_{13},
 \qquad u,v\in\Q^* ,
\]
where $u,v$ now denote rational coefficients. Inverting the two columns $(m+i,j),(i,n+j)$ of determinant $N$ gives
\[
 \eps(B_1)/\eps(C)=Z^{1+n+j}W^{-j},\qquad
 \eps(B_2)/\eps(C)=W^{1+m+i}Z^{-i}.
\]
The signs are exact because all units have norm one.

Let $z^3-Pz^2+Qz-1$ be the minimal polynomial of $Z$. Then $P,Q\in\Z$, and its discriminant is $[\ord:\Z[Z]]^2 D\ge e^{21}$. Let $[a,b,c]_Z$ denote the determinant of coordinate columns in the basis $1,Z,Z^2$. The necessary polynomial equations are
\begin{align*}
 u^3+Qu^2v+Puv^2+v^3&=1,\\
 [Z^{1+n+j},W^j,ZW^j]_Z&=0,\\
 [W^{1+m+i},Z^i,Z^{i+1}]_Z&=0 .
\end{align*}
For $(9,2,1,3,2)$ the new determinant identity gives $v=\sigma u^3$,
$\sigma=\pm1$. The norm equation becomes
$\sigma u^9+P u^7+\sigma Q u^5+u^3-1=0$.
By the rational root theorem $|u|=1$. Yet (4) gives
$\log|u|=\log(d_{23}/d_{13})\le -s/3+10.5p<0$, a contradiction.
\endgroup

\page{Results of the elimination}\label{table7}
\begingroup\small
\setlength{\abovedisplayskip}{4pt}\setlength{\belowdisplayskip}{4pt}
\setlength{\parskip}{.25em}
For a nonzero rational parameter $h$, the program \texttt{units.py} imposed $Rh=1$ and eliminated in lexicographic order $R,P,Q,h$ over $\Q$. The program \texttt{section8.py} checked the identities over the integers. For fixed signs the calculation used $h=1$. Displayed polynomials must vanish. Paired entries correspond to positive and negative signs, respectively.
\begin{center}\small
\begin{tabular}{lll}
\toprule
$(N,m,n,i,j)$ & substitution & necessary outcome\\
\midrule
$(3,1,1,1,1)$ & $u,v=\pm1$ & only $W=1-Z$, $Q=P+1$\\
$(5,1,1,2,2)$ & $(\pm1,h)$ & $h^6+2$, $h^6-4h^3+2$\\
$(5,1,2,1,1)$ & $(\pm h,h)$ & impossible, or (5) below\\
$(6,1,2,1,2)$ & $u,v=\pm1$ & impossible\\
$(8,2,2,1,1)$ & $(\pm1,h)$ & impossible, or $2h^3-5$\\
$(12,2,2,2,2)$ & $u,v=\pm1$ & impossible\\
$(4,1,1,1,2)$ & $(\pm h,h)$ & impossible, or (5a) below\\
$(8,2,1,2,2)$ & $(\pm h,h)$ & discriminant $50156096$, or impossible\\
$(12,3,1,3,2)$ & $(\pm h,h)$ & excluded modulo $3$, or $5h^3=2$\\
$(9,2,1,3,2)$ & $(h,\pm h^3)$ & excluded in Section 7 by the norm\\
\bottomrule
\end{tabular}
\end{center}
Equal weights at $1,2$ mean $d_{13}=d_{23}$, so $|u|=1$. Equal weights at $1,3$ mean $d_{12}=d_{23}$, so $|u|=|v|$. Equal weights at $2,3$ mean $d_{12}=d_{13}$, so $|v|=1$. In the third row the second sign gives
\[
             h^3=P+1,\qquad h^3(Q-P)=1.\tag{5}
\]
Thus $h^3=\pm1$, giving $(P,Q)=(0,1)$ or $(-2,-3)$, both excluded by the discriminant. For $(12,3,1,3,2)$ put $u=\sigma h$, $v=h$ and $x=h^3$. For $\sigma=+1$ the equation is
\[
 32x^4+4x^3+13x^2-10x+2=0.
\]
The leading coefficient is prime to 3 and the values at $0,1,-1$ are all nonzero modulo 3, excluding a rational root. For $\sigma=-1$ we get $5x=2$, impossible since $2/5$ is not a rational cube. The other finite cases follow by the rational root test.

\textbf{First family.} Here $W=1-Z$. Every solution ratio to $C$ belongs to $\Z[Z]$, since the two generators $Z,1-Z$ and their inverses belong to this ring. Every such ratio also lies in $\Q+\Q Z$. The intersection is $\Z+\Z Z$ by the monic cubic relation. Consequently every solution has the form $x A_1+y A_2$ for integers $x,y$. No unimodularity of these two vectors is needed.

Expanding the norm gives
\[
 \Nm(xZ+y(1-Z))=x^3+(P-2)x^2y+(1-P)xy^2+y^3=\Phi_{P-2}(x,-y)
\]
in the notation of Mignotte [M]. Indeed $\Phi_{-n-1}(-y,-x)=\Phi_n(x,y)$. Thus we can take $n\ge0$. The values $0\le n\le4$ are impossible since the discriminant on the sublattice is at least $D$. For $n\ge5$ Mignotte's theorem [M, p.~482] gives only five solutions, contradicting the assumed eight.

\textbf{Second family.} For $(4,1,1,1,2)$ the second sign gives $W=h(1-Z)$. Put $t=1/h$ temporarily. The equations give
\[
             Q-P=t^3,\qquad Q=3-2t^3+t^6.\tag{5a}
\]
Thus $t\in\Z$ since $t$ is rational. Now $Z=1-tW$, so every solution ratio belongs to $\Z[W]\cap(\Q+\Q W)=\Z+\Z W$ as before. Using the basis $W,1-tW$ of this module gives
\[
 \Nm((x-ty)W+y)=x^3-(t^4-t)x^2y+(t^5-2t^2)xy^2+y^3 .
\]
Appendix C excludes this row for both signs of $t$ using just the required large solution. For comparison, Bennett and Ghadermarzi [BG, Theorem 1.2] give at most six solutions for every integer $t$, including the extra solution at $t=-1$. We do not need their treatment of negative parameters.

\endgroup
\page{When the intersection is the tiny point}
Return to $n=0$. Only the selected pairs and the large solution on type 1 are needed in Sections 9--12. Write $P=A_2$, so $U(P)=X$, $Q=A_1$, $R=B_1$, $a=T(Q)$, $d=T(P)$. The following gives the normal form directly. In the coordinates $\tau=-U_1/2$, $o=U_2-U_3$ the line through $Q,R$ is $o=2p_1+2\kappa_1(\tau-a)$. As $|\tau(P)|\le(d+.347)/2<\rho-.000085$, we have $|\tau(P)-a|<L_1$. Thus
\[
 3d-\theta(d)\le|o(P)|<.0133,\qquad |o(P)|<2.01e^{-3a},\qquad d<.12 .
\]
All three absolute normalized factors at $P$ lie between $.78$ and $1.6$. Factors 2 and 3 have the same sign, since otherwise their sum has magnitude below $1.6|o(P)|<.022$.

\textbf{Changing the base.} Let $M$ have columns $(p,r),(q,s)$ with $\det M=\pm1$ and $F(p,r)=1$. For $F'=F\circ M$, carry the labels with the roots. Since $\prod_j(p-r\alpha_j)=1$, subtraction of the transformed roots gives
\[
 \alpha'_j=\frac{s\alpha_j-q}{p-r\alpha_j},\qquad
 \delta'_j=(\det M)(p-r\alpha_j)\delta_j,\qquad w'=(\det M)w.
\]
Hence $\lambda'_j(S)=\lambda_j(MS)$ at every point $S$. In particular the type, $T$ and $H$ are preserved under the solution bijection. The denominator is a unit, so the inverse substitution also gives equality of the two orders.

Base at $P=(1,0)$ and write $F=X^3+BX^2Y+CXY^2+EY^3$, $Q=(x,y)$. We have
\[
 |3\alpha_1+B|=|\delta_2-\delta_3|\le1.6e^\rho |o(P)|,\quad
 |x-\alpha_1 y|\le e^{-2a}/.78,\quad |y|\le4e^{a-\rho},
\]
the last by the two-factor determinant. Hence
\[
 |3x+By|\le 3|x-\alpha_1y|+|3\alpha_1+B|\,|y|
 \le (3/.78+4\cdot1.6\cdot2.01)e^{-2a}<17e^{-2a}<1.
\]
Substitution of $3x=-By$ gives $(2B^3-9BC+27E)y^3=27$ and $y=\pm1$, since the coefficient is $0,\pm2$ modulo 9. In detail, $y^3\mid27$ and $|y|=3$ would force the coefficient to be $\pm1$. With $|y|=1$, the two columns $P,Q$ are unimodular and the $X^2Y$ coefficient is $3x+By=0$. Thus
\[
 F=X^3-mXY^2+Y^3,\qquad D=4m^3-27,\qquad m\ge691.
\]
Here $4\cdot690^3-27<e^{21}$ and the new coordinates of $P,Q$ are $(1,0),(0,1)$.

\textbf{Identifying the root.} The root of index 1 satisfies
$|\alpha_1|=|\lambda_1(Q)/\lambda_1(P)|\le e^{-2a}/.78<1$.
The root of $f(X)=X^3-mX+1$ in $(0,1)$ is the middle root $\theta$.
The other roots lie outside $[-1,1]$. Section 1 supplies a large point of the same type as $Q,R$. Both changes of base preserve its parameter $c$ and carry it to the middle-root type. Thus Section 2 gives $c>7(6\rho+\log 3)^2>110\rho$, contradicting the lemma below.

\subsection*{Relation to work on the square parameter}
For $m=a^2$ with integer $a\ge27$, Wakabayashi [W, Lemma 3.5] already excludes the interval $a^{-2}<x/y<a^{-2}+5/(2a^8)$ for a solution. This suffices here. Indeed $a^{-2}<\theta<2a^{-2}$ and $\theta-a^{-2}=\theta^3/a^2$ first give $\theta<(1+8a^{-6})a^{-2}$, then $a^{-8}<\theta-a^{-2}<1.01a^{-8}$. Under the contradictory assumption $c\ge110\rho$, (A) below gives $|x/y-\theta|<a^{-220}$ since $e^\rho>a$ and $y\ne0$. The interval exclusion applies.

The same square family is the specialization $(A,B,C)=(0,T,-T)$ of [AMZ, Theorem 1.1]. The three polynomials are distinct. That theorem supplies effective eventual specialization of integral solutions from a finite set of polynomial solutions. Our middle-root bound treats every integer $m\ge691$ directly, including nonsquares, without classifying solutions at the other two roots.
\page{Bounding the middle-root solutions}\label{middle7}
\textbf{Middle-root lemma.} Let $m\ge691$ be an integer, $D=4m^3-27$, $\rho=\frac16\log D$ and $\theta$ the middle root of $f(X)=X^3-mX+1$. If $x^3-mxy^2+y^3=1$ with $x,y\in\mathbb Z$ and the least absolute normalized factor corresponds to $\theta$, its parameter $c=T(x,y)$ satisfies
\[
                            c<110\rho .
\]
No restriction on the square class of $m$ is needed.

\textbf{Proof of the lemma.} Assume $c\ge110\rho$. For clarity, for a root $\alpha_j$ put $\delta_j=\alpha_{j+1}-\alpha_{j+2}$, $w^3=\prod\delta_j$, $\lambda_j=\delta_j(x-\alpha_j y)/w$, with real $w$. We have $|w|=e^\rho$ and $e^{-2c}=|\lambda_\theta|$. The gap opposite the middle root is the largest, hence at least $e^\rho$, giving
\[
       |x-\theta y|\le e^{-2c},\qquad |y|<e^c.\tag{A}
\]
For the second inequality, the other two normalized factors are bounded by $\sqrt2 e^c$ in absolute value by their product and their sum. At $(1,0)$ all factors are bounded by 3 since the roots lie in $(-\sqrt m-1,\sqrt m+1)$ and $e^\rho>\sqrt m$. Take the determinant of two normalized factors at these two points. Its absolute value is $e^\rho |y|\le 6\sqrt2 e^c$.

Let $W=\sqrt{-3D}$, $H=|W-9|=\sqrt{12m^3}$, $T=(W+9)/(W-9)$ and $z=1-T=-18/(W-9)$. Here $H$ is a local notation. Then $|z|<.0003$ and $|T|=1$. For $v=6mX-9$, expansion gives
\[
 (W+9)(v+W)^3+(W-9)(v-W)^3=2W(6m)^3 f(X).
\]
At $X=\theta$ we have $1/m<\theta<2/m$ by direct substitution, so $|v|<3$. Thus
\[
               -(v-W)/(v+W)=T^{1/3},
\]
with the branch at $T=1$ taking value 1, since this cube root is within $6/|W|$ of 1.

\page{The approximation and the integer obstruction}
For $n\ge1$ define $A_n,B_n$ respectively by the upper and lower signs in
\[
 \sum_{j=0}^n\binom{n\pm1/3}{j}\binom{2n-j}{n}(-z)^j .
\]
We shall verify in Section 12 that
\[
 |A_n|,|B_n|\le4^n,\qquad
 |A_n-T^{1/3}B_n|\le
 \frac{|z|}{3(1-|z|)}
 \left(\frac{|z|^2}{4(1-|z|)}\right)^n,\tag{B}
\]
and $A_nB_{n+1}-A_{n+1}B_n\ne0$ at this $z$.

Set $P_n=(W-9)^n A_n$, $Q_n=(W-9)^n B_n$. Both belong to $\mathbb Z[W]$. Indeed $18^j\binom{n\pm1/3}{j}$ is integral. At primes other than 3 the factors in arithmetic progression of step 3 supply the factorial valuations. At 3 it suffices that $j+v_3(j!)\le2j$.
Consider
\[
 I_n=(6mx-9y)(P_n+Q_n)+Wy(P_n-Q_n)\in\mathbb Z[W].
\]
If nonzero, $|I_n|\ge1$ since $W$ is purely imaginary of modulus greater than one. At least one of $I_n,I_{n+1}$ is nonzero: the two consecutive rows $(P_k,Q_k)$ are independent and the map $(x,y)\mapsto (6mx-9y+Wy,6mx-9y-Wy)$ is invertible.

Using the branch just established, the linear form at $(\theta,1)$ equals
$(6m\theta-9+W)(P_n-T^{1/3}Q_n)$. Split $(x,y)=(x-\theta y,0)+y(\theta,1)$. From (A), (B), $|6m\theta-9+W|<1.01H$ and $|z|=18/H$ we obtain
\[
 |I_n|\le12m e^{-2c}(4H)^n+7e^c(82/H)^n .\tag{C}
\]
Choose $n=\lceil(c+\log100)/\log(H/82)\rceil$. The second term in (C) is at most $.07$ for both $n,n+1$. Since $\log H\ge3\rho+\frac12\log3$ and $\rho\ge3.5$,
\[
 \frac{\log(4H)}{\log(H/82)}<1.88 .
\]
Also $H^2/D=3+81/D<3.001<e^{1.1}$, so $\log H<3\rho+.55$ and $\log m<2\rho$. For either index the logarithm of the first term is therefore below
\[
 \log(12m)-2c+1.88(c+\log100)+2\log(4H)
 <8\rho+15.1-.12c\le15.1-5.2\rho\le-3.1.
\]
Here $\log12+1.88\log100+2(\log4+.55)<15.02$. Both consecutive values have modulus at most $e^{-3.1}+.07<.12$, a contradiction.

\page{Verification of the diagonal Pad\'e identities}
Write $A=A_n$, $B=B_n$, $\gamma=1/3$ and $U=(1-z)^\gamma B$. Extracting the coefficient of $s^n$ from
$(1+s)^{n-\gamma}(1+(1-z)s)^{n+\gamma}$ gives
\[
 A=\sum_{j=0}^n\binom{n+\gamma}{j}\binom{n-\gamma}{n-j}(1-z)^j .
\]
The coefficients are positive and sum to $\binom{2n}{n}$, so $|A|\le4^n$. Reversing $\gamma$ gives the same bound for $B$.

Put $a=-n-\gamma$, $b=-n$, $d=-2n$. By consecutive coefficient ratios, $A$ satisfies
\[
 z(1-z)Y''+[d-(a+b+1)z]Y'-abY=0.
\]
The polynomial $B$ satisfies the equation with $a,b$ replaced by $d-a,d-b$ up to interchange. Differentiating $U$ gives the first equation since $d-a-b=\gamma$. Both $A$ and $U$ have constant term $C=\binom{2n}{n}$. Their coefficients satisfy
\[
 (j+1)(j+d)Y_{j+1}=(j+a)(j+b)Y_j.
\]
The first exceptional step is $j=2n$, so $A-U=K z^{2n+1}+O(z^{2n+2})$.

To evaluate $K$, the polynomial $(1-z)(A'B-AB')+\gamma AB$ equals
$(1-z)^{1-\gamma}(A'U-AU')$. Its degree is at most $2n$ and its first possible term is $(2n+1)CK z^{2n}$. The derivative terms on the left have degree at most $2n-1$ after the leading cancellation. Comparing top coefficients,
\[
 K=\frac{\gamma\binom{n+\gamma}{n}\binom{n-\gamma}{n}}{(2n+1)C}
 =\frac{\gamma\prod_{j=1}^n(1-\gamma^2/j^2)}{(2n+1)C}
 \quad\text{so}\quad 0<K\le\frac1{3\cdot4^n}.
\]
Here $(2n+1)C\ge4^n$. The recurrence beyond the exceptional index gives, with rising factorials,
\[
 A-U=K z^{2n+1}\sum_{j\ge0}
 \frac{(n+1-\gamma)_j(n+1)_j}{(2n+2)_j j!}z^j .
\]
Dropping the ratio $(n+1-\gamma)_j/(2n+2)_j\le1$ gives (B). Finally $A_nB_{n+1}-A_{n+1}B_n$ has degree at most $2n+1$ and first term $K\binom{2n+2}{n+1}z^{2n+1}$. This proves the required nonvanishing at every nonzero $z$.\hfill$\square$

The lemma gives $c<110\rho$, contrary to Section 9. The case $n=0$ is therefore excluded as well. This proves the theorem, subject to the estimate in Appendix A.
\setcounter{section}{0}\renewcommand{\thesection}{\Alph{section}}\renewcommand{\theHsection}{seven.letter.\arabic{section}}
\page{The off-diagonal estimate}
This is a version of the argument of [B, Sections 5--6, especially Lemma 6.2]. We give the details since Section 2 uses it below the usual large-solution cutoff.

Put $\Delta=3D$. Let $P_1,P_2$ be two solutions of $F=1$ on the same type, $X=\sqrt{H(P_1)}$, $Y=\sqrt{H(P_2)}$, $X\le Y$. It suffices to assume
\[
 3\sqrt{\Delta}/X^3<10^{-9}.
\]
Then, for every integer $r\ge9$,
\[
 1<\frac{4^r}{2}\Delta^{1/3}X^{3r}Y^{-2}
       +\frac{2.3^r}{2}\Delta^{r-1/6}YX^{-3r}. \tag{A.1}
\]
In particular the proof needs no lower bound $X>.24\Delta$. We use the unscaled polynomials throughout, so there is no division by a coefficient gcd.

\subsection*{Resolvents and choice of branch}

Work in coordinates based at a solution as in Section 1. Let $\omega=e^{2\pi i/3}$, $\xi=w(\lambda_1-\omega\lambda_2)$ and $\eta=\bar\xi$. Choose the square root $d_0=\sqrt{-\Delta}$ with the sign for which $\xi^3-\eta^3=3d_0 F$. This follows by expansion using $\sum\lambda_i=0$. Also $\xi\eta=H$. The sum $G_0=\xi^3+\eta^3$ is one of the two signs of the integral cubic covariant, since their squares are the same polynomial. Its sign is immaterial.

For the rotations $(\omega^j\xi,\omega^{-j}\eta)$, the distances $|\omega^j\xi-\omega^{-j}\eta|$ equal $\sqrt3|w|$ times the magnitudes of $\lambda_2,\lambda_3,\lambda_1$, in that order. Hence the same rotation makes $q_i=\eta_i/\xi_i$ closest to 1 at both inputs, where subscripts now mean evaluation. This preserves all cube and product identities. For $z_i=1-q_i^3$ we have
\[
 |q_i|=1,\quad 0<|z_i|=3\sqrt{\Delta}/|\xi_i|^3<10^{-9},\quad |1-z_i|=1.
\]
Indeed $|\arg q_i|\le\pi/3$. Thus $|1+q_i+q_i^2|=1+2\cos(\arg q_i)\ge2$ and $|1-q_i|<5\cdot10^{-10}$. The same denominator equals $3-|1-q_i|^2$, so
\[
 |1-q_i|<1.012\,\sqrt\Delta/|\xi_i|^3 .
\]
In particular $q_1$ is the analytic cube root of $1-z_1$ continued from the value 1 at zero.

\subsection*{The polynomial pair}

For this section set $z=z_1$, $A=A_{r,1}$ and $B=B_{r,1}$. The polynomial pair is determined by
\[
\begin{aligned} A(z)&=\sum_{m=0}^{r}\binom{r-2/3}{m}\binom{2r-1-m}{r-1}(-z)^m,\\
 B(z)&=\sum_{m=0}^{r-1}\binom{r-1/3}{m}\binom{2r-1-m}{r}(-z)^m .\end{aligned}
\]
In the second sum the last lower index is $r$. This matches the hypergeometric expression on [B, p.~1520]. The identity for $A(1-T)$ below also follows by taking the coefficient of $u^r$ in $(1+u)^{r-1/3}(1+Tu)^{r-2/3}$, first expanding the second factor as $(1+u-(1-T)u)^{r-2/3}$.

Put $f(T)=A(1-T)$, $h(T)=B(1-T)$ and
\[
 K_r=\binom{r-2/3}{r}\binom{r-1/3}{r},\qquad
 f(T)=\sum_{j=0}^r\binom{r-2/3}{j}\binom{r-1/3}{r-j}T^j.
\]
Thus $f$ has positive coefficients, $|A(z)|\le A(0)=\binom{2r-1}{r}$ when $|1-z|=1$, and $f(0)[T^r]f=K_r$.

\clearpage\subsection*{Remainder and nonvanishing}
For completeness, the series and remainder used here have a short proof. Take $a=2/3-r$, $b=-r$, $c=1-2r$. The coefficient ratios give the equation
\[
 z(1-z)u''+[c-(a+b+1)z]u'-ab\,u=0
\]
for $A$, and the same equation with $a,b$ replaced by $c-a,c-b$ for $B$. Direct differentiation then gives the first equation for $(1-z)^{1/3}B(z)$ since $c-a-b=1/3$. The coefficient recurrence is
\[
 (m+1)(m+c)u_{m+1}=(m+a)(m+b)u_m.
\]
Both solutions have the same constant term. The first exceptional index of the recurrence is $m=2r-1$, so $A-(1-z)^{1/3}B=O(z^{2r})$. This handles the negative integer $c$ directly.

It follows at $T$ and $1/T$ near 1 that the polynomial
\[
 T^r\bigl(f(T)f(1/T)-h(T)h(1/T)\bigr)
\]
has a zero of order at least $2r$ at 1. Its degree is at most $2r$ and the top coefficient is $K_r>0$ since $\deg h=r-1$. It is exactly $K_r(T-1)^{2r}$. At $T=1-z$ this proves $|A(z)|\ne|B(z)|$, and therefore
\[
 \Sigma=q_2 A(z)-q_1 B(z)\ne0 .
\]
The reciprocal identity also determines the leading coefficient of $A-(1-z)^{1/3}B$. In the product difference the two leading errors contribute equally, since $2r$ is even. Thus the coefficient is $\lambda_r=K_r/(2A(0))=K_r/\binom{2r}r$. The recurrence beyond $2r$ gives
\[
 A-(1-z)^{1/3}B
  =\lambda_r z^{2r}\sum_{n\ge0}
    \frac{(r+2/3)_n(r)_n}{(2r+1)_n n!}\,z^n ,
\]
where $(x)_n=x(x+1)\cdots(x+n-1)$. Removing the ratio $(r+2/3)_n/(2r+1)_n\le1$ bounds the absolute remainder by $\lambda_r |z|^{2r}(1-|z|)^{-r}$. This keeps the $r$-dependent loss inside the exponential base.

\subsection*{The arithmetic lower bound}

This is the step most sensitive to a change of hypotheses in [B, p.~1521]. Here is a direct proof. Use $K=\mathbb Q(d_0)$ and
\[
 \mathcal R=\{(m+n d_0)/2:\ m,n\in\mathbb Z,\ m\equiv n\Delta\pmod2\}.
\]
This is the quadratic order of discriminant $-\Delta$, since $-\Delta\equiv0,1\bmod4$. It need not be maximal.

Both $\xi^3$ and $\eta^3$ have coefficients in $\mathcal R$. Indeed $(G_0\pm3d_0F)/2$ has the required parity since $G_0^2+27DF^2=4H^3$ gives $G_0\equiv DF\bmod2$ coefficientwise by injectivity of squaring in $\mathbb F_2[X,Y]$. Also $\xi(P)\eta(Q)\in\mathcal R$ for integral $P,Q$. Its trace is $H(P+Q)-H(P)-H(Q)$, and its difference from its conjugate is $\pm d_0\det(P,Q)$, since the discriminant of $H$ is $-\Delta$. The trace has parity $\Delta\det(P,Q)$ from the middle coefficient of $H$. In particular, $\xi/\xi_2$ and $\eta/\eta_2$ are linear forms over $K$.

Set $V=\xi_1^3$, $Z=\xi_1^3-\eta_1^3=3d_0$. Both
\[
 A_0=V^r A(Z/V),\qquad B_0=V^{r-1}B(Z/V)
\]
belong to $\mathcal R$. To check denominators, $\binom{u/3}{m}$ has denominator dividing $3^{m+v_3(m!)}$ for integral $u$. For any other prime the factors $u-3j$ for $0\le j<m$ contain at least $\lfloor m/p^a\rfloor$ multiples of $p^a$ for every $a\ge1$. Since $v_3(m!)\le\lfloor m/2\rfloor$ and $3\mid\Delta$, the factor $Z^m$ removes the entire denominator in $\mathcal R$.

\clearpage\subsection*{The cube of the linear form}
With $H_i=H(P_i)$ set
\[
 \mathcal L=\xi_1^{3r}\xi_2\Sigma=\eta_2 A_0-H_1\xi_1\xi_2 B_0 .
\]
The power $r-1$ in $B_0$ is important here. We have $\mathcal L^3\in\mathcal R$. In the expansion the two pure terms use $\eta_2^3$ and $\xi_1^3\xi_2^3$. The first cross term uses $\eta_2^2\xi_1\xi_2=H_2\xi_1\eta_2$. The other uses $3\eta_2\xi_1^2\xi_2^2=H_2(3\xi_1^2\xi_2)$, and the parenthesis is the coefficient of $u$ in $\xi(P_1+uP_2)^3$. All are in the stated order.

Finally $v=\mathcal L/\eta_2\in K^\times$, since $\xi_1\xi_2/\eta_2=(\xi_1/\xi_2)\xi_2^3/H_2$ and $\Sigma\ne0$. If $\mathcal L^3$ were real, comparing it to its conjugate would yield
\[
 (\eta_2^3)^2=(H_2\bar v/v)^3 .
\]
Thus $\eta_2^3$ is a cube in $K$ since the exponents 2 and 3 are coprime. Rotate $\eta$ by a cube root of unity so that its value at $P_2$ lies in $K$, and rotate $\xi$ by the conjugate. Their coefficient ratios place both rotated linear forms over $K$. Factoring their difference of cubes then gives a linear factor of $F$ over $K$, impossible for a rationally irreducible cubic over a quadratic extension. Consequently $\mathcal L^3$ is nonreal in $\mathcal R$ and
\[
 |\mathcal L|^3\ge\sqrt{\Delta}/2,\qquad
 |\mathcal L|\ge 2^{-1/3}\Delta^{1/6}.
\]
Neither this arithmetic proof nor nonvanishing of $\Sigma$ used a large-solution cutoff.

\subsection*{Constants for all orders}

Put $\eta_0=10^{-9}$. Apply the triangle inequality to $(q_2-1)A+(A-q_1B)$. Combining the preceding estimates, the two coefficients of $\Delta^{1/3}X^{3r}Y^{-2}$ and $\Delta^{r-1/6}Y X^{-3r}$ may be taken to be
\[
 C_1=1.012\,2^{1/3}\binom{2r-1}{r},\qquad
 C_2=2^{1/3}\lambda_r\left(\frac9{1-\eta_0}\right)^r .
\]
It suffices to enlarge these coefficients strictly. The elementary central binomial bounds
\[
 4^r/(2\sqrt r)\le\binom{2r}r\le4^r/\sqrt{r+1}\qquad(r\ge1)
\]
follow from the ratio $(2r+1)/(2r+2)$ after division by $4^r$. For $K_r$ one has
\[
 K_1=2/9,\qquad \frac{(r+1)K_{r+1}}{r K_r}=1+\frac2{9r(r+1)},\quad
 rK_r\le(2/9)e^{2/9}.
\]
Here $\sum_{j\ge1}1/(j(j+1))=1$. Thus
\[
 C_1<.638\,4^r/\sqrt r,\qquad
 C_2<.700\,(2.252)^r/\sqrt r
\]
by $2^{1/3}<1.26$ and $9/(4(1-10^{-9}))<2.252$. This proves (A.1) with margin for $r\ge9$ and even for $r\ge2$. These bounds do not use a table for small orders.
\page{Excluding eight below the threshold}\label{bridge7}
For $0<D\le10^6$, $D\ne49$, we use [B, Section 9]. Bennett used PARI/GP for units and lattice reduction and KANT for checks. In what follows assume $10^6<D<e^{21}$. For this middle range we use [C, Proposition 6.1(i)] and the calculation below. No complete Thue solver enters this calculation.

\subsection*{Choosing a base point}
If there are at most four small points we are done. Otherwise two small points $P,Q$ have the same type. Write $s<m<M$ for the magnitudes of the three normalized factors at a point, so $M=s+m$, $smM=1$ and $H=D^{1/3}(s^{-1}+s^2)$. Order the points by $M_P\le M_Q$. We claim $H(P)\le D$ as in [C, Lemma 16.3]. Indeed otherwise $s_P<1/(D^{2/3}-1)$ since $s_P<1$. Also $M_Q\le\sqrt{m_Q M_Q}+s_Q\le.72D^{5/6}+1$ and $s_QM_P\le1/m_Q\le2^{1/3}$ since $1\le2m_Q^3$. The determinant with the common least index would give
\[
 D^{1/6}\le s_P M_Q+s_Q M_P\le
 \frac{.72D^{5/6}+1}{D^{2/3}-1}+2^{1/3},
\]
impossible on dividing by $D^{1/6}$ and using $D>10^6$.

\subsection*{Exhausting the forms}
Use $P$ as first column. By shearing and changing the sign of the second variable, write the form as
\[
 F=X^3+bX^2Y+cXY^2+dY^3,\quad b=0,1,\quad d>0\ \text{if } b=0.
\]
Put $U=1\,318\,815\,734=\lfloor e^{21}\rfloor$, $\mathcal P=b^2-3c=H(1,0)$ and $G=2b^3-9bc+27d$. Since $0<\mathcal P\le D\le U$, we need only $-439\,605\,244\le c\le0$. The identity $27D=4\mathcal P^3-G^2$ gives the exact loop
\[
 \begin{split}
 \max(0,4\mathcal P^3-27U)&\le G^2\le4\mathcal P^3-27\max(\mathcal P,10^6+1),\\
 G&\equiv2b^3-9bc\pmod {27}.
 \end{split}
\]
For $b=0$ the enumeration took only positive $G$. For $b=1$ it allowed both signs, counting zero once. There are $21\,200\,079$ triples, of which $455\,038$ have a rational root. The latter are recognized by an integer root since the polynomial is monic. All roots lie between $-40000$ and $40000$ since the sum of their squares is $b^2-2c<40000^2$.

\clearpage
\subsection*{Exhausting the small points}
For $f(X)=F(X,1)$, let $\alpha_i$ be closest to $x/y$ when $y\ne0$. Since $\sum\delta_j^2=2\mathcal P\le2D$, we have $|f'(\alpha_i)|=\sqrt D/|\delta_i|\ge1/\sqrt2$. Also $|x-\alpha_jy|\ge|\alpha_i-\alpha_j||y|/2$ for $j\ne i$. Thus
\[
 |x-\alpha_i y|\le \frac{4}{|f'(\alpha_i)|y^2}\le\frac{4\sqrt2}{y^2}.
\]
Let $\mathcal Q=bc-9d$. Completing the square in the Hessian gives
\[
 3Dy^2\le(2\mathcal P x+\mathcal Q y)^2+3Dy^2=4\mathcal P H,
 \qquad y^2\le432\mathcal P D/625 .
\]
A solution is primitive. After orienting the pair to $y>0$ we may test $|F|=1$ and restore the sign afterward. For $y\ge12$ the approximation error for $x/y$ is less than $1/(2y^2)$, so Legendre's criterion puts it among the convergents of one of the three roots. For $1\le y\le11$ the program enclosed each root in $[h+a/256,h+(a+1)/256]$ with $h$ integral and $0\le a<256$. It took the floors of the endpoints multiplied by $y$ and enlarged the integer interval at both ends by $6,2,1$ for $y=1,2,\ge3$ respectively. This includes every candidate by the preceding bound. With $y=0$ only $(1,0)$ is needed.

\subsection*{Integer implementation and result}
The program \texttt{recount4.c} compares a rational $p/q$ to a specified root by counting the roots strictly above it. The sign changes in the coefficients of $f(p/q+X)$, ignoring zero coefficients, give that number exactly by Descartes' rule since all roots are real. This also gives the integer parts and detects integer roots. For the fractional part of each irrational root the program used successive convergents $p_0/q_0,p/q$. The ratios $(p_0+kp)/(q_0+kq)$ move monotonically from the preceding side to the current side. The last $k$ on the preceding side is the next partial quotient. Doubling and bisection find it up to the denominator cap. If the cap intervenes, testing the endpoint and stopping is safe since subsequent denominators exceed it. Every candidate is tested by substitution, with duplicates removed. Integer square roots use a floating seed corrected in both directions by integer comparisons.

\textbf{Integer widths.} The denominator satisfies $q\le Y=1\,096\,442\,811$ by the Hessian bound. For $h=\lfloor\alpha_i\rfloor$, the mean value theorem gives
\[
 |f(h)|,\ |f'(h)|\le (3\cdot40000+2)40000+439\,605\,244=5\,239\,685\,244.
\]
For $|p|\le q$ the absolute term sum of $q^3 f(h+p/q)$ is therefore at most
$(120\,002+2\cdot5\,239\,685\,244)Y^3<2^{124}$. Direct tests with $q\le11$ have residual $|p|\le17$ and satisfy the same bound. The C program widens the products before multiplication. The signed 128-bit checks for the cubic, the Hessian and the discriminant loop are detailed in \texttt{widths.py}.

Of the $20\,745\,041$ irreducible triples, $7\,968$ have four small points and $728$ have five. None has more. The program \texttt{recount.py} checks equality of all five-point sets with the inputs to the next step. Thus we need only exclude a large solution on one type of each of these 728 rows.

\clearpage
\subsection*{A marked type and two independent units}
We now work with a row having exactly five small points. Here $2.3<\rho<3.5$. For each row take the basis point $(1,0)$ and $U_0=U(1,0)$. The certificate marks two points on a single type with parameters $1<A$, $A+2<C<18$. It also selects two units $\eta,\zeta$ among the five solutions, with independent absolute logarithm vectors $v,w$. These choices need not be the marked pair. The certificate verifies $\|U_0\|_\infty<40$ and $\|v\|_\infty,\|w\|_\infty<70$.

Every nonzero lattice vector has spread greater than $4.8$. Indeed a nonrational unit generates a suborder of discriminant at least $D$. If its ordered logarithms are $u_1\ge u_2\ge u_3$, its three absolute conjugate differences have product at most $8e^{2u_1+u_2}=8e^{u_1-u_3}$. Thus $u_1-u_3>\log125>4.8$. The open spread ball of radius $2.4$ embeds into the quotient. In the coordinates $(u_1-u_3,u_2-u_3)$ its area is $3(2.4)^2$. The determinant of this change is three, giving $V\ge5.76$.

Suppose there is a large solution of the marked type with parameter $T$. Then $T>C$ by monotonicity and the same-type determinant gives
\[
 1\le e^{T-2C-\rho+\theta(T)}+e^{C-2T-\rho+\theta(C)}.
\]
If $T\le C+1$, this is impossible since $C>3$, $\rho>2.3$, $\theta(C)<.347$. Also $\theta(C)/\theta(A)<2e^{-6}<.005$ by $x/2\le\operatorname{arsinh}x\le x$ on $[0,1]$. Thus the two successive absolute transverse slopes are respectively greater than $.995\theta(A)/18$ and less than $.010\theta(A)$. The differences are independent. As in Section 2,
\[
 5.76\le V\le|\det|\le2T(\theta(A)+\theta(C))<2T\cdot.025\cdot1.005.
\]
Hence $T>100$. With $U$ the large point, Cramer's rule gives
\[
 k(U-U_0)=b'v+d'w,\quad k=|[v,w]|/V\in\Z,\quad b',d'\in\Z.
\]
Indeed, up to a common sign, $b'=[U-U_0,w]/V$ and $d'=[v,U-U_0]/V$. The determinants are integer multiples of $V$, so no assumption on a fundamental system of units is needed. Since $\|U\|_\infty=2T$, we get $1\le k\le2\cdot70^2/5.76<2000$ and $|b'|,|d'|\le2(2T+40)70/5.76<60T$.

\clearpage
\subsection*{A bound uniform in the 728 rows}
Take the same ordered pair $j,l$ of indices complementary to the marked type in all three differences. Set $L=v_j-v_l$, $J=w_j-w_l$ and $K=(U_0)_j-(U_0)_l=\log|\delta_j/\delta_l|$. Then
\[
 \ell=b'L+d'J+kK=k(U_j-U_l),\qquad 0<|\ell|=2k\theta(T)\le k e^{-3T}.
\]
The positive numbers $e^L,e^J,e^K$ lie in the real splitting field of degree $d=3$ or $6$. The first two are units. Every embedding permutes the roots, so their absolute logarithmic heights are at most $140$. For the third use projective height on the pair of integral root differences. Finite contributions are nonpositive and each archimedean maximum is at most $e^{40+\rho}<e^{44}$. Also $|L|,|J|\le140$ and $|K|<80$. Thus $A_i=1000$ exceeds $\max\{d\,h(\gamma_i),|\log\gamma_i|,.16\}$ for each factor $\gamma_i$.

Apply [Ma, Corollary 2.3] directly to the nonzero linear form $\ell$. Omit terms with zero coefficient or zero logarithm. For the remaining $1\le t\le3$ terms the common height parameter is $1000$, so Matveev's $B$ is the largest absolute coefficient and $1\le B\le60T$. The field is real. Thus $\varkappa=1$ in [Ma, (2.6)], and $e/2<1.4$ gives
\[
 \begin{aligned}
 -\log|\ell|&<1.4\cdot30^{t+3}t^{4.5}d^2(1+\log d)1000^t(1+\log B)\\
 &\le 1.4\cdot30^6\cdot3^{4.5}\cdot6^2(1+\log6)1000^3(1+\log(60T))\\
 &<1.45\cdot10^{22}(1+\log(60T)).
 \end{aligned}
\]
Since $0<|\ell|\le2000e^{-3T}$, we have
\[
 3T-\log2000<1.45\cdot10^{22}(1+\log(60T)).
\]
This fails at $T=10^{24}$ since $\log(60\cdot10^{24})<60$, and $3>1.45\cdot10^{22}/T$ thereafter. Consequently $|b'|,|d'|<B_0=10^{26}$.

\subsection*{The finite certificate}
Let $S=2^{448}$. The verifier enclosed $SL,SJ,SK$ in integer intervals with lower endpoints $L_0,J_0,K_0$ and widths $w_L,w_J,w_K$. Since $2000Se^{-300}<2^{30}$, we would have
\[
 |b'L_0+d'J_0+kK_0|\le E=2^{30}+B_0(w_L+w_J)+2000w_K.
\]
For $M=|L_0|>0$ write $\|x\|_M=\min_{h\in\Z}|x-hM|$. The supplied positive integer $g$ in each row satisfies
\[
 \min_{1\le k\le2000}\|gkK_0\|_M>gE+B_0\|gJ_0\|_M .
\]
Indeed, multiplying the putative linear form by $g$ and reducing modulo $M$ would give
$\|gkK_0\|_M\le gE+|d'|\|gJ_0\|_M$, a contradiction. This excludes a large solution on the marked type and proves seven.

The verifier brackets the three roots by sign changes in intervals of width $2^{-768}$. It encloses logarithms at both endpoints after extracting powers of two. For $1\le x\le2$ use $\log x=2\operatorname{artanh}((x-1)/(x+1))$. All products are rounded outwards at scale $S$. After 155 odd terms the tail before doubling is at most twice the next power, since the argument is at most $1/3$. The verifier checked the marked inequalities, determinants and all $728\cdot2000$ modular comparisons using integers.

Only the first ten fields of \file{small_bridge_witnesses.txt} enter the proof. The last three are diagnostics. At scale $2^{448}$ the minimum bit length of the positive integer slack in the modular test was 421. The stored \file{margin_bits} column has minimum 357.

\page{Direct exclusion of the second family}\label{family7}
This appendix excludes the row $(4,1,1,1,2)$ of Section 8. It uses the basis of the full unit lattice and the large solution on type 1. We need no classification of the other solutions of the parametric equation.

\subsection*{Discriminant and size of the ordinary start}
By (5a), $Z=1-tW$, where $t\in\Z\setminus\{0\}$, $Q=3-2t^3+t^6$ and $P=Q-t^3$. Substitution in the monic cubic of $Z$ gives the minimal polynomial of $W$ and the norm form in the basis $W,Z$:
\[
 \begin{aligned}
 f_t(X)&=X^3+(t^5-3t^2)X^2+(4t-t^4)X-1,\\
 F_t(x,y)&=\Nm(xW+yZ)=x^3+(t-t^4)x^2y+(t^5-2t^2)xy^2+y^3.
 \end{aligned}
\]
Both discriminants equal
\[
 D_t=t^{18}-10t^{15}+41t^{12}-90t^9+102t^6-40t^3-27.
\]
In fact $F_t(x,y)=F(xA_2+yA_1)$ since $\Nm(\eps(C))=1$. Thus $D_t=D|\det(A_2,A_1)|^6\ge D\ge e^{21}$. The maximum for $|t|\le3$ is $554\,545\,521$, so put $m=|t|\ge4$, $L=\log m$ and $\rho_t=\frac16\log D_t$. Bounding the lower powers in absolute value gives
\[
 .83m^{18}<D_t<1.17m^{18},\qquad
 H_t(0,1)=t^{10}-4t^7+7t^4-3t>.93m^{10}.
\]

The calculation of the normalized factors in Section 9 works for any nonzero determinant $d$ if the first column represents one. Indeed $\delta'_j=d(p-r\alpha_j)\delta_j$ and $w'=dw$. Only the equality of orders there uses unimodularity. The parameter of $A_1$ is therefore $a=T_{F_t}(0,1)$, and
\[
 e^{2a}=H_t(0,1)D_t^{-1/3}-e^{-4a}>
 (.93/1.06)m^4-1>.87m^4,\qquad e^{3a}>.81m^6.
\]

All units of $\ord$ belong to $\Z[W]^\times$. Indeed $Z,W$ and their inverses are in that ring and generate the norm-one group, and a sign accounts for norm $-1$. Every nonrational unit of $\ord$ thus generates a suborder of $\Z[W]$ of discriminant at least $D_t$. Applying the spread argument of [C, (F5)] with this discriminant gives
\[
 V\ge (3\rho_t-.6933)^2/4>17L^2,
\]
since $3\rho_t>9L-.1$ and $L>1.38$. We have used no equality between $\ord$ and $\Z[W]$.

\clearpage
\subsection*{The large solution and the unit basis}
Let $b=T(B_1)$ and let $T$ denote the parameter of the required large solution on type 1. Using the original $D$ in the successive gaps, Section 2 gives
\[
 17L^2<V\le 2T\{\theta(a)+\theta(b)\}<1.001T e^{-3a}.
\]
In particular $T>T_0=12m^6L^2>100$.

Write $v,w$ for the absolute logarithm vectors of $Z,W$ respectively. By Section 5, $|[v,w]|=V$. For the large solution $S$ there are therefore integers $r,s$ such that
\[
 U(S)=U(C)+rv+sw.
\]
Let $W_i$ be the three real conjugates in matching order and put $\delta_i=W_{i+1}-W_{i+2}$ in this appendix. The vector $(\lambda_i(C))_i$ is orthogonal to $(1,1,1)$ and to $(W_i)_i$ since $\lambda_i(A_2)=W_i\lambda_i(C)$. Its entries have product one. It is consequently proportional to $(\delta_i)_i$, with absolute proportionality factor $D_t^{-1/6}$. Hence $U_i(C)=\log|\delta_i|-\rho_t$.

The Cauchy root bound for the cubics of $Z,W$ and their reciprocal polynomials gives bounds $1.1m^6,1.1m^5$, respectively, on the conjugates and their reciprocals. In particular $\|v\|_\infty,\|w\|_\infty<7L$. Each absolute gap is at most $2.2m^5<m^6$, and the product of the three is $\sqrt{D_t}$, so each is greater than $m^{-4}$. Thus $\|U(C)\|_\infty<8L$. Cramer's rule gives
\[
 |r|,|s|\le\frac{2(2T+8L)7L}{17L^2}<5T.
\]
For the two indices $j,l$ complementary to the type, put $A=v_j-v_l$, $J=w_j-w_l$, $K=\log|\delta_j/\delta_l|$. The basis property gives coefficient one on $K$:
\[
 0<|rA+sJ+K|=2\theta(T)\le e^{-3T}.
\]
The real splitting field has degree at most six. The two unit ratios have height at most $14L$ and the gap ratio has projective height at most $6L$. All three logarithms have absolute value at most $14L$. Apply [Ma, Corollary 2.3] as in Appendix B, now with common height parameter $100L$ and $B\le5T$. We obtain
\[
 3T<1.45\cdot10^{19}L^3(1+\log(5T)).
\]
For $m\ge3000$, $L>8$ and $1+\log(5T_0)=1+\log60+6L+2\log L<9L$. At $T_0$ the left side exceeds $35m^6L^2$ and the right side is less than $1.305\cdot10^{20}L^4$. The former is larger at $3000$ using $\log3000<9$, and $m^6/L^2$ increases thereafter. The derivative of the right side for $T\ge T_0$ is at most $1.45\cdot10^{19}L^3/T_0<3$. This excludes the entire range.

\clearpage
\subsection*{A finite test for both signs}
It remains to consider $4\le m<3000$. Here $100L<1000$, so the comparison of Appendix B gives $T<10^{24}$ and $|r|,|s|<B_0=10^{26}$. We tested all three choices of the complementary pair, taken in cyclic order. This avoids an assumption on the ordering of the conjugates.

With $S_0=2^{512}$ the program enclosed $S_0A,S_0J,S_0K$ in intervals with integer lower endpoints $A_0,J_0,K_0$ and widths at most two. Since $S_0e^{-300}<2^{94}$, a necessary condition is
\[
 |rA_0+sJ_0+K_0|\le E=2^{94}+4B_0+2.
\]
Put $M=|A_0|$. The program verified $M>2E$. For each integer $-B_0\le s\le B_0$ we need the number of multiples of $M$ in $[sJ_0+K_0-E,sJ_0+K_0+E]$. The program computed their total by the floor sums below. This allows every integer $r$. Define
\[
 \mathcal F(n,M,a,b)=\sum_{x=0}^{n-1}\left\lfloor\frac{ax+b}{M}\right\rfloor .
\]
With $n=2B_0+1$ and $c=K_0-B_0J_0$, the total is exactly
\[
 \mathcal F(n,M,J_0,c+E)-\mathcal F(n,M,J_0,c-E-1).
\]
The subtraction of one includes the left endpoint. For signed $a,b$ first remove quotient parts by Euclidean division, adding $\lfloor a/M\rfloor n(n-1)/2+\lfloor b/M\rfloor n$. With the reduced $0\le a,b<M$, put $u=a(n-1)+b$, $h=\lfloor u/M\rfloor$. The remaining sum vanishes if $h=0$. Otherwise it equals
\[
 h+\mathcal F(h,a,M,u-Mh).
\]
Indeed each level $1\le y\le h$ contributes $1+\lfloor(u-My)/a\rfloor$ terms. Reverse their order to get the formula. The modulus strictly decreases.

\textbf{Enclosures and results.}
The program \texttt{family\_four.py} brackets the three roots by sign changes at width $2^{-768}$ and evaluates $1-tW_i$ and the gaps by interval arithmetic. The routines in \texttt{family\_intervals.py} extract powers of two and take ten successive square roots, rounding outwards at scale $2^{640}$. For the resulting $1+z$ they check $0\le z\le1/1024$. The alternating series for $\log(1+z)$ through terms 64 and 65 gives lower and upper bounds. The routines multiplied by $1024$, restored the power of two using the same procedure for $\log2$, then took differences and rounded outwards to scale $S_0$.

The three runs partition $-4,4,-5,5,\ldots,-2999,2999$ by position modulo three. The program \texttt{family\_join.py} verifies coverage of all $5\,992$ signed parameters. All $17\,976$ counts are zero. This rules out the required large solution and completes the exclusion of this row.\hfill$\square$

\clearpage
\renewcommand{\running}{Verification and references}
\section*{Verification of Appendix A}
\pdfbookmark[2]{Verification of Appendix A}{seven.sources}
\textbf{Main calculation.} In \file{Seven/} run \file{bash audit/replay.sh} with assertions enabled and SymPy installed. The census requires GNU C with \file{__int128}, OpenMP and the undefined behaviour sanitizer. See the supplement for the GCC trap option. The lattice and elimination calculations use rational arithmetic. For the enumeration the three computations have the following common endpoint.
\begin{center}
\begin{tabular}{lrr}
\toprule
 & Both ordinary & Second tiny\\
\midrule
Configurations after symmetry & 6 & 13\\
After the tiny-point exclusions & 6 & 4\\
\bottomrule
\end{tabular}
\end{center}
The second line gives the ten rows in Section 8. The two unconstrained signs for three rows and the single sign for each other row give $3\cdot4+7\cdot2=26$ substitutions. The independent elimination uses explicit Sylvester determinants. The program \texttt{from\_coordinates.py} matches both printed lists to the logs and derives the signed expression of Section 7 directly from the two unit identities. The all-orders arguments in Sections 10--12 and Appendix A are analytic proofs. Tests of particular orders are consistency checks.

\textbf{Lower range.} The program \texttt{recount.py} recompiles the integer enumeration in Appendix B from the included C source. It orients each pair to represent $+1$ before comparing the five-point sets with the certificate input. The 728 rows are normalized triples, representing 182 equivalence classes in [C]. The script \texttt{verify\_bridge.py} checks the multipliers separately. Neither test reads any PARI/GP output.

\textbf{Dependencies.} For $0<D\le10^6$ we use [B, Section 9]. Appendix B uses [C, Proposition 6.1(i)] and [Ma, Corollary 2.3]. The large range uses [C, Sections 2--3, Propositions 6.1(i) and 7.1(ii), and (F1)--(F6) in Section 9]. The first family uses [M]. For the second we use Appendix C and [Ma]. The Pad\'e input [C, Proposition 6.1(i)] draws on Evertse and [B, Sections 5--7].

\makeatletter\def\toclevel@section{1}\makeatother
\addtocontents{toc}{\protect\setcounter{tocdepth}{1}}
\phantomsection\addcontentsline{toc}{section}{References}
\section*{References}
\small\setlength{\parskip}{.30em}
[AMZ] F. Amoroso, D. Masser and U. Zannier, \emph{Pencils of norm form equations and a conjecture of Thomas}, Mathematika \textbf{67} (2021), 897--916. \href{https://doi.org/10.1112/mtk.12104}{Theorem 1.1}.

\hypertarget{sourceB}{[B]} M. A. Bennett, \emph{On the representation of unity by binary cubic forms}, Trans. Amer. Math. Soc. \textbf{353} (2001), 1507--1534. \href{https://personal.math.ubc.ca/~bennett/B-Cubic.pdf}{Full text}, especially Sections 5--6 and 9.

[BG] M. A. Bennett and A. Ghadermarzi, \emph{Extremal families of cubic Thue equations}, J. Th\'eor. Nombres Bordeaux \textbf{27} (2015), 389--403. \href{https://personal.math.ubc.ca/~bennett/BeGh-JTNB-2015.pdf#page=4}{Theorem 1.2, p.~391}.

\hypertarget{sourceC}{[C]} G. V. Chudnovsky, \emph{Cubic Thue equations $F(x,y)=1$: at most five solutions for large discriminant and at most eight with one exception}, submitted 17 December 2026. All references to its numbering are to version 12.

\hypertarget{sourceL}{[L]} M. Laurent, \emph{Linear forms in two logarithms and interpolation determinants II}, Acta Arith. \textbf{133} (2008), 325--348. \href{https://doi.org/10.4064/aa133-4-3}{doi:10.4064/aa133-4-3}.

[M] M. Mignotte, \emph{Peth\H{o}'s cubics}, Publ. Math. Debrecen \textbf{56} (2000), 481--505. \href{https://publi.math.unideb.hu/paper/601/download/10_5486_PMD_2000_2161.pdf}{Theorem on p.~482 and symmetry on p.~481}.

[Ma] E. M. Matveev, \emph{An explicit lower bound for a homogeneous rational linear form in the logarithms of algebraic numbers. II}, Izv. Math. \textbf{64} (2000), 1217--1269. \href{https://doi.org/10.1070/IM2000v064n06ABEH000314}{Corollary 2.3, p.~1219}.

\hypertarget{sourceO}{[O]} OpenAI, \emph{Absolute spectral height inequalities on the projective line}, \href{https://github.com/openai/math/tree/main/preprints/Absolute-spectral-height-inequalities-on-the-projective-line-December-14-2026}{OpenAI Math Release preprint}, 14 December 2026.

[W] I. Wakabayashi, \emph{On a family of cubic Thue equations with 5 solutions}, Acta Arith. \textbf{109} (2003), 285--298. \href{https://www.impan.pl/shop/en/publication/transaction/download/product/81921#page=6}{Lemma 3.5, p.~290}.
\end{document}